\documentclass[10pt,a4paper]{article}
\usepackage[hmargin=22mm,top=22mm,bottom=23mm,headheight=20pt,headsep=12pt,footskip=23pt]{geometry}
\usepackage{amsmath,amsfonts,amssymb,amsthm}
\usepackage[T1]{fontenc}
\usepackage{lmodern,booktabs,array}
\usepackage[scale=.92]{tgheros}
\usepackage{tikz,fancyhdr}
\definecolor{ink}{HTML}{142E44}
\definecolor{pine}{HTML}{086660}
\definecolor{mist}{HTML}{EEF6F5}
\definecolor{muted}{HTML}{4D6270}
\definecolor{rulegray}{HTML}{A3BCC0}
\newcommand{\runmark}{Main results}
\numberwithin{equation}{section}
\newcommand{\proofstep}[1]{\par\smallskip\noindent\textit{#1}\nobreak\enspace\ignorespaces}
\renewcommand{\sectionmark}[1]{\markboth{\runmark}{}}
\renewcommand{\headrule}{\hbox to\headwidth{\color{rulegray}\leaders\hrule height .45pt\hfill}}
\newcommand{\focusmath}[1]{\begingroup\setlength{\fboxsep}{7pt}\colorbox{mist}{\color{ink}$\displaystyle #1$}\endgroup}
\newcommand{\Wb}{\mathcal W}
\newcommand{\mcut}{\Lambda_\mu}
\newcommand{\sig}{{\sigma_*}}

\newtheoremstyle{paper}{5pt plus 2pt minus 1pt}{4pt plus 2pt minus 1pt}{\itshape}{}{\color{ink}\bfseries}{.}{.5em}{\thmname{#1}\thmnumber{ #2}\thmnote{\ \normalfont\color{pine}(\textit{#3})}}
\theoremstyle{paper}
\newcommand{\pb}{p_{\rm b}}
\newcommand{\wt}{\langle x\rangle}

\newcommand{\epsmu}{\varepsilon_\mu}
\newcommand{\pcl}{\mathcal P_\mu}
\newcommand{\nr}{\mathcal N}
\newcommand{\sols}{\mathcal S_\mu}
\newcommand{\soll}{\mathcal L_\mu}
\newtheoremstyle{paperremark}{5pt plus 2pt minus 1pt}{4pt plus 2pt minus 1pt}
  {\normalfont}{}{\color{ink}\bfseries}{.}{.5em}
  {\thmname{#1}\thmnote{\ \normalfont\color{pine}(\textit{#3})}}
\newtheorem{theorem}{Theorem}[section]
\newtheorem{proposition}[theorem]{Proposition}
\newtheorem{lemma}[theorem]{Lemma}
\newtheorem{corollary}[theorem]{Corollary}
\theoremstyle{paperremark}

\theoremstyle{paper}

\newcommand{\R}{\mathbb R}
\newcommand{\HH}{H^1(\R^N)}
\newcommand{\Sph}{\mathcal S}
\newcommand{\D}{D_p}
\newcommand{\ct}{c_*}
\newcommand{\norm}[1]{\left\|#1\right\|}
\newcommand{\ep}{\varepsilon}
\newcommand{\dd}{\,dx}
\newcommand{\la}{\langle}
\newcommand{\ra}{\rangle}
\usepackage[unicode,hidelinks,hypertexnames=false,bookmarksnumbered=true,bookmarksdepth=3,
  pdftitle={Uniqueness and classification of positive solutions to Choquard equations},
  pdfauthor={Shiwang Ma},
  pdfsubject={Positive solutions of the Choquard equation under a Sobolev critical perturbation},
  pdfkeywords={Choquard equation, uniqueness, nondegeneracy, classification, Sobolev critical growth, positive bubble towers}]{hyperref}
\renewcommand{\subsectionmark}[1]{\markboth{\runmark}{}}
\makeatletter
\renewcommand*\l@section[2]{%
  \addvspace{3pt}\begingroup\rmfamily\bfseries\color{pine}%
  \@dottedtocline{1}{0pt}{4.65em}{#1}{#2}\endgroup}
\renewcommand*\l@subsection{\@dottedtocline{2}{1.25em}{2.8em}}
\renewcommand{\@dotsep}{6.2}
\renewcommand{\@pnumwidth}{2.1em}
\renewcommand{\@tocrmarg}{3.2em}
\renewcommand{\section}{\@startsection{section}{1}{0pt}{-2.8ex plus -1ex minus -.2ex}{1.1ex plus .2ex}{\normalfont\fontsize{13}{16}\selectfont\bfseries\color{ink}}}
\renewcommand{\subsection}{\@startsection{subsection}{2}{0pt}{-2.2ex plus -.6ex minus -.2ex}{1ex plus .2ex}{\normalfont\large\bfseries\color{ink}}}
\renewcommand{\subsubsection}{\@startsection{subsubsection}{3}{0pt}{-1.9ex plus -.5ex minus -.2ex}{.8ex plus .2ex}{\normalfont\normalsize\bfseries\color{ink}}}
\let\paperparagraph\paragraph
\renewcommand{\paragraph}{\paperparagraph*}
\newcommand{\minorheading}{\@startsection{paragraph}{4}{0pt}{-1.55ex plus -.4ex minus -.2ex}{.55ex plus .15ex}{\normalfont\normalsize\bfseries\color{pine}}}
\def\paper@paragraph@number{(\alph{paragraph})\enspace}
\renewcommand{\@seccntformat}[1]{\@ifundefined{paper@#1@number}%
  {\csname the#1\endcsname\quad}{\csname paper@#1@number\endcsname}}
\makeatother
\allowdisplaybreaks[2]
\newcommand{\paperdisplays}{%
  \setlength{\abovedisplayskip}{4.5pt plus 1.5pt minus 1pt}%
  \setlength{\belowdisplayskip}{4.5pt plus 1.5pt minus 1pt}%
  \setlength{\abovedisplayshortskip}{2pt plus 1pt}%
  \setlength{\belowdisplayshortskip}{3.5pt plus 1pt minus 1pt}}
\AtBeginDocument{%
  \let\papernormalsize\normalsize
  \renewcommand{\normalsize}{\papernormalsize\paperdisplays}%
  \paperdisplays}
\newcommand{\Hr}{H^1_{\rm rad}(\R^N)}
\newcommand{\Om}{|\mathbb S^{N-1}|}
\newcommand{\Lop}{\mathcal L_U}
\newcommand{\diffp}{\,d}
\newcommand{\av}[2]{\overline{#1}_{#2}}
\newcommand{\cC}{\mathcal C}
\newcommand{\I}{\mathcal I}
\newcommand{\en}[1]{\langle #1\rangle}
\newcommand{\cH}{\mathcal H}
\newcommand{\cA}{\mathcal A}
\newcommand{\cE}{\mathcal E}
\newcommand{\F}{\mathcal F}
\newcommand{\supp}{\operatorname{supp}}
\newcommand{\vp}{\varphi}
\newcommand{\hd}{\mathcal H^*}
\newcommand{\cs}{\mathfrak c}
\newcommand{\B}{\mathcal B}
\newcommand{\rI}[1]{\|#1\|_{I}}
\newcommand{\ddg}[2]{\mathcal G(#1,#2)}
\newcommand{\trig}{\psi_1}
\newcommand{\ptfive}{p_{\rm t}}
\begin{document}
\thispagestyle{plain}
\begin{center}
{\fontsize{19}{23}\selectfont\bfseries\color{ink}
Uniqueness and classification of positive\\[2pt]
solutions to Choquard equations{\normalfont\small\hyperlink{grantnote}{\textsuperscript{*}}}\par}
\vspace{10pt}
{\large\bfseries Shiwang Ma\par}
\vspace{5pt}
{\small School of Mathematical Sciences and LPMC, Nankai University\\
Tianjin 300071, China\par}
\end{center}
\begingroup
\renewcommand{\thefootnote}{\fnsymbol{footnote}}
\footnotetext[1]{\hypertarget{grantnote}{}This work is supported by the National Natural Science Foundation of China (Grant No.~12671198).%
\\\textit{Email address.} \href{mailto:shiwangm@nankai.edu.cn}{\texttt{shiwangm@nankai.edu.cn}}}
\endgroup
\par\smallskip
\begingroup
\small
\setlength{\parindent}{1.25em}
\noindent\textbf{Abstract.}
We study the long-standing open problem of uniqueness of positive solutions to the Choquard equation
\[
 -\Delta U+U=(I_\alpha*U^p)U^{p-1},\quad U\in H^1(\mathbb R^N),\qquad
 N\ge3,\quad 0<\alpha<N,\quad \frac{N+\alpha}{N}<p<\frac{N+\alpha}{N-2}.
\]

This problem dates back to Lieb's pioneering work in 1977. Despite decades of progress, the case \(p<2\) with \(\alpha\ne2\) remained open in general. The singular factor \(U^{p-2}\) and the algebraic decay of \(U\) obstruct standard spectral comparison and continuation arguments.
We combine the order-preserving property of the normalized Riesz operator with a Nehari manifold argument to prove uniqueness up to translations throughout the admissible range. The centered solution \(U_0\) is nondegenerate modulo translations and has Morse index one.
For \(p<2\), the optimal power of the \(H^1\)-distance to the extremals in the sharp Choquard inequality is \(2\) for nonnegative functions and \(2+\frac{2(2-p)}{Np-2\alpha}\) for general real-valued functions.

As an application, we study the classification of positive solutions under the Sobolev critical perturbation \(\nu U^{(N+2)/(N-2)}\). We find new dimension-dependent patterns of multiplicity and concentration. Fix an admissible pair \((\alpha,p)\) and take \(\nu>0\) sufficiently small. For \(N=3\) and \(p\ge\min\{2,1+\alpha/2\}\), the number of solutions drops from two to one at \(p=2+\alpha\). For \(N=4\), two solutions persist at \(p=1+\alpha/2\).
For \(p<\min\{2,1+\alpha/4\}\), there are exactly four solutions in dimension five and three in dimension six. In both dimensions, two solutions concentrate at asymptotically equal scales but have distinct \(L^2\) limits, \(0\) and \(U_0\).
For \(N\ge7\) and \(p<\min\{2,1+\alpha/(N-2)\}\), positive bubble towers of every finite length yield infinitely many solutions for each such \(\nu\). All counts are up to translations.
\par\endgroup
\begingroup
\small
\setlength{\parskip}{0pt}
\setlength{\parindent}{0pt}
\renewcommand{\contentsname}{Contents}
\tableofcontents
\endgroup
\par
\section{Introduction and main results}\label{sec:intro}
Let \(N\ge3\) and let \(I_\alpha\) denote the Riesz potential of order \(\alpha\in(0,N)\). We consider the Choquard equation
\begin{equation}\tag{C}\label{eq:pure}
 -\Delta U+U=(I_\alpha*U^p)U^{p-1}\quad\text{in }\R^N,\qquad U>0,\quad U\in\HH.
\end{equation}
\emph{Must any two positive solutions be translates?} We prove that they are whenever
\[
 p_-:=\frac{N+\alpha}{N}<p<\frac{N+\alpha}{N-2}=:p_+.
\]
As an application, we study the Choquard equation with a Sobolev critical perturbation
\[
 -\Delta U+U=(I_\alpha*U^p)U^{p-1}+\nu U^{(N+2)/(N-2)},\qquad U>0,\quad U\in\HH.
\]
To distinguish the perturbed equation from \eqref{eq:pure}, we set \(u=\nu^{(N-2)/4}U\) and write
\begin{equation}
 -\Delta u+u=\mu(I_\alpha*u^p)u^{p-1}+u^{(N+2)/(N-2)},\qquad u>0,\quad u\in\HH.\tag{$Q_\mu$}\label{eq:Q}
\end{equation}
We classify its positive solutions for fixed \((\alpha,p)\) as \(\nu\downarrow0\), that is, as \(\mu=\nu^{-(N-2)(p-1)/2}\to\infty\).

We normalize the Riesz potential in \eqref{eq:pure} by
\[
 I_\alpha(x)=\frac{\Gamma((N-\alpha)/2)}{2^\alpha\pi^{N/2}\Gamma(\alpha/2)}
             |x|^{\alpha-N}.
\]
By the Hardy--Littlewood--Sobolev (HLS) inequality \cite{Lieb} and the definition of \(p_\pm\),
\[
 s=\frac{2Np}{N+\alpha},\qquad
 \int (I_\alpha*|U|^p)|U|^p\lesssim\|U\|_s^{2p},
 \qquad 2<s<\frac{2N}{N-2}\ \Longleftrightarrow\ p_-<p<p_+.
\]
At \(p=p_-\) we have \(s=2\). For the lower critical problem with an external potential see \cite{MVSlow}.

\subsection{The uniqueness problem for the Choquard equation}
The classical case of \eqref{eq:pure}, with \(N=3\) and \(\alpha=p=2\), arises in Pekar's theory of the polaron, described in his 1954 monograph \cite{Pekar}. In 1976 Choquard proposed studying the associated minimization problem in a model of a one-component plasma \cite{Lieb77,Guide}. Lieb \cite{Lieb77} proved in 1977 that a positive minimizer at fixed mass exists and is unique up to translations. In 1980 Lions \cite{Lions80} obtained infinitely many solutions without a sign restriction. This left open the question whether \emph{every positive solution is a translate of the minimizer}.

For the local equation \(-\Delta U+U=U^{q-1}\), Kwong \cite{Kwo} proved uniqueness of the positive radial solution in 1989 for \(2<q<2N/(N-2)\).

For the Choquard equation with \(\alpha=p=2\), the admissible dimensions are \(N=3,4,5\). In 1999 Tod and Moroz \cite{TM} studied the radial problem in dimension three. In 2008 Choquard, Stubbe and Vuffray \cite{CSV} proved uniqueness of the positive radial profile.

In 2009 Lenzmann \cite[Theorem~4]{Len} and Wei and Winter \cite{WW} proved nondegeneracy of the three-dimensional ground state. Its linearized kernel is spanned by the three translation modes. Krieger, Lenzmann and Rapha\"el \cite[Section~4]{KLR} proved uniqueness of the positive radial solution and triviality of the radial kernel in dimension four.

In 2010 Ma and Zhao \cite{MZ} proved that in the classical three-dimensional case every positive solution is radial about some point. Uniqueness up to translations was thus settled for \emph{all} positive solutions in this case.

For general \(\alpha\) and \(p\), Moroz and Van Schaftingen \cite{MVS} established the optimal existence range \(p_-<p<p_+\) in 2013. They proved radial symmetry up to translations of positive ground states and determined their decay at infinity, which is exponential for \(p>2\) and algebraic for \(p<2\). Here a ground state minimizes the action among all nonzero solutions.

In 2016 Xiang \cite{Xiang} proved uniqueness and nondegeneracy of positive ground states for \(N=3\), \(\alpha=2\) and \(2<p<2+\varepsilon\). In 2017 Wang and Yi \cite{WY} obtained uniqueness of positive solutions for \(\alpha=p=2\) in dimensions four and five. For a survey of the results then available, see \cite[Section~3.3.5]{Guide}.

In 2019 Seok \cite[Theorems~1.1--1.4]{Seok} proved uniqueness and nondegeneracy of positive radial ground states in the following two parameter ranges
\[
 \begin{aligned}
  &N=3,\quad 2\le p<3, &&0<\alpha<\varepsilon,\\
  &N\ge3,\quad 2<p<\frac{2N}{N-2}, &&N-\varepsilon<\alpha<N,
 \end{aligned}
\]
where \(\varepsilon=\varepsilon(N,p)>0\).

In 2021 Chen \cite{Chen} proved nondegeneracy of ground states in the full space for \(\alpha=p=2\) and \(N=3,4,5\). In 2022 Arora and Roudenko \cite[Appendix~A]{AR} gave a unified proof of radial uniqueness in these dimensions.

In a 2022 preprint, Li \cite[Theorems~1.5, 1.8 and~1.9]{ZLi} established a priori bounds and compactness up to translations near the Newtonian case. For each \(N\in\{3,4,5\}\), Li proved uniqueness and nondegeneracy of \emph{all} positive solutions whenever
\[
 |\alpha-2|\le\varepsilon_N,\qquad 2\le p\le2+\varepsilon_N
\]
for some \(\varepsilon_N>0\). In 2024 Luo, Zhang and Xu \cite{LZX} gave another proof of uniqueness and nondegeneracy of ground states for \(N=3\), \(p=2\) and \(\alpha\) close to \(2\).

In 2025 Xia, Zhang and Zhang \cite{XZZdecay} established algebraic decay of positive solutions for \(p<2\) without assuming radial symmetry. In May 2026 de Souza B\"oer, dos Santos and de Paula Ramos \cite{BSR} proved a symmetry theorem for a coupled Hartree system whose scalar case gives radial symmetry up to translations for every positive solution of \eqref{eq:pure} with \(p\ge2\).

In November 2026 Fan, Li and Zhang \cite[Theorem~1.1]{FLZ} and Xia, Zhang and Zhang \cite[Theorem~1.1]{XZZ} settled the symmetry question for the full range \(p_-<p<p_+\). Every positive solution is radial and strictly decreasing about some point.

Fan, Li and Zhang \cite[Theorems~1.2 and~1.3]{FLZ} proved uniqueness up to translations, nondegeneracy and Morse index one for \emph{all} positive solutions when \(0<\alpha<N\) and \(2\le p<p_+\). Xia, Zhang and Zhang \cite[Theorem~1.2]{XZZ} proved uniqueness and nondegeneracy for \(2<\alpha<N\) and \(2\le p<p_+\), and for \(\alpha=2\) throughout the admissible range \(p_-<p<p_+\). The range left open by these two preprints for uniqueness and nondegeneracy is
\[
 \focusmath{0<\alpha<N,\qquad \alpha\ne2,\qquad p_-<p<\min\{2,p_+\}.}
\]
For \(N\ge5\) and fixed \(\alpha\in(0,N)\setminus\{2\}\), the fraction of the admissible \(p\)-interval in this region is \[ \frac{\min\{2,p_+\}-p_-}{p_+-p_-}=\begin{cases} 1,&0<\alpha\le N-4,\\[3pt] \dfrac{(N-2)(N-\alpha)}{2(N+\alpha)},&N-4<\alpha<N. \end{cases} \] Thus for every fixed \(\alpha>0\), \(\alpha\ne2\), this region contains the \emph{entire} admissible interval whenever \(N\ge\alpha+4\). \par For \(\alpha=2\) the corresponding fraction is zero. Since this line has zero area in the \((\alpha,p)\)-plane, the fraction of the total admissible area left open for \(N\ge5\) is \[ 1-\frac{\displaystyle\int_{N-4}^{N}(p_+-2)\,d\alpha}{\displaystyle\int_0^N(p_+-p_-)\,d\alpha}=1-\frac{8}{3N}\longrightarrow1\qquad(N\to\infty). \] This fraction exceeds one half for every \(N\ge6\). Theorem~\ref{thm:pure} settles the remaining case and establishes uniqueness and nondegeneracy throughout the admissible range.

We call a positive solution \(U\) \emph{centered} if its center of symmetry is the origin. The real linearization at \(U\) is
\[
 \mathcal L_U h=-\Delta h+h-(p-1)(I_\alpha*U^p)U^{p-2}h-pU^{p-1}\big(I_\alpha*(U^{p-1}h)\big).
\]
We regard \(\mathcal L_U\) as a symmetric map from \(\HH\) to \(H^{-1}(\R^N)\). Its closed form, bounded from below, defines a self-adjoint operator on \(L^2(\R^N)\).

\begin{theorem}[Uniqueness and nondegeneracy in the full admissible range]\label{thm:pure}
Let \(N\ge3\), \(0<\alpha<N\) and \(p_-<p<p_+\). Then the following assertions hold.
\begin{enumerate}
\item[(i)] There is a unique centered positive solution \(U_0\) of \eqref{eq:pure}. It is radial, \(U_0'(r)<0\) for \(r>0\), and every positive solution has the form \(U_0(\cdot-x_0)\).
\item[(ii)] For every such solution \(U\),
\[
 \focusmath{\operatorname{ind}(\mathcal L_U)=1,\qquad
 \ker\mathcal L_U=\operatorname{span}\{\partial_j U:1\le j\le N\}.}
\]
\end{enumerate}
\end{theorem}

Two obstructions coincide in the remaining range. The subquadratic power prevents the continuation in \(\alpha\) used by Fan, Li and Zhang \cite{FLZ}, and the restriction \(\alpha\ne2\) rules out the Newtonian comparison used for \(p<2\).\par For fixed \(2<p<2N/(N-2)\), the continuation argument of Fan, Li and Zhang \cite[Lemma~5.3]{FLZ} starts from uniqueness near \(\alpha=N\). Compactness and local continuation then keep the number of centered solutions constant as \(\alpha\) varies. For fixed \(p<2\), one cannot start near \(N\), since
\[
 p>1+\frac{\alpha}{N}\qquad\Longrightarrow\qquad \alpha<N(p-1)<N.
\]
Even with a different starting point, the local argument in \cite[Lemma~5.3, Step~2]{FLZ} requires Fr\'echet differentiability from \(H^1_{\rm rad}\) to \(H^{-1}_{\rm rad}\). For \(p<2\), the equation can be linearized at a centered solution \(U\) along each fixed direction. For radial perturbations supported on annuli tending to infinity, however, the linearization error can be of the same order as the perturbation itself (Section~\ref{sec:nondeg}). Thus invertibility of the radial linearization does not suffice to apply the implicit function theorem.

The spectral comparison of Xia, Zhang and Zhang \cite[Lemma~6.9]{XZZ} requires a strict sign. For a centered solution \(U\), put \(V=(I_\alpha*U^p)U^{p-2}\). For the nonconstant radially nonincreasing test functions \(f\) considered there, the required implication is
\[ \int_{\R^N}VU^2f\,dx=0\quad\Longrightarrow\quad\int_{\R^N}U^2f\,dx<0. \]
For \(p\ge2\), \(V\) is strictly decreasing, so the implication follows from Chebyshev's inequality with weight \(U^2\). For \(p<2\), \(I_\alpha*U^p\) decreases while \(U^{p-2}\) increases. The algebraic decay estimates in \cite{XZZdecay} and \cite[Lemma~2.3]{XZZ} give
\[ 0<\lim_{r\to\infty}r^{(N-\alpha)/(2-p)}U(r)<\infty,\qquad \lim_{r\to\infty}V(r)=1. \]
Thus multiplication by \(V\) is not compact from \(H^1\) to \(H^{-1}\), and the limit at infinity gives no ordering of \(V\) at finite radii. When \(\alpha=2\), the Poisson identity \(-\Delta(I_2*U^p)=U^p\) yields the integral comparison needed for the strict sign. For \(\alpha>2\), this identity is unavailable, so the comparison leaves the spectral endpoint \(\lambda=p-1\) unresolved \cite[Remark~6.10]{XZZ}. For \(0<\alpha<2\), an obstruction arises even earlier. The proof that the normalized Riesz operator preserves radial monotonicity relies on log-concavity of the transformed kernel, established for \(\alpha\ge2\) in \cite[Lemmas~5.2 and~5.3]{XZZ}.

To prove isolation we estimate the difference of two solutions directly. To obtain the strict sign we compare \(V(r)\) with its \(U^2\)-weighted average over \(B_r\). This comparison requires no pointwise monotonicity of \(V\).

The perturbation problem explains why we need both assertions for \emph{every} positive solution. When passing to the limit away from a concentration point, we do not know in advance whether the limit minimizes the action. Part~\textup{(i)} identifies any such limit that extends to a positive \(\HH\) solution of \eqref{eq:pure}. Part~\textup{(ii)} then gives
\[
 \ker\mathcal L_{U_0}\cap\Hr=\{0\},
\]
which allows us to compare solutions having the same limit.

\paragraph{The subquadratic case.}
We use \cite[Theorems~1.2 and~1.3]{FLZ} for \(p\ge2\) and give a proof for all admissible \(p<2\), including \(\alpha=2\). Let \(U\) be a centered positive solution of \eqref{eq:pure} with \(p<2\). The difference estimate in Lemma~\ref{pure:secant} gives local uniqueness.
To establish the strict sign for the full range of \(\alpha\), we prove that \(\log U\) is convex in \(r^2/2\) and deduce
\[ \frac{\displaystyle\int_{B_r} VU^2\,dx}{\displaystyle\int_{B_r} U^2\,dx}>V(r)
 \qquad(r>0).
\]
Consequently the quotient on the left is strictly decreasing. For \(0<\alpha<2\) we use the order given by averages on balls with respect to \(VU^2\,dx\). For \(\alpha\ge2\) the pointwise radial order suffices.

The normalized Riesz operator preserves this order. We fix one density in the Riesz interaction and maximize over the other. The chain of inequalities in Proposition~\ref{maxcone} shows that the constrained maximizer also maximizes the functional with one density fixed over the full radial unit ball. Iterating the order-preserving operators on bounded directions then shows that a failure of radial coercivity would give a function \(f\) with
\[
  \mathcal L_U(Uf)=0,\qquad \int VU^2f=0,\qquad \int U^2f<0.
\]
For \(U_\rho(x)=\rho^{(2+\alpha)/(2p-2)}U(\rho x)\), differentiation gives \(\mathcal L_U(\partial_\rho U_\rho|_{\rho=1})=-2U\). Pairing with \(Uf\) and using symmetry yields \(\int U^2f=0\), a contradiction. The radial spectral gap then yields quadratic growth on the Nehari manifold. We conclude by a deformation argument as in \cite[Section~7]{XZZ}.

\paragraph{The upper critical exponent.}
At \(p=p_+\) the massless equation \[ -\Delta U=(I_\alpha*U^{p_+})U^{p_+-1} \]
is invariant under \(U(x)\mapsto\lambda^{(N-2)/2}U(\lambda x)\). Du and Yang \cite{DY} classified its positive solutions in the range \(p_+\ge2\). For nondegeneracy of the bubble, see Du and Yang \cite{DY} and Giacomoni, Wei and Yang \cite{GWY} for perturbative results, and Li, Liu, Tang and Xu \cite{LLTX} for \(N\ge3\), \(0<\alpha<N\). Here the derivative with respect to \(\lambda\) at \(\lambda=1\) belongs to the kernel of the massless linearization.

\paragraph{Quantitative stability.} Bianchi and Egnell \cite{BE} proved that the deficit in the sharp Sobolev inequality controls the squared distance to its extremals. For the Newtonian interaction \((N,\alpha,p)=(3,2,2)\), d'Avenia and Squassina \cite[Theorem~1.1]{dAS} obtained a local quadratic estimate for the energy at fixed mass. Feliciangeli, Rademacher and Seiringer \cite[Lemma~6]{FRS} proved a global quadratic bound for the Pekar energy on the unit \(L^2\)-sphere. For \(N\ge3\), \(\alpha=N-2\) and \(p=2\), Gu and Yang \cite[Theorem~1.4]{GuYang} proved a global quadratic remainder for the sharp mass-critical Hartree interpolation inequality with both the \(L^2\)-norm and the \(L^2\)-norm of the gradient fixed.

For \(2\le p<p_+\), we combine the uniqueness and nondegeneracy results of Fan, Li and Zhang \cite[Theorems~1.2 and~1.3]{FLZ} with compactness of normalized extremizing sequences modulo translations to obtain a quadratic estimate for the sharp Choquard inequality. We prove sharp stability for \(p_-<p<\min\{2,p_+\}\) as an application of Theorem~\ref{thm:pure}. For nonnegative functions the optimal power of the \(H^1\)-distance to the extremals remains two. For general real-valued functions it increases to \(2+\frac{2(2-p)}{Np-2\alpha}\), even in the radial class (Theorem~\ref{thm:stability}).
\subsection{Classification under a Sobolev critical perturbation}
Theorem~\ref{thm:pure} singles out one positive solution \(U_0\). How many positive solutions can an arbitrarily small Sobolev critical perturbation produce? In dimensions five and six, two solutions can have the same leading bubble and asymptotically equal concentration scales. In the original variables, one converges to zero and the other to \(U_0\) in \(L^2(\R^N)\). In dimensions seven and higher, even the number of bubbles can be arbitrarily large for a single fixed perturbation.

Let \(Q=2N/(N-2)\). For the exact counts in \eqref{eq:Q} we assume \(N\ge3\), \(0<\alpha<N\) and
\[
 \begin{cases}
  \min\{2,1+\alpha/2\}\le p<3+\alpha,& N=3,\\
  p_-<p<p_+,& N\ge4.
 \end{cases}
\]
In this range we fix \(N,\alpha,p\) and count positive solutions up to translations. In the original variables there is a unique bounded branch of centered solutions. It converges to \(U_0\) in \(H^1\) as \(\nu\downarrow0\). In the variables of \eqref{eq:Q} we denote this branch by \(G_\mu\). For any choice of centered solutions \(u_\mu\) with \(u_\mu\ne G_\mu\) for all sufficiently large \(\mu\), we have \(u_\mu(0)\to\infty\) as \(\mu\to\infty\).

Indeed, consider centered solutions \(U\) of the perturbed equation in the original variables. If \(U\) remains bounded in \(H^1\) as \(\nu\downarrow0\), then
\[
 \|\nu U^{Q-1}\|_{H^{-1}}\lesssim \nu\|U\|_{H^1}^{Q-1}=o(1).
\]
Since \(2<s<Q\), radial compactness in \(L^s\) and the HLS inequality give convergence of the nonlocal term in \(H^{-1}\) along a subsequence. Since \(-\Delta+1\) is an isomorphism from \(H^1\) onto \(H^{-1}\), the same subsequence converges strongly in \(H^1\). Testing the equation by \(U\) gives
\[
 1\lesssim \|U\|_{H^1}^{2p-2}+\nu\|U\|_{H^1}^{Q-2}.
\]
Hence the limit is nonzero, and Theorem~\ref{thm:pure}\textup{(i)} identifies it as \(U_0\).

For \(p\ge2\), the implicit function theorem now gives local uniqueness in the radial space. For \(p<2\), Lemma~\ref{pure:secant} controls the normalized difference of two such solutions. We give both arguments in Section~\ref{sec:large}.

\paragraph{Comparison with local powers.}
For the local problem
\[
 -\Delta u+u=\mu u^{q-1}+u^{Q-1},\qquad 2<q<Q,
\]
Wei and Wu \cite{WeiWu} obtained at least two positive radial solutions for \(N=3\), \(2<q<4\) and large \(\mu\). Ma and Moroz \cite{MMlocal} determined the concentrating scale of ground states in the small-parameter limit. For the classification at small frequency in dimension three see Akahori, Ibrahim, Kikuchi, Shibata and Wei \cite{AIKSW}. For two strictly subcritical local powers, Song and Zou \cite{SZ} proved uniqueness for every positive frequency when \(N\ge5\). For the local problem displayed above, M.~Liu, T.~Liu, Song and Zou \cite[Theorem~1.1]{LLSZ} proved uniqueness up to translations for every \(N\ge5\), \(2<q<Q\) and \(\mu>0\). By Theorem~\ref{thm:count}, for \(N\ge7\) and \(p_-<p<\min\{2,1+\alpha/(N-2)\}\), equation \eqref{eq:Q} has infinitely many positive solutions for each sufficiently large fixed \(\mu\). In this comparison, multiplicity in dimensions \(N\ge5\) is specific to the Choquard interaction.

\paragraph{Choquard equations with a local term.}
Li, Ma and Zhang \cite{LMZ} studied existence and qualitative properties for equations with a local power. Ma and Moroz considered the asymptotics of ground states for \(p_-\le p\le p_+\), \(2<q<Q\) in \cite{MMcomb}, the locally critical case \(q=Q\) in \cite{MM}, and a general attractive local perturbation in \cite{MMgen}. The classification below concerns arbitrary positive solutions. In particular, there is no prescribed upper bound on the action or the Morse index.

We denote the set of positive solutions of \eqref{eq:Q} modulo translations by \(\pcl\) and write \(\nr(\alpha,p,\mu)=\#\pcl\). We center each representative at its maximum and set
\[
 \sols=\{u\in\pcl:u(0)<1\},\qquad \soll=\{u\in\pcl:u(0)>1\}.
\]
We call these solutions small and large, respectively. Whenever the integrals are finite, we write
\[
 A(u)=\|\nabla u\|_2^2,\quad M(u)=\|u\|_2^2,\quad B(u)=\|u\|_Q^Q,\quad
 \D(u)=\int (I_\alpha*|u|^p)|u|^p.
\]
Thus \(A(u)\), \(M(u)\) and \(B(u)\) are defined for \(u\in D^{1,2}(\R^N)\), \(u\in L^2(\R^N)\) and \(u\in L^Q(\R^N)\), respectively.
The HLS inequality gives \(\D(u)<\infty\) for \(u\in L^s(\R^N)\).
For the action and its least value on the Nehari manifold we use
\[
 J_\mu(u)=\tfrac12\|u\|_{H^1}^2-\tfrac1Q B(u_+)-\tfrac{\mu}{2p}\D(u_+),
 \qquad m_\mu=\inf_{u_+\ne0}\max_{t>0}J_\mu(tu).
\]
Let \(S\) be the sharp constant in \(S\|w\|_Q^2\le\|\nabla w\|_2^2\). Put
\[
 \ct=\frac{S^{N/2}}N,\qquad
  \delta=N+\alpha-(N-2)p.
\]
Thus \(0<\delta<2p\) and \(2<s<Q\). Define the transition power by
\[
 \pb=\begin{cases}
 2+\alpha,&N=3,\\[2pt]
 1+\alpha/(N-2),&N\ge4.
 \end{cases}
\]

\paragraph{From two solutions to exact counts.}
For \(N\ge4\), Ma \cite[Theorem~1.2]{Ma} obtained at least two positive solutions when \(p_-<p<\pb\) and \(\mu\) is large. Is two the exact number? Theorem~\ref{thm:count} gives an affirmative answer in dimension four, even at \(p=\pb\). For \(N\ge5\) and \(p\) sufficiently close to \(p_-\), the count is four in dimension five, three in dimension six and infinite in every higher dimension.

In dimension three, Ma \cite[Theorem~1.2]{Ma} obtained at least two solutions for \(p_-<p<1+\alpha\) and for \(\max\{2,1+\alpha\}<p<2+\alpha\) when \(\mu\) is large. Theorem~\ref{thm:count} gives exactly two solutions throughout the intervening interval \(1+\alpha\le p\le\max\{2,1+\alpha\}\) considered in \cite[Remark~1.1]{Ma}. For \(1\le\alpha<3\) this interval reduces to \(p=1+\alpha\).

We first identify the solution that converges to \(U_0\) after rescaling. A bound on the maximum and a bound on the action give equivalent characterizations.

\begin{theorem}[The small solution]\label{thm:smallfull}
Fix \(N\ge3\), \(0<\alpha<N\), \(p_-<p<p_+\) and \(0<\sigma<\ct\). For \(N=3\) assume also \(p\ge\min\{2,1+\alpha/2\}\). Then, for all sufficiently large \(\mu\),
\[
 \pcl=\sols\mathbin{\dot\cup}\soll,\qquad
 \sols=\{u\in\pcl:J_\mu(u)\le\ct-\sigma\}=\{G_\mu\}.
\]
Moreover,
\[
 J_\mu(G_\mu)=m_\mu,\qquad
 \mu^{1/(2p-2)}G_\mu\longrightarrow U_0\quad\text{in }H^1(\R^N).
\]
If \(p<2\), then \(G_\mu\) has Morse index one and its kernel consists of the translation modes.
\end{theorem}

Under the assumptions of Theorem~\ref{thm:smallfull}, set \(\epsmu=\mu^{-1/(2p-2)}\). Then for every fixed \(R>\|U_0\|_{H^1}\) and all sufficiently large \(\mu\),
\[
 \{u\in\pcl:\|u/\epsmu\|_{H^1}\le R\}=\{G_\mu\}.
\]
Indeed, \(G_\mu/\epsmu\to U_0\), while \(\|u/\epsmu\|_{H^1}\le R\) gives \(J_\mu(u)\le \epsmu^2 R^2/2<\ct/2\). Theorem~\ref{thm:smallfull} with \(\sigma=\ct/2\) gives the assertion. Its disjoint decomposition also gives
\[
 \nr(\alpha,p,\mu)=1+\#\soll.
\]
In particular, if \(u_\mu\ne G_\mu\) for all sufficiently large \(\mu\), then \(u_\mu(0)>1\). If these maxima did not tend to infinity, they would be bounded along a sequence \(\mu_j\to\infty\). Lemma~\ref{peak} would then give a subsequence along which \(u_{\mu_j}(0)\to0\), a contradiction.

\begin{theorem}[Exact counts and a lower bound in dimension three]\label{thm:count}
Fix \(N\ge3\), \(0<\alpha<N\) and \(p_-<p<p_+\). Define \(\ptfive\) by the second column below. Then there exists
\(\mu_0=\mu_0(N,\alpha,p)>0\) such that, for every \(\mu\ge\mu_0\), the number \(\nr=\nr(\alpha,p,\mu)\)
of positive solutions of \eqref{eq:Q} up to translations satisfies
\begin{equation}\label{eq:count}
 \begingroup
 \setlength{\arraycolsep}{12pt}\renewcommand{\arraystretch}{1.30}
 \begin{array}{@{}c c c c c c@{}}
 \toprule
 N & \ptfive & p_-<p<\ptfive & \ptfive\le p<\pb & p=\pb & \pb<p<p_+\\
 \midrule
 3 & \mbox{\(\min\{2,1+\alpha/2\}\)} & \ge 2 & 2 & 1 & 1\\
 4 & \mbox{\(1+\alpha/4\)} & \text{\normalfont\textemdash} & 2 & 2 & 1\\
 5 & \mbox{\(\min\{2,1+\alpha/4\}\)} & 4 & 2 & 1 & 1\\
 6 & \mbox{\(\min\{2,1+\alpha/4\}\)} & 3 & 2 & 1 & 1\\
 \ge 7 & \mbox{\(\min\{2,\pb\}\)} & \infty & 2 & 1 & 1\\
 \bottomrule
 \end{array}
 \endgroup
\end{equation}
The dash denotes the empty interval \((p_-,\ptfive)\) for \(N=4\), since \(\ptfive=p_-\). If \(\ptfive=\pb\), then \([\ptfive,\pb)\) is empty. In each case marked \(2\), exactly one solution is large.
For \(N=3\) and \(p_-<p<\ptfive\), the entry \(\ge2\) asserts only a lower bound.
\end{theorem}

\begin{figure}[!htb]
\centering
\begin{tikzpicture}[x=1bp,y=1bp,line join=round,line cap=round]
\definecolor{phA}{HTML}{24518F}
\definecolor{phB}{HTML}{00665F}
\definecolor{phC}{HTML}{98430E}
\definecolor{phD}{HTML}{674495}
\definecolor{phE}{HTML}{1A3147}
\definecolor{phF}{HTML}{ABBCC6}
\definecolor{phG}{HTML}{486276}
\definecolor{phH}{HTML}{E2ECFA}
\definecolor{phI}{HTML}{D4EFE9}
\definecolor{phJ}{HTML}{EDE4F7}
\definecolor{phK}{HTML}{FFE3BE}
\fill[phK] (19,138)--(142.33,156.8)--(204,156.8)--cycle;
\fill[phH] (19,156.8)--(204,213.2)--(204,232)--(19,175.6)--cycle;
\fill[phI] (19,138)--(142.33,156.8)--(204,156.8)--(204,213.2)--(19,156.8)--cycle;
\draw[phF,line width=0.44bp,dash pattern=on 1bp off 2bp] (204,138)--(204,232);
\draw[phF,line width=0.4bp,dash pattern=on 1bp off 2bp] (19,156.8)--(204,156.8);
\draw[phF,line width=0.4bp,dash pattern=on 1bp off 2bp] (142.33,138)--(142.33,156.8);
\draw[phA,line width=0.81bp,dash pattern=on 2.45bp off 2.1bp] (19,175.6)--(204,232);
\draw[phA,line width=1.05bp] (19,156.8)--(204,213.2);
\draw[phB,line width=0.98bp] (19,138)--(142.33,156.8);
\draw[phB,line width=0.98bp] (142.33,156.8)--(204,156.8);
\draw[phF,line width=0.65bp,dash pattern=on 2.2bp off 1.95bp] (19,138)--(204,156.8);
\draw[phG,line width=0.54bp] (19,138)--(211,138);
\fill[phG] (213,138)--(209,136.65)--(209,139.35)--cycle;
\draw[phG,line width=0.54bp] (19,138)--(19,238);
\fill[phG] (19,240)--(17.7,236)--(20.3,236)--cycle;
\node[phE,inner sep=0pt,font=\fontsize{9.6}{10.6}\selectfont] at (109.65,244) {$N=3$};
\node[phE,inner sep=0pt,font=\fontsize{8.6}{9.6}\selectfont] at (218,137.5) {$\alpha$};
\node[phE,inner sep=0pt,font=\fontsize{8.2}{9.2}\selectfont] at (11,238) {$p$};
\draw[phG,line width=0.5bp] (19,138)--(17,138);
\node[phE,inner sep=0pt,font=\fontsize{7.6}{8.6}\selectfont] at (12.2,138) {$1$};
\draw[phG,line width=0.5bp] (19,156.8)--(17,156.8);
\node[phE,inner sep=0pt,font=\fontsize{7.6}{8.6}\selectfont] at (12.2,156.8) {$2$};
\draw[phG,line width=0.5bp] (19,138)--(19,136);
\node[phE,inner sep=0pt,font=\fontsize{7.7}{8.7}\selectfont] at (19,130.6) {$0$};
\draw[phG,line width=0.5bp] (142.33,138)--(142.33,136);
\node[phE,inner sep=0pt,font=\fontsize{7.7}{8.7}\selectfont] at (142.33,130.6) {$2$};
\draw[phG,line width=0.5bp] (204,138)--(204,136);
\node[phE,inner sep=0pt,font=\fontsize{7.7}{8.7}\selectfont] at (204,130.6) {$3$};
\node[phA,inner sep=0pt,font=\fontsize{10.2}{11.2}\selectfont] at (98.55,190.45) {$\mathbf{1}$};
\node[phB,inner sep=0pt,font=\fontsize{11.5}{12.5}\selectfont] at (118.28,170.71) {$\mathbf{2}$};
\draw[phC,line width=.48bp] (150,153.9)--(159,144.8);
\fill[phC] (150,153.9) circle (.9bp);
\node[phC,inner sep=0pt,font=\fontsize{9.4}{10.4}\selectfont] at (169.3,144.2) {$\boldsymbol{\ge 2}$};
\fill[phH] (247,138)--(403,200.67)--(403,232)--(247,169.33)--cycle;
\fill[phI] (247,138)--(403,200.67)--(403,169.33)--cycle;
\draw[phF,line width=0.44bp,dash pattern=on 1bp off 2bp] (403,138)--(403,232);
\draw[phA,line width=0.81bp,dash pattern=on 2.45bp off 2.1bp] (247,169.33)--(403,232);
\draw[phB,line width=1.05bp] (247,138)--(403,200.67);
\draw[phB,line width=0.8bp,dash pattern=on 2.2bp off 1.95bp] (247,138)--(403,169.33);
\draw[phG,line width=0.54bp] (247,138)--(410,138);
\fill[phG] (412,138)--(408,136.65)--(408,139.35)--cycle;
\draw[phG,line width=0.54bp] (247,138)--(247,238);
\fill[phG] (247,240)--(245.7,236)--(248.3,236)--cycle;
\node[phE,inner sep=0pt,font=\fontsize{9.6}{10.6}\selectfont] at (323.44,244) {$N=4$};
\node[phE,inner sep=0pt,font=\fontsize{8.6}{9.6}\selectfont] at (417,137.5) {$\alpha$};
\node[phE,inner sep=0pt,font=\fontsize{8.2}{9.2}\selectfont] at (239,238) {$p$};
\draw[phG,line width=0.5bp] (247,138)--(245,138);
\node[phE,inner sep=0pt,font=\fontsize{7.6}{8.6}\selectfont] at (240.2,138) {$1$};
\draw[phG,line width=0.5bp] (247,169.33)--(245,169.33);
\node[phE,inner sep=0pt,font=\fontsize{7.6}{8.6}\selectfont] at (240.2,169.33) {$2$};
\draw[phG,line width=0.5bp] (247,138)--(247,136);
\node[phE,inner sep=0pt,font=\fontsize{7.7}{8.7}\selectfont] at (247,130.6) {$0$};
\draw[phG,line width=0.5bp] (403,138)--(403,136);
\node[phE,inner sep=0pt,font=\fontsize{7.7}{8.7}\selectfont] at (403,130.6) {$4$};
\node[phA,inner sep=0pt,font=\fontsize{10.2}{11.2}\selectfont] at (314.08,180.61) {$\mathbf{1}$};
\node[phB,inner sep=0pt,font=\fontsize{10.5}{11.5}\selectfont] at (349.96,169.02) {$\mathbf{2}$};
\fill[phH] (18,13)--(126,68)--(126,90)--(18,35)--cycle;
\fill[phI] (18,13)--(126,68)--(126,46)--(104.4,46)--cycle;
\fill[phK] (18,13)--(104.4,46)--(126,46)--cycle;
\draw[phF,line width=0.44bp,dash pattern=on 1bp off 2bp] (126,13)--(126,90);
\draw[phF,line width=0.4bp,dash pattern=on 1bp off 2bp] (18,46)--(126,46);
\draw[phF,line width=0.4bp,dash pattern=on 1bp off 2bp] (104.4,13)--(104.4,46);
\draw[phA,line width=0.81bp,dash pattern=on 2.45bp off 2.1bp] (18,35)--(126,90);
\draw[phA,line width=1.05bp] (18,13)--(126,68);
\draw[phB,line width=0.98bp] (18,13)--(104.4,46);
\draw[phB,line width=0.98bp] (104.4,46)--(126,46);
\draw[phC,line width=0.8bp,dash pattern=on 2.2bp off 1.95bp] (18,13)--(126,46);
\draw[phG,line width=0.54bp] (18,13)--(133,13);
\fill[phG] (135,13)--(131,11.65)--(131,14.35)--cycle;
\draw[phG,line width=0.54bp] (18,13)--(18,96);
\fill[phG] (18,98)--(16.7,94)--(19.3,94)--cycle;
\node[phE,inner sep=0pt,font=\fontsize{9.6}{10.6}\selectfont] at (70.92,102) {$N=5$};
\node[phE,inner sep=0pt,font=\fontsize{8.6}{9.6}\selectfont] at (140,12.5) {$\alpha$};
\node[phE,inner sep=0pt,font=\fontsize{8.2}{9.2}\selectfont] at (10,96) {$p$};
\draw[phG,line width=0.5bp] (18,13)--(16,13);
\node[phE,inner sep=0pt,font=\fontsize{7.6}{8.6}\selectfont] at (11.2,13) {$1$};
\draw[phG,line width=0.5bp] (18,46)--(16,46);
\node[phE,inner sep=0pt,font=\fontsize{7.6}{8.6}\selectfont] at (11.2,46) {$2$};
\draw[phG,line width=0.5bp] (18,13)--(18,11);
\node[phE,inner sep=0pt,font=\fontsize{7.7}{8.7}\selectfont] at (18,5.6) {$0$};
\draw[phG,line width=0.5bp] (104.4,13)--(104.4,11);
\node[phE,inner sep=0pt,font=\fontsize{7.7}{8.7}\selectfont] at (104.4,5.6) {$4$};
\draw[phG,line width=0.5bp] (126,13)--(126,11);
\node[phE,inner sep=0pt,font=\fontsize{7.7}{8.7}\selectfont] at (126,5.6) {$5$};
\node[phA,inner sep=0pt,font=\fontsize{10.2}{11.2}\selectfont] at (64.44,47.65) {$\mathbf{1}$};
\node[phB,inner sep=0pt,font=\fontsize{9.3}{10.3}\selectfont] at (114.55,54.09) {$\mathbf{2}$};
\draw[phC,line width=0.54bp] (102.24,41.88)--(91.01,27.03);
\node[phC,inner sep=0pt,font=\fontsize{9.2}{10.2}\selectfont] at (87.77,25.54) {$\mathbf{4}$};
\fill[phH] (162,13)--(270,70.75)--(270,90)--(162,32.25)--cycle;
\fill[phI] (162,13)--(270,70.75)--(270,51.5)--(234,51.5)--cycle;
\fill[phK] (162,13)--(234,51.5)--(270,51.5)--cycle;
\draw[phF,line width=0.44bp,dash pattern=on 1bp off 2bp] (270,13)--(270,90);
\draw[phF,line width=0.4bp,dash pattern=on 1bp off 2bp] (162,51.5)--(270,51.5);
\draw[phF,line width=0.4bp,dash pattern=on 1bp off 2bp] (234,13)--(234,51.5);
\draw[phA,line width=0.81bp,dash pattern=on 2.45bp off 2.1bp] (162,32.25)--(270,90);
\draw[phA,line width=1.05bp] (162,13)--(270,70.75);
\draw[phB,line width=0.98bp] (234,51.5)--(270,51.5);
\fill[phA] (234,51.5) circle[radius=1.35bp];
\draw[phC,line width=0.8bp,dash pattern=on 2.2bp off 1.95bp] (162,13)--(270,51.5);
\draw[phG,line width=0.54bp] (162,13)--(277,13);
\fill[phG] (279,13)--(275,11.65)--(275,14.35)--cycle;
\draw[phG,line width=0.54bp] (162,13)--(162,96);
\fill[phG] (162,98)--(160.7,94)--(163.3,94)--cycle;
\node[phE,inner sep=0pt,font=\fontsize{9.6}{10.6}\selectfont] at (214.92,102) {$N=6$};
\node[phE,inner sep=0pt,font=\fontsize{8.6}{9.6}\selectfont] at (284,12.5) {$\alpha$};
\node[phE,inner sep=0pt,font=\fontsize{8.2}{9.2}\selectfont] at (154,96) {$p$};
\draw[phG,line width=0.5bp] (162,13)--(160,13);
\node[phE,inner sep=0pt,font=\fontsize{7.6}{8.6}\selectfont] at (155.2,13) {$1$};
\draw[phG,line width=0.5bp] (162,51.5)--(160,51.5);
\node[phE,inner sep=0pt,font=\fontsize{7.6}{8.6}\selectfont] at (155.2,51.5) {$2$};
\draw[phG,line width=0.5bp] (162,13)--(162,11);
\node[phE,inner sep=0pt,font=\fontsize{7.7}{8.7}\selectfont] at (162,5.6) {$0$};
\draw[phG,line width=0.5bp] (234,13)--(234,11);
\node[phE,inner sep=0pt,font=\fontsize{7.7}{8.7}\selectfont] at (234,5.6) {$4$};
\draw[phG,line width=0.5bp] (270,13)--(270,11);
\node[phE,inner sep=0pt,font=\fontsize{7.7}{8.7}\selectfont] at (270,5.6) {$6$};
\node[phA,inner sep=0pt,font=\fontsize{10.2}{11.2}\selectfont] at (208.44,47.46) {$\mathbf{1}$};
\node[phB,inner sep=0pt,font=\fontsize{9.3}{10.3}\selectfont] at (260.46,58.57) {$\mathbf{2}$};
\node[phC,inner sep=0pt,font=\fontsize{8.8}{9.8}\selectfont] at (229.5,43.08) {$3$};
\fill[phH] (306,13)--(414,72.89)--(414,90)--(306,30.11)--cycle;
\fill[phI] (306,13)--(414,72.89)--(414,55.78)--(383.14,55.78)--cycle;
\fill[phJ] (306,13)--(383.14,55.78)--(414,55.78)--cycle;
\draw[phF,line width=0.44bp,dash pattern=on 1bp off 2bp] (414,13)--(414,90);
\draw[phF,line width=0.4bp,dash pattern=on 1bp off 2bp] (306,55.78)--(414,55.78);
\draw[phF,line width=0.4bp,dash pattern=on 1bp off 2bp] (383.14,13)--(383.14,55.78);
\draw[phA,line width=0.81bp,dash pattern=on 2.45bp off 2.1bp] (306,30.11)--(414,90);
\draw[phA,line width=1.05bp] (306,13)--(414,72.89);
\draw[phB,line width=0.98bp] (383.14,55.78)--(414,55.78);
\fill[phA] (383.14,55.78) circle[radius=1.35bp];
\draw[phD,line width=0.8bp,dash pattern=on 2.2bp off 1.95bp] (306,13)--(414,55.78);
\draw[phG,line width=0.54bp] (306,13)--(421,13);
\fill[phG] (423,13)--(419,11.65)--(419,14.35)--cycle;
\draw[phG,line width=0.54bp] (306,13)--(306,96);
\fill[phG] (306,98)--(304.7,94)--(307.3,94)--cycle;
\node[phE,inner sep=0pt,font=\fontsize{9.6}{10.6}\selectfont] at (358.92,102) {$N=7$};
\node[phE,inner sep=0pt,font=\fontsize{8.6}{9.6}\selectfont] at (428,12.5) {$\alpha$};
\node[phE,inner sep=0pt,font=\fontsize{8.2}{9.2}\selectfont] at (298,96) {$p$};
\draw[phG,line width=0.5bp] (306,13)--(304,13);
\node[phE,inner sep=0pt,font=\fontsize{7.6}{8.6}\selectfont] at (299.2,13) {$1$};
\draw[phG,line width=0.5bp] (306,55.78)--(304,55.78);
\node[phE,inner sep=0pt,font=\fontsize{7.6}{8.6}\selectfont] at (299.2,55.78) {$2$};
\draw[phG,line width=0.5bp] (306,13)--(306,11);
\node[phE,inner sep=0pt,font=\fontsize{7.7}{8.7}\selectfont] at (306,5.6) {$0$};
\draw[phG,line width=0.5bp] (383.14,13)--(383.14,11);
\node[phE,inner sep=0pt,font=\fontsize{7.7}{8.7}\selectfont] at (383.14,5.6) {$5$};
\draw[phG,line width=0.5bp] (414,13)--(414,11);
\node[phE,inner sep=0pt,font=\fontsize{7.7}{8.7}\selectfont] at (414,5.6) {$7$};
\node[phA,inner sep=0pt,font=\fontsize{10.2}{11.2}\selectfont] at (352.44,47.31) {$\mathbf{1}$};
\node[phB,inner sep=0pt,font=\fontsize{9.3}{10.3}\selectfont] at (405.82,62.07) {$\mathbf{2}$};
\node[phD,inner sep=0pt,font=\fontsize{10.1}{11.1}\selectfont] at (379.29,47.83) {$\infty$};
\end{tikzpicture}
\caption{\small Number of positive solutions up to translations for fixed \((\alpha,p)\) and large \(\mu\). The label \(\ge2\) gives a lower bound. The lower panels show the regions with four, three and infinitely many solutions, respectively. The dashed lines mark \(p_-\) and \(p_+\). The dotted lines are guides. Solid lines and filled points belong to the regions of their respective colors.}
\label{fig:counts}
\end{figure}
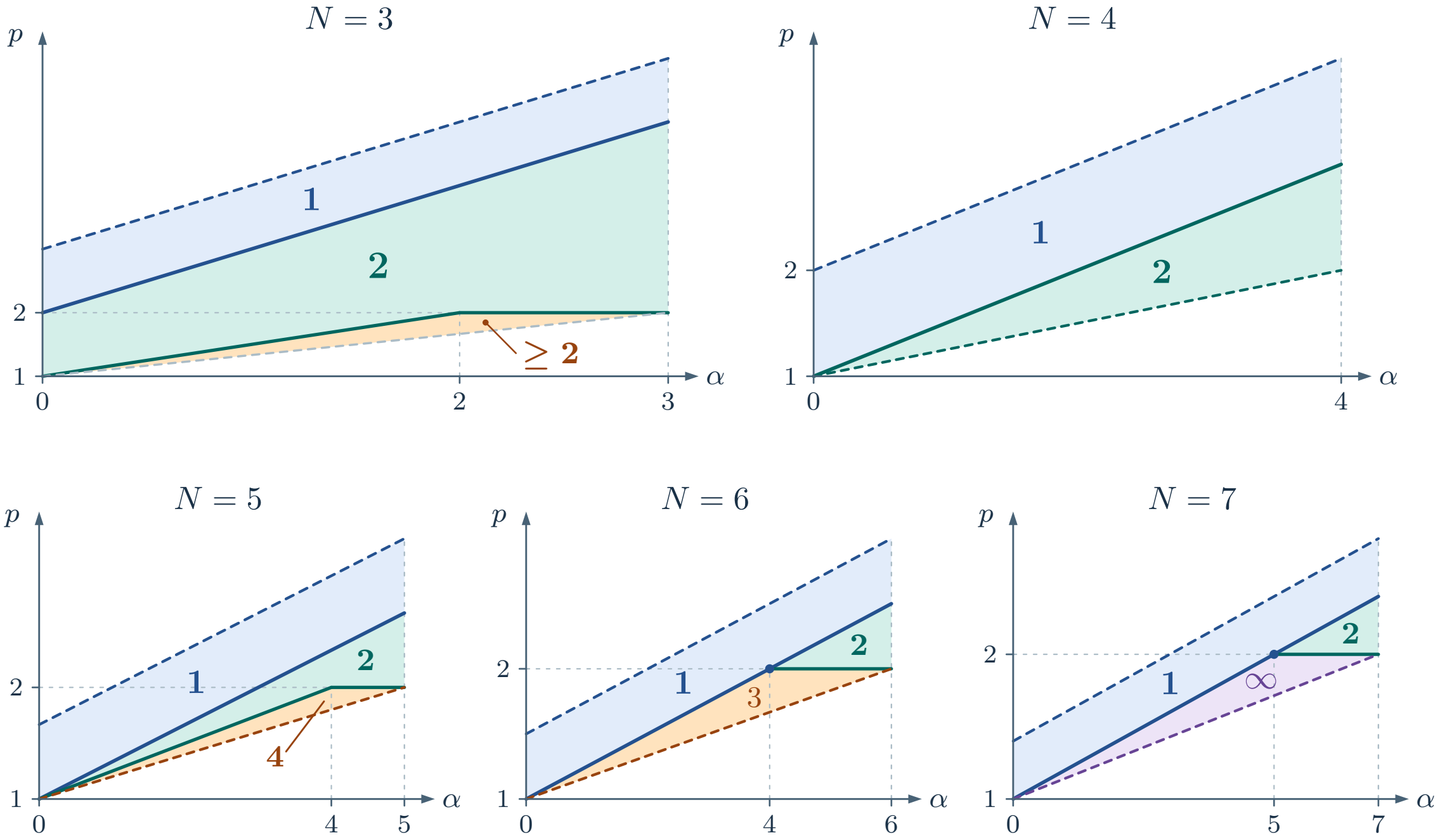

\subsection{New concentration phenomena}
The lower panels of Figure~\ref{fig:counts} reflect two different ways in which the critical perturbation produces additional solutions. In dimensions five and six one must determine what remains after a single bubble is removed. From dimension seven onwards, several bubbles can concentrate at the same point.

\paragraph{The same bubble with two different outer profiles.}
Let \(N=5,6\) and \(p_-<p<\min\{2,1+\alpha/4\}\). There are two distinct concentrating solutions \(T_\mu,H_\mu\) with the same leading bubble and asymptotically equal scales. Returning to the original variables, we find as \(\mu\to\infty\) that
\[
 T_\mu/\epsmu\longrightarrow0,\qquad H_\mu/\epsmu\longrightarrow U_0
 \qquad\text{in }L^2(\R^N).
\]
Thus the unique positive solution of the unperturbed equation occurs both as a strong \(H^1\) limit and as the outer profile of a concentrating solution. In dimension five a third concentrating solution has the same nonzero outer profile at a scale smaller by a factor tending to zero. In dimension six the Morse indices of \(G_\mu,T_\mu,H_\mu\) are \(1,2,3\), respectively. See Theorems~\ref{five:count} and~\ref{six:three}.

\paragraph{Positive bubble towers for a fixed equation.}
Let \(N\ge7\) and \(p_-<p<\min\{2,1+\alpha/(N-2)\}\). Theorem~\ref{tw:tower} gives a threshold \(\mu_0\) independent of the number of bubbles. For each fixed \(\mu\ge\mu_0\) and every \(m\ge1\) there is a positive solution \(u_{\mu,m}\) with \(m\) bubbles centered at the same point on successively separated scales. Each additional bubble contributes \(\ct\) to the action to leading order. Indeed, subtracting the two uniform expansions in \eqref{tw:energy} gives
\[
 \lim_{\mu\to\infty}\sup_{m\ge1}
 \big|J_\mu(u_{\mu,m+1})-J_\mu(u_{\mu,m})-\ct\big|=0.
\]
Hence, for each sufficiently large fixed \(\mu\), consecutive actions differ by at least \(\ct/2\). It follows that for every sufficiently small fixed \(\nu>0\) the perturbed Choquard equation admits infinitely many positive solutions up to translations.

\paragraph{The scales of concentration.}
In the single-bubble regime we prove the pointwise estimate
\[
 u(x)\le C k^{-a}(1+|x|/k)^{2-N},\qquad
 a=\frac{N-2}{2},\qquad k=u(0)^{-1/a},
\]
for every \(u\in\soll\) when \(N=4\) or when \(N\ge5\) and \(p\ge2\). For \(p\ge2\) we use the sign of a local Poho\v zaev quantity. In dimension four with \(p<2\), we locate the maximum of \(r^2u(r)\) using the harmonic function \(r^{-2}\). Put
\[
 W(x)=\left(1+\frac{|x|^2}{N(N-2)}\right)^{-a},\quad
 \Wb_k(x)=k^{-a}W(x/k),\quad b=\frac1{2p-2},\quad\theta=\frac{\delta}{2p}.
\]
Write \(\mathcal L_{\mu,u}\) for the real linearization of \eqref{eq:Q} at \(u\) and \(\operatorname{ind}(u)\) for its Morse index on \(H^1(\R^N)\).

For \(N\ge5\) and \(2\le p<\pb\), Theorem~\ref{thm:count} gives a unique large solution \(T_\mu\). With \(k=T_\mu(0)^{-1/a}\), the limits used below as \(\mu\to\infty\) are
\begin{align}
 k^a T_\mu(k\,\cdot)&\longrightarrow W\quad\text{strongly in }H^1(\R^N),\label{eq:mainlimits}\\
 k&\simeq
 \left(\frac{M(W)}{\theta\mu\D(W)}\right)^{1/(\delta-2)},\label{eq:maink}\\
 J_\mu(T_\mu)-\ct&\simeq
 \frac{\delta-2}{2\delta}\,M(W) k^2.\label{eq:excess}
\end{align}

\paragraph{The outer profile of a concentrating solution.}
We now turn to the second use of Theorem~\ref{thm:pure}. Let \(N\ge5\) and \(p<2\). The factor \(u^{p-2}\) increases with the radius, so we estimate the interaction of the two nonlinearities directly. For \(p<\pb\), we first identify the large solution whose action differs from \(\ct\) by \(o(m_\mu)\) as \(\mu\to\infty\).

\begin{theorem}[Large solutions for \(p<2\)]\label{thm:whole}
Let \(N\ge5\), \(0<\alpha<N\) and \(p_-<p<\min\{2,p_+\}\). Then \(\sols=\{G_\mu\}\) for all sufficiently large \(\mu\). If \(p\ge\pb\), then \(\pcl=\{G_\mu\}\). If \(p<\pb\), define, for \(K_*>0\),
\begin{equation}\label{eq:edge}
 \sig=\frac12\min\left\{Q-2,\frac{2p-\delta}{p(\delta-2)}\right\},
 \qquad \mcut=\ct+m_\mu-K_*m_\mu^{1+\sig}.
\end{equation}
Then one can choose \(K_*=K_*(N,\alpha,p)>0\) so that, for all sufficiently large \(\mu\), there is a unique \(T_\mu\in\soll\) with
\begin{equation}\label{eq:winall}
 \focusmath{\{u\in\pcl:J_\mu(u)\le\mcut\}
       =\{G_\mu,T_\mu\}.}
\end{equation}
The solution \(T_\mu\) satisfies \eqref{eq:mainlimits}--\eqref{eq:excess}. Moreover, for \(p<\pb\),
\[
 N=5,\quad p>1+\alpha/4\quad\Longrightarrow\quad\soll=\{T_\mu\}.
\]
\end{theorem}
By Theorem~\ref{thm:smallfull} and the Nehari identity,
\(m_\mu\simeq \frac{p-1}{2p}\epsmu^2\|U_0\|_{H^1}^2\) as \(\mu\to\infty\).
Assume now that \(p<\pb\). Since
\[
 \delta-2=(N-2)(\pb-p)>0,\qquad 2p-\delta=N(p-p_-)>0,
\]
\eqref{eq:maink} and \eqref{eq:excess} give
\[
 \frac{J_\mu(T_\mu)-\ct}{m_\mu}
 =O\left(\mu^{-\frac{2p-\delta}{(\delta-2)(p-1)}}\right)
 \longrightarrow0\qquad(\mu\to\infty).
\]
Fix \(0<\sigma<\sig\) and \(0<\eta<1\). For large \(\mu\) we have \(m_\mu^\sigma<\eta\) and \(K_*m_\mu^{\sig-\sigma}<1\). Hence
\[
 J_\mu(T_\mu)<\ct+(1-\eta)m_\mu<\ct+m_\mu-m_\mu^{1+\sigma}<\mcut
 \qquad(\mu\ \text{large}).
\]

\begin{proposition}[Structure below the second critical level]\label{prop:background}
Let \(N\ge5\), \(0<\alpha<N\), \(p_-<p<\min\{2,\pb\}\) and \(\mu\to\infty\).
Let \(T_\mu\) be as in Theorem~\ref{thm:whole} and suppose that
\[
 u_\mu\in\pcl\setminus\{G_\mu,T_\mu\},\qquad
 \limsup_{\mu\to\infty}J_\mu(u_\mu)<2\ct\quad\text{if }N\ge7.
\]
Set \(k=u_\mu(0)^{-1/a}\).
Then there are scales \(\lambda_\mu\simeq k\) such that
\begin{align}
 \|u_\mu-\Wb_{\lambda_\mu}-\epsmu U_0\|_{H^1}
   &=O(\epsmu^{1+2\sig}),\qquad u_\mu/\epsmu\to U_0\quad\text{in }L^2,\label{eq:bgprofile}\\
 J_\mu(u_\mu)&=\ct+m_\mu+O(m_\mu^{1+\sig}).\label{eq:bgaction}
\end{align}
\end{proposition}
\paragraph{The remainder after one bubble.}
Let \(N\ge5\), \(p_-<p<\min\{2,\pb\}\) and \(u_\mu\in\soll\). For \(N\ge7\) assume also \(\limsup_{\mu\to\infty}J_\mu(u_\mu)<2\ct\). Then for some \(\lambda_\mu\simeq u_\mu(0)^{-1/a}\),
\begin{equation}\label{eq:outerpair}
 \left(\frac{u_\mu-\Wb_{\lambda_\mu}}{\epsmu},
       \frac{J_\mu(u_\mu)-\ct}{m_\mu}\right)
 =
 \begin{cases}
  (0,0)+o(1),& u_\mu=T_\mu,\\
  (U_0,1)+o(1),& u_\mu\ne T_\mu
 \end{cases}
\end{equation}
in \(H^1(\R^N)\times\R\) as \(\mu\to\infty\). Thus the nonzero outer profile is precisely the limit of \(G_\mu/\epsmu\), and its contribution to the action is \(m_\mu+o(m_\mu)\). For \(N\ge7\), towers with at least two bubbles lie outside the stated action range.

For \(N=5,6\) and \(p_-<p<\min\{2,1+\alpha/4\}\), consider the pair \(T_\mu,H_\mu\) above. In dimension five we take \(H_\mu=H_{\mu,+}\), the solution with outer profile \(U_0\) at the larger scale. Write \(k_T,k_H\) for their respective bubble scales. Then, as \(\mu\to\infty\),
\[
 \frac{k_H}{k_T}\longrightarrow1,\qquad
 \frac{\|T_\mu\|_2}{\|H_\mu\|_2}\longrightarrow0,\qquad
 \frac{J_\mu(H_\mu)-J_\mu(T_\mu)}{m_\mu}\longrightarrow1.
\]
Indeed, the scale equations in Sections~\ref{sec:five} and~\ref{sec:highcounts} give \eqref{eq:maink} for both scales. Since \(2<\delta<2p\), we have \(k_T,k_H=o(\epsmu)\). Thus \(\|\Wb_k\|_2=k\|W\|_2\) and \eqref{eq:outerpair} give the mass ratio, and subtracting the two action expansions gives the last limit.

\begin{corollary}[Identification by the mass]\label{cor:masscut}
Under the parameter assumptions of Proposition~\ref{prop:background}, fix \(0<\omega,\eta<1\).
Then, for all sufficiently large \(\mu\),
\[
 \left\{u\in\pcl:\ J_\mu(u)\le(2-\eta)\ct,\quad
       \|u\|_2\le\omega\|G_\mu\|_2\right\}=\{T_\mu\}.
\]
For \(N=5,6\) the action restriction can be omitted.
\end{corollary}

\paragraph{Proof checks.}
The author used ChatGPT (OpenAI) to help identify possible gaps in the proofs,
suggest intermediate steps, and check selected calculations, including the
bounds in \eqref{fv:signs}.

\paragraph{Organization.}
In \ref{sec:pureproof} we prove Theorem~\ref{thm:pure}. Section~\ref{sec:nondeg} determines the kernel and the Morse index at an arbitrary positive solution. Section~\ref{sec:unique-gap} uses the resulting spectral gap to prove uniqueness. In Section~\ref{sec:stability} we apply Theorem~\ref{thm:pure} to prove the sharp stability estimates in Theorem~\ref{thm:stability}. In \ref{sec:application} we use uniqueness and nondegeneracy from Theorem~\ref{thm:pure} to classify positive solutions of the perturbed Choquard equation \eqref{eq:Q}. Section~\ref{sec:variational} separates the small solution from the concentrating solutions. Section~\ref{sec:concentration} treats dimension four and establishes the estimates used in higher dimensions. Sections~\ref{sec:five} and~\ref{sec:highcounts} determine the counts in dimensions five and six and construct towers in higher dimensions. Section~\ref{sec:threecount} completes the proof of Theorem~\ref{thm:count} in dimension three.

\paragraph{Notation.}
All function spaces are real. Unless otherwise specified, the underlying domain is \(\R^N\). We write
\[
 L^q=L^q(\R^N),\qquad \|u\|_q=\|u\|_{L^q(\R^N)},\qquad
 H^1=\HH,\qquad H^{-1}=(H^1)^*.
\]
For \(1<q<\infty\) we set \(q'=q/(q-1)\). In spatial integrals we usually omit the domain \(\R^N\) and, when clear, the differential. Thus
\[
 \int f=\int_{\R^N}f(x)\,dx,\qquad
 \iint F(x,y)\,dx\,dy=\iint_{\R^N\times\R^N}F(x,y)\,dx\,dy.
\]
We use the inner product and norm
\[
 (u,v)_{H^1}=\int(\nabla u\cdot\nabla v+uv),\qquad
 \|u\|_{H^1}^2=\|\nabla u\|_2^2+\|u\|_2^2,
\]
and denote the duality pairing by \(\langle\cdot,\cdot\rangle\). We write \(H^1_{\rm rad}\) for the closed subspace of \(H^1\) consisting of functions radial about the origin. The space \(D^{1,2}=D^{1,2}(\R^N)\) is the completion of \(C_c^\infty(\R^N)\) with respect to the norm \(u\mapsto\|\nabla u\|_2\).

We set \(B_r=B_r(0)\), \(\mathbb S^{N-1}=\partial B_1\) and \(u_\pm=\max\{\pm u,0\}\). For a radial function we use the same letter for \(u(x)\) and its profile \(u(r)\), where \(r=|x|\). In particular,
\[
 \int u=\Om\int_0^\infty u(r)r^{N-1}\,dr
 \qquad\text{for radial }u\in L^1.
\]

The constants \(c,C>0\) may vary from line to line and are independent of the limiting parameter. For nonnegative \(f,g\) we write
\[
 f\lesssim g\ \Longleftrightarrow\ g\gtrsim f\ \Longleftrightarrow\ f\le Cg,
 \qquad f\sim g\ \Longleftrightarrow\ f\lesssim g\lesssim f,
 \qquad f\simeq g\ \Longleftrightarrow\ f/g\to1.
\]
In \(f\lesssim_R g\) the constant may depend on \(R\). Ratios are used when the denominator is eventually positive. As \(t\to t_0\), where \(t_0\) may be infinite, we write \(f(t)=O(g(t))\) if \(|f(t)|\le C|g(t)|\) near \(t_0\), and \(f(t)=o(g(t))\) if \(f(t)/g(t)\to0\). For a normed space \(X\), \(f=o_X(g)\) means \(\|f\|_X=o(|g|)\), and similarly for \(O_X(g)\). In a sequence indexed by \(n\) or \(j\), the index tends to infinity.

\renewcommand{\runmark}{The pure Choquard equation}
\section{Uniqueness and nondegeneracy for the pure Choquard equation}\label{sec:pureproof}
To prove uniqueness we start with an arbitrary centered positive solution \(U\) of \eqref{eq:pure} in the range \(p_-<p<\min\{2,p_+\}\). We cannot assume that \(U\) minimizes the action. We therefore prove Theorem~\ref{thm:pure}\textup{(ii)} first. Positivity in the second spherical harmonics yields a convexity estimate. We use it to prove a radial spectral gap on the tangent space \((h,U)_{H^1}=0\). This gap determines the kernel and the Morse index and gives the local estimate needed for uniqueness.

\subsection{Nondegeneracy and the Morse index}\label{sec:nondeg}

\subsubsection{Convexity in the squared radius}\label{sec:conv}
We first justify the local regularity used for both \eqref{eq:pure} and \eqref{eq:Q}. Let \(w>0\) be an \(H^1\) solution of either equation, and put \(H=(I_\alpha*w^p)w^{p-1}\). Fix
\[
 0<\eta<\min\{2/N,\delta/N,\,2/N-(p-2)/Q\}.
\]
Suppose \(w\in L^r_{\rm loc}\) for some \(r\ge Q\). The part of the potential coming from outside a larger ball is bounded on each fixed ball by H\"older's inequality, since \(w^p\in L^{2N/(N+\alpha)}\). For the remaining part, Young's inequality for the truncated kernel and H\"older's inequality give
\[
 H\in L^t_{\rm loc},\qquad
 \frac1t=\frac1r+\frac2N-\eta>
 \frac{p-1}{r}+\max\left\{0,\frac p r-\frac\alpha N\right\}.
\]
Indeed, the truncated kernel belongs to \(L^j\) for \(1\le j<N/(N-\alpha)\). We use inclusion on bounded sets if the resulting exponent is larger than \(t\), and the strict inequality follows from \(r\ge Q\) and the choice of \(\eta\).

Take a smooth compactly supported cut-off \(\chi\), set \(w_L=\min\{w,L\}\) and \(2\ell=r(2/Q+\eta)\). Testing by \(\chi^2 w w_L^{2\ell-2}\) and applying the Sobolev inequality to \(z_L=\chi w w_L^{\ell-1}\) give
\[
 \|z_L\|_Q^2\le C\left(\int |\nabla\chi|^2 w^{2\ell}
       +\int\chi^2 H w^{2\ell-1}+\int w^{Q-2}z_L^2\right),
\]
where \(C\) is independent of \(L\). The first two integrals are bounded since \(2\ell<r\) and \(1/t+(2\ell-1)/r=1\). On \(\{w>K\}\) the last integral is at most \(\|w^{Q-2}\mathbf1_{\{w>K\}}\|_{N/2}\|z_L\|_Q^2\). Choose \(K\) large to absorb this term. On \(\{w\le K\}\) use \(\|z_L\|_2^2\le\int\chi^2 w^{2\ell}\). Letting \(L\to\infty\) gives \(w\in L^{\ell Q}_{\rm loc}\). Since \(\ell Q/r=1+Q\eta/2>1\), iteration gives every finite local exponent. Interior elliptic regularity now gives \(w\in C^{1,\gamma}_{\rm loc}\) for \(0<\gamma<1\). The strong maximum principle gives a positive minimum on each compact set. Differentiating the localized convolution on its density and the exterior part on its kernel then gives local smoothness by elliptic regularity.

Let \(U\) be a positive solution of \eqref{eq:pure} with \(p_-<p<p_+\). By \cite[Theorem~1.1]{FLZ} we may center \(U\) so that \(U=U(r)\) is decreasing. Write \(P_U=I_\alpha*U^p\) and \(V=P_U U^{p-2}\). Primes denote radial derivatives unless a different variable is specified. Since the convolution of two nonnegative radially nonincreasing functions is radially nonincreasing, \(P_U'(r)\le0\). Differentiating \eqref{eq:pure} for \(r>0\), we find that \(h(r)=-U'(r)\ge0\) satisfies
\[
 -h''-\frac{N-1}{r}h'+\left(1+\frac{N-1}{r^2}\right)h
 =-P_U'U^{p-1}+(p-1)Vh\ge0 .
\]
If \(h\) vanished at some positive radius, the strong maximum principle on annuli would give \(h\equiv0\) on \((0,\infty)\). This contradicts the fact that \(U\) is nonconstant. Thus \(U'(r)<0\) for every \(r>0\) throughout the admissible range.

For the rest of this subsection we assume
\[
 0<\alpha<N,\qquad p_-<p<\min\{2,p_+\},\qquad
 d=N-\alpha,\quad b=2-p.
\]
Then \(0<b<1\) and \(V=P_U U^{-b}\).

\minorheading{Decay and the second spherical harmonics}
Since \(p>p_-\), we have \(k:=d/b>N\). We claim that, as \(r\to\infty\),
\begin{equation}\label{tail}
 r^d P_U(r)\longrightarrow c_{N,\alpha}\int U^p=:\kappa,\quad
 r^k U(r)\longrightarrow \kappa^{1/b},\quad V(r)\longrightarrow1.
\end{equation}

In fact, write \(I_\alpha(x)=c_{N,\alpha}|x|^{-d}\). Radial monotonicity and \(U\in L^2\) give \(U(r)\lesssim r^{-N/2}\). Thus we can start with \(a=N/2\), for which \(\alpha<pa<N\). Suppose now that \(U(r)=O(r^{-a})\) with \(a\ge N/2\) and \(pa<N\). For \(|x|=r\ge2\), split the convolution over \(|y|<r/2\), \(r/2\le |y|\le2r\) and \(|y|>2r\). Then
\[
 P_U(r)\lesssim r^{-d}r^{N-pa}
   +r^{-pa}\int_{|z|\le3r}|z|^{-d}\,dz
   +\int_{2r}^\infty s^{\alpha-pa-1}\,ds
 \lesssim r^{\alpha-pa}.
\]
Since \((-\Delta+1)U=P_U U^{p-1}\), we obtain \(\big[(-\Delta+1)U\big](r)=O(r^{-a_1})\), where
\[
 a_1=(2p-1)a-\alpha,\qquad a_1-a\ge N(p-1)-\alpha>0.
\]
Comparison with a large multiple of \(r^{-a_1}\) outside a ball yields \(U(r)=O(r^{-a_1})\). At \(pa=N\) the first integral acquires a logarithm, which we absorb into \(r^\varepsilon\) with \(0<\varepsilon<N(p-1)-\alpha\). Since each step increases the exponent by at least \(N(p-1)-\alpha-\varepsilon>0\), we reach \(pa>N\) in finitely many steps. Hence \(U^p\in L^1\) and the contribution of \(|y|>r/2\) to \(r^d P_U(r)\) is \(O(r^{N-pa})=o(1)\) as \(r\to\infty\). On \(|y|\le r/2\) we have \(r^d|x-y|^{-d}\le2^d\) and \(r^d|x-y|^{-d}\to1\) for each fixed \(y\). Thus dominated convergence gives the first limit in \eqref{tail}. Since \(b=2-p\),
\[
 (-\Delta+b)U^b\ge b P_U,\qquad
 (-\Delta+b)U\le b P_U^{1/b}.
\]
Indeed, differentiating \(U^b\) gives the first inequality since \(0<b<1\). The second follows from \(P_U U^{1-b}\le b P_U^{1/b}+(1-b)U\). For any \(j>0\),
\[
 (-\Delta+b)r^{-j}=r^{-j}\bigl(b+O(r^{-2})\bigr).
\]
To compare these powers with \(U^b\) and \(U\), fix \(0<\eta<\kappa\), \(0<\sigma<\sqrt b\) and write \(L_b=-\Delta+b\). The first limit in \eqref{tail} gives, for \(R\) sufficiently large and \(r\ge R\),
\[
 L_b\big((\kappa-\eta)r^{-d}\big)\le bP_U(r),\quad
 L_b\big((\kappa+\eta)^{1/b}r^{-k}\big)\ge bP_U(r)^{1/b},\quad
 L_b e^{-\sigma(r-R)}\ge0.
\]
Subtract \(Ce^{-\sigma(r-R)}\) from the first comparison function and add it to the second. Choose \(C\) so that they bound \(U^b\) from below and \(U\) from above at \(R\). All four functions tend to zero at infinity. Thus a violation of either ordering would give a positive interior maximum of a difference \(z\) satisfying \(L_bz\le0\). At such a maximum \(L_bz\ge bz>0\), a contradiction. Multiply the two bounds by \(r^d\) and \(r^k\), respectively. Let \(r\to\infty\) first, so the exponential terms vanish. Then let \(\eta\downarrow0\). We obtain, as in \cite[Section~6]{MVS},
\[
 \liminf_{r\to\infty}r^d U(r)^b\ge\kappa,\qquad
 \limsup_{r\to\infty}r^k U(r)\le\kappa^{1/b}.
\]
Since \(kb=d\), the first inequality gives \(\liminf_{r\to\infty}r^kU(r)\ge\kappa^{1/b}\). Combining the two inequalities yields
\[
 r^kU(r)\to\kappa^{1/b},\qquad
 V(r)=\frac{r^dP_U(r)}{(r^kU(r))^b}\to1\qquad(r\to\infty).
\]
The claim is proved.

We next use the decay just proved to control the derivatives. Since \(V(r)\to1\) and \(r^kU(r)\to\kappa^{1/b}>0\) as \(r\to\infty\), \(V\) is bounded outside a ball and \(\sup_{B_1(x)}U\le CU(x)\) for large \(|x|\). Interior estimates for \(-\Delta U=(V-1)U\) give
\[
 |\nabla U(x)|\le C\big(\|U\|_{L^\infty(B_1(x))}
       +\|(V-1)U\|_{L^\infty(B_1(x))}\big)\le CU(x).
\]
The radial equation yields \(|U''(r)|\le CU(r)\) outside the unit ball. By local smoothness and positivity, derivatives of \(U^p\) through order two are bounded by \(CU^p\), and convolution gives the corresponding bounds for \(P_U\). Also
\[
 |rU'(r)|+|rU''(r)|\lesssim rU(r)\quad(r\ge1),\qquad rU'\in\HH.
\]
Indeed, \(\left|\frac{d}{dr}(rU'(r))\right|\le |U'(r)|+r|U''(r)|\), and \(\int_1^\infty r^{N+1-2k}\,dr<\infty\) since \(k>N\) and \(N\ge3\). The local bounds and \eqref{tail} also give \(0<\inf V\le\sup V<\infty\).

The nonlocal term \(Kh=pU^{p-1}(I_\alpha*(U^{p-1}h))\) is compact from \(H^1\) to \(H^{-1}\). Indeed, set \(s=2Np/(N+\alpha)\) and \(q=s/p\). Since \(2<s<2^*\), local compactness and
\[
 \|U^{p-1}h\|_{L^q(|x|>R)}
 \le \|U\|_{L^s(|x|>R)}^{p-1}\|h\|_s
\]
give compactness of \(h\mapsto U^{p-1}h\) into \(L^q\). By the HLS inequality, \(\|Kh\|_{H^{-1}}\lesssim\|U^{p-1}h\|_q\). Hence
\[
 \Lop=(-\Delta+b)-(p-1)(V-1)-K
\]
is a relatively form compact perturbation of \(-\Delta+b\). To make the compactness assertion precise, put \(B_0=-\Delta+b\) and \(C_0=(p-1)(V-1)+K\). If \(h_j\rightharpoonup0\) in \(H^1\), then for each \(R>0\)
\[
 \|C_0 h_j\|_{H^{-1}}\lesssim
 \|h_j\|_{L^2(B_R)}+\sup_{|x|>R}|V(x)-1|\,\|h_j\|_2
 +\|U^{p-1}h_j\|_q .
\]
First let \(j\to\infty\) and then \(R\to\infty\). Hence \(C_0:H^1\to H^{-1}\) is compact. Also, since \(2N(p-1)/\alpha>2\),
\[
 |\langle Kh,h\rangle|
 \lesssim\|U^{p-1}h\|_q^2
 \le C\|U^{p-1}\|_{2N/\alpha}^2\|h\|_2^2 .
\]
Thus the perturbation is bounded on \(L^2\). For large \(\lambda>0\),
\[
 (\Lop+\lambda)^{-1}-(B_0+\lambda)^{-1}
 =(\Lop+\lambda)^{-1}C_0(B_0+\lambda)^{-1}
\]
is compact on \(L^2\), since both resolvents map \(H^{-1}\) to \(H^1\). By invariance of the essential spectrum under compact resolvent differences, \(\sigma_{\rm ess}(\Lop)=\sigma_{\rm ess}(B_0)\). The form of \(\Lop\) is closed and bounded below on \(H^1\), and \(\sigma_{\rm ess}(\Lop)=[b,\infty)\). In particular all nonpositive spectral values are isolated eigenvalues of finite multiplicity. The negative spectral subspace has finite dimension, equal to the maximal dimension of a subspace on which the form is negative definite. We use this characterization of the Morse index below.

We next justify the linearization at \(U\). Since \(p-2<0\), we keep the decaying factor \(P_U\) together with the difference quotient of the power \(p-1\).
Put
\[
 \mathcal F(v)=(-\Delta+1)v-(I_\alpha*v_+^p)v_+^{p-1}.
\]
Fix \(h\in H^1\) and let \(t\to0\). The power map from \(L^s\) to \(L^q\) gives
\[
 \frac{(U+th)_+^p-U^p}{t}\longrightarrow pU^{p-1}h\quad\text{in }L^q,
 \qquad
 (U+th)_+^{p-1}\longrightarrow U^{p-1}\quad\text{in }L^{s/(p-1)}.
\]
For the second limit use the continuity of the sublinear power. Also
\[
 \left|P_U\,\frac{(U+th)_+^{p-1}-U^{p-1}}{t}\right|
 \le V|h|\in L^2
\]
because \(|(1+z)_+^{p-1}-1|\le |z|\) on \(\R\). Indeed, for \(z\ge0\) use \((1+z)^{p-1}\le1+z\), and for \(-1\le z\le0\) use the reverse inequality. For \(z<-1\) the left side is one. Since \(U>0\), dominated convergence now shows that the last quotient with the factor \(P_U\) converges to \((p-1)Vh\) in \(L^2\). Combining these limits with
\(\|(I_\alpha*f)g\|_{H^{-1}}\lesssim\|f\|_q\|g\|_{s/(p-1)}\) yields
\[
 \lim_{t\to0}\frac{\mathcal F(U+th)-\mathcal F(U)}t=\Lop h
 \quad\text{in }H^{-1}.
\]

The lack of uniformity in \(h\) can already be seen with radial tests. Take smooth radial cut-offs \(0\le\chi,\eta\le1\) supported in \(1<|x|<2\), with \(\eta\not\equiv0\) and \(\chi=1\) near its support. Set
\[
 h_R=-\chi(x/R)U,\qquad \psi_R=\eta(x/R)U,\qquad t_R=R^{N/2-k}.
\]
By \eqref{tail} and the gradient estimate, \(\|h_R\|_{H^1}\sim\|\psi_R\|_{H^1}\sim t_R\to0\) as \(R\to\infty\).
As \(h_R/t_R\rightharpoonup0\), compactness gives \(\|Kh_R\|_{H^{-1}}=o(t_R)\).
Put \(\mathcal R_R=\mathcal F(U+h_R)-\mathcal F(U)-\Lop h_R\). Since \(U+h_R=0\) near the support of \(\psi_R\),
\[
 \langle\mathcal R_R,\psi_R\rangle
 =b\int V\eta(x/R)U^2+\langle Kh_R,\psi_R\rangle
 =t_R^2\left(b\kappa^{2/b}\int\eta(y)|y|^{-2k}\,dy+o(1)\right).
\]
Since the coefficient is positive, there is \(c>0\) such that for all large \(R\),
\[
 \frac{\|\mathcal R_R\|_{H^{-1}}}{\|h_R\|_{H^1}}
 \ge\frac{|\langle\mathcal R_R,\psi_R\rangle|}
          {\|h_R\|_{H^1}\|\psi_R\|_{H^1}}\ge c.
\]
Thus \(\mathcal F\) fails to be Fr\'echet differentiable at \(U\) even on the radial subspace. The same obstruction applies to the map \(v\mapsto(-\Delta+1)v-(I_\alpha*|v|^p)|v|^{p-2}v\) used in \cite[Section~5.2]{FLZ}. Indeed, the two maps agree on the nonnegative cone. For each radial \(h\in C_c^\infty(\R^N)\), positivity of \(U\) on \(\operatorname{supp}h\) gives \(U+th>0\) for all sufficiently small \(|t|\). Hence both directional derivatives equal \(\Lop h\). By density, any Fr\'echet derivative of the latter map on \(H^1_{\rm rad}\) would therefore equal \(\Lop\). But \(U+h_R=(1-\chi(x/R))U\ge0\), so the same lower bound for the remainder contradicts Fr\'echet differentiability. We shall prove isolation of positive solutions directly from their difference equation.

We now determine the nonpositive eigenfunctions which are odd with respect to a hyperplane through the origin. Since \(U\) is radial, \(\Lop\) commutes with each orthogonal transformation. The even and odd subspaces for each reflection are therefore invariant.
Differentiating \(P_U\) by transferring the derivative to \(U^p\) gives
\(\partial_j P_U=pI_\alpha*(U^{p-1}\partial_j U)\). Since \(\partial_jU\in H^1\) by the derivative bounds above, differentiation of \eqref{eq:pure} yields
\[
 \Lop\partial_j U=0,\qquad
 \partial_j U(x)=U'(r)x_j/r\quad (1\le j\le N).
\]
The functions \(\partial_jU\) are linearly independent because \(U'(r)<0\) for \(r>0\).
On the odd subspace for reflection in \(x_1=0\), the integral kernel in the half-space is strictly positive since
\[
 I_\alpha(x-y)-I_\alpha(x-y^{\rm ref})>0\qquad(x_1,y_1>0).
\]
Set \(H=\{x_1>0\}\) and let \(\widetilde\psi\) be the odd extension of \(|\psi|\) from \(H\), where \(\psi\in H^1\) is odd. Since \(\psi|_{\partial H}=0\),
\[
 \widetilde\psi\in H^1,\qquad
 \|\widetilde\psi\|_2=\|\psi\|_2,\qquad
 \|\nabla\widetilde\psi\|_2=\|\nabla\psi\|_2.
\]
For \(x,y\in H\) put
\[
 B(x,y)=U(x)^{p-1}U(y)^{p-1}
          \big(I_\alpha(x-y)-I_\alpha(x-y^{\rm ref})\big).
\]
Since \(|x-y^{\rm ref}|^2-|x-y|^2=4x_1y_1>0\), we have \(B(x,y)>0\) off the diagonal. Splitting the integral into the two half-spaces and using oddness gives
\[
 \langle K\psi,\psi\rangle
   =2p\iint_{H\times H} B(x,y)\psi(x)\psi(y)\,dx\,dy .
\]
Replacing \(\psi|_H\) by its absolute value increases this pairing whenever both signs occur on sets of positive measure. The local part of the form is unchanged. Since \(K\) enters \(\Lop\) with a minus sign,
\[
 \langle\Lop\widetilde\psi,\widetilde\psi\rangle
 \le\langle\Lop\psi,\psi\rangle,
\]
strictly if \(\psi\) takes both signs on sets of positive measure in \(H\).
Let \(\lambda_o\) be the bottom of the odd spectrum. Since
\(\Lop\partial_1 U=0\), we have \(\lambda_o\le0<b\). The odd restriction is a reducing part of \(\Lop\), so its spectrum below \(b\) is discrete. Hence the infimum of its Rayleigh quotient is attained by some \(\psi_o\) with \(\|\psi_o\|_2=1\). The strict comparison just proved forces \(\psi_o\) to have one sign on \(H\). Since \(\partial_1U<0\) on \(H\), oddness and symmetry of the form yield
\[
 (\psi_o,\partial_1U)_{L^2}\ne0,\qquad
 \lambda_o(\psi_o,\partial_1U)_{L^2}
 =\langle\Lop\partial_1U,\psi_o\rangle=0.
\]
Thus \(\lambda_o=0\). If the odd kernel had dimension at least two, it would contain a nonzero function orthogonal to \(\partial_1U\). After normalization this function would also minimize the Rayleigh quotient, which is impossible since every minimizer has one sign on \(H\) and \(\partial_1U<0\) there. Therefore the odd kernel is exactly \(\operatorname{span}\{\partial_1U\}\). By rotation the same conclusion holds for every hyperplane through the origin.

For a reflection \(S\) with unit normal \(n\), put \(\psi^-_S=(\psi-\psi\circ S)/2\). Since \(\Lop\) commutes with \(S\),
\[
 \Lop\psi=\lambda\psi,\quad\lambda\le0
 \quad\Longrightarrow\quad
 \psi^-_S\in
 \begin{cases}
 \{0\},&\lambda<0,\\
 \operatorname{span}\{\partial_n U\},&\lambda=0.
 \end{cases}
\]
Let \(E=\operatorname{span}\{\partial_jU:1\le j\le N\}\). If an eigenfunction \(\psi\) with eigenvalue \(\lambda\le0\) satisfies \(\psi\perp E\) in \(L^2\), then \(\psi^-_S\perp E\) since \(E\) is invariant under \(S\). The preceding alternatives imply \(\psi^-_S=0\) for every \(S\). Reflections generate the orthogonal group, so \(\psi\) is radial. In particular every negative eigenfunction is radial, because it is orthogonal to the zero modes in \(E\). For a zero mode, subtracting its \(L^2\) projection onto \(E\) leaves a radial zero mode. We have proved
\[
 \ker\Lop=E\oplus(\ker\Lop\cap\Hr),\qquad
 \operatorname{ind}(\Lop)=\operatorname{ind}(\Lop|_{\Hr}).
\]
Let \(\mathcal H_2\) denote the closed subspace of \(L^2(\R^N)\) of spherical degree two. The Laplacian, multiplication by radial functions and convolution with \(I_\alpha\) preserve each spherical degree. For the convolution this follows first for smooth data from the heat representation and then for the weighted operator \(K\) by continuity. Thus \(\mathcal H_2\) is reducing. Since \(\mathcal H_2\perp E\) and \(\mathcal H_2\) is orthogonal to radial functions, the preceding reflection argument gives
\[
 \ker(\Lop-\lambda)\cap\mathcal H_2=\{0\}\qquad(\lambda\le0).
\]
If \(\inf\sigma(\Lop|_{\mathcal H_2})\le0\), this infimum lies strictly below \(b\). It would therefore be an eigenvalue, since all spectral projections below any fixed number less than \(b\) have finite rank. Hence there exists \(c_2>0\) such that
\[
 \langle\Lop\psi,\psi\rangle\ge c_2\|\psi\|_2^2
 \qquad(\psi\in H^1\text{ of spherical degree two}).
\]
We shall use this bound before analyzing the radial kernel.

The strict bound in this sector is needed because the second derivative in the squared radius changes the dimension by four. In fact, the two radial operators which occur below satisfy
\[
 D^2\Delta_N=\Delta_{N+4}D^2,\qquad
 D=\frac1r\frac{d}{dr}.
\]
A defect of convexity of \(\log U\) therefore satisfies a differential inequality in dimension \(N+4\). We shall transfer it to an inequality for the quadratic form in dimension \(N\). The translation modes have degree one, so they do not occur in the resulting test. The radial part of the kernel is still unknown at this stage.

\minorheading{A heat equation inequality}
For a radial function set \(t=r^2/2\), \(D=\partial_t\), and
\[
 \Delta_n=2tD^2+nD,\qquad
 W(F)=D^2F-\frac{(DF)^2}{F}=F D^2\log F,\qquad
 H(F)=(-W(F))_+.
\]
The subscript in \(\Delta_n\) denotes the dimension. The Riesz operator in dimension \(n\) is denoted by \(\I^{(n)}_\alpha\), with multiplier \(|\xi|^{-\alpha}\) for the convention \(e^{-ix\cdot\xi}\).

\begin{lemma}[A heat kernel comparison]\label{heat}
Let \(F=U^p\) and \(P_U=I_\alpha*F\). Then
\begin{equation}\label{transfer}
 H(P_U)\le \I^{(N+4)}_\alpha H(F)
       =p\,\I^{(N+4)}_\alpha\big(U^{p-1}H(U)\big).
\end{equation}
\end{lemma}
\begin{proof}
Write \(F_s=e^{s\Delta_N}F\), \(y_s=D\log F_s\) and \(W_s=W(F_s)\).
The heat kernel and \(F\) are radial and nonincreasing. Their convolution is nonincreasing in the radius, as follows by writing both as superpositions of indicators of concentric balls. Hence \(y_s\le0\). As \(D\Delta_n=\Delta_{n+2}D\), differentiation gives
\begin{align}
 (\partial_s-\Delta_{N+4})W_s
 &=4y_sW_s+\frac{4t}{F_s}W_s^2 . \label{heatid}
\end{align}
Indeed, with \(\mathcal D=\partial_s-\Delta_{N+4}\),
\(\mathcal D F_s=-4DF_s\), \(\mathcal D(DF_s)=-2D^2F_s\) and \(\mathcal D(D^2F_s)=0\). For any positive \(g\),
\[
 \mathcal D(h^2/g)=2(h/g)\mathcal D h-(h/g)^2\mathcal Dg
 -\frac{4t}{g}\big(Dh-(h/g)Dg\big)^2.
\]
Taking \(g=F_s,\ h=DF_s\) gives \eqref{heatid}. On \(\{W_s<0\}\) both \(y_sW_s\) and \(W_s^2\) are nonnegative. Thus Kato's inequality for the negative part gives
\[
 (\partial_s-\Delta_{N+4})(-W_s)_+
 \le-\mathbf1_{\{W_s<0\}}(\partial_s-\Delta_{N+4})W_s\le0 .
\]
Since \((-W_0)_+=H(F)\), comparison with the heat flow in dimension \(N+4\) gives
\[
 H(F_s)\le e^{s\Delta_{N+4}} H(F).
\]
To justify comparison on the whole space, fix \(S>0\). For \(0\le s\le S\), the first two Cartesian derivatives of \(F_s\) are bounded by \(CF_s\) by convolution. This bounds \(W_s\) for \(r\ge1\). Near zero smoothness and radial symmetry bound its extension at \(t=0\), uniformly on the interval. Indeed, the even Taylor expansion in \(r\) controls \(D^2F_s\) near \(r=0\), and \(F_s\) has a positive lower bound on compact subsets of \([0,S]\times\R^N\). Thus the subsolution is bounded. One can apply comparison on balls after adding \(\varepsilon(1+|x|^2+2(N+4)s)\) to the upper solution, then let the radius tend to infinity and finally let \(\varepsilon\downarrow0\).

It remains to pass from the heat flow to the Riesz potential. For a positive mixture \(G=\int F_s\diffp\pi(s)\) over a compact interval of positive times, Cauchy--Schwarz gives
\[
 \frac{(DG)^2}{G}\le\int\frac{(DF_s)^2}{F_s}\diffp\pi(s),\qquad
 W(G)\ge\int W_s\diffp\pi(s).
\]
Taking negative parts and applying the preceding comparison, we obtain
\[
 H(G)\le\int H(F_s)\diffp\pi(s)
 \le\int e^{s\Delta_{N+4}}H(F)\diffp\pi(s).
\]
Take the interval \([\epsilon,L]\) and the measure
\(\diffp\pi(s)=s^{\alpha/2-1}\diffp s/\Gamma(\alpha/2)\).
For fixed \(r>0\), the derivative bounds give \(|DF_s(r)|+|D^2F_s(r)|\le C_r F_s(r)\). Moreover,
\[
 0<F_s(r)\le\min\{\|F\|_\infty,(4\pi s)^{-N/2}\|F\|_1\}.
\]
The majorant is integrable against \(d\pi\) since \(0<\alpha<N\). Thus as \(\epsilon\downarrow0\) and \(L\to\infty\), \(G,DG,D^2G\) converge to \(P_U,DP_U,D^2P_U\) by the heat representation of the Riesz kernel and dominated convergence. The last integral increases to \(\I_\alpha^{(N+4)}H(F)\). Finally, \(D^2\log(U^p)=pD^2\log U\) gives \(H(F)=pU^{p-1}H(U)\), proving \eqref{transfer}.
\end{proof}

\begin{proposition}[Convexity in the squared radius]\label{conv}
Let \(U\) be a centered positive solution of \eqref{eq:pure}. Then
\[
 D^2\log U\ge0,\qquad \phi(r):=-\frac{U'(r)}{rU(r)}>0,\qquad
 \phi'(r)\le0\quad(r>0).
\]
\end{proposition}
\begin{proof}
Let \(G=P_U U^{p-1}\), \(y=D\log U\), \(z=D\log G\) and \(W=W(U)\).
Using \((1-\Delta_N)U=G\) and \(D\Delta_n=\Delta_{n+2}D\), we obtain
\begin{equation}\label{ellid}
 (1-\Delta_{N+4})W=W(G)+G(z-y)^2+4yW+\frac{4t}{U}W^2.
\end{equation}
In fact, the terms from \(G\) sum to \(D^2G-2yDG+y^2G\).
Also \(W(G)=U^{p-1}W(P_U)+(p-1)VW\).
On \(\{W<0\}\) we have \(yW\ge0\) since \(y<0\). The two square terms in \eqref{ellid} are nonnegative. Thus, with \(h=(-W)_+=H(U)\), Kato's inequality gives
\[
 (1-\Delta_{N+4})h
 \le-\mathbf1_{\{W<0\}}W(G)
 \le U^{p-1}H(P_U)+(p-1)Vh.
\]
Applying Lemma~\ref{heat} to \(H(P_U)\), we obtain
\begin{equation}\label{sub}
 (1-\Delta_{N+4})h
 \le(p-1)Vh+pU^{p-1}\I_\alpha^{(N+4)}(U^{p-1}h).
\end{equation}
We use \eqref{sub} as a distributional inequality in \(\R^{N+4}\). We first test it against nonnegative radial functions there and then transfer the quadratic form to the degree-two sector in \(\R^N\).
The map \(h(r)\mapsto r^2h(r)Y_2(\omega)\), with \(Y_2\) a normalized spherical harmonic of degree two, is an isometry for the radial \(L^2\) measures with the sphere factor suppressed. The identity
\[
 \Delta\big(r^2h(r)Y_2(\omega)\big)
 =r^2(\Delta_{N+4}h)(r)Y_2(\omega)
\]
also determines the action of the nonlocal operator. To see this, normalize \(\int_{\mathbb S^{N-1}}Y_2^2=1\) and write \(\Psi_h=r^2hY_2\). If \(h\) is smooth, radial and compactly supported in \(\R^{N+4}\), then \(\Psi_h\) is smooth at zero because \(r^2Y_2\) is a homogeneous harmonic polynomial. The two functions
\[
 e^{s\Delta_N}\Psi_h,\qquad \Psi_{e^{s\Delta_{N+4}}h}
\]
solve the same heat equation in \(\R^N\) with initial value \(\Psi_h\). Both are continuous in \(L^2\) down to \(s=0\) by the isometry, so uniqueness of the heat flow gives equality. Multiplication by any bounded radial weight commutes with the map \(h\mapsto\Psi_h\). Hence for \(0<\epsilon<L\) and \(u=U^{p-1}h\),
\[
 \int_\epsilon^L
 (\Psi_u,e^{s\Delta_N}\Psi_u)_{L^2(\R^N)}\,
 \frac{s^{\alpha/2-1}\,ds}{\Gamma(\alpha/2)}
 =\int_\epsilon^L\!\int_0^\infty
 u(r)(e^{s\Delta_{N+4}}u)(r)\,r^{N+3}\,dr\,
 \frac{s^{\alpha/2-1}\,ds}{\Gamma(\alpha/2)} .
\]
The same heat measure occurs on both sides because the Riesz operators are normalized by the Fourier multiplier \(|\xi|^{-\alpha}\) in their respective dimensions. Passing to the full time interval gives the last of the identities
\[
 \begin{gathered}
 \int_{\R^N} (|\nabla\Psi_h|^2+\Psi_h^2)
 =\int_0^\infty (|h'|^2+h^2)r^{N+3}\,dr,\qquad
 \int_{\R^N} V\Psi_h^2=\int_0^\infty Vh^2 r^{N+3}\,dr,\\
 \langle K\Psi_h,\Psi_h\rangle
 =p\int_0^\infty U^{p-1}h\,\I_\alpha^{(N+4)}(U^{p-1}h)r^{N+3}\,dr .
 \end{gathered}
\]
The first two follow from the isometry and the Laplacian identity. In the last one the angular factor has disappeared. In particular, nonnegative radial truncations of \(h\) can be compared on the right even though \(Y_2\) changes sign on the left.

Here \(r^2 h(r)\le C U(r)\) at infinity, since \(r^2 D^2\log U=(\log U)''-(\log U)'/r\) in ordinary radial derivatives. Thus \(h\in L^2(r^{N+3}\diffp r)\). The integral pairing on the right of \eqref{sub} against \(h\) is finite. Indeed
\[
 \norm{U^{p-1} r^2 h Y_2}_{2N/(N+\alpha)}
 \le C \norm{U^{p-1}}_{2N/\alpha}\norm{r^2hY_2}_2
\]
and \(2N(p-1)/\alpha>2\). The intertwining follows first for compact radial truncations and then by this bound and positivity of the higher-dimensional heat kernel. To justify the test at infinity, write \(d\rho=r^{N+3}\,dr\) and denote the nonnegative right side of \eqref{sub} by \(G_h\). We have just shown that \(\int G_h h\,d\rho<\infty\). Choose \(0\le\chi_R\le1\), equal to one on \([0,R]\), supported in \([0,2R]\), with \(|\chi_R'|\le C/R\). Local regularity of \(W\) permits testing by \(h\chi_R^2\) by approximation. The product rule gives
\[
 \int\big(|(h\chi_R)'|^2+h^2\chi_R^2\big)\,d\rho
 \le\int G_h h\chi_R^2\,d\rho+
      \frac{C}{R^2}\int_R^{2R}h^2\,d\rho.
\]
The last term is bounded by \(CR^{-2}\|h\|_{L^2(d\rho)}^2\to0\) as \(R\to\infty\). The left side bounds the energy on every fixed ball, so \(h\) has finite energy in dimension \(N+4\). In particular, \(\chi_R h\to h\) in \(H^1(d\rho)\), since the energy on \(r>R\) tends to zero and the preceding bound controls \(h\chi_R'\). By this convergence on the left and dominated convergence on the right, the energy is at most \(\int G_h h\,d\rho\). Under the isometry above this is exactly
\(\langle\Lop(r^2hY_2),r^2hY_2\rangle\le0\).
The degree-two estimate now yields \(0\ge c_2\int_0^\infty h^2\,d\rho\). Hence \(h=0\). Since \(U>0\), we obtain \(D^2\log U\ge0\). Finally \(\phi=-D\log U>0\) by \(U'<0\), and \(\phi'=-rD^2\log U\le0\).
\end{proof}

\minorheading{The strict average inequality}
Define the radial measures \(m,\nu\) and their distribution functions by
\[
 \diffp m=r^{N-1}U(r)^2\diffp r=w(r)\diffp r,\qquad
 \diffp\nu=V(r)\diffp m,\qquad M_U(r)=m(0,r),\qquad F(r)=\nu(0,r).
\]
For a positive measure \(\rho\) on \((0,\infty)\) we write
\[
 \int g\diffp\rho=\int_0^\infty g(r)\diffp\rho(r),\qquad
 \av{g}{\rho}(r)=\frac{1}{\rho(0,r)}\int_0^r g\diffp\rho
 \quad\text{if }0<\rho(0,r)<\infty.
\]
Define \(X(r)=-rU'(r)/U(r)=r^2\phi(r)\), \(S(r)=rM_U'(r)/M_U(r)\).
Then
\begin{equation}\label{average}
 \boxed{\quad \av{V}{m}(r)>V(r),\qquad
 \av{V}{m}(r)> V_*:=\frac{2p}{N+\alpha-(N-2)p}.\quad}
\end{equation}
To prove the first inequality, multiply the radial equation by \(U(s)s^{N-1}\) and integrate on \((0,r)\). The boundary term at zero vanishes, so
\[
 F(r)-M_U(r)
 =\int_0^r |U'(s)|^2s^{N-1}\,ds-r^{N-1}U(r)U'(r)
 =\int_0^r\frac{X(s)^2}{s^2}\,dm(s)+rM_U'(r)\phi(r).
\]
Also \((s^NU(s)^2)'=(N-2X(s))w(s)\). Dividing the first identity and the integral of the second by \(M_U(r)\), we find
\[
 \av{V}{m}(r)=1+\av{X^2/s^2}{m}(r)+S(r)\phi(r),\qquad 2\av{X}{m}(r)=N-S(r).
\]
Also, \(V(r)=1+N\phi(r)+r\phi'(r)-r^2\phi(r)^2\).
Here \(s\) is the integration variable in each average. Subtracting gives the exact identity
\[
 \av{V}{m}(r)-V(r)
 =\frac1{M_U(r)}\int_0^r
 \left[\left(\frac{X(s)}s-s\phi(r)\right)^2
 +(r^2-s^2)\phi(r)^2\right]\diffp m(s)
 -r\phi'(r)>0.
\]
The strict sign follows from \(\phi>0\) and \(\phi'\le0\) in Proposition~\ref{conv}. In particular,
\[
 \left(\frac F{M_U}\right)'=\frac{M_U'}{M_U}\left(V-\frac F{M_U}\right)<0.
\]
Testing \eqref{eq:pure} with \(U\) and differentiating the action along \(U(\rho\,\cdot)\) at \(\rho=1\) give
\[
 A(U)+M(U)=\Om F(\infty),\qquad
 (N-2)A(U)+NM(U)=\frac{N+\alpha}{p}\Om F(\infty).
\]
The bounds following \eqref{tail} justify the differentiation in \(H^1\). Since \(M(U)=\Om M_U(\infty)\), subtracting \(N-2\) times the first identity from the second gives
\[
  2M_U(\infty)=\left(\frac{N+\alpha}{p}-(N-2)\right)F(\infty).
\]
Since \(F/M_U\) is strictly decreasing and both total masses are finite and positive, \(F(r)/M_U(r)>F(\infty)/M_U(\infty)=V_*\) for every finite \(r>0\), which proves \eqref{average}. Taking reciprocals in the first inequality of \eqref{average} and differentiating \(M_U/F\), we obtain
\begin{equation}\label{recip}
 \av{1/V}{\nu}(r)=\frac{M_U(r)}{F(r)}<\frac1{V(r)},\qquad
 \left(\frac{M_U}{F}\right)'=\frac{F'}{F}\left(\frac1V-\frac{M_U}{F}\right)>0\quad(r>0).
\end{equation}
We shall use this pointwise comparison to determine the sign of a pairing even when the other factor changes sign several times.
\subsubsection{The radial operators and averages on balls}\label{sec:op}
In \(L^2(\diffp\nu)\) let
\[
 Pg=\frac{I_\alpha*(U^p g)}{P_U},\qquad
 \mathfrak a(f,g)=\int_0^\infty f'g'\diffp m+b\int_0^\infty fg\diffp\nu.
\]
Here and below the domain of the form is \(\{f:Uf\in\Hr\}\). The weight in the second integral arises from \((-\Delta+1)U=VU\). Indeed, for a smooth compactly supported radial \(f\), testing this equation by \(Uf^2\) gives
\[
 \int \big(f^2|\nabla U|^2+2Uf\nabla U\cdot\nabla f+U^2f^2\big)
 =\int VU^2 f^2.
\]
Adding \(\int U^2|\nabla f|^2\) and passing to radial coordinates yields
\begin{equation}\label{pic}
 \frac{\norm{Uf}_{H^1}^2}{\Om}=\int |f'|^2\diffp m+\int f^2\diffp\nu.
\end{equation}
If \(Uf\in\Hr\), choose radial \(h_j\in C_c^\infty\) with \(h_j\to Uf\) in \(H^1\). Since \(U\) is smooth and positive, \eqref{pic} applies to \(f_j=h_j/U\). Applied to \(f_i-f_j\), it shows that \(f_j\) and \(f_j'\) are Cauchy in \(L^2(d\nu)\) and \(L^2(dm)\), respectively. On every compact annulus their limits are \(f\) and its weak derivative. This proves \eqref{pic} on the whole domain. Conversely, if \(f\) is locally absolutely continuous on \((0,\infty)\) and the right side of \eqref{pic} is finite, then \(Uf\) and \((Uf)'=U'f+Uf'\) are square integrable with weight \(r^{N-1}\) since \(\inf V>0\) and \(|U'|\le CU\). Thus \(Uf\in\Hr\).

In particular, since \(0<b<1\),
\[
 b\,\frac{\|Uf\|_{H^1}^2}{\Om}
 \le\mathfrak a(f,f)\le\frac{\|Uf\|_{H^1}^2}{\Om}.
\]
Thus the form domain is a Hilbert space in the norm \(\|f\|_{\mathfrak a}=\mathfrak a(f,f)^{1/2}\). Since \(|\int gh\,d\nu|\le b^{-1/2}\|g\|_{L^2(d\nu)}\|h\|_{\mathfrak a}\), for every \(g\in L^2(d\nu)\) there is a unique \(Rg\) in this space such that
\(\mathfrak a(Rg,h)=\int gh\diffp\nu\).
Taking \(h=1\) gives \(b\int Rg\,d\nu=\int g\,d\nu\), and \(R1=1/b\). For the operator \(P\), the identity \(VU^2=P_U U^p\) gives
\[
 \Om\int fPg\,d\nu
 =\iint I_\alpha(x-y)U(x)^pf(x)U(y)^pg(y)\,dx\,dy .
\]
For bounded inputs, symmetry and \(P1=1\) imply \(\int Pg\,d\nu=\int g\,d\nu\). Jensen's inequality gives \(|Pg|^2\le P(|g|^2)\), so \(P\) extends to a self-adjoint contraction on \(L^2(d\nu)\). The heat representation gives \(\int gPg\,d\nu\ge0\). Both \(P\) and \(R\) therefore preserve the subspace of zero \(\nu\)-mean.

\minorheading{Two orders on radial functions}
For a finite measure \(\rho\) with positive density on \((0,\infty)\), define
\[
 \cC_\rho=\{g\in L^2(\diffp\rho):\av{g}{\rho}\text{ is nonincreasing}\}.
\]
For each fixed \(r>0\) the average is a continuous linear functional of \(g\). Thus the inequalities between averages at \(r_1<r_2\) define a closed convex cone. Since
\[
 (\av{g}{\rho})'(r)=\frac{\rho'(r)}{\rho(0,r)}
       \big(g(r)-\av{g}{\rho}(r)\big)\quad\text{a.e.},
\]
membership is equivalent to \(g\le\av{g}{\rho}\) almost everywhere. In particular every nonincreasing function in \(L^2(d\rho)\) belongs to \(\cC_\rho\). For \(g,h\in L^2(\diffp\rho)\) and \(0<L\le\infty\),
\begin{equation}\label{cov}
 \int_0^L gh\diffp\rho-
 \frac{\int_0^L g\diffp\rho\int_0^L h\diffp\rho}{\rho(0,L)}
 =\int_0^L(g-\av{g}{\rho})(h-\av{h}{\rho})\diffp\rho.
\end{equation}
Indeed, put \(M_\rho(r)=\rho(0,r)\). Then
\[
 \big(M_\rho\av g\rho\,\av h\rho\big)'
 =\rho'\big(g\av h\rho+h\av g\rho-\av g\rho\,\av h\rho\big).
\]
Integrate on \((\epsilon,L)\) and use
\[
 \big|\rho(0,\epsilon)\av g\rho(\epsilon)\av h\rho(\epsilon)\big|
 \le\|g\|_{L^2((0,\epsilon),d\rho)}
      \|h\|_{L^2((0,\epsilon),d\rho)}\longrightarrow0 .
\]
Taking \(g=h\) first yields the square identity by monotone convergence. Polarization proves \eqref{cov}, also for \(L=\infty\) by passage to the limit.

We describe the geometric meaning of this identity. Write
\[
 \mathsf D_\rho g=\av g\rho-g,\qquad
 L^2_0(d\rho)=\Big\{g\in L^2(d\rho):\int g\,d\rho=0\Big\}.
\]
By \eqref{cov}, \(\mathsf D_\rho\) is an isometry from \(L^2_0(d\rho)\) into \(L^2(d\rho)\). It is onto. Indeed, in the variable \(u=\rho(0,r)/\rho(0,\infty)\) the normalized measure becomes \(du\) on \((0,1)\). For a smooth \(h\) compactly supported in \((0,1)\), put
\[
 g(u)=\int_u^1\frac{h(v)}v\,dv-h(u).
\]
Then \(\int_0^1g=0\) and \(u^{-1}\int_0^u g(v)\,dv=\int_u^1 h(v)\,dv/v\). Thus \(\mathsf D_\rho g=h\). The range is closed by the isometry and contains a dense set, which proves surjectivity.
In particular \(\mathsf D_\rho\) maps \(\cC_\rho\cap L^2_0(d\rho)\) onto the nonnegative cone. Consequently, for \(G\in L^2_0(d\rho)\),
\begin{equation}\label{ord:duality}
 G\in\cC_\rho
 \quad\Longleftrightarrow\quad
 \int fG\,d\rho\ge0\quad\text{for every }f\in\cC_\rho .
\end{equation}
For the reverse implication choose the mean-zero \(f\) for which
\(\mathsf D_\rho f=(\mathsf D_\rho G)_-\), where \(v_-=\max\{-v,0\}\).
Then \eqref{cov} gives \(\int fG\,d\rho=-\|(\mathsf D_\rho G)_-\|_2^2\). The forward implication follows directly from \eqref{cov}. Constants do not affect either test because \(G\) has mean zero.

The comparison of the two measures \(m,\nu\) is strict. More precisely, by \eqref{recip},
\begin{equation}\label{sign}
 f\in\cC_\nu,\quad \int f\diffp\nu=0,\quad f\ne0
 \quad\Longrightarrow\quad \int f\diffp m<0.
\end{equation}
In fact, \(1/V\) is bounded and \(\int f\,d\nu=0\). Applying \eqref{cov} with \(\rho=\nu\), \(g=f\), \(h=1/V\) and \(L=\infty\), we obtain
\[
 \int f\,dm=\int f\,\frac1V\,d\nu
 =\int (f-\av f\nu)\left(\frac1V-\frac{M_U}F\right)d\nu .
\]
The second factor is strictly positive by \eqref{average}. The first is nonpositive and cannot vanish almost everywhere. Otherwise \((\av f\nu)'=0\) almost everywhere, so \(\av f\nu\) would be constant and equal to its limit \(0\) at infinity. This would give \(f=0\), contrary to the hypothesis. Hence \eqref{sign} holds.

\begin{lemma}[Order preservation by the resolvent]\label{Rinv}
Let \(g\) be bounded. If \(g\) is nonincreasing, then \(Rg\) is nonincreasing. If \(g\in\cC_\nu\), then \(Rg\in\cC_\nu\).
\end{lemma}
\begin{proof}
Let \(f=Rg\), \(n=F'\) and \(C=\|g\|_\infty/b\). Taking \((f-C)_+\) as a test gives
\[
 \int |((f-C)_+)'|^2\,dm+b\int(f-C)_+^2\,d\nu
 =\int(g-bC)(f-C)_+\,d\nu\le0.
\]
Applying this also to \(-f\) yields
\(\norm f_\infty\le\norm g_\infty/b\). The equation and its integral are
\[
 -(wf')'+bnf=ng,\qquad
 wf'=F(b\av f\nu-\av g\nu).
\]
Indeed, \((wf')'=n(bf-g)\in L^1(0,\infty)\). Hence \(wf'\) has finite endpoint limits. If the limit at zero were nonzero, then \(\int_0^1|f'|^2w\,dr=\infty\) since \(w(r)\sim r^{N-1}\) as \(r\downarrow0\). This proves the integrated formula. Its right side tends to zero as \(r\to\infty\) since \(b\int f\,d\nu=\int g\,d\nu\).

If \(g\) is nonincreasing, set \(H=-wf'\). Then
\[
 -(H'/n)'+bH/w=-g'\ge0,\qquad H(0)=H(\infty)=0.
\]
For \(\epsilon>0\), the test \(\zeta=(-H-\epsilon)_+\) has compact support in \((0,\infty)\) by the two endpoint limits. Since \(-g'\) is a nonnegative measure, testing by \(\zeta\) gives
\[
 0\le-\int\frac{|\zeta'|^2}{n}\,dr
      -b\int\frac{\zeta(\zeta+\epsilon)}{w}\,dr\le0.
\]
Here the test is justified by approximation on its compact support. Hence \(\zeta=0\). Letting \(\epsilon\downarrow0\) gives \(H\ge0\), so \(f'=-H/w\le0\).

Suppose next \(g\in\cC_\nu\). Put \(B=F(f-\av f\nu)\). Then
\[
 B'=Ff',\qquad
 \frac{w}{F^2}B'=b\av f\nu-\av g\nu,\qquad
 \left(\frac{w}{F^2}B'\right)'=\frac{bn}{F^2}B-(\av g\nu)'.
\]
Since \(|B(r)|\le2F(r)\|f\|_\infty\), \(B\) is bounded and \(B(0)=0\). If \(B>0\) on a component \((a,c)\), then \(B(a)=0\), so \(B'(r_0)>0\) at some \(r_0\in(a,c)\). By the last identity and \((\av g\nu)'\le0\), \(w B'/F^2\) is increasing there. Thus for \(r_0<r<c\),
\[
 B(r)\ge B(r_0)+\frac{w(r_0)B'(r_0)}{F(r_0)^2}
                   \int_{r_0}^r\frac{F(s)^2}{w(s)}\,ds .
\]
If \(c<\infty\), this contradicts \(B(c)=0\). If \(c=\infty\), the integral diverges since \(F(s)\to F(\infty)>0\) and \(w(s)\to0\) as \(s\to\infty\), contradicting boundedness of \(B\). Hence \(B\le0\), or equivalently \(f\in\cC_\nu\).
\end{proof}

\minorheading{The Riesz operator}
\begin{lemma}[Order preservation by the Riesz operator]\label{Pinv}
If \(\alpha\ge2\) and \(g\) is bounded and nonincreasing, then \(Pg\) is nonincreasing. If \(0<\alpha<2\), then
\[
 P\cC_\nu\subset\cC_\nu.
\]
\end{lemma}
\begin{proof}
Set \(a=\alpha/2\), \(\gamma=d/2\), \(q(x)=U(\sqrt x)^p\).
For a radial input we write \(g(y)\) in this proof for its value at radius \(\sqrt y\). Up to a positive dimensional factor, the joint measure of \(P\) in the variables \(x=r^2,\ y=s^2\) has density
\begin{equation}\label{joint}
 q(x)q(y)\int_0^{\min(x,y)}
 z^{\gamma-1}(x-z)^{a-1}(y-z)^{a-1}\diffp z.
\end{equation}
Indeed, by \cite[Lemma~3.3]{FLZ} the interaction of balls of radii \(\sqrt x,\sqrt y\) is a positive constant times
\[
 \int_0^\infty z^{\gamma-1}(x-z)_+^a(y-z)_+^a\,dz .
\]
Since \(a>0\), each factor is locally absolutely continuous in its squared radius. Integrating the mixed derivative over a rectangle recovers the interaction of the corresponding two annuli by Tonelli's theorem. Multiplication by the two densities \(q(x),q(y)\) gives \eqref{joint}, with the positive constant fixed by the normalization \(P1=1\). In particular, for \(x<y\) the substitution \(z=xu\) gives the integral in \eqref{joint} as
\[
 x^{N/2-1}y^{a-1}\int_0^1
 u^{\gamma-1}(1-u)^{a-1}(1-ux/y)^{a-1}\diffp u.
\]
This is the Euler integral for the angular average multiplied by the radial Jacobians, up to a constant. Local integrability, including the diagonal, also follows directly by integrating first in \(x\) and \(y\) on a rectangle.

For \(a>0\) set \(K_0(x,z)=(x-z)^{a-1}\) if \(z<x\), and zero otherwise. Suppose first \(a\ge1\). For \(x_1<x_2\) and \(z_1<z_2\) we have
\[
 K_0(x_1,z_1)K_0(x_2,z_2)-K_0(x_1,z_2)K_0(x_2,z_1)\ge0.
\]
Indeed \(K_0(x_2,z)/K_0(x_1,z)\) is nondecreasing for \(z<x_1\), and for \(z_2\ge x_1\) the subtracted product is zero. This property is unchanged by transposition or by multiplication by positive factors of one variable.
For any such kernel \(K\) and a positive measure \(\lambda\), normalize \(K(x,z)\,d\lambda(z)\) to a probability with mass denominator \(Z_K(x)\). Let \(\mathcal A g(x)\) be the resulting average of \(g\). If \(g\) is nonincreasing, then
\[
 \begin{gathered}
 Z_K(x_1)Z_K(x_2)(\mathcal A g(x_1)-\mathcal A g(x_2))
 =\iint_{z_1<z_2}(g(z_1)-g(z_2))\,\mathcal K_{12}(z_1,z_2)\,
 d\lambda(z_1)d\lambda(z_2)\ge0,\\
 \mathcal K_{12}(z_1,z_2)=
 \big[K(x_1,z_1)K(x_2,z_2)-K(x_1,z_2)K(x_2,z_1)\big].
 \end{gathered}
\]
In \eqref{joint} first average \(g(y)\) at fixed \(z\) with weight \(q(y)K_0(y,z)\). The result is nonincreasing in \(z\). Its average at fixed \(x\) with weight
\(K_0(x,z)z^{\gamma-1}\int K_0(y,z)q(y)\,dy\)
is \(Pg(x)\), because the denominator is the marginal of \eqref{joint} after canceling the common factor \(q(x)\). Applying the determinant inequality to this second average proves the assertion for \(a\ge1\).

Let \(0<a<1\). Denote by \(\nu_0\) the pushforward of \(d\nu/F(\infty)\) under \(r\mapsto r^2\). Put
\[
 J(s)=\nu_0((0,s))=\frac{F(\sqrt{s})}{F(\infty)},\qquad
 b_s=\mathbf1_{(0,s)}/J(s).
\]
Then \(\int b_s\,d\nu_0=1\) and \(\int gb_s\,d\nu_0=\av{g}{\nu_0}(s)\). Define
\[
 T_s(z)=\mathbf1_{z<s}\int_z^s (x-z)^{a-1}q(x)\diffp x,\qquad
 T=T_\infty,\qquad
 \diffp\pi(z)=c z^{\gamma-1}T(z)^2\diffp z,
\]
where \(c\) makes \(\pi\) a probability. Integrating \eqref{joint} first in \(x,y\) over the full quadrant and then over \((0,s)\times(0,\infty)\), we obtain
\[
 1=c\int_0^\infty z^{\gamma-1}T(z)^2\,dz,\qquad
 J(s)=c\int_0^\infty z^{\gamma-1}T_s(z)T(z)\,dz
      =\int\frac{T_s}{T}\,d\pi.
\]
Write \(Q_s=T_s/(TJ(s))\). We claim that
\begin{equation}\label{mixed}
 K(s,t):=\frac{\int_0^t P\mathbf1_{(0,s)}\diffp\nu_0}{J(s)J(t)}
        =\int Q_s Q_t\diffp\pi,\qquad \partial_s\partial_t K\ge0
\end{equation}
in the sense of distributions.

In fact, substituting \(Q_s,Q_t\) into \eqref{joint} gives the representation of \(K\). To prove the sign of the mixed derivative, we first determine the monotonicity of \(\dot Q_s=\partial_s Q_s\) in \(z\).

Both \(T\) and \(T_s\) are decreasing in \(z\) on their support, by shifting the integration variable and using decrease of \(q\). On \(z<s\), the difference
\(\int_s^\infty(x-z)^{a-1}q(x)\diffp x=T-T_s\) is increasing. Hence \(T_s/T\) decreases. For almost every \(s\),
\[
 \dot Q_s(z)=\frac{q(s)\mathbf1_{z<s}(s-z)^{a-1}}{J(s)T(z)}
                 -\frac{J'(s)}{J(s)}Q_s(z).
\]
Fix \(0<l<L<\infty\). For every \(z>0\), \(s\mapsto T_s(z)\) is absolutely continuous on \([l,L]\), since \(a>0\). The same holds for \(Q_s(z)\) since \(J(l)>0\). Using \(0\le T_s/T\le1\) and monotonicity in \(s\), we get
\[
 \int_l^L|\dot Q_s(z)|\,ds
 \le \frac{T_L(z)-T_l(z)}{T(z)J(l)}
       +\int_l^L\frac{J'(s)}{J(s)^2}\,ds
 \le\frac{2}{J(l)}.
\]
Thus \(\int\dot Q_s\,d\pi=0\) for almost every \(s\), by \(\int Q_s\,d\pi=1\). Moreover,
\[
 \int\!\left(\iint_{[l,L]^2}|\dot Q_s(z)\dot Q_t(z)|\,ds\,dt\right)d\pi(z)
 =\int\left(\int_l^L|\dot Q_s(z)|\,ds\right)^2d\pi(z)
 \le\frac4{J(l)^2}.
\]
This estimate is on the product of the two parameter intervals. At a fixed \(s\), the singular factor \((s-z)^{a-1}\) need not have a square integrable trace at \(z=s\). No estimate of \(\int|\dot Q_s|^2\,d\pi\) is needed.

If \(s<t\), the function \(\dot Q_s\) vanishes outside \((0,s)\) up to a null set. Since \(a<1\), both \((s-z)^{a-1}\) and \(1/T(z)\) are nondecreasing there. Since \(Q_s\) is nonincreasing and \(J'\ge0\), the derivative formula shows that \(\dot Q_s\) and \(\dot Q_t\) are nondecreasing on \((0,s)\), and \(\dot Q_t\) is bounded there. Chebyshev's inequality gives
\[
 \int\dot Q_s\dot Q_t\,d\pi
 \ge \frac{\int_0^s\dot Q_s\,d\pi\int_0^s\dot Q_t\,d\pi}{\pi(0,s)}=0
\]
for almost every such pair, since \(\int_0^s\dot Q_s\,d\pi=\int\dot Q_s\,d\pi=0\). Interchanging \(s,t\) gives the other half of the square. Hence for every rectangle \([s_1,s_2]\times[t_1,t_2]\subset[l,L]^2\), Fubini's theorem gives
\[
 K(s_2,t_2)-K(s_1,t_2)-K(s_2,t_1)+K(s_1,t_1)
 =\int_{s_1}^{s_2}\!\int_{t_1}^{t_2}
 \left(\int\dot Q_s\dot Q_t\,d\pi\right)dt\,ds\ge0.
\]
The preceding integrability bound justifies Fubini's theorem even for rectangles crossing the diagonal. Since \(0<l<L\) are arbitrary, \(\partial_s\partial_t K\) is a nonnegative distribution. This proves the claim.

The rectangle increment just obtained is precisely \(\int(b_{t_1}-b_{t_2})P(b_{s_1}-b_{s_2})\,d\nu_0\). In fact, if \(G=P(b_{s_1}-b_{s_2})\), then
\[
 \av{G}{\nu_0}(t)=K(s_1,t)-K(s_2,t),\qquad
 \av{G}{\nu_0}(t_1)-\av{G}{\nu_0}(t_2)
 =K(s_1,t_1)-K(s_2,t_1)-K(s_1,t_2)+K(s_2,t_2)\ge0
\]
for \(s_1<s_2\) and \(t_1<t_2\). Since \(P1=1\) and \(P\) is self-adjoint,
\[
 G\in\cC_{\nu_0},\qquad
 \int G\,d\nu_0=0 .
\]
By \eqref{ord:duality}, \(\av{Pf}{\nu_0}(s_1)-\av{Pf}{\nu_0}(s_2)=\int fG\,d\nu_0\ge0\) whenever \(f\in\cC_{\nu_0}\). The change to the squared radius preserves initial intervals. This proves the second assertion.
\end{proof}

In the maximization argument below we shall apply the order comparison to \(f^2\) when only \(f\in L^2(d\nu)\) is known. The function \(f^2\) is then in \(L^1(d\nu)\). A two-sided truncation of \(f^2\) could alter its initial averages, so we extend the comparison by truncating the interval of integration instead.

\begin{lemma}[The cone in \(L^1\)]\label{coneone}
Let \(\mathcal K\) be the cone of functions in \(L^1(\diffp\nu)\) with nonincreasing initial averages if \(0<\alpha<2\), and the cone of nonincreasing functions in \(L^1(\diffp\nu)\) if \(\alpha\ge2\). Then
\[
 P\mathcal K\subset\mathcal K,\qquad
 f\ge0,\quad f\in\mathcal K,\quad f^q\in L^1(\diffp\nu),\quad q\ge1
 \quad\Longrightarrow\quad f^q\in\mathcal K.
\]
Moreover, for every nonconstant \(f\in\mathcal K\),
\begin{equation}\label{strictone}
 \int f\diffp m < V_*^{-1}\int f\diffp\nu.
\end{equation}
\end{lemma}
\begin{proof}
Since \(|Pf|\le P|f|\) and \(\int P|f|\,d\nu=\int|f|\,d\nu\) by Tonelli's theorem, \(P\) is an \(L^1(d\nu)\) contraction. When \(\alpha\ge2\), the truncations \(\max\{-j,\min\{j,f\}\}\) are bounded and nonincreasing. Their images under \(P\) are nonincreasing by Lemma~\ref{Pinv} and converge in \(L^1(d\nu)\) to \(Pf\). An almost everywhere convergent subsequence therefore gives a nonincreasing representative of \(Pf\).

When \(0<\alpha<2\), let \(G\) be the bounded mean-zero function used at the end of the proof of Lemma~\ref{Pinv}. We must justify the sign of \(\int fG\,d\nu\) for \(f\) merely integrable. Integrating the derivative used in \eqref{cov} over \((\epsilon,L)\), we find
\[
 \int_\epsilon^L(f-\av f\nu)(G-\av G\nu)\,d\nu
 =\int_\epsilon^L fG\,d\nu-\big[F\av f\nu\av G\nu\big]_\epsilon^L .
\]
The product in the integral on the left is nonnegative. The absolute value of the boundary term at \(\epsilon\) is at most
\(\|G\|_\infty\int_0^\epsilon|f|\,d\nu\to0\) as \(\epsilon\downarrow0\). At \(L\) it tends to zero as \(L\to\infty\) since \(\int G\,d\nu=0\) and \(F(L)\av f\nu(L)\) stays bounded.
Thus monotone convergence on the left and dominated convergence on the right give \(\int fG\,d\nu\ge0\). Self-adjointness against bounded inputs follows by Tonelli applied to the positive and negative parts, so the last comparison in Lemma~\ref{Pinv} gives \(Pf\in\mathcal K\). For nonnegative \(f\) the assertion about \(f^q\) follows from monotonicity if \(\alpha\ge2\). If \(0<\alpha<2\), Jensen's inequality gives
\(f^q\le(\av f\nu)^q\le\av{f^q}\nu\).
Finally \(V^{-1}\) is bounded, and
\[
 V^{-1}-\av{V^{-1}}\nu>0,\qquad
 f-\av f\nu\le0.
\]
The latter inequality is strict on a set of positive measure unless \(f\) is constant. Applying the same integration formula to \(G=1/V\), the upper boundary term now tends to
\[
 \frac{\int (1/V)\,d\nu}{F(\infty)}\int f\,d\nu
 =\frac{M_U(\infty)}{F(\infty)}\int f\,d\nu=V_*^{-1}\int f\,d\nu .
\]
Since the product of the two differences is nonpositive and strictly negative on a set of positive measure, \(\int f\,dm-V_*^{-1}\int f\,d\nu<0\).
\end{proof}

\subsubsection{The radial spectral gap and the full kernel}\label{sec:end}
Fix the positive solution \(U\) used in Section~\ref{sec:conv}. We shall maximize the Riesz interaction among functions \(v\) for which \(v/U\in\mathcal K\). The order constraint provides a comparison with \(U\), but it prevents us from taking arbitrary variations. We first show why maximizing with one density fixed removes this difficulty.

\minorheading{A sublinear comparison}

\begin{lemma}[Comparison for a fixed density]\label{frozen}
Let \(g>0\) belong to \(\mathcal K\) and let \(Z\in \Hr\) be a positive weak solution of
\[
 -\Delta Z+Z=\kappa P_U g Z^{p-1},\qquad \kappa>0.
\]
Assume that \(g\) is locally bounded away from the origin and
\(\int g (Z/U)^p\diffp\nu<\infty\). Then \(Z/U\in\mathcal K\).
\end{lemma}
\begin{proof}
Put \(y=Z/U\), \(n=F'\), and \(H=w y'\). By \eqref{pic} and the equations for \(U\) and \(Z\),
\[
 \int y^2\diffp\nu+\int |y'|^2\diffp m<\infty,\qquad
 H'=n(y-\kappa g y^{p-1})=n y^{p-1}(y^b-\kappa g).
\]
The equation follows by subtracting the two equations after multiplication by \(U\) and \(Z\), respectively. Since \(\nu\) is finite, \(y\in L^1(d\nu)\). Moreover, by H\"older's inequality,
\[
 \int g y^{p-1}\,d\nu
 \le \left(\int g y^p\,d\nu\right)^{(p-1)/p}
     \left(\int g\,d\nu\right)^{1/p}<\infty .
\]
Hence \(H'\in L^1(0,\infty)\). Thus \(H\) is locally absolutely continuous with finite endpoint limits. Since
\[
 \int_0^\infty H^2/w<\infty,\qquad
 \int_0^1 w^{-1}=\int_1^\infty w^{-1}=\infty,
\]
both limits vanish. On compact annuli \(y\) is positive and \(C^1\).

Suppose first \(\alpha\ge2\). On any component of \(H>0\), \(y\) increases and \(g\) is nonincreasing. Hence \(y^b-\kappa g\) is increasing. If \((a,c)\) were such a component, then \(H(a)=H(c)=0\), also when an endpoint is \(0\) or \(\infty\). For \(a<t<c\), \(\int_a^t H'=H(t)>0\). Hence \(y^b-\kappa g>0\) at some point in \((a,t)\) for the monotone representative of \(g\). This difference stays positive thereafter, so \(H\) cannot decrease to zero at \(c\). Thus \(H\le0\), which gives \(y'\le0\).

Let \(0<\alpha<2\). Multiply the flux equation by \((y+\epsilon)^{1-p}\) and integrate from zero to \(r\). For fixed \(\epsilon>0\) the multiplier is bounded and \(H(0)=0\). Integrating first from a positive lower endpoint and then letting it decrease to zero gives
\[
 H(r)(y(r)+\epsilon)^{1-p}
 =\int_0^r (y+\epsilon)^{1-p}(y-\kappa g y^{p-1})\diffp\nu
 -(p-1)\int_0^r(y+\epsilon)^{-p}|y'|^2\diffp m.
\]
The last term is nonpositive. The absolute value of the first integrand is bounded by \(y^b+\kappa g\in L^1(d\nu)\). Letting \(\epsilon\downarrow0\) and using concavity of the power \(b\) yields
\begin{equation}\label{fluxkey}
 H(r)y(r)^{1-p}
 \le F(r)\big(\av{y^b}\nu-\kappa\av g\nu\big)
 \le F(r)\big((\av y\nu)^b-\kappa\av g\nu\big).
\end{equation}
Set \(B=F(y-\av y\nu)\). Then \(B'=Fy'\) and \((\av y\nu)'=nB/F^2\).
As \(r\downarrow0\), \(B(r)\to0\), since the radial \(H^1\) bound gives
\(Z(r)=O(r^{-(N-2)/2})\), \(U(0)>0\), and \(F(r)=O(r^N)\).

If \(B>0\) on a component \((a,c)\), then \(B(a)=0\), so \(B'(r_0)>0\) for some \(r_0\in(a,c)\). Since \(B'=FH/w\), we have \(H(r_0)>0\). By \eqref{fluxkey},
\((\av y\nu(r_0))^b>\kappa\av g\nu(r_0)\).
On this component \(\av y\nu\) increases and \(\av g\nu\) is nonincreasing. Thus for almost every \(r\in(r_0,c)\),
\[
 y(r)^b>(\av y\nu(r))^b>\kappa\av g\nu(r)\ge\kappa g(r).
\]
Hence \(H'>0\) and \(B'>0\) there. If \(c<\infty\) this contradicts \(B(c)=0\). If \(c=\infty\) it contradicts \(H(\infty)=0\). Consequently \(B\le0\) and \(y\in\mathcal K\).
\end{proof}

\minorheading{An extremal property of every positive solution}
Write \(\|v\|=\|v\|_{H^1}\) and
\[
 \mathcal B(a,c)=\int (I_\alpha*a)c,\qquad
 \D(v)=\mathcal B(|v|^p,|v|^p),\qquad
 \mathcal K_U=\{v\in\Hr:v\ge0,\ v/U\in\mathcal K\}.
\]
\begin{proposition}[A constrained maximum]\label{maxcone}
Let \(U\) be a centered positive solution of \eqref{eq:pure}. Then
\begin{equation}\label{maximal}
 \max_{\substack{v\in\mathcal K_U\\\|v\|=1}}\D(v)
 =\D(U/\|U\|).
\end{equation}
The maximizer is unique.
\end{proposition}
\begin{proof}
To avoid differentiating at a boundary point of the cone, we shall vary only the second density in the Riesz pairing and use Lemma~\ref{frozen} to recover the order constraint.

Put \(s=2Np/(N+\alpha)\), \(q=s/p\). The bounds on \(p\) give \(2<s<2^*\). By \eqref{pic},
\[
 \Om\|v/U\|_{L^2(d\nu)}^2=\int Vv^2\le\|v\|^2 .
\]
Thus \(v\mapsto v/U\) is bounded from \(\Hr\) into \(L^2(d\nu)\). Both orders define closed convex cones in \(L^2(d\nu)\). For the pointwise order this follows by almost everywhere convergence along a subsequence, and for the average order it follows by continuity of each initial average. Hence \(\mathcal K_U\) is weakly closed.

Choose a maximizing sequence \(v_j\) in the closed unit ball of \(\mathcal K_U\). By weak compactness and the radial embedding \cite{Strauss}, after extraction \(v_j\rightharpoonup v\) in \(\Hr\) and \(v_j\to v\) in \(L^s\). Since
\[
 \|v_j^p-v^p\|_q\le C(\|v_j\|_s^{p-1}+\|v\|_s^{p-1})\|v_j-v\|_s\to0,
\]
the HLS inequality \cite{Lieb} gives \(\D(v_j)\to\D(v)\). The competitor \(U/\|U\|\) gives \(\D(v)>0\), so \(v\ne0\). If \(\|v\|<1\), rescaling \(v\) to norm one increases the value by the factor \(\|v\|^{-2p}>1\). Hence \(\|v\|=1\).

We now fix \(v^p\) in the first entry of \(\mathcal B\) and remove the order constraint in the second entry. By the same compactness argument there exists \(Z\in\Hr\) such that
\[
 \mathcal B(v^p,|Z|^p)
 =\max_{\substack{z\in\Hr\\\|z\|\le1}}\mathcal B(v^p,|z|^p).
\]
Replacing \(Z\) by \(|Z|\) preserves both its norm and the value of the functional. Thus \(Z\ge0\), and homogeneity gives \(\|Z\|=1\). The Lagrange multiplier equation holds for every radial test since there is no order constraint in this maximization. Testing it with \(Z\) determines the multiplier and gives
\[
 -\Delta Z+Z=\kappa(I_\alpha*v^p)Z^{p-1},\qquad
 \kappa=\mathcal B(v^p,Z^p)^{-1}>0.
\]
It holds for all tests by rotation averaging. In particular \(Z>0\) by the strong maximum principle on annuli. Put \(f=v/U\). Since \(f\in L^2(d\nu)\) and \(\nu\) is finite,
\[
 \int f^p\,d\nu\le F(\infty)^{1-p/2}\left(\int f^2\,d\nu\right)^{p/2}<\infty.
\]
Thus \(f\in\mathcal K\) and \(f\ge0\) allow us to apply both assertions of Lemma~\ref{coneone}. We obtain
\[
 f^p\in\mathcal K,\qquad
 g:=\frac{I_\alpha*v^p}{P_U}=P(f^p)\in\mathcal K.
\]
The potential is bounded on compact annuli by the radial bound there, local integrability of the kernel, and H\"older away from the diagonal with \(v^p\in L^{2N/(N+\alpha)}\). Also
\(\Om\int g(Z/U)^p\diffp\nu=\mathcal B(v^p,Z^p)<\infty\).
Lemma~\ref{frozen} therefore implies \(Z\in\mathcal K_U\).

To compare the two maximization problems, recall that for real densities \(a,c\in L^{2N/(N+\alpha)}\) the heat representation gives
\[
 \mathcal B(a,c)=\frac1{\Gamma(\alpha/2)}
 \int_0^\infty s^{\alpha/2-1}
 \big(e^{s\Delta/2}a,e^{s\Delta/2}c\big)_{L^2}\,ds .
\]
For smooth compactly supported densities this follows from the semigroup property. The HLS inequality applied to the diagonal bounds the squared norm of \(s\mapsto e^{s\Delta/2}a\) in the weighted space on the right by \(C\|a\|_{2N/(N+\alpha)}^2\). Approximation therefore gives the identity and the Cauchy--Schwarz inequality for the stated class. Since \(v\) is a competitor in the second problem and \(Z\) is a competitor in the first, we obtain
\begin{equation}\label{chainmax}
 \D(v)\le\mathcal B(v^p,Z^p)
 \le\sqrt{\D(v)\D(Z)}\le\D(v).
\end{equation}
The first and last terms agree. Equality in the first inequality means that \(v\) itself maximizes the frozen functional on the entire radial unit ball. We may therefore take \(Z=v\) in the Euler equation and obtain
\[
 -\Delta v+v=\D(v)^{-1}(I_\alpha*v^p)v^{p-1}.
\]
Since the right-hand nonlinearity is homogeneous of degree \(2p-1\),
\(\D(v)^{-1/(2p-2)}v\) solves \eqref{eq:pure} and is positive. Applying the two global identities of Section~\ref{sec:conv} to this solution and canceling the common squared amplitude gives
\[
 \|v\|^2=V_*M(v).
\]
On the other hand, \eqref{pic} for \(U\), applied with \(f=v/U\), gives
\[
 0=\frac{\|v\|^2-V_*M(v)}{\Om}
  =\int |f'|^2\,dm+\int f^2\,d\nu-V_*\int f^2\,dm .
\]
If \(f\) were nonconstant, so would be \(f^2\), since \(f\ge0\). By \eqref{pic}, \(f^2\in L^1(\nu)\), and Lemma~\ref{coneone} gives \(f^2\in\mathcal K\). Thus \eqref{strictone} gives
\[
 \int f^2\,d\nu-V_*\int f^2\,dm>0,
\]
contradicting the preceding identity. Hence \(f\) is constant. Since \(v\ge0\) and \(\|v\|=1\), every maximizer equals \(U/\|U\|\).
\end{proof}

\minorheading{Excluding the first radial mode}
We next pass from the constrained maximum to a coercive estimate. For \(h=Uf\in\Hr\), the equation for \(U\) gives
\[
 (h,U)_{H^1}=\int VUh=\Om\int f\,d\nu.
\]
Thus the orthogonal complement of \(U\) in the radial space corresponds to
\[
 \mathcal T=\left\{f:Uf\in\Hr,\quad\int f\diffp\nu=0\right\}.
\]
The second variation on this space has two parts. For \(h=Uf\), the term contributed by the power \(U^{p-1}\) is
\[
 \frac1{\Om}\left(\|h\|^2-(p-1)\int Vh^2\right)
 =\int|f'|^2\,dm+(2-p)\int f^2\,d\nu
 =\mathfrak a(f,f).
\]
The variation of the potential contributes \(p\int fPf\,d\nu\) with a minus sign. The operator representing the latter pairing depends on the inner product. In \(L^2(d\nu)\) it is \(pP\), whereas in the form space it is \(pRP\). This distinction is important since we shall iterate the operator and use the limiting eigenfunction as an \(H^1\) variation.

We regard \(RP\) as an operator on the form space with inner product \(\mathfrak a\). By the definition of \(R\) and the identity \(VU^2=P_U U^p\),
\[
 \Om\,\mathfrak a(RPf,g)=\Om\int gPf\,d\nu
 =\mathcal B\big(U^{p-1}(Uf),U^{p-1}(Ug)\big).
\]
The pairing is symmetric and nonnegative on the diagonal by the heat representation. Put \(q=2N/(N+\alpha)\). By \eqref{pic} and compact multiplication in Section~\ref{sec:conv},
\[
 f_j\rightharpoonup0\ \text{in the form space}
 \ \Longrightarrow\ Uf_j\rightharpoonup0\ \text{in }\Hr
 \ \Longrightarrow\ \|U^{p-1}(Uf_j)\|_q\to0 .
\]
Hence, by the HLS inequality,
\[
 \|RPf_j\|_{\mathfrak a}
 \le C\|U^{p-1}(Uf_j)\|_q
      \sup_{\mathfrak a(g,g)\le1}\|U^{p-1}(Ug)\|_q=o(1).
\]
Thus \(RP\) is compact, self-adjoint and nonnegative. Since \(P1=1\), \(R1=1/b\) and \(\mathfrak a(f,1)=b\int f\,d\nu\), we have
\[
 \mathfrak a(RPf,1)=\mathfrak a(f,RP1)=b^{-1}\mathfrak a(f,1).
\]
Hence \(\mathcal T\) is invariant. Write \(\tau=\|RP|_{\mathcal T}\|_{\mathfrak a}\). By \eqref{pic} and the definition of \(\Lop\),
\begin{equation}\label{form}
 \frac{\en{\Lop(Uf),Uf}}{\Om}=\mathfrak a(f,f)-p\int fPf\diffp\nu.
\end{equation}
In particular, \(\int fPf\,d\nu=\mathfrak a(RPf,f)\le\tau\mathfrak a(f,f)\) on \(\mathcal T\). It therefore suffices to prove \(\tau<1/p\). Proposition~\ref{maxcone} initially controls only the directions which preserve the order.

For every bounded \(f\in\mathcal T\cap\mathcal K\), the functions \(U(1+t f)\) belong to \(\mathcal K_U\) for \(0<t<(1+\|f\|_\infty)^{-1}\). Indeed \(1+tf>0\), and adding a constant and multiplying by a positive scalar preserve either order. Hence the quotient
\[
 \frac{\D(U(1+tf))}{\|U(1+tf)\|^{2p}}
\]
has a one-sided maximum at \(t=0\) by Proposition~\ref{maxcone}. Write \(D(t)=\D(U(1+tf))\), \(H_f(t)=\|U(1+tf)\|^2\). The mean-zero condition gives
\[
 H_f'(0)=2(U,Uf)_{H^1}=0,\qquad
 D'(0)=2p\Om\int f\,d\nu=0.
\]
Since \(f\) is bounded, for small \(|t|\) the factor \(1+tf\) lies in \([1/2,3/2]\). Both derivatives of the density of orders one and two are then bounded by \(C_f U^p\). Thus the HLS inequality permits two differentiations of the pairing and gives
\[
 D''(0)=2p\Om\left((p-1)\int f^2\diffp\nu+p\int fPf\diffp\nu\right),
 \quad H_f''(0)=2\|Uf\|^2.
\]
Since \(D(0)=H_f(0)=\|U\|^2\), the vanishing first derivatives and the one-sided maximum imply
\[
 0\ge H_f(0)^p\left.\frac{d^2}{dt^2}\frac{D(t)}{H_f(t)^p}\right|_{t=0}
 =D''(0)-pH_f''(0)
 =-2p\langle\Lop(Uf),Uf\rangle .
\]
Combining this inequality with \eqref{form} yields
\begin{equation}\label{conehess}
 \mathfrak a(f,f)-p\int fPf\diffp\nu\ge0
 \qquad(f\in\mathcal T\cap\mathcal K,\ f\ \text{bounded}).
\end{equation}

Suppose, to the contrary, that \(\tau\ge1/p\). Then \(\tau>0\) is an eigenvalue of \(RP|_{\mathcal T}\). In order to use \eqref{conehess}, we need an eigenfunction obtained as a form limit of bounded elements of \(\mathcal T\cap\mathcal K\). We obtain such an eigenfunction by projecting a suitable monotone input.

The relevant Rayleigh quotient is
\[
 \tau=\sup_{0\ne h\in\mathcal T}
       \frac{\int hPh\,d\nu}{\mathfrak a(h,h)} .
\]
We use density only to select an ordered direction with nonzero projection onto the top eigenspace. Iteration then isolates this projection while keeping each approximant in the cone.

We choose a bounded nonincreasing \(g\in\mathcal T\) whose projection onto the \(\tau\)-eigenspace is nonzero. To justify the choice, let \(f\in\mathcal T\). Approximate \(Uf\) in \(\Hr\) by smooth compactly supported radial functions vanishing near zero. Such functions are dense since cutting a fixed smooth function off on \(B_\epsilon\) costs \(O(\epsilon^{N-2})\) in squared gradient norm as \(\epsilon\downarrow0\). Division by \(U\) and \eqref{pic} therefore give compactly supported profiles \(q_j\) with \(q_j\to f\) in the form norm. For each such profile \(q\), set
\[
 q_1(r)=\int_r^\infty(q'(s))_-\,ds,\qquad
 q_2(r)=\int_r^\infty(q'(s))_+\,ds .
\]
Both functions are bounded, nonincreasing and constant near zero, and \(q=q_1-q_2\). Put \(m_\nu(h)=F(\infty)^{-1}\int h\,d\nu\). Subtracting \(m_\nu(q_i)\) from \(q_i\) preserves monotonicity and gives a function in \(\mathcal T\). Since \(m_\nu\) is continuous in the form norm,
\[
 q_j-m_\nu(q_j)\longrightarrow f
 \qquad\text{in the form norm as }j\to\infty .
\]
Thus bounded nonincreasing elements of \(\mathcal T\) span a dense subspace. If each had zero projection onto the top eigenspace, the projection would vanish on \(\mathcal T\), which is impossible. This proves the required choice of \(g\).

Set \(f_j=\tau^{-j}(RP)^jg\) and \(\lambda=1/\tau\). The spectral theorem gives
\[
 f=\lim_{j\to\infty}\tau^{-j}(RP)^jg\ne0,\qquad
 \mathfrak a(f,h)=\lambda\int hPf\diffp\nu,\qquad 0<\lambda\le p.
\]
Indeed, let \(E\) be the orthogonal projection in the form norm onto the \(\tau\)-eigenspace. Compactness and nonnegativity imply
\(\theta=\|RP|_{(I-E)\mathcal T}\|_{\mathfrak a}<\tau\).
Hence
\[
 \|\tau^{-j}(RP)^jg-Eg\|_{\mathfrak a}
 \le(\theta/\tau)^j\|(I-E)g\|_{\mathfrak a}\longrightarrow0.
\]
Thus \(f=Eg\ne0\) and \(RPf=\tau f\). For a general form test \(h\), the defining identity \(\mathfrak a(RPf,h)=\int hPf\,d\nu\) gives the displayed eigenvalue equation. In particular the test need not have mean zero.

Since \(\|Pg\|_\infty\le\|g\|_\infty\) and \(\|Rg\|_\infty\le b^{-1}\|g\|_\infty\), each \(f_j\) is bounded. Lemmas~\ref{Pinv} and~\ref{Rinv} give by induction
\[
 f_j\in\mathcal T,\qquad
 \begin{cases}
 f_j\ \text{is nonincreasing},&\alpha\ge2,\\
 f_j\in\cC_\nu,&0<\alpha<2.
 \end{cases}
\]
A nonincreasing function has nonincreasing initial averages. Hence \(f_j\in\cC_\nu\) in either case. Form convergence implies \(L^2(d\nu)\) convergence, and \(\cC_\nu\) is closed. We therefore have \(f\in\cC_\nu\), \(f\ne0\) and \(\int f\,d\nu=0\). Applying \eqref{sign} gives
\begin{equation}\label{strictmass}
 \int f\diffp m<0.
\end{equation}

We apply \eqref{conehess} to each \(f_j\) before taking the limit, since we have no uniform \(L^\infty\) bound on the sequence. The form convergence and boundedness of \(P\) on \(L^2(d\nu)\) give
\[
 \mathfrak a(f_j,f_j)\to\mathfrak a(f,f),\qquad
 \int f_jPf_j\,d\nu\to\int fPf\,d\nu=\tau\mathfrak a(f,f).
\]
Since \(\tau\ge1/p\), we conclude that
\[
 0\le\mathfrak a(f,f)-p\int fPf\diffp\nu
 =(1-p\tau)\mathfrak a(f,f)\le0.
\]
Since \(f\ne0\), the preceding inequalities force \(\tau=1/p\). Hence for every radial test \(Ug\), polarization of \eqref{form} gives
\[
 \frac{\langle\Lop(Uf),Ug\rangle}{\Om}
 =\mathfrak a(f,g)-p\int gPf\,d\nu
 =\mathfrak a(f-pRPf,g)=0 .
\]
The distribution \(\Lop(Uf)\) is radial. Its action on any test equals its action on the spherical average of the test, so \(\Lop(Uf)=0\) in \(H^{-1}\).

The condition \(\int f\,d\nu=0\) is already encoded in the eigenvalue equation. Indeed, pairing the kernel equation with \(U\) only recovers
\[
 0=\langle\Lop U,Uf\rangle=-2(p-1)\Om\int f\,d\nu .
\]
To get a second condition we need a test whose image under \(\Lop\) is proportional to \(U\). We therefore vary the coefficient of the mass term. Put \(\beta=(2+\alpha)/(2p-2)\) and \(U_\rho(x)=\rho^\beta U(\rho x)\). Since
\[
 I_\alpha*U_\rho^p=\rho^{p\beta-\alpha}P_U(\rho\,\cdot),\qquad
 (2p-1)\beta-\alpha=\beta+2,
\]
we have \(-\Delta U_\rho+\rho^2U_\rho=(I_\alpha*U_\rho^p)U_\rho^{p-1}\).
Differentiate at \(\rho=1\) against compactly supported smooth tests. The explicit formula for the potential and the decay estimates in Section~\ref{sec:conv} justify this calculation. Since \(\beta U+x\cdot\nabla U\in H^1\), density gives
\[
 \Lop(\beta U+x\cdot\nabla U)=-2U\quad\text{in }H^{-1}.
\]
By symmetry of the form and \(\Lop(Uf)=0\),
\[
 -2\Om\int f\,dm
 =-2\int U(Uf)
 =\langle\Lop(\beta U+x\cdot\nabla U),Uf\rangle
 =\langle\Lop(Uf),\beta U+x\cdot\nabla U\rangle=0 .
\]
This contradicts the strict sign in \eqref{strictmass}.

Consequently \(\tau<1/p\). For \(f\in\mathcal T\), \eqref{form} and \eqref{pic} imply
\[
 \frac{\langle\Lop(Uf),Uf\rangle}{\Om}
 \ge (1-p\tau)\mathfrak a(f,f)
 \ge \frac{(2-p)(1-p\tau)}{\Om}\|Uf\|_{H^1}^2.
\]
Hence for every \(h\in\Hr\) with \(\int VUh=0\),
\begin{equation}\label{coerce}
 \langle\Lop h,h\rangle\ge c_U\|h\|_{H^1}^2,\qquad
 c_U=(2-p)(1-p\tau)>0.
\end{equation}
Since \(\Lop U=-2(p-1)VU\), we have
\[
 \langle\Lop U,U\rangle=-2(p-1)\|U\|_{H^1}^2<0.
\]
For \(h\in\ker\Lop\cap\Hr\), symmetry gives
\[
 0=\langle\Lop h,U\rangle
   =\langle\Lop U,h\rangle=-2(p-1)\int VUh .
\]
Since \(\int VUh=0\), \eqref{coerce} yields \(0\ge c_U\|h\|_{H^1}^2\), so \(h=0\). The reflection argument in Section~\ref{sec:conv} now gives
\[
 \ker\Lop=\operatorname{span}\{\partial_1U,\ldots,\partial_N U\}.
\]

Since \(\langle\Lop U,U\rangle<0\), we have \(\operatorname{ind}(\Lop)\ge1\). For the reverse inequality, suppose there are two linearly independent negative eigenfunctions \(h_1,h_2\). Both are radial by Section~\ref{sec:conv}. We can choose \(a_1,a_2\), not both zero, so that
\[
 h=a_1h_1+a_2h_2,\qquad \int VUh=0.
\]
Since \(h\ne0\) belongs to the negative spectral subspace, \(\langle\Lop h,h\rangle<0\). But \eqref{coerce} gives \(\langle\Lop h,h\rangle\ge c_U\|h\|_{H^1}^2>0\). This contradiction proves \(\operatorname{ind}(\Lop)=1\).

We record the radial inverse estimate that will be used for normalized differences. For \(h\in\Hr\) set
\[
 h=\gamma U+h^\perp,\qquad
 \gamma=\frac{(h,U)_{H^1}}{\|U\|_{H^1}^2},\qquad
 \mathfrak R_U h=h^\perp-\gamma U .
\]
Since \((U,h^\perp)_{H^1}=0\), the equation for \(U\) gives
\[
 \langle\Lop U,h^\perp\rangle
 =-2(p-1)\int VUh^\perp=-2(p-1)(U,h^\perp)_{H^1}=0.
\]
Thus the decomposition is also orthogonal for the linearized form. By \eqref{coerce},
\begin{equation}\label{pure:reflection}
 \langle\Lop h,\mathfrak R_U h\rangle
 \ge c_U\|h^\perp\|_{H^1}^2+2(p-1)\gamma^2\|U\|_{H^1}^2
 \ge\min\{c_U,2(p-1)\}\|h\|_{H^1}^2 .
\end{equation}
Since \(\mathfrak R_U\) is an isometric involution on \(\Hr\), the form \((h,g)\mapsto\langle\Lop h,\mathfrak R_Ug\rangle\) is bounded and coercive. Given \(\ell\in(\Hr)^*\), solve with right-hand side \(g\mapsto\ell(\mathfrak R_Ug)\). The range of \(\mathfrak R_U\) is the whole radial space. Thus \(\Lop h=\ell\) there and
\[
 \|h\|_{H^1}\le \frac{\|\ell\|_{(\Hr)^*}}{\min\{c_U,2(p-1)\}}.
\]
This estimate concerns the linear form at a fixed solution. The example in Section~\ref{sec:conv} explains why a further argument is necessary for differences of nearby solutions.

\renewcommand{\runmark}{Uniqueness up to translations}
\subsection{Uniqueness up to translations}\label{sec:unique-gap}
We now turn to uniqueness. The estimate \eqref{coerce} holds at every centered positive solution. To compare two such solutions, we first show that each is an isolated strict local minimum on the same constraint. Since the residual need not be Fr\'echet differentiable, we derive the required lower bound directly from the energy.

\subsubsection{The Nehari manifold and quadratic growth}
On \(\Hr\) put
\[
 D_+(v)=\mathcal B(v_+^p,v_+^p),\qquad
 J(v)=\tfrac12\|v\|^2-\tfrac1{2p}D_+(v),\qquad
 C(v)=\|v\|^2-D_+(v).
\]
Here \(\|\,\cdot\,\|\) denotes the \(H^1\) norm. Let \(\mathcal M=\{v\ne0:C(v)=0\}\).
With \(s=2Np/(N+\alpha)\) and \(q=s/p\), the map \(v\mapsto v_+^p\) is \(C^1\) from \(L^s\) to \(L^q\). Indeed, for \(1<p<2\),
\[
 \|(v+h)_+^p-v_+^p-pv_+^{p-1}h\|_q\le C\|h\|_s^p,\qquad
 \|(v+h)_+^{p-1}-v_+^{p-1}\|_{s/(p-1)}\le\|h\|_s^{p-1}.
\]
Thus the HLS inequality gives \(J,C\in C^1\), and on \(\mathcal M\) we have
\[
 C'(v)[v]=(2-2p)\|v\|^2,\qquad
 J(v)=\frac{p-1}{2p}\|v\|^2,\qquad
 \|v\|^2=D_+(v)\le C_1\|v\|^{2p}.
\]
In particular \(\|v\|\ge C_1^{-1/(2p-2)}\) on \(\mathcal M\). Continuity of \(C\) and this lower bound show that \(\mathcal M\) is closed. Since \(C'(v)[v]\ne0\), it is a \(C^1\) hypersurface. If \(J'(v)=\lambda C'(v)\) at \(v\in\mathcal M\), then
\[
 0=C(v)=J'(v)[v]=(2-2p)\lambda\|v\|^2,
\]
so \(\lambda=0\). Testing the free equation by \(v_-\) gives \(-\|v_-\|^2=0\). Rotation averaging extends the equation to all tests. Since \(v\ne0\), the strong maximum principle gives \(v>0\). Conversely, every centered positive solution satisfies \(C(v)=0\) by testing with \(v\) and is a critical point of \(J|_{\mathcal M}\).

Let \(v_j\in\mathcal M\) have bounded energy and \(\|(J|_{\mathcal M})'(v_j)\|\to0\) as \(j\to\infty\). The energy identity bounds \(\|v_j\|\). Since the tangent space is \(\ker C'(v_j)\), orthogonal projection onto its normal gives multipliers \(\lambda_j\) with
\[
 J'(v_j)-\lambda_jC'(v_j)=o(1)\quad\text{in }(\Hr)^*,\qquad
 (2p-2)\lambda_j\|v_j\|^2=o(1).
\]
The second relation follows by testing the first with \(v_j\). Thus \(\lambda_j\to0\), and \(J'(v_j)\to0\) since \(C'(v_j)\) is bounded. After extraction, radial compactness gives \(v_j\rightharpoonup v\) in \(\Hr\) and \(v_j\to v\) in \(L^s\). Consequently
\[
 (v_j)_+^p\to v_+^p\quad\text{in }L^q,\qquad
 (v_j)_+^{p-1}\to v_+^{p-1}\quad\text{in }L^{s/(p-1)} .
\]
By the HLS inequality the nonlinear terms converge in \(H^{-1}\). Hence \((-\Delta+1)v_j\) converges in the radial dual, so \(v_j\to v\) strongly in \(\Hr\). As \(\mathcal M\) is closed, this proves the Palais--Smale condition on \(\mathcal M\).

We next prove a quadratic lower bound for \(J\) near any critical point \(U\) of \(J|_{\mathcal M}\). The main issue is that the perturbation may be larger than \(U\) far from the origin.
Let \(U\) be a critical point and \(v_j=U+\epsilon_j h_j\in\mathcal M\), where \(\epsilon_j\downarrow0\) and \(\|h_j\|=1\). After passing to a subsequence, \(h_j\rightharpoonup h\) in \(\Hr\), \(h_j\to h\) in \(L^s\) and almost everywhere. Since \(C\) is \(C^1\) and \(\|h_j\|=1\),
\[
 0=\frac{C(v_j)-C(U)}{\epsilon_j}=C'(U)[h_j]+o(1)
 \longrightarrow C'(U)[h]=2(1-p)\int VUh .
\]
Since \(C'(U)[U]=-2(p-1)\|U\|^2\ne0\), the equation for \(U\) gives
\[
 T_U\mathcal M=\ker C'(U)
 =\{v\in\Hr:(U,v)_{H^1}=0\}
 =\Big\{v\in\Hr:\int VUv=0\Big\}.
\]
Hence \(h\in T_U\mathcal M\) and \eqref{coerce} applies to \(h\). Weak convergence only gives \(\|h\|\le1\). To estimate the energy carried by the remaining part of \(h_j\), we use the following inequality for every real \(z\).
\begin{equation}\label{power}
 0\le (1+z)_+^p-1-pz\le \tfrac{p^2}{4}z^2.
\end{equation}
The lower bound follows by convexity. For \(z\ge-1\), square the concavity bound \((1+z)^{p/2}\le1+pz/2\). For \(z<-1\) use \(0\le(1+pz/2)^2\). The upper bound is attained at \(z=-2/p\).
The sharp coefficient matters for perturbations which change sign far from the origin. Indeed, if the upper coefficient in the scalar inequality is \(C\), the energy of a weakly null part of a unit perturbation will be bounded below by \(1/2-C/p\). Thus we need \(C<p/2\). Here \(C=p^2/4\) satisfies this strict inequality throughout \(1<p<2\). A Taylor expansion at \(z=0\) alone would provide no uniform control at \(z=-2/p\).
Put
\[
 d_j=\frac{(v_j)_+^p-U^p}{\epsilon_j},\qquad
 a_j=\frac{(v_j)_+^p-U^p-pU^{p-1}\epsilon_j h_j}
               {U^{p-2}\epsilon_j^2h_j^2}
\]
with \(a_j=p(p-1)/2\) where \(h_j=0\). Then \(0\le a_j\le p^2/4\),
and \(a_j\to p(p-1)/2\) almost everywhere since \(\epsilon_jh_j/U\to0\) pointwise wherever \(h_j\to h\). Applying the \(L^q\) remainder estimate at the start of this subsection with \(v=U\) and increment \(\epsilon_j h_j\), followed by H\"older's inequality, gives
\[
 \|d_j-pU^{p-1}h\|_q
 \le C\epsilon_j^{p-1}\|h_j\|_s^p
      +p\|U\|_s^{p-1}\|h_j-h\|_s\to0 .
\]
The bilinearity of \(\mathcal B\) yields
\[
 D_+(v_j)-D_+(U)
 =2\epsilon_j\mathcal B(U^p,d_j)+\epsilon_j^2\mathcal B(d_j,d_j),\qquad
 \mathcal B(U^p,d_j)
 =p\int VUh_j+\epsilon_j\int Va_jh_j^2.
\]
Since \((U,h_j)_{H^1}=\int VUh_j\), the terms of order \(\epsilon_j\) cancel in the energy difference. Using \(\|h_j\|=1\), we obtain
\[
 \frac{J(v_j)-J(U)}{\epsilon_j^2}
 =\frac12-\frac1p\int V a_jh_j^2-\frac1{2p}\mathcal B(d_j,d_j).
\]
Write \(r_j=h_j-h\). Since \(V\) is bounded, dominated convergence gives \(Va_j h\to p(p-1)Vh/2\) in \(L^2\). Since \(r_j\rightharpoonup0\) in \(L^2\), \(\int Va_jhr_j\to0\). The estimate \(a_j\le p^2/4\) and \eqref{pic} therefore give
\[
 \int Va_j h_j^2
 \le\frac{p(p-1)}2\int Vh^2+\frac{p^2}{4}\int Vr_j^2+o(1),\qquad
 \int Vr_j^2\le\|r_j\|^2=1-\|h\|^2+o(1).
\]
Also \(\mathcal B(d_j,d_j)\to p^2\mathcal B(U^{p-1}h,U^{p-1}h)\) by the HLS inequality. Write \(1=\|h\|^2+(1-\|h\|^2)\). The terms involving \(h\) give
\[
 \frac12\|h\|^2-\frac{p-1}{2}\int Vh^2
 -\frac p2\mathcal B(U^{p-1}h,U^{p-1}h)
 =\frac12\langle\Lop h,h\rangle .
\]
The coefficient of \(1-\|h\|^2\) is bounded below by
\(\frac12-\frac1p\frac{p^2}{4}=\frac{2-p}{4}>0\). Hence
\[
 \liminf_{j\to\infty}\frac{J(v_j)-J(U)}{\epsilon_j^2}
 \ge \frac12\langle\Lop h,h\rangle
 +\frac{2-p}{4}\big(1-\|h\|^2\big)
 \ge\min\{c_U/2,(2-p)/4\}>0.
\]
For the last inequality we used \(\langle\Lop h,h\rangle\ge c_U\|h\|^2\) and \(0\le\|h\|^2\le1\). The lower bound is positive also when \(h=0\). Hence there is \(r_U>0\) such that for \(v\in\mathcal M\) with \(\|v-U\|<r_U\),
\[
 J(v)-J(U)\ge \min\{c_U/4,(2-p)/8\}\|v-U\|^2.
\]
Indeed, a sequence violating this inequality and converging to \(U\) would give, after normalization by \(\epsilon_j=\|v_j-U\|\), a quotient at most half the lower bound just obtained.

\subsubsection{Isolation and the deformation argument}
The quadratic lower bound shows that \(U\) is a strict local minimum. It still allows distinct critical values decreasing to \(J(U)\). To exclude such a sequence we prove an estimate for differences. We give it also for positive supersolutions, since the rescaled solutions of \eqref{eq:Q} have a nonnegative additional term.

In this argument let \(X=\Hr\), \(X^*\) be its dual and
\[
 P_v=I_\alpha*v^p,\qquad
 \mathcal F(v)=(-\Delta+1)v-P_v v^{p-1}\quad(v>0).
\]
A supersolution means that \(\mathcal F(v)\ge0\) on nonnegative tests. All inequalities below extend from smooth radial tests by density. The restriction to radial functions removes the translation kernel in \eqref{pure:reflection}.

\begin{lemma}[An estimate for differences near a positive solution]\label{pure:secant}
Let \(p_-<p<\min\{2,p_+\}\), and let \(U\) be a centered positive solution of \eqref{eq:pure}. Then there are \(\eta,C>0\) such that, if \(v_1,v_2\) are positive radial supersolutions and \(\|v_i-U\|_X<\eta\), then
\begin{equation}\label{pure:pairbound}
 \|v_1-v_2\|_X\le C\|\mathcal F(v_1)-\mathcal F(v_2)\|_{X^*}.
\end{equation}
\end{lemma}
\begin{proof}
Put \(v_-^{\,*}=\min\{v_1,v_2\}\), \(v_+^{\,*}=\max\{v_1,v_2\}\). At each point let \(P_{\rm lo}\) be \(P_{v_i}\) for the index realizing the minimum, with the first index used in case of equality. Define
\[
 a_{12}=P_{\rm lo}\frac{v_1^{p-1}-v_2^{p-1}}{v_1-v_2},\qquad
 d_{12}=p\int_0^1\big((1-t)v_1+tv_2\big)^{p-1}\,dt .
\]
At equality use the derivative of the power. Write
\[
 \mathfrak K_{12}h=(v_+^{\,*})^{p-1}\big(I_\alpha*(d_{12}h)\big),\qquad
 \mathfrak L_{12}h=(-\Delta+1)h-a_{12}h-\mathfrak K_{12}h .
\]
On \(\{v_1>v_2\}\) the nonlinear difference is
\[
 P_{v_2}(v_1^{p-1}-v_2^{p-1})+v_1^{p-1}(P_{v_1}-P_{v_2}).
\]
The analogous formula on \(\{v_2>v_1\}\) uses \(P_{v_1}\) in the first term. Thus
\begin{equation}\label{pure:pairidentity}
 \mathcal F(v_1)-\mathcal F(v_2)=\mathfrak L_{12}(v_1-v_2).
\end{equation}
We estimate the multiplication term and the integral term separately.

By concavity of \(t^{p-1}\) we have
\(0\le a_{12}\le(p-1)P_{\rm lo}(v_-^{\,*})^{p-2}\).
The minimum satisfies
\[
 (-\Delta+1)v_-^{\,*}\ge P_{\rm lo}(v_-^{\,*})^{p-1}.
\]
Indeed, take a smooth nondecreasing \(\chi\) equal to zero on \((-\infty,0]\) and one on \([1,\infty)\). Put \(\chi_\epsilon=\chi((v_1-v_2)/\epsilon)\). For a nonnegative compactly supported test \(\psi\), test the supersolution inequalities by \((1-\chi_\epsilon)\psi\) and \(\chi_\epsilon\psi\), respectively. The additional gradient term on the left is
\[
 -\epsilon^{-1}\int\chi'((v_1-v_2)/\epsilon)|\nabla(v_1-v_2)|^2\psi\le0 .
\]
Discard it and let \(\epsilon\downarrow0\). The gradients of the two functions agree almost everywhere on their equality set. Dominated convergence in the remaining terms gives the asserted inequality, including the convention on that set.

For smooth compactly supported \(h\) test this last inequality by \(h^2/(v_-^{\,*}+\epsilon)\). The gradient contribution is at most \(\int|\nabla h|^2\), and the zero order contribution is at most \(\int h^2\). Monotone convergence and density give
\begin{equation}\label{pure:pairpic}
 0\le\int a_{12}h^2\le(p-1)\|h\|_X^2,\qquad
 \langle(-\Delta+1-a_{12})h,h\rangle\ge(2-p)\|h\|_X^2 .
\end{equation}

We prove that the following lower bound holds in a neighborhood of \(U\), uniformly for the pairs under consideration,
\begin{equation}\label{pure:pairuniform}
 \|\mathfrak L_{12}h\|_{X^*}\ge c\|h\|_X\qquad(h\in X).
\end{equation}
Otherwise choose \(v_{i,j}\to U\) in \(X\), \(i=1,2\), and \(h_j\in X\) with
\(\|h_j\|_X=1\) and \(\mathfrak L_j h_j\to0\) in \(X^*\), where the subscript \(j\) indicates the pair. Pass to \(h_j\rightharpoonup h\) in \(X\) and \(h_j\to h\) in \(L^s\), where \(s=2Np/(N+\alpha)\) and \(q=s/p\). The power inequality for the exponent \(p-1\) gives
\[
 d_j\to pU^{p-1},\qquad (v_{+,j}^{\,*})^{p-1}\to U^{p-1}
 \quad \text{in }L^{s/(p-1)},\qquad
 d_jh_j\to pU^{p-1}h \quad \text{in }L^q .
\]
In the first convergence both endpoints of the segment tend to \(U\), uniformly with respect to its parameter. The HLS inequality now yields
\[
 \mathfrak K_jh_j\longrightarrow
 pU^{p-1}\big(I_\alpha*(U^{p-1}h)\big)=Kh
 \quad\text{in }X^* .
\]
For the multiplication term fix a compact annulus \(D\). The radial embedding on \(D\) gives uniform convergence \(v_{i,j}\to U\) there, so the power quotients converge uniformly to \((p-1)U^{p-2}\). Moreover,
\[
 |P_{{\rm lo},j}-P_U|\le |P_{v_{1,j}}-P_U|+|P_{v_{2,j}}-P_U|
 \longrightarrow0\quad\text{in }L^{q'},\qquad q'=\frac{2N}{N-\alpha}>2 .
\]
Thus \(a_j\to(p-1)V\) in \(L^2(D)\). Testing against a smooth function supported in \(D\) gives \(\Lop h=0\) away from the origin. This argument only takes the limit where \(U\) is bounded away from zero.

To remove the origin, let \(\chi_\epsilon\) vanish on \(B_\epsilon\), equal one outside \(B_{2\epsilon}\), and satisfy \(|\nabla\chi_\epsilon|\le C/\epsilon\). For every smooth radial compactly supported \(\psi\),
\[
 \|\psi-\chi_\epsilon\psi\|_X^2
 \le C_\psi(\epsilon^N+\epsilon^{N-2})\longrightarrow0
 \qquad(\epsilon\downarrow0).
\]
Since \(\Lop h\in X^*\), it vanishes on \(X\). Hence \(h=0\) by \eqref{pure:reflection}. In particular \(\mathfrak K_jh_j\to0\) in \(X^*\). The estimate \eqref{pure:pairpic} then gives
\[
 2-p\le\langle\mathfrak L_jh_j,h_j\rangle+
                 \langle\mathfrak K_jh_j,h_j\rangle=o(1)
 \qquad(j\to\infty),
\]
a contradiction. This proves \eqref{pure:pairuniform}. Applying it to \(h=v_1-v_2\) in \eqref{pure:pairidentity} proves \eqref{pure:pairbound}.
\end{proof}

Let \(v\) be a critical point of \(J|_{\mathcal M}\) with \(\|v-U\|_X<\eta\). Both \(v\) and \(U\) are positive radial solutions, so Lemma~\ref{pure:secant} gives
\[
 \|v-U\|_X\le C\|\mathcal F(v)-\mathcal F(U)\|_{X^*}=0 .
\]
Thus every critical point is isolated.

We now exclude two distinct centered positive solutions by a deformation on the unit sphere.
The argument follows the minimax principle in \cite{Gho} and will also apply to the Neumann problem in Section~\ref{sec:singular}. Define
\[
 \mathcal O=\{v\in\Hr:\|v\|=1,\ D_+(v)>0\},\qquad
 \Pi(v)=D_+(v)^{-1/(2p-2)}v.
\]
For \(t>0\) and \(v\in\mathcal O\),
\[
 tv\in\mathcal M
 \quad\Longleftrightarrow\quad t^2=t^{2p}D_+(v)
 \quad\Longleftrightarrow\quad t=D_+(v)^{-1/(2p-2)} .
\]
Thus \(\Pi\) is a \(C^1\) diffeomorphism from \(\mathcal O\) onto \(\mathcal M\), with inverse \(u\mapsto u/\|u\|\). For \(\Phi=J\circ\Pi\),
\[
 \Phi(v)=\frac{p-1}{2p}D_+(v)^{-1/(p-1)},\qquad
 \Phi(v)\le M\ \Longrightarrow\
 D_+(v)\ge\left(\frac{p-1}{2pM}\right)^{p-1}.
\]
Thus each finite sublevel of \(\Phi\) is closed in the sphere. Moreover, for \(u\in\mathcal M\),
\[
 D(\Pi^{-1})(u)[h]=\frac{h}{\|u\|}
 -\frac{(u,h)_{H^1}}{\|u\|^3}u,\qquad
 \|D(\Pi^{-1})(u)\|\le\frac1{\|u\|}\le C .
\]
If \(v_j\) is a Palais--Smale sequence for \(\Phi\), put \(u_j=\Pi(v_j)\). Since \(J|_{\mathcal M}=\Phi\circ\Pi^{-1}\),
\[
 J(u_j)=\Phi(v_j),\qquad
 \|(J|_{\mathcal M})'(u_j)\|\le C\|d\Phi(v_j)\|_{\rm tan}\to0 .
\]
The compactness already proved gives a convergent subsequence of \(u_j\), hence also of \(v_j=\Pi^{-1}(u_j)\).

Suppose that \(\Phi\) has distinct critical points \(v_0,v_1\), corresponding to the positive solutions \(\Pi(v_0),\Pi(v_1)\). The normalized segment
\[
 \gamma_0(t)=\frac{(1-t)v_0+tv_1}{\|(1-t)v_0+tv_1\|}\qquad(0\le t\le1)
\]
lies in \(\mathcal O\) by positivity. Thus the following minimax value is finite.
\[
 c=\inf_{\gamma}\max_{0\le t\le1}\Phi(\gamma(t)),
 \qquad \gamma\in C([0,1],\mathcal O),\quad\gamma(i)=v_i\ (i=0,1).
\]
At every critical point \(v_*\) of \(\Phi\), the local quadratic bound for \(J\) and local Lipschitz continuity of \(\Pi^{-1}\) give constants \(a_*,r_*>0\) such that
\[
 \Phi(v)\ge\Phi(v_*)+a_*\|v-v_*\|^2
 \qquad(\|v-v_*\|\le r_*,\ v\in\mathcal O).
\]
Choose these radii at \(v_0,v_1\) small enough that the closed balls are disjoint and contained in \(\mathcal O\) relative to the sphere. Every admissible path crosses both boundaries. Hence
\[
 c\ge\max_{i=0,1}\big(\Phi(v_i)+a_i r_i^2\big)>\max_{i=0,1}\Phi(v_i).
\]

Every sequence in the critical set at level \(c\) is a Palais--Smale sequence, so this set is compact. All its points are isolated by the difference argument and the diffeomorphism \(\Pi\). Hence the set is finite, since an infinite compact set would have an accumulation point. Choose disjoint open balls in the sphere about these points with closures in \(\mathcal O\) and missing both endpoints. By quadratic growth, \(\Phi\ge c+\eta\) on their boundaries for some \(\eta>0\). Write \(B\) for their union and \(B',B''\) for the concentric unions of half and quarter radii. If this critical set is empty we take all three unions to be empty and fix any \(\eta>0\). The Palais--Smale condition gives \(\delta,\sigma>0\) such that
\[
 |\Phi-c|\le2\delta,\qquad v\notin B''
 \quad\Longrightarrow\quad \|d\Phi(v)\|_{\rm tan}\ge2\sigma.
\]
Indeed, failure of this estimate would give a sequence outside \(B''\) with \(\Phi(v_j)\to c\) and \(\|d\Phi(v_j)\|_{\rm tan}\to0\). A subsequence would converge to a critical point at level \(c\) outside \(B''\), a contradiction. Decreasing \(\delta\) if necessary, we have \(\Phi(v_i)<c-2\delta\) for \(i=0,1\).

Put
\[
 \Omega=\{v\in\mathcal O:|\Phi(v)-c|<2\delta\}\setminus\overline{B''},\qquad
 A_1=\{v\in\mathcal O:|\Phi(v)-c|\le\delta\}\setminus B',
 \qquad A_0=\mathcal O\setminus\Omega .
\]
All closures are taken in the unit sphere. Since the family of balls is finite,
\(\overline{B''}\subset B'\). Hence \(\Omega\) is relatively open in
\(\mathcal O\), and \(A_0,A_1\) are disjoint relatively closed sets.
For \(v\in\Omega\) choose a unit tangent vector \(\xi_v\) with
\(d\Phi(v)[\xi_v]\le-2\sigma\). Put
\[
 X_v(z)=\xi_v-(\xi_v,z)_{H^1}z .
\]
Then \(\|X_v(z)\|\le1\), and \(d\Phi(z)[X_v(z)]\le-\sigma\) in a
neighborhood of \(v\) in \(\Omega\). A locally Lipschitz partition of unity
subordinate to these neighborhoods gives a locally Lipschitz tangent field
on \(\Omega\) with the same bounds. We multiply this field by a cut-off
equal to one on \(A_1\) and supported in \(\Omega\). Composing
\[
 z\longmapsto\frac{\operatorname{dist}(z,A_0)}
 {\operatorname{dist}(z,A_0)+\operatorname{dist}(z,A_1)}
\]
with a Lipschitz function on \([0,1]\) taking values in \([0,1]\), equal to zero on \([0,1/3]\) and to one on \([2/3,1]\), gives the required cut-off. If \(A_1\) is empty we take the field to be zero. If \(A_0\) is empty and \(A_1\) is nonempty we use the constant cut-off one. Extending by zero gives a locally Lipschitz tangent field \(X\) on \(\mathcal O\) satisfying
\[
 \|X\|\le1,\qquad d\Phi[X]\le0,\qquad
 d\Phi[X]\le-\sigma\quad\text{on }\{|\Phi-c|\le\delta\}\setminus B'.
\]

Let \(z(t)\) solve \(\dot z=X(z)\). Since \(X\) is tangent, \(\|z(t)\|=1\), and \(\Phi(z(t))\) is nonincreasing. If the maximal existence time were finite, the speed bound would give a limit on the sphere. The closed sublevel bound would put that limit in \(\mathcal O\), so local existence would extend the solution. Thus the flow exists for all \(t\ge0\), and it fixes the two endpoints since \(X(v_i)=0\).

Choose \(0<\varepsilon<\min\{\eta,\delta\}\) so that
\(2\varepsilon/\sigma<\operatorname{dist}(B',\mathcal O\setminus B)\).
When the critical set is empty, omit the distance restriction. Take an admissible path \(\gamma\) with \(\max\Phi(\gamma)\le c+\varepsilon\). It cannot enter \(B\), since it starts outside \(B\) and \(\Phi\ge c+\eta>c+\varepsilon\) on \(\partial B\). Put \(T=2\varepsilon/\sigma\). By the speed bound, the flow of every point of \(\gamma\) stays outside \(B'\) up to time \(T\). Until the energy falls to \(c-\varepsilon\), it lies in \([c-\varepsilon,c+\varepsilon]\), so its derivative is at most \(-\sigma\). Once below \(c-\varepsilon\), it cannot increase. Consequently the deformed path \(\gamma_T\) satisfies
\[
 \max_{0\le t\le1}\Phi(\gamma_T(t))
 \le\max\{c-\varepsilon,c+\varepsilon-\sigma T\}
 =c-\varepsilon.
\]
Continuity of the flow and the fixed endpoints make \(\gamma_T\) admissible. This contradicts the definition of \(c\).

It follows that there is at most one centered positive solution when \(p<2\). Existence follows from \cite{MVS}, and the symmetry theorem gives every other positive solution by translation. The kernel and the Morse index were determined above for an arbitrary centered solution. Since translation conjugates the corresponding linearizations, these conclusions hold for every translate as well.

\subsubsection{Completion of the proof for \texorpdfstring{\(p\ge2\)}{p >= 2}}
For \(2\le p<p_+\) we use the uniqueness and nondegeneracy results of Fan, Li and Zhang \cite[Theorems~1.2 and~1.3]{FLZ}. We give the index argument in this range as well. For \(v\ne0\) let \(v^*\) be the Schwarz rearrangement of \(|v|\). The P\'olya--Szeg\H{o} and Riesz rearrangement inequalities give
\[
 \|v^*\|_{H^1}\le\|v\|_{H^1},\qquad \D(v^*)\ge\D(v).
\]
Thus a maximizing sequence for \(\D\) on the unit sphere of \(H^1\) can be chosen radial and nonnegative. Since \(2<2Np/(N+\alpha)<2^*\), radial compactness, the HLS inequality and homogeneity give a maximizer of norm one, as in the proof of Proposition~\ref{maxcone}. Consider
\[
 J_{\rm abs}(v)=\tfrac12\|v\|_{H^1}^2-\tfrac1{2p}\D(v)
 \quad\text{on } H^1.
\]
For \(v\ne0\) the unique maximum on its positive ray occurs on the Nehari manifold and has value
\[
 \max_{t>0}J_{\rm abs}(tv)
 =\frac{p-1}{2p}\left(\frac{\|v\|_{H^1}^{2p}}{\D(v)}\right)^{1/(p-1)}.
\]
Consequently the maximizer just obtained, rescaled to this manifold, minimizes \(J_{\rm abs}\) there. The multiplier vanishes by testing with the minimizer, and the strong maximum principle gives a positive solution. By uniqueness, every positive solution \(U\) is a translate of this minimizer.

Since \(p\ge2\), the map \(v\mapsto |v|^p\) from \(L^{2Np/(N+\alpha)}\) to \(L^{2N/(N+\alpha)}\) is \(C^2\). Thus the HLS inequality gives \(J_{\rm abs}''(U)=\mathcal L_U\). If \((U,h)_{H^1}=0\), put
\[
 v(t)=a(t)(U+th),\qquad
 a(t)=\left(\frac{\|U+th\|_{H^1}^2}{\D(U+th)}\right)^{1/(2p-2)} .
\]
Then \(v(t)\) lies on the Nehari manifold. Since \(\D'(U)[h]=2p(U,h)_{H^1}=0\), we have \(a(0)=1\) and \(a'(0)=0\). Hence
\[
 \langle\mathcal L_U h,h\rangle
 =\left.\frac{d^2}{dt^2}J_{\rm abs}(v(t))\right|_{t=0}\ge0 .
\]
This hyperplane has codimension one, while \(\langle\mathcal L_U U,U\rangle=-2(p-1)\|U\|_{H^1}^2<0\). Thus the Morse index is one in this range too. This completes the proof of Theorem~\ref{thm:pure}. \hfill\(\square\)

\renewcommand{\runmark}{Quantitative stability}
\subsection{Quantitative stability for the sharp Choquard inequality}\label{sec:stability}

For \(2\le p<p_+\), Taylor expansion and the spectral gap implied by Theorem~\ref{thm:pure} give a local quadratic bound. Following Bianchi and Egnell \cite{BE}, we use compactness modulo translations to pass to a global estimate. For \(p<2\), the expansion is not uniform for perturbations supported far from the origin. We first prove a quadratic bound for nonnegative functions by estimating the remainder directly. We then use the algebraic decay of \(U_0\) to control the change in distance when passing from \(|v|\) to \(v\). Write \(\|v\|=\|v\|_{H^1}\) and set
\[
 S_{\alpha,p}=\inf_{v\in H^1\setminus\{0\}}
 \frac{\|v\|^2}{\D(v)^{1/p}}.
\]
Let \(U=U_0\) be the centered solution of \eqref{eq:pure}. Set
\[
 U_y=U(\cdot-y),
 \qquad
 \mathcal M_{\alpha,p}=\{tU_y:t\in\R,\ y\in\R^N\}.
\]

\begin{theorem}[Sharp stability exponents]\label{thm:stability}
Let \(N\ge3\), \(0<\alpha<N\) and \(p_-<p<p_+\). Then
\(S_{\alpha,p}=\|U_0\|_{H^1}^{2(p-1)/p}\), and equality in the sharp Choquard inequality holds precisely on \(\mathcal M_{\alpha,p}\).
There exists \(c=c(N,\alpha,p)>0\) such that for every real \(v\in H^1\setminus\{0\}\),
\begin{equation}\label{stab:signed}
 \focusmath{
 \|v\|^2-S_{\alpha,p}\D(v)^{1/p}
 \ge c\,\|v\|^{2-\gamma_p}
 \operatorname{dist}_{H^1}(v,\mathcal M_{\alpha,p})^{\gamma_p},}
\end{equation}
where \(\gamma_p=2+\frac{2(2-p)_+}{Np-2\alpha}\). Moreover, for every real \(v\in H^1\),
\begin{equation}\label{stab:mod}
 \|v\|^2-S_{\alpha,p}\D(v)^{1/p}\ge c\,\operatorname{dist}_{H^1}(|v|,\mathcal M_{\alpha,p})^2.
\end{equation}
Both exponents are optimal, even among radial functions.
\end{theorem}

To see why the exponents in \eqref{stab:signed} and \eqref{stab:mod} differ for \(p<2\), consider a radial function equal to \(U_0\) on \(B_R\) and to \(-U_0\) outside \(B_{R+1}\), with a smooth transition in between. Its modulus differs from \(U_0\) only on the annulus, whereas its distance to the extremals reflects the mass of the entire tail. The decay in \eqref{tail} determines the optimal exponent in \eqref{stab:signed}.

\begin{proof}
Let \(H=H^1\) and \(a_0=\|U\|^2=\D(U)\). For \(v\in H\), write
\[
 \delta(v)=\|v\|^2-S_{\alpha,p}\D(v)^{1/p},\qquad
 d(v)=\operatorname{dist}_{H^1}(v,\mathcal M_{\alpha,p}).
\]
\proofstep{Extremals and compactness.}
Put \(q=2N/(N+\alpha)\) and \(s=pq\). Since \(2<s<2^*\), the Sobolev and Hardy--Littlewood--Sobolev inequalities yield \(0<K:=\sup_{\norm v=1}\D(v)<\infty\).
Let \(\norm{v_n}=1\) and \(\D(v_n)\to K\). If \(\sup_{y\in\R^N}\int_{B_1(y)}v_n^2\to0\), then \(v_n\to0\) in \(L^s\).
Indeed, summing the local Sobolev inequality over a covering by unit balls of bounded overlap gives
\[
 \int |v_n|^{2+4/N}\lesssim
 \left(\sup_{y\in\R^N}\int_{B_1(y)}v_n^2\right)^{2/N}\norm{v_n}^2.
\]
Interpolation gives the assertion, contradicting the HLS inequality and
\(\D(v_n)\to K>0\).
Thus, after translation and extraction,
\(v_n\rightharpoonup v\ne0\) in \(H\) and \(v_n\to v\) almost everywhere.
Writing \(r_n=v_n-v\), we have
\[
 |v_n|^p-|r_n|^p\longrightarrow |v|^p\quad\text{in }L^q,
 \qquad |r_n|^p\rightharpoonup0\quad\text{in }L^q.
\]
Indeed, the first convergence holds locally by compactness. On the
complement of a ball \(B_R\) the norm of the difference from \(|v|^p\)
is at most \(C(\norm v_{L^s(B_R^c)}^p+
\norm{r_n}_s^{p-1}\norm v_{L^s(B_R^c)})\). The second convergence
follows from boundedness and almost everywhere convergence. Hence,
as in the nonlocal splitting argument of \cite[Lemma~2.4]{MVS},
\[
 \D(v_n)=\D(v)+\D(r_n)+o(1),\qquad
 \norm{r_n}^2=1-\norm v^2+o(1).
\]
Put \(t=\norm v^2\in(0,1]\). Then
\[
 K\le K[t^p+(1-t)^p]\le K.
\]
Since \(p>1\), we have \(t=1\). Thus \(v_n\to v\) in \(H\).
Since \(\norm{|v|}=\norm v\), \(z=|v|\) is also a maximizer. Its Euler equation is
\[
 -\Delta z+z=K^{-1}(I_\alpha*z^p)z^{p-1}.
\]
Hence \(z>0\) by the strong maximum principle, and
\(K^{-1/(2p-2)}z\) solves \eqref{eq:pure}.
Theorem~\ref{thm:pure} gives \(K^{-1/(2p-2)}z=U_y\) for some \(y\).
Moreover, \(v/z\in H^1_{\mathrm{loc}}\) takes values in \(\{-1,1\}\)
and has zero weak gradient. It is therefore constant. Thus
\[
 1=K^{1/(p-1)}a_0,\qquad S_{\alpha,p}=K^{-1/p}=a_0^{(p-1)/p},
\]
and the equality set is precisely \(\mathcal M_{\alpha,p}\).

Since \(\delta(tv)=t^2\delta(v)\) and \(d(tv)=|t|d(v)\), it suffices to work on \(\norm v^2=a_0\). There,
\begin{equation}\label{stab:compare}
 \frac{a_0-\D(v)}p\le \delta(v)=a_0\big[1-(\D(v)/a_0)^{1/p}\big]\le a_0-\D(v).
\end{equation}
For \(\mathcal O_U=\{\pm U_y:y\in\R^N\}\) one has
\[
 d(v)^2\le\operatorname{dist}_H(v,\mathcal O_U)^2\le2d(v)^2.
\]
Indeed, with \(b=\sup_y|(v,U_y)_H|/a_0\), the two squared distances
are \(a_0(1-b^2)\) and \(2a_0(1-b)\), respectively.
For \(v\ge0\) the positive sign suffices since \((v,U_y)_H\ge0\)
by the equation for \(U_y\).

\proofstep{Local stability.}
Put \(P=I_\alpha*U^p\), \(V=PU^{p-2}\) and
\(E=\{U,\partial_1U,\ldots,\partial_NU\}^{\perp_H}\).
We first record that
\begin{equation}\label{stab:gap}
 \langle \mathcal L_U h,h\rangle
 =\norm h^2-(p-1)\int Vh^2-p\B(U^{p-1}h,U^{p-1}h)
 \ge c_0\norm h^2\qquad(h\in E).
\end{equation}
Indeed, \(\langle \mathcal L_U U,h\rangle=-2(p-1)(U,h)_H\).
Thus the Morse index gives nonnegativity on \(U^{\perp_H}\), and every
null vector there is in the full kernel by polarization.
Multiplication by \(U^{p-1}\) is compact from \(H\) to \(L^q\)
by local compactness and the \(L^s\) tail of \(U\).
For \(p<2\), \(V\) is bounded and tends to one by \eqref{tail},
also obtained for ground states in \cite[Proposition~6.6]{MVS}.
Thus the form is a compact perturbation of
\(\int(|\nabla h|^2+(2-p)h^2)\).
For \(p\ge2\), the term \(\int Vh^2\) is compact as a form.
In fact, for \(h_n\rightharpoonup0\) in \(H\),
\(U^{p-2}h_n^2\) is bounded in \(L^q\) and converges locally to zero
in \(L^q\), while \(P\in L^{q/(q-1)}\).
If \eqref{stab:gap} failed, there would be \(h_n\in E\) with
\(\norm{h_n}=1\), \(h_n\rightharpoonup h\in E\) and
\(\langle\mathcal L_Uh_n,h_n\rangle\to0\). The compactness just proved gives
\[
 0\ge \langle\mathcal L_Uh,h\rangle+
 b_p(1-\norm h^2),\qquad
 b_p=\begin{cases}2-p,&p<2,\\1,&p\ge2.\end{cases}
\]
Hence \(\norm h=1\) and \(h\in E\cap\ker\mathcal L_U=\{0\}\) by
Theorem~\ref{thm:pure}. This contradiction proves \eqref{stab:gap}.

Consider a normalized sequence approaching \(\mathcal O_U\), with
\(v_n\ge0\) if \(p<2\). By adjusting the sign and translation we may write
\[
 v_n=U+\varepsilon_n h_n,\qquad
 \varepsilon_n=\operatorname{dist}_H(v_n,\mathcal O_U)>0,\qquad
 \varepsilon_n\to0,\qquad \norm{h_n}=1.
\]
The nearest translate exists since the correlation is continuous and
vanishes at infinity. Differentiating with respect to the center and using
\(\norm{v_n}^2=a_0\), respectively, gives
\[
 (h_n,\partial_j U)_H=0\quad(1\le j\le N),\qquad
 2(U,h_n)_H=-\varepsilon_n.
\]
After extraction \(h_n\rightharpoonup h\in E\) and \(h_n\to h\)
almost everywhere. For \(p\ge2\), \(\D\) is twice continuously
differentiable on \(H\) by the power map \(L^s\to L^q\) and the HLS
inequality. Taylor expansion of
\(J_{\rm abs}(v)=\norm v^2/2-\D(v)/(2p)\) gives
\[
 \frac{a_0-\D(v_n)}{2p\varepsilon_n^2}
 =\tfrac12\langle \mathcal L_U h_n,h_n\rangle+o(1)\ge c_0/2+o(1)
\]
since \(h_n+\varepsilon_n U/(2a_0)\in E\) and \eqref{stab:gap} applies.

For \(p<2\) and \(z\ge-1\), concavity of \(t^{p-1}\) gives
\[
 0\le (1+z)^p-1-pz\le(p-1)z^2 .
\]
Indeed, multiply \((1+z)^{p-1}\le1+(p-1)z\) by \(1+z\).
Set \(g_n=(v_n^p-U^p)/\varepsilon_n\) and write
\[
 g_n=pU^{p-1}h_n+\varepsilon_n a_nU^{p-2}h_n^2,\qquad
 0\le a_n\le p-1,\qquad a_n\to p(p-1)/2\quad\text{a.e.}
\]
At zero increments we use the limiting value. We retain this weighted expansion for the term paired with \(I_\alpha*U^p\). To prove strong convergence in \(L^q\), we use the unweighted remainder estimate at the beginning of Section~\ref{sec:unique-gap}. Indeed, for \(a,a+t\ge0\), the H\"older continuity of \(s\mapsto s^{p-1}\) on \([0,\infty)\) gives
\[
 |(a+t)^p-a^p-pa^{p-1}t|
 \le p|t|\int_0^1|\tau t|^{p-1}\,d\tau=|t|^p.
\]
Since \(v_n=U+\varepsilon_n h_n\ge0\), \(pq=s\) and \(\norm{h_n}=1\), we obtain
\[
 \|g_n-pU^{p-1}h_n\|_q
 \le\varepsilon_n^{p-1}\|h_n\|_s^p
 \longrightarrow0\qquad(n\to\infty).
\]
As in the proof of \eqref{stab:gap}, multiplication by \(U^{p-1}\) is compact from \(H\) to \(L^q\). Hence \(U^{p-1}h_n\to U^{p-1}h\) in \(L^q\). Thus \(g_n\to pU^{p-1}h\) in \(L^q\). Bilinearity now yields
\[
 \frac{a_0-\D(v_n)}{2p\varepsilon_n^2}
 =\frac12-\frac1p\int Va_n h_n^2-\frac1{2p}\B(g_n,g_n).
\]
Testing the equation for \(U\) with \(\psi^2/U\) and using density
gives \(\int V\psi^2\le\norm\psi^2\).
Since \(Va_nh\to p(p-1)Vh/2\) in \(L^2\), splitting off \(h_n-h\) gives
\[
 \limsup_{n\to\infty}\int Va_n h_n^2
 \le\frac{p(p-1)}2\int Vh^2+(p-1)(1-\norm h^2).
\]
Hence
\[
 \liminf_{n\to\infty}\frac{a_0-\D(v_n)}{2p\varepsilon_n^2}
 \ge\frac12\langle \mathcal L_U h,h\rangle+
 \frac{2-p}{2p}(1-\norm h^2)>0.
\]
Suppose that \(\delta(v)\ge c\,d(v)^2\) fails on the sphere
\(\norm v^2=a_0\), where for \(p<2\) we restrict to \(v\ge0\).
Then there are \(v_n\) on this sphere with \(d(v_n)>0\) and
\[
 0\le\delta(v_n)<n^{-1}d(v_n)^2\le a_0/n.
\]
By \eqref{stab:compare}, \(\D(v_n)\to a_0\). The compactness
proved above, applied to \(v_n/\sqrt{a_0}\), yields
\(\varepsilon_n=\operatorname{dist}_H(v_n,\mathcal O_U)\to0\).
However,
\[
 0\le\frac{a_0-\D(v_n)}{\varepsilon_n^2}
 \le\frac{p\delta(v_n)}{d(v_n)^2}\longrightarrow0,
\]
contrary to the local lower bounds. This proves \eqref{stab:signed} for
\(p\ge2\). Applying the estimate to \(|v|\) gives \eqref{stab:mod}
for all \(p\), since \(\delta(v)=\delta(|v|)\).

\proofstep{Recovering a single sign when \(p<2\).}
Let \(k=(N-\alpha)/(2-p)>N\) and \(\beta=2k-N>0\).
By \eqref{tail} and positivity,
\[
 w(x):=U(x)^2\sim (1+|x|)^{-2k},\qquad
 \int_{|x|>R}w\sim R^{-\beta}\quad(R\ge2).
\]
Translate a normalized \(v\) so that
\(\eta=\norm{|v|-U}^2=\operatorname{dist}_H(|v|,\mathcal O_U)^2\).
By \eqref{stab:mod}, \(\eta\le C\delta(v)\). We prove that
\begin{equation}\label{stab:recover}
 d(v)^2\le C(R\eta+R^{-\beta})\qquad(R\ge2).
\end{equation}
Put \(f=v/U\) and \(g=\max\{-1,\min\{1,2f\}\}\).
The ground state identity gives
\[
 \int w|\nabla f|^2=\norm v^2-\int Vv^2
 =\eta-\int V(|v|-U)^2\le\eta .
\]
Indeed, for compactly supported smooth functions the first equality
follows by integration by parts. Take \(v_j\in C_c^\infty(\R^N)\) with \(v_j\to v\) in \(H\). Applying this identity to \(v_i-v_j\) gives
\[
 \int U^2\left|\nabla\left(\frac{v_i-v_j}{U}\right)\right|^2
 =\norm{v_i-v_j}^2-\int V(v_i-v_j)^2\le\norm{v_i-v_j}^2 .
\]
Hence \(U\nabla(v_j/U)\) is Cauchy in \(L^2\). Since \(U\) is smooth and positive, \(v_j/U\to v/U\) in \(H^1_{\rm loc}\). Thus the strong \(L^2\) limit is \(U\nabla(v/U)\). As \(V\) is bounded, we may now pass to the limit in the identity for \(v_j\).
The second equality follows by expanding the square and using the
equation for \(U\). On \(F=\{|f|\le1/2\}\) we have
\(w\le4(|v|-U)^2\). Therefore
\begin{equation}\label{stab:transition}
 \int w(1-|g|)\le4\eta,\qquad
 \int w|\nabla g|\le2\left(\int_F w\right)^{1/2}
 \left(\int w|\nabla f|^2\right)^{1/2}\le4\eta .
\end{equation}
Let \(m\) be the mean of \(g\) on \(B_2\) and choose
\(\sigma\in\{-1,1\}\) so that \(\sigma m=|m|\).
Since \(w\) is bounded below on \(B_2\), the \(L^1\) Poincar\'e
inequality and \eqref{stab:transition} give
\[
 \int_{B_2}|g-\sigma|
 \le 2\int_{B_2}|g-m|+\int_{B_2}(1-|g|)\le C\eta .
\]
We claim that
\begin{equation}\label{stab:weighted}
 \int \frac{w(x)}{1+|x|}|g(x)-\sigma|\dd\le C\eta .
\end{equation}
In fact, on almost every ray \(g(r\theta)\) has a locally absolutely continuous representative for \(r>0\). By Fubini's theorem these representatives agree with \(g\) for almost every \(\theta\) at almost every radius. Since \(\int_{B_2}|g-\sigma|\le C\eta\), polar integration allows us to choose such a radius \(r_0\in[1,2]\) with
\(\int_{\mathbb S^{N-1}}|g(r_0\theta)-\sigma|\,d\theta\le C\eta\).
Hence for almost every \(\theta\) and every \(r>r_0\),
\[
 |g(r\theta)-\sigma|\le |g(r_0\theta)-\sigma|
       +\int_{r_0}^r|\partial_tg(t\theta)|\,dt .
\]
Multiply by \(r^{N-1}w(r)/(1+r)\) and integrate.
For \(t\ge1\) one has
\[
 \int_t^\infty\frac{r^{N-1}w(r)}{1+r}\,dr
 \le C t^{-\beta-1}\le C t^{N-1}w(t).
\]
Thus Fubini's theorem and \eqref{stab:transition} give \eqref{stab:weighted}.
The claim is proved.

On \(E_\sigma=\{\sigma v<0\}\), \(|g-\sigma|\ge1\). Hence
\[
 \int_{E_\sigma}w\le (1+R)\int_{B_R}\frac{w}{1+|x|}|g-\sigma|
 +\int_{|x|>R}w\le C(R\eta+R^{-\beta}).
\]
Since \((U,\psi)_H=\int VU\psi\), \(V\) is bounded and
\(2U|v|\le (|v|-U)^2+3U^2\), we obtain
\[
 \norm{v-\sigma U}^2
 =\eta+4\int_{E_\sigma}VU|v|
 \le C\left(\eta+\int_{E_\sigma}w\right)
 \le C(R\eta+R^{-\beta}).
\]
This proves \eqref{stab:recover}. If \(\eta=0\), let \(R\to\infty\).
For small \(\eta>0\) take \(R=\eta^{-1/(\beta+1)}\) to get
\(d(v)^2\le C\eta^{\beta/(\beta+1)}\).
For larger \(\eta\) use \(d(v)^2\le a_0\). Thus
\[
 d(v)^{2+2/\beta}\le C\eta\le C\delta(v).
\]
Since \(\beta=(Np-2\alpha)/(2-p)\), homogeneity proves
\eqref{stab:signed}.

\proofstep{Optimality.}
Suppose first that \(p<2\). Take a smooth \(\chi:\R\to[-1,1]\) equal
to \(1\) on \((-\infty,0]\) and to \(-1\) on \([1,\infty)\).
Put \(v_R(x)=U(x)\chi(|x|-R)\) and \(C_R=\{R<|x|<R+1\}\).
Write \(\chi_R(x)=\chi(|x|-R)\). The ground state identity gives
\[
 \norm{v_R}^2-a_0=\int_{C_R}w\big(|\nabla\chi_R|^2+V(\chi_R^2-1)\big).
\]
Since \(0\le U^p-|v_R|^p\le U^p\mathbf 1_{C_R}\) and
\(PU^p=Vw\), bilinearity and positivity of the Riesz kernel yield
\[
 \big|\norm{v_R}^2-a_0\big|
 \le C\int_{C_R}w\le C R^{-\beta-1},\qquad
 0\le a_0-\D(v_R)\le 2\int_{C_R}PU^p
 \le C R^{-\beta-1}.
\]
Since \(t^{1/p}\) is Lipschitz near \(a_0>0\) and \(\delta(U)=0\),
we obtain \(\delta(v_R)\le CR^{-\beta-1}\) as \(R\to\infty\).
Every element of \(\mathcal M_{\alpha,p}\) has a fixed sign. Thus
\[
 d(v_R)^2\ge\min\left\{\int_{B_R}w,\int_{|x|>R+1}w\right\}
 \ge cR^{-\beta}.
\]
As \(\norm{v_R}^2\to a_0>0\), an exponent \(\gamma<2+2/\beta\)
would require \(R^{-\beta\gamma/2}\le CR^{-\beta-1}\), a contradiction.

Finally choose a nonzero radial \(h\in C_c^\infty(\R^N)\) with
\((U,h)_H=0\). Then \(h\in E\) and \(U+th>0\) for small \(|t|\).
The perturbation is supported where \(U\) has a positive lower bound,
so \(\delta(U+th)=O(t^2)\) as \(t\to0\). Also
\(d(U+th)=|t|\norm h+o(|t|)\). Indeed, any approximating extremal
\(a_tU_{y_t}\) with error \(O(|t|)\) must have \(a_t\to1\) and
\(y_t\to0\) by decay of the correlation and uniqueness of its maximum.
Since \(U,\partial_1U,\ldots,\partial_NU\) are linearly independent in \(H\),
\[
 a_tU_{y_t}-U=(a_t-1)U-y_t\cdot\nabla U+o_H(|a_t-1|+|y_t|)
\]
implies \(|a_t-1|+|y_t|=O(|t|)\). The two leading terms are orthogonal to \(h\).
Thus, for a nearest extremal,
\[
 t^2\norm h^2\ge d(U+th)^2
 =t^2\norm h^2+\norm{(a_t-1)U-y_t\cdot\nabla U}^2+o(t^2).
\]
This proves the distance asymptotic and the optimality of the quadratic exponent.
\end{proof}

\renewcommand{\runmark}{The perturbed Choquard equation}
\section{Classification for the perturbed Choquard equation}\label{sec:application}
We now apply Theorem~\ref{thm:pure} to \eqref{eq:Q}. We count solutions up to translations. Except in Section~\ref{sec:exist}, where we also prove the lower bound in dimension three, we assume
\begin{equation}\label{eq:scope}
 0<\alpha<N,\qquad
 \begin{cases}
  \min\{2,1+\alpha/2\}\le p<3+\alpha,&N=3,\\
  p_-<p<p_+,&N\ge4 .
 \end{cases}
\end{equation}
For \(N\ge7\) and \(p_-<p<\min\{2,\pb\}\), the single-bubble conclusion of Proposition~\ref{prop:background} requires \(\limsup_{\mu\to\infty}J_\mu(u_\mu)<2\ct\). The tower construction in Theorem~\ref{tw:tower} is independent of this restriction.
\renewcommand{\runmark}{Existence and separation of solutions}
\subsection{Existence and separation of the two solution classes}\label{sec:variational}
By Lemma~\ref{peak}, a uniform bound on \(u(0)\) forces \(u(0)\to0\) as \(\mu\to\infty\). This implies convergence to \(U_0\) after rescaling. The trivial radial kernel at \(U_0\) then excludes a second solution with the same bound. To count the remaining solutions we first establish existence at two different action levels.

\subsubsection{The least action and the second solution}\label{sec:exist}

For \(N\ge3\), \(0<\alpha<N\) and \(p_-<p<p_+\), we first construct a least-action solution for large \(\mu\). A second solution will be obtained by a minimax argument in the range
\begin{equation}\label{regime}
 \begin{cases}
   p_-<p<2+\alpha,&N=3,\\
   p_-<p\le\pb,&N=4,\\
   p_-<p<\pb,&N\ge5 .
 \end{cases}
\end{equation}
\begin{theorem}[Two action levels at large coupling]\label{thm:main}
Let \(N\ge3\), \(0<\alpha<N\) and \(p_-<p<p_+\). Then for all sufficiently large \(\mu\) there exists \(G\in\pcl\) with \(J_\mu(G)=m_\mu<\ct\). If \eqref{regime} holds, there also exists \(T\in\pcl\) such that
\[
 m_\mu<\ct<J_\mu(T)<\ct+m_\mu.
\]
For \(N\ge5\) and \(p<\pb\) one can choose \(T=T_\mu\) so that
\[
 0<J_\mu(T_\mu)-\ct=O\big(\mu^{-2/(\delta-2)}\big)=o(m_\mu)
 \qquad(\mu\to\infty).
\]
\end{theorem}

\minorheading{Symmetry and uniform bounds}\label{sec:sym}
Let \(u\) be a positive solution of \eqref{eq:Q}. Then the following Nehari and Poho\v zaev identities hold (see \cite[Lemma~2.1]{Ma}).
\[
  A(u)+M(u)=B(u)+\mu\D(u),\qquad
  (N-2)A(u)+NM(u)=(N-2)B(u)+\frac{N+\alpha}{p}\mu\D(u).
\]
Subtracting \(N-2\) times the first identity from the second, we obtain
\begin{equation}\label{eq:mass}
 M(u)=\theta\mu\D(u),\qquad
 \theta=\frac{\delta}{2p}\in(0,1).
\end{equation}
The Hardy--Littlewood--Sobolev inequality gives \(\D(u)\lesssim \|u\|_s^{2p}\). Constants in the next two lemmas depend only on \(N,\alpha,p\).

\begin{lemma}[Radial symmetry and strict decrease]\label{lem:rad}
Let \(u\) solve \eqref{eq:Q}. Then \(u(x)=U(|x-x_0|)\) for some \(x_0\in\R^N\), where \(U(r_1)>U(r_2)\) for \(0\le r_1<r_2\).
\end{lemma}
\begin{proof}
Put \(V=I_\alpha*u^p\). By the local regularity argument at the beginning of Section~\ref{sec:conv}, \(u\) is smooth. For any real \(\phi\in H^1\) the positive solution identity yields
\begin{equation}\label{eq:pic}
 \int (\mu V u^{p-2}+u^{Q-2})\phi^2\le\|\phi\|_{H^1}^2.
\end{equation}
Indeed, testing by \(\phi^2/(u+\ep)\) for \(\phi\in C_c^\infty\) gives
\[
 \nabla u\cdot\nabla\frac{\phi^2}{u+\ep}
 =|\nabla\phi|^2-\left|\nabla\phi-\frac{\phi\nabla u}{u+\ep}\right|^2
 \le|\nabla\phi|^2.
\]
Let \(\ep\downarrow0\) and apply Fatou's lemma and density.

In \(\Sigma=\{x_1<l\}\) let \(v\) be the reflection of \(u\) across \(x_1=l\), \(W\) the reflection of \(V\), \(E=\{x\in\Sigma:u(x)>v(x)\}\), and \(w=(u-v)_+\) in \(\Sigma\), extended by zero. The reflected kernel difference is nonnegative, so
\[
 (V-W)_+\le p I_\alpha*({\bf1}_E u^{p-1}w)\quad\hbox{in }\Sigma.
\]
On \(E\) decompose the Hartree difference as \((V-W)u^{p-1}+W(u^{p-1}-v^{p-1})\). After testing by \(w\) the first term is bounded by \(C\|u\|_{L^s(E)}^{2p-2}\|w\|_s^2\) by the HLS inequality. For \(1<p<2\), concavity and \eqref{eq:pic} for \(v\) give
\[
 \mu\int_E W(u^{p-1}-v^{p-1})w
 \le(p-1)\mu\int_E Wv^{p-2}w^2
 \le(p-1)\|w\|_{H^1}^2.
\]
For \(p\ge2\) the same left side is bounded by
\[
 C\mu\|W\|_{L^{2N/(N-\alpha)}(E)}
 \|u\|_{L^s(E)}^{p-2}\|w\|_s^2.
\]
At \(p=2\) use instead the decomposition \(V(u-v)+(V-W)v\), so the potential in this last estimate is \(V\), fixed independently of the plane. The local term contributes at most \((Q-1)\|u\|_{L^Q(E)}^{Q-2}\|w\|_Q^2\).

Put \(t=2N/(N-\alpha)\) and \(\kappa_p=2-p\) for \(p<2\), \(\kappa_p=1\) otherwise. Thus
\[
 \kappa_p\|w\|_{H^1}^2\lesssim
 \big(\mu\|u\|_{L^s(E)}^{2p-2}+\|u\|_{L^Q(E)}^{Q-2}+\mu R_p(E)\big)\|w\|_{H^1}^2,
\]
where \(R_p(E)=0\) for \(p<2\), \(R_2(E)=\|V\|_{L^t(E)}\) and \(R_p(E)=\|V\|_t\|u\|_{L^s(E)}^{p-2}\) for \(p>2\).
As \(l\to-\infty\) the coefficient on the right tends to zero. Hence \(u\le v\) for \(l\) sufficiently negative. If the plane could move to \(+\infty\), then \(u\) would be positive and nondecreasing along every line parallel to the direction of motion. By Fubini's theorem this contradicts \(u\in L^2\). Thus the limiting position \(l_*\) is finite. At \(l_*\), \(u\le v\) implies \(V\le W\). Thus either \(u\equiv v\) or \(u<v\) in \(\Sigma\) by the strong maximum principle. In the latter case \(\mathbf 1_{E_l}\to0\) a.e.\ as \(l\downarrow l_*\). By dominated convergence \(w=0\) for \(l>l_*\) close to \(l_*\), a contradiction. At any earlier plane equality would give two parallel symmetry planes, hence a nonzero period, contrary to \(u\in L^2\). Thus comparison is strict before the limiting plane. Applying this argument to the coordinate directions gives a unique maximum at the intersection of their symmetry planes. Every other symmetry plane must contain that maximum. Hence \(u\) is radial and strictly decreasing about it.
\end{proof}

\begin{lemma}[Uniform mass and pointwise bounds]\label{lem:bound}
Let \(u\) be a centered positive solution of \eqref{eq:Q}. Then there exist \(R>1\) and \(C>0\), independent of \(\mu\), such that
\begin{equation}\label{eq:tail}
 M(u)\le C\int_{B_R}u^2\le C,\qquad u(r)\le C r^{-(N-2)/2}\quad(0<r\le R).
\end{equation}
\end{lemma}
\begin{proof}
For \(\phi_r(x)=\phi(x/r)\), \(0\ne\phi\in C_c^\infty(B_1)\), radial monotonicity and \eqref{eq:pic} give
\[
 u(r)^{Q-2}\le \frac{\|\phi_r\|_{H^1}^2}{\|\phi_r\|_2^2}
 =1+\frac{\|\nabla\phi\|_2^2}{r^2\|\phi\|_2^2}.
\]
For \(t\ge r\) set \(b_r(t)=u(r)(r/t)^{N-2}e^{r-t}\). Since \((-\Delta+1)b_r=-(N-3)b_r/t\le0\), exterior comparison gives
\begin{equation}\label{base}
 b_r(t)\le u(t),\qquad 0\le-u'(r)\le(1+(N-2)/r)u(r).
\end{equation}
Hence for \(R\ge1\), we use \(-u'\lesssim u\) on \([R,\infty)\) and \(R^Nu(R)^2\lesssim M(u)\) by monotonicity. Integration by parts gives
\[
 \int_{|x|>R}|\nabla u|^2\lesssim \int_R^\infty -(u^2)'r^{N-1}\,dr
 \lesssim \big(R^{N-1}u(R)^2+M(u)/R\big)\le CM(u)/R.
\]
Test the equation on \(|x|>R\) by \(u\). The boundary contribution to the left side is \(|\partial B_R|u(R)u'(R)\le0\). Consequently
\[
 \mu\int_{|x|>R}Vu^p\le(1+C/R)M(u).
\]

We next estimate the interior term by a localized dilation identity. Fix a smooth nonincreasing radial cut-off \(\chi\), equal to one on \(B_R\) and zero off \(B_{2R}\). Put \(a=(N-2)/2\), \(Z=x\cdot\nabla u+au\), \(h=u^p\), \(X(x)=\chi(x)x\). Integration by parts and symmetrization give
\begin{align*}
 \int V u^{p-1}\chi Z
 &= (a-N/p)\int\chi Vh-\tfrac1p\int(x\cdot\nabla\chi)Vh\\
 &\quad+\frac{N-\alpha}{2p}\iint I_\alpha(x-y)h(x)h(y)
 \frac{(X(x)-X(y))\cdot(x-y)}{|x-y|^2}\,dx\,dy.
\end{align*}
The quotient equals
\[
 \frac{\chi(x)+\chi(y)}2+
 \frac{(\chi(x)-\chi(y))(|x|^2-|y|^2)}{2|x-y|^2}
 \le\frac{\chi(x)+\chi(y)}2.
\]
One may first regularize the kernel by replacing \(|x-y|^2\) with \(|x-y|^2+\ep^2\). The symmetrized integrand is dominated by \(C I_\alpha(x-y)h(x)h(y)\) because \(X\) is Lipschitz. Hence
\[
 \int V u^{p-1}\chi Z\le -\theta\int\chi Vh-\tfrac1p\int(x\cdot\nabla\chi)Vh.
\]
Testing by \(\chi Z\) cancels the interior gradient and critical terms. With \(K=B_{2R}\setminus B_R\) the local side is
\[
 \int\big[\nabla u\cdot\nabla(\chi Z)+(u-u^{Q-1})\chi Z\big]
 =-\int\chi u^2+\int_K Z\nabla u\cdot\nabla\chi
 -\int_K (x\cdot\nabla\chi)\left(\tfrac12|\nabla u|^2+\tfrac12u^2-\tfrac1Q u^Q\right).
\]
On \(K\) we have \(|\nabla u|\le C u\) and \(u\le C\). Also \(\mu\int_K Vh\le C_R\int_{B_{3R}}u^2\) by \eqref{eq:pic} applied to \(u\) times a cut-off supported in \(B_{3R}\setminus B_{R/2}\) and equal to one on \(K\). We conclude that
\[
 \theta\mu\int_{B_R}Vu^p\le C_R\int_{B_{3R}}u^2,\qquad
 M(u)\le C_R\int_{B_{3R}}u^2+\theta(1+C/R)M(u).
\]
Choose \(R\) with \(\theta(1+C/R)<1\). Then \(M(u)\lesssim_R\int_{B_{3R}}u^2\lesssim_R\int_0^{3R}r\,dr\), which gives \eqref{eq:tail} after relabeling the radius.
\end{proof}

\minorheading{Radial compactness and the least action}\label{sec:ps}
For \(u\in H^1\) with \(u_+\ne0\), let \(u^*\) be the Schwarz rearrangement of \(|u|\). We have
\[
 \max_{t>0}J_\mu(tu^*)\le\max_{t>0}J_\mu(t|u|)\le\max_{t>0}J_\mu(tu).
\]
Thus the radial and unrestricted infima agree.
Put \(\Sph=\{w\in H^1_{\mathrm{rad}}:\|w\|_{H^1}=1,\ w_+\ne0\}\). On \(\Sph\) set
\[
 F_\mu(w)=\max_{t>0}J_\mu(tw)=J_\mu(t_\mu(w)w),\qquad
 1=t_\mu^{Q-2}\|w_+\|_Q^Q+\mu t_\mu^{2p-2}\D(w_+).
\]
The right side is strictly increasing from zero to infinity. The HLS inequality and \(2<s<Q\) give \(C^1\) dependence for \(p>1\). At the maximum
\begin{equation}\label{eq:fib}
 c_1t_\mu^2\le F_\mu(w)\le c_2t_\mu^2,\qquad
 \partial_\mu F_\mu=-t_\mu^{2p}\D(w_+)/(2p)<0,
\end{equation}
where \(c_1,c_2\) are the minimum and maximum of \(1/N\) and \((p-1)/(2p)\). For \(\mu\) in a compact subset of \((0,\infty)\), the ray equation and \eqref{eq:fib} give
\[
 F_\mu(w)\le L\quad\Longrightarrow\quad
 c\le t_\mu(w)\le\sqrt{L/c_1},\qquad
 \|w_+\|_Q+\|w_+\|_s\ge c_L>0.
\]
Hence finite sublevels are complete. With \(t=t_\mu(w)\),
\[
 J_\mu'(tw)[w]=0,\qquad
 F_\mu'(w)[h]=tJ_\mu'(tw)[h]\quad(h\perp_{H^1}w).
\]
In particular, write \(h=h_T+(h,w)_{H^1}w\) for a radial test. The component along \(w\) contributes zero, and \(\|h_T\|_{H^1}\le\|h\|_{H^1}\). For an arbitrary test its spherical average has no larger norm and has the same pairing with \(J_\mu'(tw)\). Consequently
\[
 \|J_\mu'(tw)\|_{H^{-1}}\le t^{-1}\|F_\mu'(w)\|_{(T_w\Sph)^*}.
\]
The lower bound on \(t\) now lifts any bounded Palais--Smale sequence to \(J_\mu\). Testing the limiting equation with the negative part and using the maximum principle shows that nonzero critical points are positive.

Following Lions \cite{Lions}, we describe loss of radial compactness by translations in the logarithmic radius. Each nonzero profile extracted from the remainder contributes \(\ct\).

\begin{lemma}[Radial compactness and energy splitting]\label{lem:PS}
Let \(\mu_n\to\mu>0\) and \(u_n\in H^1_{\mathrm{rad}}\) satisfy
\[
 \sup_n\|u_n\|_{H^1}<\infty,\qquad J_{\mu_n}(u_n)\to c,\qquad J_{\mu_n}'(u_n)\to0\quad\text{in }H^{-1}.
\]
Then, along a subsequence,
\[
 u_n\rightharpoonup v,\quad J_\mu'(v)=0,\quad c=J_\mu(v)+j\ct,\quad j\in\mathbb N_0.
\]
If \(j=0\), then \(u_n\to v\) in \(H^1\). In particular, if \(m_\mu\le\ct\), then \(F_\mu\) satisfies the Palais--Smale condition for \(c\in(-\infty,\ct)\cup(\ct,\ct+m_\mu)\).
\end{lemma}
\begin{proof}
After extraction, \(u_n\rightharpoonup v\) in \(H^1\) and \(u_n\to v\) almost everywhere. By radial compactness and the HLS inequality,
\[
 u_n\to v\ \text{in }L^s,\quad
 (I_\alpha*(u_n)_+^p)(u_n)_+^{p-1}\to
 (I_\alpha*v_+^p)v_+^{p-1}\ \text{in }H^{-1}.
\]
Since \((u_n)_+^{Q-1}\) is bounded in \(L^{Q'}\) and converges almost everywhere to \(v_+^{Q-1}\), it converges weakly in \(L^{Q'}\). Thus \(J_\mu'(v)=0\). Testing by \((u_n)_-\) gives \(\|(u_n)_-\|_{H^1}\to0\). Put \(v_n=u_n-v\). Subtracting the limit equation and using the following derivative splitting of Brezis--Lieb type \cite{BL}, we obtain
\[
 -\Delta v_n+v_n-(v_n)_+^{Q-1}\to0\quad\text{in }H^{-1}.
\]
The derivative splitting follows from
\(|(x+y)_+^{Q-1}-x_+^{Q-1}|\le\ep |x|^{Q-1}+C_\ep |y|^{Q-1}\)
with \(y=v\). Indeed, let \(Q'=Q/(Q-1)\) and set
\[
 E_n=(u_n)_+^{Q-1}-(v_n)_+^{Q-1}-v_+^{Q-1}.
\]
Since \(v_n\to0\) almost everywhere,
\[
 (|E_n|-\ep|v_n|^{Q-1})_+\to0\quad\text{a.e.},\qquad
 (|E_n|-\ep|v_n|^{Q-1})_+\le(C_\ep+1)|v|^{Q-1}.
\]
The majorant belongs to \(L^{Q'}\). Hence
\[
 \limsup_{n\to\infty}\|E_n\|_{Q'}
 \le\ep\sup_n\|v_n\|_Q^{Q-1}\longrightarrow0
 \qquad(\ep\downarrow0).
\]
Thus the remainder equation holds in the dual norm, so the tests may depend on the concentration scale.

Set \(a=(N-2)/2\) and \(z_n(t)=e^{at}v_n(e^t)\). For functions of \(t=\log r\), integrals and \(L^q\) norms are taken on \(\R\) with respect to \(dt\). Dividing \(A(v_n),M(v_n),B(v_n)\) by \(|\mathbb S^{N-1}|\) gives, respectively,
\[
 \int_{\R}(|z_n'|^2+a^2 z_n^2),\qquad \int_{\R}e^{2t} z_n^2,\qquad
 \int_{\R}|z_n|^Q.
\]
Put
\[
 \|z\|_{\mathcal H_a}^2=\int_{\R}\big(|z'|^2+(a^2+e^{2t})z^2\big).
\]
The equation for \(z_n\) takes the form
\begin{equation}\label{ps:cylindereq}
 \left|\int_{\R}\big[z_n'\psi'+(a^2+e^{2t})z_n\psi
                          -(z_n)_+^{Q-1}\psi\big]\right|
 \le o(1)\|\psi\|_{\mathcal H_a}.
\end{equation}
Here the change of variables is an isometry up to the sphere factor, first for tests supported in annuli and then by density. In particular \(z_n\rightharpoonup0\) in \(H^1(\R)\), hence \(z_n\to0\) uniformly on bounded intervals.
If \(\limsup_{n\to\infty}\|(z_n)_+\|_Q>0\), then
\[
 \|(z_n)_+\|_Q^Q\le\|(z_n)_+\|_\infty^{Q-2}\|z_n\|_2^2,
\]
so \(z_n(t_n)\ge c>0\) along a subsequence. Since \(z_n\to0\) locally uniformly, \(|t_n|\to\infty\). The uniform \(1/2\)-H\"older bound gives \(z_n\ge c/2\) on \([t_n-\rho,t_n+\rho]\) for some \(\rho>0\). Thus \(e^{2t_n}\lesssim\int e^{2t}z_n^2\lesssim1\), so \(t_n\to-\infty\). After translation and extraction,
\[
 z_n(\cdot+t_n)\rightharpoonup z\quad\text{in }H^1(\R),\qquad
 z_n(\cdot+t_n)\to z\quad\text{in }C_{\rm loc}(\R),\qquad z(0)\ge c .
\]
For \(\psi\in C_c^\infty(\R)\), put \(\psi_n=\psi(\cdot-t_n)\). Since
\[
 \|\psi_n\|_{\mathcal H_a}^2
 =\int(|\psi'|^2+a^2\psi^2)+e^{2t_n}\int e^{2s}\psi(s)^2\,ds=O(1),
 \qquad
 \left|\int e^{2t}z_n\psi_n\right|\lesssim_\psi e^{t_n}\to0,
\]
we may use \(\psi_n\) in \eqref{ps:cylindereq}. Passing to the limit gives the autonomous equation. Testing it by \(z_-\) gives \(z_-=0\). Since \(z(0)>0\), the strong maximum principle and the first integral yield
\[
 -z''+a^2z=z_+^{Q-1},\qquad z>0,\qquad
 (z')^2=a^2z^2-2z^Q/Q.
\]
The constant in the first integral vanishes because \(z,z'\in L^2(\R)\). At any maximum \(z=(Qa^2/2)^{1/(Q-2)}\) and \(z'=0\). These data determine the solution of the autonomous equation uniquely. The transform of a Talenti bubble has the same data after translation. Thus the profile is precisely that transform, with action \(\ct\).

Let \(\chi(t)=1\) for \(t\le0\) and \(\chi(t)=0\) for \(t\ge1\), with a smooth transition. Subtract \(\chi(t)z(t-t_n)\). Since \(t_n\to-\infty\), the error from the cut-off vanishes in the unweighted \(H^1\) norm. With \(s=t-t_n\),
\[
 \int e^{2t}\chi(t)^2 z(t-t_n)^2\,dt
    =\int e^{2(s+t_n)}\chi(s+t_n)^2 z(s)^2\,ds\longrightarrow0
\]
by dominated convergence, since the weight with the cut-off is bounded by \(e^2\). Write \(b_n(t)=\chi(t)z(t-t_n)\), \(r_n=z_n-b_n\) and
\(\|f\|_a^2=\int(|f'|^2+a^2f^2)\).
The translate of \(b_n\) converges strongly to \(z\) in this norm. Weak convergence of the translate of \(z_n\) and the Brezis--Lieb splitting yield
\[
 \|z_n\|_a^2=\|r_n\|_a^2+\|z\|_a^2+o(1),\qquad
 \int (z_n)_+^Q=\int(r_n)_+^Q+\int z^Q+o(1).
\]
We check the dual norm after subtraction. Put \(\widetilde b_n=z(\cdot-t_n)\). Then
\[
 \|b_n-\widetilde b_n\|_a+\|e^t b_n\|_2=o(1),\qquad
 \|(b_n)_+^{Q-1}-\widetilde b_n^{Q-1}\|_{Q'}=o(1).
\]
The first norm controls the cut-off in the translation invariant part of the equation. For the mass term use
\[
 \left|\int e^{2t}b_n\psi\right|
 \le\|e^t b_n\|_2\|e^t\psi\|_2=o(1)\|\psi\|_{\mathcal H_a}.
\]
In the translated coordinate the preceding estimate for \(E_n\) applies with weak limit \(z\). Hence
\[
 \|(z_n)_+^{Q-1}-(r_n)_+^{Q-1}-(b_n)_+^{Q-1}\|_{Q'}\to0 .
\]
Subtracting the equation of \(\widetilde b_n\) from \eqref{ps:cylindereq} thus gives the same estimate for \(r_n\). Only \(b_n\) occurs in the weighted norm. In particular the argument applies also in dimensions three and four, where the uncut Sobolev optimizer has infinite mass.

\proofstep{Separation of the scales.}
Since \(r_n(\cdot+t_n)\rightharpoonup0\) in \(H^1(\R)\), for every \(L>0\),
\[
 \sup_{|s|\le L}|r_n(s+t_n)|\to0.
\]
Hence \(r_n(s_n)\ge c>0\) at the next center implies \(|s_n-t_n|\to\infty\). For any fixed \(z\in H^1(\R)\), \(z(\cdot+t_n-s_n)\rightharpoonup0\) in \(H^1(\R)\). Thus subtraction preserves the zero weak limit at every earlier center. By induction and reordering,
\[
 t_{i+1,n}-t_{i,n}\to\infty
 \quad\Longrightarrow\quad
 \frac{\ep_{i,n}}{\ep_{i+1,n}}=\exp(t_{i,n}-t_{i+1,n})\to0,
\]
where the fixed shifts of the Talenti profiles have been included in the centers.

Let \(\omega=|\mathbb S^{N-1}|\). Each extraction subtracts \(\omega\|z\|_a^2=S^{N/2}\) from the squared gradient norm. If \(j\) profiles have been extracted, then
\[
 jS^{N/2}\le\limsup_{n\to\infty}A(v_n)<\infty.
\]
Thus the iteration stops. For the final remainder \(r_n\) we have \(\|(r_n)_+\|_Q\to0\). Using \(\psi=r_n\) in its version of \eqref{ps:cylindereq}, we get
\[
 \|r_n\|_{\mathcal H_a}^2=\|(r_n)_+\|_Q^Q+o(1)\|r_n\|_{\mathcal H_a}=o(1).
\]
Since each cut-off profile has vanishing mass, the splittings yield
\[
 \|u_n\|_{H^1}^2=\|v\|_{H^1}^2+jS^{N/2}+o(1),\qquad
 \|(u_n)_+\|_Q^Q=\|v_+\|_Q^Q+jS^{N/2}+o(1).
\]
The nonlocal term converges to that of \(v\). Therefore \(c=J_\mu(v)+j\ct\). In particular, when \(m_\mu\le\ct\),
\[
 j\ge1\quad\Longrightarrow\quad
 \begin{cases}
 c\ge m_\mu+\ct,&v\ne0,\\
 c=\ct\ \text{or}\ c\ge2\ct\ge m_\mu+\ct,&v=0 .
 \end{cases}
\]
Thus \(j=0\) in both stated intervals. For a lifted sequence \(u_n=t_n w_n\), strong convergence descends to \(w_n\) since \(t_n=\|u_n\|_{H^1}\) stays bounded away from zero.
\end{proof}

Let \(U_\ep\) be an Aubin--Talenti optimizer \cite{Aub,Talenti}. Following the cut-off construction of Br\'ezis and Nirenberg \cite{BN}, set
\[
 U_\ep(x)=[N(N-2)]^{(N-2)/4}
   \left(\frac{\ep}{\ep^2+|x|^2}\right)^a,
 \qquad \widetilde U_\ep=\chi U_\ep,
\]
where \(U_\ep=\Wb_{\ep/\sqrt{N(N-2)}}\) in the notation of Section~1.3 and \(\chi\) is smooth, radial, nonnegative, compactly supported and equal to one near zero. As \(\ep\downarrow0\), direct integration and restriction of the Riesz interaction to \(B_\ep\times B_\ep\) give
\begin{align}
 A(\widetilde U_\ep)&=S^{N/2}+O(\ep^{N-2}),\quad B(\widetilde U_\ep)=S^{N/2}+O(\ep^N),\nonumber\\
 \D(\widetilde U_\ep)&\ge c\ep^\delta,\quad
 M(\widetilde U_\ep)=O(L_N(\ep)),\qquad
 L_N(\ep)=\begin{cases}
 \ep,&N=3,\\ \ep^2|\log\ep|,&N=4,\\ \ep^2,&N\ge5.
 \end{cases}\label{eq:cut}
\end{align}
By interpolation \(\D(\widetilde U_\ep)\to0\). Hence the maximizing multiplier tends to one and, for fixed \(\mu\),
\[
 m_\mu\le\max_{t>0}J_\mu(t\widetilde U_\ep)\le\ct+C L_N(\ep)-c\mu\ep^\delta.
\]
In particular \(m_\mu\le\ct\). To get strict inequality for large \(\mu\), fix \(w\in\Sph\). The ray equation and \eqref{eq:fib} give
\[
  t_\mu(w)^{2p-2}\le\frac{1}{\mu\D(w_+)},\qquad
  0<m_\mu\le F_\mu(w)\le c_2\big(\mu\D(w_+)\big)^{-1/(p-1)}\longrightarrow0
  \quad(\mu\to\infty).
\]
Fix \(\mu\) with \(m_\mu<\ct\) and choose \(0<\eta<\ct-m_\mu\). Apply Ekeland's variational principle \cite{Eke} on the complete sublevel \(\{w\in\Sph:F_\mu(w)\le m_\mu+\eta\}\). We obtain \(F_\mu(w_j)\to m_\mu\) and
\[
 F_\mu(z)\ge F_\mu(w_j)-o(1)\|z-w_j\|_{H^1}
\]
on this sublevel. Since \(F_\mu(w_j)<m_\mu+\eta/2\) for large \(j\), both signs of any local tangent variation at \(w_j\) are admissible. Hence \(\|F_\mu'(w_j)\|\to0\). Put \(u_j=t_\mu(w_j)w_j\). By \eqref{eq:fib} and the derivative estimate above, \((u_j)\) is a bounded Palais--Smale sequence for \(J_\mu\). Lemma~\ref{lem:PS} gives
\[
 m_\mu=J_\mu(G)+j_0\ct,\qquad J_\mu'(G)=0,\qquad j_0\in\mathbb N_0 .
\]
Since every critical point has nonnegative action, \(j_0=0\). Thus \(u_j\to G\) in \(H^1\) along a subsequence. The inequality \(m_\mu>0\) excludes \(G=0\), so \(G>0\). This proves the first assertion of Theorem~\ref{thm:main}.

\minorheading{A barrier near the Sobolev optimizers}\label{sec:barrier}
For \(w\in\Sph\) set \(H(w)=1-S\|w_+\|_Q^2\). By Sobolev's inequality,
\[
 H(w)\ge1-\|\nabla w_+\|_2^2\ge M(w)>0.
\]
\begin{lemma}[A barrier at the Sobolev level]\label{lem:bar}
Let \eqref{regime} hold. Then
\[
 \lim_{h\downarrow0}\sup_{0<H(w)\le h}\frac{\D(w_+)}{H(w)}=0.
\]
Hence for each \(M_0>0\) there exist \(h_0,c>0\) such that for \(0<\mu\le M_0\),
\begin{equation}\label{eq:bar}
 F_\mu(w)\ge\ct+cH(w)\qquad (0<H(w)\le h_0).
\end{equation}
\end{lemma}
\begin{proof}
Write \(H=H(w)\) and let \(H\downarrow0\). If \(\delta>2\), then the HLS inequality and interpolation give
\[
 \D(w_+)\lesssim \|w_+\|_2^\delta\|w_+\|_Q^{2p-\delta}
 \lesssim H^{\delta/2}=o(H).
\]
Here \(\delta>2\) holds for \(N\ge4\) with \(p<\pb\) and for \(N=3\) with \(p<1+\alpha\). It remains to consider \(N=3\), \(1+\alpha\le p<2+\alpha\), and \(N=4\), \(p=\pb\). Since
\[
 \|\nabla w_+\|_2^2-S\|w_+\|_Q^2\le H,\qquad \|w_+\|_Q\simeq S^{-1/2},
\]
quantitative Sobolev stability \cite{BE} gives \(y\in\R^N\), \(\ep>0\) and \(\lambda\sim1\) with
\[
 \|w_+-\lambda U_\ep(\cdot-y)\|_Q\lesssim\sqrt H.
\]
The scale \(\ep\) is free in the stability estimate. Its relation to the defect \(H\) follows by comparing the mass on two balls. The first comparison forces \(\ep\to0\), and the second detects the different rates of divergence of the mass of \(U_1\) in dimensions three and four.
By H\"older's inequality on \(B_\ep(y)\),
\[
 c\ep\le \|\lambda U_\ep(\cdot-y)\|_{L^2(B_\ep(y))}
 \le\sqrt H+C\ep\sqrt H.
\]
Thus \(\ep\lesssim\sqrt H\). On \(B_1(y)\) the same estimate gives
\[
 L_N(\ep)\lesssim\|\lambda U_\ep(\cdot-y)\|_{L^2(B_1(y))}^2
 \lesssim M(w_+)+\|w_+-\lambda U_\ep(\cdot-y)\|_Q^2\lesssim H.
\]
In particular,
\[
 \ep\lesssim H\quad(N=3),\qquad
 \ep^2\log(1/\ep)\lesssim H\quad(N=4).
\]
At \(N=4\), \(p=\pb\), interpolation alone gives \(\D(w_+)=O(H)\) since \(\delta=2\). The extra logarithm will give the strict gain. Take the cut-off in \eqref{eq:cut} equal to one on \(B_1\). Since
\(\|U_\ep-\widetilde U_\ep\|_Q\lesssim\ep^a\), the remainder \(R_\ep=w_+-\lambda \widetilde U_\ep(\cdot-y)\) satisfies
\[
 \|R_\ep\|_2+\|R_\ep\|_Q
 \lesssim\sqrt H+L_N(\ep)^{1/2}+\ep^a\lesssim\sqrt H.
\]
By the HLS inequality and interpolation, \(\D(w_+)\lesssim H^p+\|\widetilde U_\ep\|_s^{2p}\). For \(N=4\), \(p=\pb\), we have \(s>2\), so \(U_1\in L^s\) and
\[
 \|\widetilde U_\ep\|_s^{2p}\lesssim\ep^2\lesssim H/\log(1/\ep)=o(H).
\]
For \(N=3\), integration in polar coordinates gives
\[
 \|\widetilde U_\ep\|_s^{2p}\lesssim \begin{cases}
 \ep^p,&s<3,\\
 \ep^p(1+|\log\ep|)^{2p/s},&s=3,\\
 \ep^{3+\alpha-p},&s>3.
 \end{cases}
\]
Since \(\min\{p,3+\alpha-p\}>1\) and \(\ep\lesssim H\) in dimension three, this is again \(o(H)\). Thus \(\D(w_+)=o(H)\) in both cases. Taking \(t=S^{N/4}\) gives
\[
 F_\mu(w)\ge\ct+\tfrac{S^{N/2}}Q[1-(1-H)^{Q/2}]
 -\tfrac{\mu S^{Np/2}}{2p}\D(w_+).
\]
Since \(1-(1-H)^{Q/2}\simeq QH/2\) as \(H\downarrow0\), we get
\[
 \liminf_{h\downarrow0}\ \inf_{\substack{0<H(w)\le h\\0<\mu\le M_0}}
 \frac{F_\mu(w)-\ct}{H(w)}\ge\frac{S^{N/2}}2>0 .
\]
Indeed, \(\mu\D(w_+)/H(w)\le M_0\D(w_+)/H(w)\to0\) as \(H(w)\downarrow0\), uniformly for \(0<\mu\le M_0\). This proves \eqref{eq:bar}.
\end{proof}

\minorheading{Construction of a second positive solution}\label{sec:second}
\begin{proof}[Completion of the proof of Theorem~\ref{thm:main}]
Assume \eqref{regime}. Fix \(\mu\) sufficiently large that \(J_\mu(G)=m_\mu<\ct\). Write \([v]=v/\|v\|_{H^1}\) for \(v\ge0\), \(v\ne0\). We first treat \(N=3,4\). Apply Lemma~\ref{lem:bar} with \(M_0=\mu\). Since \(F_\mu([G])<\ct\), we have \(H([G])>h_0\). On the other hand, \eqref{eq:cut} gives \(H([\widetilde U_\ep])\to0\) and \(F_\mu([\widetilde U_\ep])\to\ct\) as \(\ep\downarrow0\). Hence for \(0<h<h_0\) and \(\ep\) sufficiently small,
\[
 H([\widetilde U_\ep])<h<H([G]),\quad
 \max\{F_\mu([G]),F_\mu([\widetilde U_\ep])\}<\ct+ch/2.
\]
We first claim that, for sufficiently small \(\ep>0\),
\begin{equation}\label{eq:path}
 \sup_{s,t\ge0}J_\mu(sG+t\widetilde U_\ep)<m_\mu+\ct.
\end{equation}
In fact, take \(\chi\) supported in \(B_{2r_0}\), equal to one on \(B_{r_0}\), with \(0\le\chi\le1\). By the equation for \(G\) and local boundedness,
\[
 0\le (G,\widetilde U_\ep)_{H^1}
 =\int(\mu(I_\alpha*G^p)G^{p-1}+G^{Q-1})\widetilde U_\ep
 \le C r_0^2\ep^a,\qquad
 \int G \widetilde U_\ep^{Q-1}\ge c_G\ep^a.
\]
Here \(c_G>0\) is independent of small \(r_0\) by restriction to \(B_\ep\) for \(\ep<r_0\). Local boundedness of the potential follows by splitting its defining integral at distance one, using boundedness of \(G\) locally and the exponents in the HLS inequality on the complement.
For \(x,y\ge0\), \((x+y)^Q\ge x^Q+y^Q+Qxy^{Q-1}\), and the Hartree integral dominates the contribution of \(sG\) alone. Thus
\[
 J_\mu(sG+t\widetilde U_\ep)\le J_\mu(sG)+J_0(t\widetilde U_\ep)
 +stCr_0^2\ep^a-st^{Q-1}c_G\ep^a.
\]
The negative \(Q\)-powers confine all maximizing pairs to a fixed compact square. There
\[
 J_\mu(sG)+J_0(t\widetilde U_\ep)\to J_\mu(sG)+S^{N/2}(t^2/2-t^Q/Q)
\]
uniformly as \(\ep\downarrow0\). Since the limit has a unique maximum at \((1,1)\), there is a fixed gap outside \([1/2,2]^2\). Inside this square choose \(r_0\) so that \(Cr_0^2\le 2^{1-Q}c_G\). Then \(st(Cr_0^2-t^{Q-2}c_G)\le-c<0\). By \eqref{eq:cut}, as \(\ep\downarrow0\) with \(\mu,r_0\) fixed,
\[
 \max_{t\ge0}J_0(t\widetilde U_\ep)\le\ct+O(L_N(\ep))=\ct+o(\ep^a)
\]
since \(L_N(\ep)=o(\ep^a)\) for \(N=3,4\). Thus, on \([1/2,2]^2\),
\[
 J_\mu(sG+t\widetilde U_\ep)\le m_\mu+\ct-c\ep^a+o(\ep^a)<m_\mu+\ct
\]
for sufficiently small \(\ep>0\). On the rest of the fixed compact square the error \(O(\ep^a)\) is smaller than the fixed gap. The claim is proved.

Let \(\Gamma\) be the paths in \(\Sph\) joining \([G]\) to \([\widetilde U_\ep]\). Since the endpoint values of \(H\) lie on opposite sides of \(h\), every path crosses \(H=h\). Using \eqref{eq:bar} at this crossing and \eqref{eq:path} along \(\gamma_0(t)=[(1-t)G+t\widetilde U_\ep]\), we obtain
\[
 \ct+ch\le d_\mu:=\inf_{\gamma\in\Gamma}\max_{[0,1]}F_\mu(\gamma(t))
 \le\max_{[0,1]} F_\mu(\gamma_0(t))<\ct+m_\mu.
\]
Both endpoints lie below \(d_\mu\). Since \(\ct<d_\mu<\ct+m_\mu\), Lemma~\ref{lem:PS} gives compactness at \(d_\mu\). Since the finite sublevels are complete, the mountain-pass theorem gives a critical point of \(F_\mu\) at that level. Its lift \(T\) is positive and \(J_\mu(T)=d_\mu>\ct>J_\mu(G)\).

In particular, if \(N=3\) and \(p_-<p<\ptfive\), then \(p<1+\alpha\), so the interpolation estimate in Lemma~\ref{lem:bar} suffices. Since \(J_\mu(G)<\ct<J_\mu(T)\) and \(J_\mu\) is translation invariant, \(G\) and \(T\) cannot be translates. This proves the lower bound in \eqref{eq:count}.

Now suppose that \(N\ge5\) and \(\delta>2\). In dimension five this second construction gives the sharper action bound needed in Theorem~\ref{thm:whole}. By the ray equation, the HLS inequality and the Sobolev inequality,
\[
 m_\mu\sim \mu^{-1/(p-1)}\quad(\mu\ge1),
\]
where \(1\le C(t_\mu^{Q-2}+\mu t_\mu^{2p-2})\) gives the lower bound, and a fixed nonzero nonnegative test gives the upper bound. Use the path of normalized cut-off bubbles \([\widetilde U_\ep]\), \(0<\ep\le\ep_0\) for a fixed small \(\ep_0\). The last endpoint has level tending to zero as \(\mu\to\infty\). Wherever \(F_\mu([\widetilde U_\ep])\ge\ct\), the maximizing multiplier on \(\widetilde U_\ep\) is bounded below by \eqref{eq:fib} and above by the local term of the ray equation. Hence
\[
 F_\mu([\widetilde U_\ep])\le\ct+C\ep^2-c\mu\ep^\delta
 \le\ct+C'\mu^{-2/(\delta-2)}<\ct+m_\mu
\]
for large \(\mu\), since \(\delta<2p\). For each such \(\mu\) choose \(h\) in \eqref{eq:bar} below \(H([\widetilde U_{\ep_0}])\) and start at a sufficiently small positive \(\ep\) with \(H<h\) and level below \(\ct+ch/2\). The same minimax argument gives a solution \(T_\mu\) satisfying
\begin{equation}\label{eq:secondcost}
 \ct<J_\mu(T_\mu)\le\ct+C\mu^{-2/(\delta-2)}
 =\ct+o(m_\mu)\qquad(\mu\to\infty).
\end{equation}
In the range of \eqref{eq:edge} we also have \(J_\mu(T_\mu)<\mcut\) for every fixed \(K_*>0\) and sufficiently large \(\mu\).
\end{proof}

\subsubsection{Separation of the two solution classes}\label{sec:large}
At bounded action, a sequence either converges after the small-solution rescaling or loses an integer multiple of \(\ct\) through concentration. A separate estimate on the maximum removes the action hypothesis in the identification of the small solution.

\minorheading{Compactness at bounded action}\label{sec:bounded}

\begin{theorem}[Compactness at bounded action]\label{thm:large}
Assume \eqref{eq:scope}. Let \(\mu_n\to\infty\), \(u_n\in\mathcal P_{\mu_n}\) centered and \(\sup_n J_{\mu_n}(u_n)<\infty\). Then, along a subsequence, either
\begin{enumerate}
\item[(a)] \(\mu_n^{1/(2p-2)}u_n\to U_0\) strongly in \(\HH\), with \(U_0\) as in Theorem~\ref{thm:pure}, or
\item[(b)] for some \(j\ge1\) and scales \(\ep_{i,n}\to0\),
\[
 J_{\mu_n}(u_n)\to j\ct,\quad M(u_n)\to0,\quad
 \ep_{i,n}/\ep_{i+1,n}\to0\quad(1\le i<j),\quad
 \left\|\nabla\left(u_n-\sum_{i=1}^j U_{\ep_{i,n}}\right)\right\|_2\to0.
\]
\end{enumerate}
For each \(\sigma\in(0,\ct)\) and all sufficiently large \(\mu\),
\[
 \#\{u\in\pcl:J_\mu(u)\le\ct-\sigma\}=1.
\]
\end{theorem}
\begin{proof}
By \eqref{eq:fib} and \eqref{eq:mass},
\[
 \|u_n\|_{H^1}^2\lesssim J_{\mu_n}(u_n)\lesssim1,\qquad
 \D(u_n)=M(u_n)/(\theta\mu_n)\to0.
\]
For any weakly convergent subsequence, radial compactness in \(L^s\) and the HLS inequality give \(\D(u_n)\to\D(u_*)\), where \(u_*\) is its weak limit. Hence \(\D(u_*)=0\), so \(u_*=0\) by positivity of the kernel. Thus \(u_n\rightharpoonup0\) in \(H^1\). By local compactness in \(L^2\) and \eqref{eq:tail}, \(M(u_n)\lesssim\|u_n\|_{L^2(B_R)}^2\to0\). Cauchy--Schwarz and \eqref{eq:pic} now give
\[
 \left|\mu_n\int (I_\alpha*u_n^p)u_n^{p-1}\phi\right|
 \le(\mu_n\D(u_n))^{1/2}\|\phi\|_{H^1}=o(1)\|\phi\|_{H^1}.
\]
Consequently
\[
 |J_{\mu_n}(u_n)-J_0(u_n)|=\frac{M(u_n)}{2p\theta}\to0,\qquad
 \|J_0'(u_n)\|_{H^{-1}}\le \sqrt{M(u_n)/\theta}\to0 .
\]
Thus \eqref{ps:cylindereq} holds with \(v_n=u_n\). Arguing as in the proof of Lemma~\ref{lem:PS}, we obtain
\[
 J_{\mu_n}(u_n)=j\ct+o(1),\qquad
 \left\|\nabla\left(u_n-\sum_{i=1}^j U_{\ep_{i,n}}\right)\right\|_2=o(1).
\]
The cut-off profiles in that proof can be replaced in the gradient norm by the full \(U_{\ep_{i,n}}\), since \(j\) is fixed and each cut-off error tends to zero. Thus \(j\ge1\) gives (b).

Otherwise \(b_n=\|u_n\|_{H^1}\to0\). Put \(w_n=u_n/b_n\). The Nehari identity and \eqref{eq:mass} imply
\[
 \mu_n b_n^{2p-2}\D(w_n)=1-o(1),\qquad M(w_n)\to\theta>0.
\]
By \eqref{eq:tail}, \(\int_{B_R}w_n^2\gtrsim M(w_n)\to\theta\). By compactness in \(L^2(B_R)\), \(w_n\rightharpoonup w\ne0\) along a subsequence and \(\D(w_n)\to\D(w)>0\) by radial compactness. Hence
\[
 \mu_n^{1/(2p-2)}b_n\to\D(w)^{-1/(2p-2)},\qquad
 v_n:=\mu_n^{1/(2p-2)}u_n\rightharpoonup v\ne0.
\]
In the equation
\[
 -\Delta v_n+v_n=(I_\alpha*v_n^p)v_n^{p-1}
 +\mu_n^{-(Q-2)/(2p-2)}v_n^{Q-1}
\]
the Hartree term converges strongly in \(H^{-1}\) by strong \(L^s\) convergence and the HLS inequality. For the critical term, boundedness of \(v_n\) in \(L^Q\) gives
\[
 \|\mu_n^{-(Q-2)/(2p-2)}v_n^{Q-1}\|_{H^{-1}}
 \le C\mu_n^{-(Q-2)/(2p-2)}\|v_n\|_Q^{Q-1}=o(1).
\] Hence \(v_n\) converges strongly in \(H^1\) to a nonzero, nonnegative solution of \eqref{eq:pure}. The strong maximum principle and Theorem~\ref{thm:pure} identify the centered limit as \(U_0\). This proves (a).

Let \(p\ge2\), \(X=H^1_{\mathrm{rad}}\) and \(\nu=\mu^{-(Q-2)/(2p-2)}\). By the HLS inequality and H\"older's inequality, the map
\[
 \Phi(v,\nu)=(-\Delta+1)v-(I_\alpha*|v|^p)|v|^{p-2}v-\nu|v|^{Q-2}v
\]
is \(C^1\) from \(X\times\R\) to \(X^*\). By Theorem~\ref{thm:pure} and the compact embedding \(X\hookrightarrow L^s\),
\[
 \Phi(U_0,0)=0,\qquad D_v\Phi(U_0,0)=\mathcal L_{U_0}:X\to X^*
 \quad\text{is invertible}.
\]
Indeed both terms of the Hartree linearization at \(U_0\) paired with a test \(g\) are bounded by \(C\|U_0\|_s^{2p-2}\|h\|_s\|g\|_s\). Thus on composing with \((-\Delta+1)^{-1}\) we have the identity minus a compact operator on \(X\). Its kernel is trivial since no nonzero linear combination of translations is radial. The Fredholm alternative gives surjectivity. The implicit function theorem now gives local uniqueness in a fixed neighborhood of \((U_0,0)\). Since \(m_\mu\to0\), minimizers yield a branch. Any second sequence with \(J_{\mu_n}(u_n)\le\ct-\sigma\) satisfies (a), so \(v_n\to U_0\) in \(X\), contradicting local uniqueness.

\proofstep{Uniqueness when \(p<2\).}
Suppose two centered solutions satisfy the action bound along \(\mu\to\infty\). By part (a) both rescaled solutions \(v_i\) converge to \(U_0\) in \(X=\Hr\). With \(\nu=\mu^{-(Q-2)/(2p-2)}\) they satisfy
\[
 \mathcal F(v_i)=\nu v_i^{Q-1}\ge0,\qquad i=1,2 ,
\]
where \(\mathcal F\) is the pure equation residual in Lemma~\ref{pure:secant}. They are therefore supersolutions in the neighborhood of that lemma. In particular the constant in \eqref{pure:pairbound} is independent of \(\mu\). The critical embedding \(X\hookrightarrow L^Q\) and H\"older's inequality give
\[
 \|v_1-v_2\|_X
 \le C\nu\|v_1^{Q-1}-v_2^{Q-1}\|_{X^*}
 \le C\nu\big(\|v_1\|_Q^{Q-2}+\|v_2\|_Q^{Q-2}\big)\|v_1-v_2\|_X .
\]
Since \(v_i\to U_0\) in \(X\) and \(\nu\to0\), the coefficient of \(\|v_1-v_2\|_X\) on the right is less than one for large \(\mu\). Thus \(v_1=v_2\). Since \(m_\mu\to0\), the minimizer gives existence below \(\ct-\sigma\).
\end{proof}

\minorheading{Decay at infinity for \texorpdfstring{\(p\le2\)}{p <= 2}}\label{sec:decay}
We use the exterior comparison of Moroz and Van Schaftingen \cite[Section~6]{MVS} to estimate the coefficient of the linearized equation at infinity. Here \(N\ge3\) and the constants may depend on the solution.
\begin{theorem}[Decay of the potential and the solution]\label{thm:tail}
Assume \eqref{eq:scope} and \(p\le2\). Let \(u\) be a centered positive solution. Set \(d=N-\alpha\), \(I_\alpha(x)=A_\alpha(N)|x|^{-d}\) and \(k=\mu A_\alpha(N)\int u^p\). Then \(0<k<\infty\) and
\[
\mu V(r)\simeq k r^{-d}\quad(r\to\infty),\qquad V=I_\alpha*u^p.
\]
If \(p<2\), then
\begin{equation}\label{eq:sub}
u(r)\simeq k^{1/(2-p)}r^{-d/(2-p)},\qquad
 \mu V(r)u(r)^{p-2}\to1\qquad(r\to\infty).
\end{equation}
If \(p=2\), then for \(R\) sufficiently large there is \(C_u\in(0,\infty)\) such that
\[
 \lim_{r\to\infty} r^{(N-1)/2}u(r)
 \exp\left(\int_R^r\sqrt{1-kt^{-d}}\,dt\right)=C_u.
\]
\end{theorem}
\begin{proof}
Fix \(\mu\) and \(u\). All estimates in this proof are taken as \(r\to\infty\).
First suppose \(p<2\). Radial monotonicity and \(u\in L^2\) give \(u(r)=O(r^{-N/2})\). Start with \(\beta=N/2\), so \(p\beta>\alpha\) by \(p>p_-\). If \(\alpha<p\beta<N\), splitting at \(|y|=r/2\) and \(2r\) gives \(V(r)=O(r^{\alpha-p\beta})\). At \(p\beta=N\) one obtains \(O(r^{-d}\log r)\). Since \(u(r)^{Q-2}\to0\), comparison in the exterior with a multiple of a negative power of \(r\) for \(-\Delta+1/2\) improves \(\beta\) to
\[
 \beta'=(2p-1)\beta-\alpha
\]
with an arbitrarily small loss in the logarithmic case. Indeed, \((-\Delta+1/2)u\le \mu V u^{p-1}\) there, and \((-\Delta+1/2)r^{-\gamma}\ge r^{-\gamma}/4\) for large \(r\) and fixed \(\gamma>0\). The gain is at least \(N(p-1)-\alpha>0\) before the loss. Thus after finitely many steps \(p\beta>N\). In particular \(u^p\in L^1\). On \(|y|\le r/2\) dominated convergence gives the potential limit, and on the complement the contribution after multiplication by \(r^d\) is \(O(r^{N-p\beta})\).

Write \(b=2-p\). Since \(b\in(0,1)\),
\[
 (-\Delta+b)u^b=b\mu V+b u^{Q-p}+b(1-b)u^{b-2}|\nabla u|^2\ge b\mu V.
\]
Fix \(0<\xi<b\). Young's inequality gives \(\mu V u^{p-1}\le(p-1)u+b(\mu V)^{1/b}\). Since \(u(r)\to0\) as \(r\to\infty\), we can choose \(R=R(\xi)\) so that \(u(r)^{Q-2}\le\xi\) for \(r\ge R\). Substituting both bounds into \eqref{eq:Q} gives
\[
 (-\Delta+b-\xi)u\le b(\mu V)^{1/b}.
\]
Since \(r^d\mu V(r)\to k\) and \((-\Delta+c)r^{-\gamma}=(c+O(r^{-2}))r^{-\gamma}\) as \(r\to\infty\), for each \(0<\eta<k\) and all sufficiently large \(r\) we have
\[
 (-\Delta+b)\big[(k-\eta)r^{-d}\big]\le b\mu V(r),\qquad
 (-\Delta+b-\xi)\left[\frac{b(k+\eta)^{1/b}}{b-\xi}r^{-d/b}\right]
 \ge b(\mu V(r))^{1/b}.
\]
As in the proof of \eqref{tail}, we correct the boundary values by exponentially decaying terms and apply the exterior comparison principle. Letting \(r\to\infty\) and then \(\eta\downarrow0\), with \(\xi\) fixed, yields
\[
 \liminf_{r\to\infty} r^d u(r)^b\ge k,\qquad
 \limsup_{r\to\infty} r^{d/b}u(r)\le \frac b{b-\xi}k^{1/b}.
\]
Since \(b>0\), the first bound gives \(\liminf_{r\to\infty}r^{d/b}u(r)\ge k^{1/b}\). Letting \(\xi\downarrow0\) in the second bound, we obtain \(r^{d/b}u(r)\to k^{1/b}\) as \(r\to\infty\). Therefore
\[
 \mu V(r)u(r)^{p-2}=\frac{r^d\mu V(r)}{(r^{d/b}u(r))^b}\longrightarrow1
 \quad(r\to\infty),
\]
which proves \eqref{eq:sub}.

If \(p=2\), radial monotonicity and \(u\in L^2\) first give \(V(r)=O(r^{-d})\) by splitting the integral at \(|x-y|=r/2\). For \(0<\sigma<1\) we have \(1-\mu V(r)-u(r)^{Q-2}\ge\sigma^2\) outside a sufficiently large ball. Comparison with \(Ce^{-\sigma r}\) gives \(u(r)=O(e^{-\sigma r})\). The finite first moment yields \(\mu V(r)=kr^{-d}+O(r^{-d-1})\) by the mean value theorem on \(|y|\le r/2\) and exponential decay outside. For \(z(r)=r^{(N-1)/2}u(r)\), one obtains
\[
 z''=(h+h_1)z,\quad h(r)=1-kr^{-d},\quad h_1(r)=O(r^{-d-1}+r^{-2}+u(r)^{Q-2}),\quad h_1\in L^1(R,\infty).
\]
With \(t=\int_R^r\sqrt{h(s)}\,ds\) and \(w=h^{1/4}z\), differentiation gives
\[
 w_{tt}=(1+g)w,\qquad
 g=\frac{h_1}{h}+\frac{h''}{4h^2}-\frac{5(h')^2}{16h^3}.
\]
Since \(h(r)\to1\) and \(h_1,h'',(h')^2\in L^1(R,\infty)\), we have \(g\in L^1(dt)\). A decaying solution is \(e^{-t}v(t)\), where
\[
 v(t)=1+\tfrac12\int_t^\infty(1-e^{2(t-s)})g(s)v(s)\,ds.
\]
Choose \(T\) so large that \(\tfrac12\int_T^\infty|g(s)|\,ds<1\). Then the integral operator on the right is a contraction on \(L^\infty(T,\infty)\). Its fixed point satisfies
\[
 |v(t)-1|\le\tfrac12\|v\|_\infty\int_t^\infty|g(s)|\,ds\to0
 \qquad(t\to\infty).
\]
Reduction of order gives a second solution growing like a positive multiple of \(e^t\). Since \(w(t)>0\) and \(w(t)\to0\) as \(t\to\infty\), only the decaying solution occurs. Thus \(e^tw(t)\to C_u>0\). Since \(h(r)\to1\) as \(r\to\infty\), the change of variables gives the asserted limit.
\end{proof}
For \(N=3\) and \(0<\alpha<1\), we have \(d>1\), so \(\sqrt{1-kr^{-d}}-1=O(r^{-d})\) is integrable at infinity. Hence for \(p=2\) we obtain \(\lim_{r\to\infty} r e^r u(r)\in(0,\infty)\). For \(p<2\) the local multiplier \((p-1)\mu V(r)u(r)^{p-2}\) tends to \(p-1\) as \(r\to\infty\), leaving a positive limiting coefficient \(2-p\) in the local part of the linearization.

\minorheading{Nonradial directions for \texorpdfstring{\(p\le2\)}{p <= 2}}\label{sec:nonradial}
\begin{theorem}[Essential spectrum and nonradial modes]\label{thm:ker}
Assume \eqref{eq:scope} and \(p\le2\). Let \(u\) be a centered positive solution of \eqref{eq:Q}. Define the real linearized operator by
\[
 L\phi=-\Delta\phi+[1-(Q-1)u^{Q-2}-(p-1)\mu V u^{p-2}]\phi -p\mu u^{p-1}(I_\alpha*(u^{p-1}\phi))
\]
Then
\[
 \sigma_{\mathrm{ess}}(L)=[\ell_p,\infty),\qquad
 \ell_p=\begin{cases}2-p,&p<2,\\1,&p=2,\end{cases}
\]
\[
 \ker L=\ker L_{\mathrm{rad}}\oplus
 \operatorname{span}\{\partial_1u,\ldots,\partial_Nu\},\qquad
 \operatorname{ind}(L)=\operatorname{ind}(L_{\mathrm{rad}}).
\]
Here \(L\) is defined by the displayed linearization on \(H^1\) in the sense of forms. For \(p<2\) this assertion does not require a twice continuously differentiable action on a neighborhood in \(H^1\).
\end{theorem}
\begin{proof}
By Theorem~\ref{thm:tail},
\[
 1-(Q-1)u(x)^{Q-2}-(p-1)\mu V(x)u(x)^{p-2}=\ell_p+o(1)
 \qquad (|x|\to\infty).
\]
The coefficient is bounded. Since \(2<s<Q\), the compact multiplication argument in Section~\ref{sec:conv} applies with \(u\) in place of \(U\). Hence \(L-(-\Delta+\ell_p)\) is form compact and \(\sigma_{\rm ess}(L)=[\ell_p,\infty)\).

Moreover, \(-\Delta u\in L^2\) since the coefficient multiplying \(u\) in the equation is bounded, so \(u\in H^2\). Differentiation in distributions gives \(L\partial_i u=0\). In the convolution one uses \(\partial_i(u^p)=pu^{p-1}\partial_i u\in L^{2N/(N+\alpha)}\).

Fix a unit vector \(\omega\), let \(\Pi=\{x\cdot\omega>0\}\) and denote reflection in its boundary by \(\rho\). On the odd subspace the restriction of the integral term to \(\Pi\) has kernel
\[
 p\mu u(x)^{p-1}\big[I_\alpha(x-y)-I_\alpha(x-\rho y)\big]u(y)^{p-1}>0
 \qquad(x,y\in\Pi,\ x\ne y).
\]
The additional local term is invariant under odd extension of the absolute value. Put \(h=-\partial_\omega u\). By radial monotonicity of \(u,V\), \(h\ge0\) and
\[
 (-\Delta+1)h=-\mu(\partial_\omega V)u^{p-1}
       +\big((p-1)\mu V u^{p-2}+(Q-1)u^{Q-2}\big)h\ge0
       \quad\text{in }\Pi .
\]
Since \(h\not\equiv0\), the strong maximum principle gives \(h>0\) on \(\Pi\). As \(\ell_p>0\), the reflection argument in Section~\ref{sec:conv} gives
\[
 \inf\sigma(L_{\rm odd})=0,\qquad
 \ker L_{\rm odd}=\operatorname{span}\{\partial_\omega u\}.
\]
Taking all directions \(\omega\) gives the two assertions on the kernel and the index.
\end{proof}

In particular, for \(p\le2\) a possible loss of nondegeneracy modulo translations can only occur in the radial sector. The positive lower edge of the essential spectrum holds for each fixed \(p\), with no uniform assertion as \(p\uparrow2\).

\minorheading{Bounds on the peak height}\label{sec:unifpeak}
Assume \eqref{eq:scope}. Recall \(a=(N-2)/2\), \(b=1/(2p-2)\). For a centered solution set
\[
 v=\mu^b u,\quad
 P_v=I_\alpha*v^p,\quad \beta=\tfrac{N+\alpha}{2p},\quad
 \gamma=\delta/p,\quad T(r)=r^2 P_v(r)v(r)^{p-2}.
\]
Thus \(a<\beta<N/2\) and \(0<\gamma=2(\beta-a)<2\).
\begin{lemma}[The alternatives for the peak height]\label{peak}
Let \(\mu\to\infty\) along centered solutions of \eqref{eq:Q}. Then
\begin{equation}\label{cap}
 M(v)\lesssim1,\quad v(r)\lesssim r^{-\beta},\quad
 P_v(r)\lesssim\min\{r^{-(N-\alpha)/2},v(0)^{p-\alpha/\beta}\}.
\end{equation}
After extraction either \(H=u(0)\to0\) or \(H\to\infty\). In the latter case put \(k=H^{-1/a}\). Then
\begin{equation}\label{inner}
 \mu^b k^{\beta-a}\lesssim1,\quad \mu k^\delta\lesssim k^\gamma,\qquad
 z(x)=k^a u(kx)\longrightarrow W(x)=
 \left(1+\frac{|x|^2}{N(N-2)}\right)^{-a}
\end{equation}
in \(C^1\) on compact sets. If \(p\ge2\), then \(T(r)\lesssim r^\gamma\).
\end{lemma}
\begin{proof}
Since \(M(v)=\theta\D(v)\), restriction to \(B_r\times B_r\) gives
\(r^{N+\alpha}v(r)^{2p}\lesssim M(v)\). Hence \eqref{eq:tail} gives
\[
 M(v)\lesssim M(v)^{1/p}\int_0^R r^{N-1-2\beta}\,dr\lesssim M(v)^{1/p}.
\]
The convolution of \(|x|^{\alpha-N}\) with \(|x|^{-p\beta}\) is a constant times \(|x|^{\alpha-p\beta}\) since \(\alpha<p\beta<N\). Since \(P_v\) is radially nonincreasing, \(P_v(r)\le P_v(0)\). In the integral for \(P_v(0)\), use \(v(r)\le v(0)\) up to \(v(0)^{-1/\beta}\) and \(v(r)\lesssim r^{-\beta}\) beyond it. This gives \eqref{cap}. For \(p\ge2\) it gives \(T(r)\lesssim r^{2+\alpha-2\beta(p-1)}=r^\gamma\).

Let \(r_0\) be the first radius with \(v(r_0)=v(0)/2\). By \eqref{cap}, \(r_0\lesssim v(0)^{-1/\beta}\). On \([0,r_0]\) the integrated equation gives
\[
 1\lesssim r_0^2\big(H^{2/a}+v(0)^{2p-2-\alpha/\beta}\big)
 \lesssim v(0)^{-2/\beta}H^{2/a}+v(0)^{-\gamma/\beta}.
\]
If \(H\) stays away from zero, \(v(0)\to\infty\). Hence \(v(0)\lesssim H^{\beta/a}\), so \(H\to\infty\) and the first two bounds of \eqref{inner} follow. For \(0<z\le1\) the nonlocal term in the scaled equation is bounded by
\[
 k^2 P_v(0)v(0)^{p-2}z^{p-1}\lesssim
 k^2 v(0)^{(2-\gamma)/\beta}\lesssim k^\gamma.
\]
Thus the integrated radial equation with \(z(0)=1\) and \(z'(0)=0\) yields the stated convergence by uniqueness of the limiting initial value problem.
\end{proof}

\minorheading{Identification of the small solution}\label{sec:smallsolution}
Let \(\mu\to\infty\) along a sequence of centered positive solutions \(u=u_\mu\), and write \(H=u_\mu(0)\).
If \(H\to0\), then the Nehari identity, \eqref{eq:mass} and \eqref{cap} imply
\[
 \|u\|_{H^1}^2\le(H^{Q-2}+\theta^{-1})M(u)\lesssim\mu^{-2b}.
\]
Thus \(J_\mu(u)\to0\). If instead \(H\to\infty\), Fatou's lemma and \eqref{inner} give \(\liminf_{\mu\to\infty} B(u)\ge B(W)=S^{N/2}\). Since \(Q=2N/(N-2)\), the Nehari identity and \eqref{eq:mass} imply
\begin{equation}\label{eq:action}
 J_\mu(u)=\frac{B(u)}{N}+\frac{p-1}{\delta}M(u),
\end{equation}
so \(\liminf_{\mu\to\infty} J_\mu(u)\ge\ct\). If the height and action cutoffs failed to separate the solutions for arbitrarily large \(\mu\), Lemma~\ref{peak} would give a subsequence with either \(H\to0\) or \(H\to\infty\). In the first case both \(H<1\) and \(J_\mu(u)<\ct/2\) eventually hold, and in the second both inequalities are reversed. Thus for all sufficiently large \(\mu\),
\begin{equation}\label{eq:smallexact}
 \pcl=\sols\mathbin{\dot\cup}\soll,\qquad
 \sols=\{u\in\pcl:J_\mu(u)\le\ct/2\}.
\end{equation}
By Theorem~\ref{thm:large} with \(\sigma=\ct/2\) and the existence of a minimizer for large \(\mu\),
\[
 \sols=\{G_\mu\},\quad J_\mu(G_\mu)=m_\mu,\qquad
 \mu^bG_\mu\to U_0\quad\text{in }H^1.
\]
For any fixed \(\sigma\in(0,\ct)\) this same solution is the unique one below \(\ct-\sigma\) for large \(\mu\), since \(m_\mu\to0\).

\paragraph{Radial nondegeneracy for \(p<2\).}
Let \(v=\mu^bG_\mu\) and \(\nu=\mu^{-b(Q-2)}\). We have \(v\to U_0\) in \(X=\Hr\) and \(\mathcal F(v)=\nu v^{Q-1}\ge0\). The case \(v_1=v_2=v\) in \eqref{pure:pairuniform} gives the bound for the pure linearization at \(v\). Writing \(vv\) for this equal pair, we have
\[
 a_{vv}=(p-1)(I_\alpha*v^p)v^{p-2},\qquad
 \mathfrak K_{vv}h=pv^{p-1}\big(I_\alpha*(v^{p-1}h)\big).
\]
In the rescaled equation the additional linearized term satisfies
\[
 \|\nu(Q-1)v^{Q-2}h\|_{X^*}
 \le C\nu\|v\|_Q^{Q-2}\|h\|_X.
\]
Consequently, for sufficiently large \(\mu\),
\[
 \|\mathfrak L_{vv}h-\nu(Q-1)v^{Q-2}h\|_{X^*}
 \ge (c-C\nu\|v\|_Q^{Q-2})\|h\|_X
 \ge \tfrac12 c\|h\|_X .
\]
Thus the rescaled linearization has trivial radial kernel. Since \(\mu\epsmu^{2p-2}=1\) and \(\epsmu^{Q-2}=\nu\), this is also the linearization at \(G_\mu\). Theorem~\ref{thm:ker} now gives the full translation kernel.

Set \(G=G_\mu\). Along the ray through \(G\),
\[
 \left.\frac{d^2}{dt^2}J_\mu(tG)\right|_{t=1}
 =-(Q-2)B(G)-2(p-1)\mu\D(G)<0.
\]
Suppose the negative space had dimension at least two. By continuity of the form and density, there would be a two-dimensional negative subspace of compactly supported smooth variations. Choose a nonzero vector \(h\) in this subspace tangent to the Nehari manifold at \(G\).

Let \(t(s)\) maximize \(J_\mu(t(G+sh))\) over \(t>0\). Since \(G\) lies on the Nehari manifold, uniqueness of the maximum on its ray gives \(t(0)=1\). Positivity of \(G\) on the compact support of \(h\) gives twice continuous differentiability in \((t,s)\) near \((1,0)\). The strictly negative second derivative in \(t\) permits the implicit function theorem. Differentiating the Nehari constraint and using tangency gives \(t'(0)=0\). Since \(J_\mu'(G)=0\),
\[
 0\le\left.\frac{d^2}{ds^2}J_\mu\bigl(t(s)(G+sh)\bigr)\right|_{s=0}
   =\langle\mathcal L_{\mu,G}h,h\rangle<0,
\]
where the first inequality follows from \(J_\mu(G)=m_\mu\). This contradiction proves Theorem~\ref{thm:smallfull}.

For later use define
\[
 I(v)=\tfrac12\|v\|_{H^1}^2-\tfrac1{2p}\D(v),\qquad
 \epsmu=\mu^{-b}.
\]
Under \eqref{eq:scope} the strong convergence gives
\begin{equation}\label{eq:groundexp}
 m_\mu/\epsmu^2=I(\mu^bG_\mu)-\tfrac{\epsmu^{Q-2}}{Q}\|\mu^bG_\mu\|_Q^Q
 \longrightarrow I(U_0)>0.
\end{equation}

Assume \(p<2\). We shall need a bound on the error in \eqref{eq:groundexp}. The estimate for differences also identifies the first correction. Set
\[
 X=\Hr,\qquad v_\mu=G_\mu/\epsmu,\qquad
 \nu=\epsmu^{Q-2},\qquad
 z=\mathcal L_{U_0}^{-1}(U_0^{Q-1})\in X .
\]
The inverse here is the radial inverse from \eqref{pure:reflection}. Since
\(\mathcal F(v_\mu)=\nu v_\mu^{Q-1}\ge0\) for the pure residual and \(\mathcal F(U_0)=0\), \eqref{pure:pairbound} gives
\[
 \|v_\mu-U_0\|_X\le C\nu\|v_\mu\|_Q^{Q-1}=O(\nu).
\]
Write \(\mathfrak L_\mu=\mathfrak L_{12}\) for the pair \(v_\mu,U_0\). By \eqref{pure:pairidentity},
\[
 \mathfrak L_\mu\Big(\frac{v_\mu-U_0}{\nu}-z\Big)
 =v_\mu^{Q-1}-U_0^{Q-1}+(\mathcal L_{U_0}-\mathfrak L_\mu)z .
\]
For fixed \(\psi\in C_c^\infty(\R^N\setminus\{0\})\) radial, the local convergence of \(a_{12}\) and the estimate from the HLS inequality in Lemma~\ref{pure:secant} give
\[
 \|(\mathcal L_{U_0}-\mathfrak L_\mu)\psi\|_{X^*}\to0 .
\]
By \eqref{pure:pairpic}, Cauchy--Schwarz and the uniform \(L^s\) bounds, \(\|\mathfrak L_\mu\|_{X\to X^*}\le C\) for all sufficiently large \(\mu\). Hence
\[
 \limsup_{\mu\to\infty}\|(\mathcal L_{U_0}-\mathfrak L_\mu)z\|_{X^*}
 \le C\|z-\psi\|_X .
\]
By density the left side is zero. Since \(v_\mu\to U_0\) in \(L^Q\), \eqref{pure:pairuniform} yields
\begin{equation}\label{small:response}
 v_\mu=U_0+\nu z+o_{H^1}(\nu)\qquad(\mu\to\infty).
\end{equation}

To pass to the action, put \(h=v_\mu-U_0\) and \(V_0=(I_\alpha*U_0^p)U_0^{p-2}\). Since \(I'(U_0)=0\), \eqref{power} and the HLS inequality give
\begin{align*}
 |I(v_\mu)-I(U_0)|
 &\lesssim \|h\|_X^2+\int V_0 h^2
             +\|v_\mu^p-U_0^p\|_{2N/(N+\alpha)}^2
 \lesssim \nu^2,\\
 \big|B(v_\mu)-B(U_0)\big|
 &\lesssim\big(\|v_\mu\|_Q^{Q-1}+\|U_0\|_Q^{Q-1}\big)\|h\|_Q
 \lesssim\nu .
\end{align*}
Thus
\begin{equation}\label{small:action}
 m_\mu=\epsmu^2 I(U_0)-\frac{\epsmu^Q}{Q}B(U_0)
                +O(\epsmu^{2Q-2})\qquad(\mu\to\infty).
\end{equation}

\minorheading{The local Poho\v zaev inequality}
For the critical Choquard problem on a bounded domain, Gao and Yang \cite{GY} established existence results of Br\'ezis--Nirenberg type. Localized Poho\v zaev identities enter the analysis of single-bubble solutions in Squassina, Yang and Zhao \cite{SYZ}. In the whole space the localization to \(B_r\) leaves an interaction with its complement. Its sign will be used below.

Let \(Y(r)=r^a u(r)\), let a dot denote \(d/d\log r\) and put
\[
 E(r)=\frac{\dot Y(r)^2-a^2Y(r)^2}{2}+\frac{Y(r)^Q}Q
 -\frac{r^2Y(r)^2}2+\frac{T(r)Y(r)^2}{p}.
\]
Writing \(V=I_\alpha*u^p\), the radial equation gives
\[
 E'(r)=-r^{N-1}u(r)^2+\mu r^{N-1}u(r)^p\big[(N/p-a)V(r)+rV'(r)/p\big].
\]
To keep track of the boundary term, write \(h=u^p\) and regularize \(I_\alpha\) by \(K_\varepsilon(x)=c_{N,\alpha}(|x|^2+\varepsilon^2)^{(\alpha-N)/2}\), with the same normalization. Then
\[
 \int_{B_r}h\,x\cdot\nabla(K_\varepsilon*h)
 =-(N-\alpha)\int_{B_r}\int_{\R^N}
 K_\varepsilon(x-y)h(x)h(y)
 \frac{x\cdot(x-y)}{|x-y|^2+\varepsilon^2}\,dy\,dx.
\]
On \(B_r\times B_r\), interchange \(x,y\) and average. The last quotient is replaced by \(|x-y|^2/(2|x-y|^2+2\varepsilon^2)\le1/2\). For \(|x|<r\le |y|\) use
\[
 2x\cdot(x-y)=|x-y|^2+|x|^2-|y|^2\le|x-y|^2.
\]
The negative prefactor therefore gives a lower bound on both parts. As \(\varepsilon\downarrow0\), the convolutions and their first derivatives converge locally. Indeed, near the singularity one transfers the derivative to a compactly supported localization of the density, and away from it one uses dominated convergence. Hence
\[
 \int_{B_r} h\,x\cdot\nabla V\ge-\frac{N-\alpha}{2}\int_{B_r}hV.
\]
Since \(N/p-a-(N-\alpha)/(2p)=\theta\) and \(E(0)=0\), integration gives
\begin{equation}\label{local}
 E(r)\ge\theta\mu\int_0^r s^{N-1}V(s)u(s)^p\,ds-\int_0^r s^{N-1}u(s)^2\,ds.
\end{equation}
In particular, \eqref{inner} and the self-interaction on \(B_k\times B_k\) give
\begin{equation}\label{eq:core}
 E(r)\ge c\mu k^\delta-\int_0^r s^{N-1}u(s)^2\,ds
 \qquad(r\ge k)
\end{equation}
along any sequence with \(H\to\infty\). No bound on \(J_\mu\) has been used.

\begin{lemma}[Sign of the local Poho\v zaev quantity]\label{lem:sign}
Let \(N\ge3\) and \(2\le p<p_+\). For a centered positive solution put
\[
 B_u(r)=\mu V(r)u(r)^{p-2},\qquad
 d\nu(r)=r^{N-1}u(r)^2\,dr,\quad m_0(u)=\frac{M(u)}{|\mathbb S^{N-1}|}.
\]
Then, for every \(r>0\),
\begin{equation}\label{eq:sign}
 \focusmath{E(r)\ \ge\
 \frac{\theta}{m_0(u)}\int_0^r\int_r^\infty
 \big(B_u(s)-B_u(t)\big)\,d\nu(t)\,d\nu(s)\ \ge\ 0.}
\end{equation}
\end{lemma}
\begin{proof}
By Lemma~\ref{lem:rad}, \(u\) is decreasing. Since the convolution of two nonnegative radial nonincreasing functions is nonincreasing in the radius, \(V\) is nonincreasing as well. This follows by writing both factors as integrals of indicators of balls and using the monotonicity of the overlap in the distance between the centers. Thus \(B_u\) is nonincreasing, including at \(p=2\).

Since \(\nu((0,\infty))=m_0(u)\) and \(\theta\mu\D(u)=M(u)\) by \eqref{eq:mass}, \(\theta\int_0^\infty B_u\,d\nu=m_0(u)\). Substitution in \eqref{local} gives
\[
 E(r)\ge \int_0^r(\theta B_u(s)-1)\,d\nu(s) =\frac{\theta}{m_0(u)}\int_0^r\int_0^\infty (B_u(s)-B_u(t))\,d\nu(t)\,d\nu(s).
\]
The integral on \((0,r)^2\) vanishes by antisymmetry. On the remaining region \(s\le r\le t\), the integrand is nonnegative. This proves \eqref{eq:sign}.
\end{proof}

\renewcommand{\runmark}{Concentration in higher dimensions}
\subsection{Concentration in dimensions four and higher}\label{sec:concentration}
For a large solution, write \(k=u(0)^{-1/a}\) and \(z(x)=k^au(kx)\). Since \(M(u)=k^2M(z)\) and \(\D(u)=k^\delta\D(z)\), the mass identity \eqref{eq:mass} becomes
\begin{equation}\label{mass4}
 M(z)=\theta\mu k^{\delta-2}\D(z).
\end{equation}
The limiting bubble \(W\) belongs to \(L^2(\R^N)\) exactly when \(N\ge5\). In dimension four the logarithmic divergence of its mass changes the scale at \(p=\pb\).

\subsubsection{Classification for \texorpdfstring{\(p\ge2\)}{p >= 2}}\label{sec:high}

\minorheading{Uniform decay and the concentration scale}\label{sec:sharpN}
Assume \(N\ge4\) and \(2\le p<p_+\). We consider arbitrary sequences \(\mu\to\infty\) and \(u\in\soll\). By Lemma~\ref{peak}, \(H=u(0)\to\infty\) and \(k=H^{-1/a}\to0\). No bound on the action is imposed.

\begin{lemma}[Uniform decay of every large solution]\label{lem:all}
Let \(N\ge4\), \(2\le p<p_+\) and \(u\in\soll\). Fix \(L\) sufficiently large and \(\rho>0\) sufficiently small. Then for all sufficiently large \(\mu\),
\begin{equation}\label{eq:neckN}
 -r\le\log\frac{r^{2a}u(r)}{(Lk)^{2a}u(Lk)}
 \le C\big(Y(Lk)^{Q-2}+r^\gamma\big)\quad(Lk\le r\le\rho).
\end{equation}
Consequently, with \(\wt=1+|x|\),
\begin{equation}\label{eq:all}
 0<z(x)=k^a u(kx)\lesssim\wt^{2-N},\qquad
 u(r)\le C_\rho k^a e^{-(r-\rho)/2}\quad(r\ge\rho).
\end{equation}
\end{lemma}
\begin{proof}
For fixed \(L\), \eqref{inner} gives \(Y(Lk)\to L^a W(L)\) as \(\mu\to\infty\). Since \(L^aW(L)=O(L^{-a})\) as \(L\to\infty\), we take \(L\) large. Then \(\dot Y(Lk)<0\) for all sufficiently large \(\mu\) by the derivative convergence in \eqref{inner}. By \eqref{eq:sign} and \(T(r)\lesssim r^\gamma\),
\begin{equation}\label{eq:logslope}
 \left(\frac{\dot Y}{Y}\right)^2
 \ge a^2+r^2-\frac{2}{Q}Y^{Q-2}-\frac{2}{p}T
 \ge a^2-C(Y^{Q-2}+r^\gamma).
\end{equation}
Choose \(L\) large and \(\rho\) small so that the last expression is greater than \(a^2/4\) whenever \(Y(r)\le Y(Lk)\) and \(r\le\rho\). Up to a first zero of \(\dot Y\), \(Y\) is decreasing, so \eqref{eq:logslope} rules out such a zero. Hence
\[
 \dot Y/Y\le-a/2,\qquad Y(r)\le Y(Lk)(Lk/r)^{a/2}.
\]
Using the negative square root in \eqref{eq:logslope} and the lower bound from \eqref{base}, we get
\[
 -r\le\frac{d\log(r^{2a}u(r))}{d\log r}
 =a+\dot Y/Y\le C(Y^{Q-2}+r^\gamma).
\]
Integration yields \eqref{eq:neckN}. On \(0\le r\le Lk\) we use \eqref{inner}. Thus
\[
 u(r)\lesssim k^a(k+r)^{-2a}\quad(0\le r\le\rho).
\]

To continue this estimate, recall that \(\beta-a=\theta<1\le a\). By \eqref{inner},
\[
 v(\rho)=\mu^b u(\rho)\lesssim_\rho k^{a-\theta}\longrightarrow0.
\]
The estimate at any smaller fixed radius follows from the same argument. At larger radii use radial monotonicity. Since \(v(y)^p\lesssim |y|^{-p\beta}\) and \(\alpha<p\beta<N\), the function \(|x-y|^{\alpha-N}|y|^{-p\beta}\) is integrable in \(y\) for each fixed \(|x|=\rho>0\). The singularities at \(0\) and \(x\) are separated. Thus dominated convergence gives \(P_v(\rho)\to0\). For \(p=2\) use \(v^{p-2}=1\). Therefore
\[
 \sup_{r\ge\rho}(u^{Q-2}+B_u)(r)
 =u(\rho)^{Q-2}+P_v(\rho)v(\rho)^{p-2}\longrightarrow0.
\]
It follows that \((-\Delta+1/2)u\le0\) outside \(B_\rho\). Comparison with \(u(\rho)e^{-(r-\rho)/2}\) gives \eqref{eq:all}.
\end{proof}

\begin{lemma}[Concentration scale]\label{sharp}
Let \(N\ge4\) and \(2\le p<p_+\). Suppose that \(u\in\soll\) along a sequence \(\mu\to\infty\). Then
\begin{equation}\label{eq:casesN}
 N=4,\quad p\le\pb\qquad\text{or}\qquad N\ge5,\quad p<\pb.
\end{equation}
Moreover,
\begin{equation}\label{sharp4}
 0<z(x)=k^a u(kx)\lesssim\wt^{2-N},\qquad
 \theta\mu k^{\delta-2}\D(W)\simeq
 \begin{cases}
 C_4\log(1/k),&N=4,\\
 M(W),&N\ge5,
 \end{cases}
\end{equation}
where \(C_4=64|\mathbb S^3|\). Moreover \(z\to W\) strongly in \(D^{1,2}\), and in \(H^1\) for \(N\ge5\).
\end{lemma}
\begin{proof}
Since \((N-2)s>N\), \eqref{inner} and \eqref{eq:all} give \(z\to W\) in \(L^s\cap L^Q\) by dominated convergence. Thus \(\D(z)\to\D(W)\) by the HLS inequality. Also \(B(u)\to S^{N/2}\) and \(M(u)\to0\) by \eqref{cap}. The Nehari identity and \eqref{eq:mass} give \(A(u)=B(u)+(\theta^{-1}-1)M(u)\to A(W)\). Together with local convergence this gives strong convergence in \(D^{1,2}\).
For \(N\ge5\) we have \(z\to W\) in \(L^2\) by the same majorant. Thus \eqref{mass4} proves \eqref{sharp4} in that case.

For \(N=4\), put \(l=\log(1/k)\) and \(r_*=1/l\). Then \eqref{eq:neckN} and \(L^2W(L)\to8\) imply
\[
 \lim_{L\to\infty}\limsup_{k\to0}\sup_{Lk\le r\le r_*}|r^2u(r)/k-8|=0.
\]
For fixed \(L\) and \(\rho\), let \(k\downarrow0\). The mass on \(r\le Lk\) is \(O_L(k^2)\). On \(r_*\le r\le\rho\) it is \(O(k^2\log l)\), and beyond \(\rho\) it is \(O_\rho(k^2)\) by \eqref{eq:all}. Integrating on \([Lk,r_*]\) and then letting \(L\to\infty\) gives \(M(z)\simeq C_4 l\). Now \eqref{mass4} proves \eqref{sharp4}.

Finally \(\mu k^{\delta-2}\to\infty\) if \(\delta\le2\). For \(N\ge5\) this contradicts \eqref{sharp4}. For \(N=4\) and \(\delta<2\), \(\mu k^{\delta-2}/l\to\infty\), again impossible. This proves \eqref{eq:casesN}.
\end{proof}

\minorheading{The leading term of the excess action}
Write \(\|\cdot\|=\|\cdot\|_{H^1}\) and \(J_0(w)=\|w\|^2/2-\|w_+\|_Q^Q/Q\).
\begin{lemma}[The radial dilation]\label{lem:adjust}
Let \(N\ge5\), \(k\to0\) and \(f=f_k\in H^1_{\mathrm{rad}}(\R^N)\) with \(\|f-\Wb_k\|_{H^1}=o(1)\). Then there exists \(\lambda\simeq k\) such that
\begin{equation}\label{eq:adjust}
 \|f-\Wb_\lambda\|
 \lesssim\|J_0'(f)\|_{H^{-1}}+\|\Wb_\lambda\|_{H^{-1}}.
\end{equation}
Moreover \(\|\Wb_\lambda\|_{H^{-1}}=o(\lambda)\).
\end{lemma}
\begin{proof}
Set \(Z_\lambda=\lambda\partial_\lambda\Wb_\lambda\). Minimize \(\|\nabla(f-\Wb_\lambda)\|_2\) for \(\lambda\in[k/2,2k]\). Put \(d(t)=\|\nabla(W-\Wb_t)\|_2\). By scaling and minimality,
\[
 d(\lambda/k)\le 2\|\nabla(f-\Wb_k)\|_2=o(1).
\]
The continuous function \(d\) has a positive minimum on \(\{t\in[1/2,2]:|t-1|\ge\eta\}\) for each \(0<\eta<1/2\). Hence \(\lambda/k\to1\). Thus the minimum is interior and
\[
 \int\nabla(f-\Wb_\lambda)\cdot\nabla Z_\lambda=0.
\]
For \(h\) radial with this orthogonality, we claim that for all sufficiently small \(\lambda>0\),
\[
 \|h\|\lesssim\|\mathcal A_\lambda h\|_{H^{-1}},\qquad
 \mathcal A_\lambda=-\Delta+1-(Q-1)\Wb_\lambda^{Q-2}.
\]

In fact, if the estimate failed, we could choose a sequence with \(\|h\|=1\), \(\mathcal A_\lambda h\to0\) in \(H^{-1}\) and \(\lambda\to0\). After scaling, \(\lambda^a h(\lambda\,\cdot)\rightharpoonup h_0\) in \(D^{1,2}\) along a subsequence. Testing against rescaled compactly supported functions gives
\[
 -\Delta h_0=(Q-1)W^{Q-2}h_0,\qquad
 \int\nabla h_0\cdot\nabla Z_1=0.
\]
The radial kernel is spanned by \(Z_1\). Indeed, the potential is smooth and bounded, and the regular radial initial value problem is determined by its value at zero. Differentiation in scale gives the solution \(Z_1\) with \(Z_1(0)=-a\). Hence \(h_0\) is a multiple of \(Z_1\), and the orthogonality gives \(h_0=0\). Put \(\widetilde h(x)=\lambda^a h(\lambda x)\). Local compactness gives \(\widetilde h\to0\) in \(L^2(B_R)\) for fixed \(R\). By the Sobolev inequality,
\[
 \int_{|x|>R} W^{Q-2}\widetilde h^2
 \le \|W^{Q-2}\|_{L^{N/2}(|x|>R)}\|\widetilde h\|_Q^2
 \longrightarrow0\quad(R\to\infty)
\]
uniformly in \(\lambda\). Thus \(\int\Wb_\lambda^{Q-2}h^2=\int W^{Q-2}\widetilde h^2\to0\) as \(\lambda\downarrow0\). Testing by \(h\) now gives
\[
 1=\langle\mathcal A_\lambda h,h\rangle
     +(Q-1)\int\Wb_\lambda^{Q-2}h^2=o(1),
\]
a contradiction. The claim is proved.

Apply this bound to \(h=f-\Wb_\lambda\). Since \(\|h\|=o(1)\) as \(k\downarrow0\), the power remainder is \(o(\|h\|)\) in \(H^{-1}\), uniformly in \(\lambda\), by Sobolev's inequality and scaling. As \(J_0'(\Wb_\lambda)=\Wb_\lambda\), absorption proves \eqref{eq:adjust}. Finally \(\|\Wb_\lambda\|_2=\lambda\|W\|_2\). On \(B_{L\lambda}\) use \(\|\phi\|_{L^2(B_{L\lambda})}\lesssim L\lambda\|\phi\|\) and on the complement use the \(L^2\) tail of \(W\). Thus
\[
 \lambda^{-1}\|\Wb_\lambda\|_{H^{-1}}
 \lesssim L\lambda+\|W\|_{L^2(|x|>L)}\longrightarrow0
\]
by taking \(\lambda\to0\) first and then \(L\to\infty\).
\end{proof}
\begin{lemma}[The scale and the excess action]\label{lem:excess}
Let \(N\ge5\), \(p_-<p<\pb\) and \(u\in\soll\) with \(k=u(0)^{-1/a}\to0\). Suppose \(z=k^a u(k\,\cdot)\to W\) in \(H^1\). Then
\[
 k\simeq\left(\frac{M(W)}{\theta\mu\D(W)}\right)^{1/(\delta-2)},
 \qquad
 J_\mu(u)-\ct\simeq\frac{\delta-2}{2\delta}M(W) k^2.
\]
\end{lemma}
\begin{proof}
The first identity follows from \(M(z)=\theta\mu k^{\delta-2}\D(z)\) and strong convergence. Since \(\|u\|_s=k^\theta\|z\|_s\),
\[
 \|J_0'(u)\|_{H^{-1}}\lesssim\mu\|u\|_s^{2p-1}
 \lesssim k^{2-\theta}=o(k).
\]
Use Lemma~\ref{lem:adjust} to find \(\lambda\simeq k\) with \(\|u-\Wb_\lambda\|=o(k)\). The homogeneous functional
\(E_*(w)=A(w)/2-B(w)/Q\) is stationary at \(\Wb_\lambda\) and has uniformly bounded second derivative on bounded sets of \(D^{1,2}\). Thus
\[
 E_*(u)=\ct+o(k^2),\qquad
 J_\mu(u)=E_*(u)+\left(\frac12-\frac1\delta\right)k^2M(z)
\]
by \eqref{eq:mass}. As \(\delta>2\), this proves the asserted equivalent.
\end{proof}

\minorheading{Uniqueness of the concentrating solution}\label{sec:highcomp}
Assume \eqref{eq:casesN} and \(p\ge2\). Consider two large solutions at the same \(\mu\) satisfying these conditions. Write \(R_t=(-\Delta+t^2)^{-1}\) on \(\R^N\), \(F(z)=(I_\alpha*z^p)z^{p-1}\) and \(\lambda_t=\mu t^\delta\). Order their scales so that \(k_1\ge k_2\) and put
\[
 K=k_1,\qquad L=\log(1/K),\qquad h=\log(k_1/k_2).
\]
Here \(K\to0\) as \(\mu\to\infty\). The rescaled equations and the estimates for the two scales read
\begin{equation}\label{res}
 z_i=R_{k_i}(z_i^{Q-1}+\lambda_{k_i}F(z_i)),\qquad
 \log(1/k_i)\simeq L,\qquad \lambda_t\lesssim Lt^2\quad(k_2\le t\le K).
\end{equation}
For \(N\ge5\), \eqref{sharp4} gives \(k_1/k_2\to1\) since \(\delta>2\). For \(N=4\), \eqref{sharp4} gives \(\log(1/k_2)/L\to1\) for \(\delta=2\). If \(N=4\) and \(\delta>2\), dividing the two scale laws gives
\[
 e^{-(\delta-2)h}=(1+o(1))(1+h/L).
\]
The left side is at most one and \(1+h/L\ge1\). Hence \(e^{-(\delta-2)h}\to1\), so \(h\to0\). When \(\delta=2\) the same comparison gives only \(h=o(L)\). We shall use estimates proportional to \(h\) in both cases. Finally, \(\lambda_t/t^2=\mu t^{\delta-2}\le\mu K^{\delta-2}\lesssim L\) by \(\delta\ge2\) and \eqref{sharp4}.
Choose \(0<\eta<1/4\) with \(4\eta<N-\alpha\) and \((N-2-\eta)s>N\). Define
\[
 \|f\|_X=\sup_x\wt^{N-2-\eta}|f(x)|.
\]
\begin{lemma}[Comparison of rescaled profiles]\label{diff}
Assume \(N\ge4\) and \(2\le p<p_+\). Let \(z_1,z_2\) be centered radial profiles satisfying \eqref{inner}, \eqref{res} and \eqref{sharp4}, with \(z_i(0)=1\). Then for some \(\sigma>0\),
\[
 \|z_1-z_2\|_X\lesssim K^\sigma h.
\]
\end{lemma}
\begin{proof}
Write \(w=z_1-z_2\) and
\[
 A_0=(Q-1)\int_0^1(tz_1+(1-t)z_2)^{Q-2}\,dt\lesssim\wt^{-4}.
\]
By \eqref{sharp4} and \(p\ge2\),
\begin{equation}\label{F}
 |F(z_i)|\lesssim\wt^{2-N-\eta},\qquad
 |F(z_1)-F(z_2)|\lesssim\|w\|_X\wt^{2-N-\eta}.
\end{equation}
Indeed, \(z_i^p\lesssim\wt^{-N}\) and \(|z_1^p-z_2^p|\lesssim\|w\|_X\wt^{-N+\eta}\). Splitting at \(|y|=|x|/2\) and \(2|x|\) gives \(I_\alpha*\langle\cdot\rangle^{-N+\eta}\lesssim\wt^{\alpha-N+\eta}\). Also
\(|z_1^{p-1}-z_2^{p-1}|\lesssim\|w\|_X\wt^{2-N+\eta}\). These estimates prove \eqref{F}.

For \(0<t<1/2\) we use
\begin{equation}\label{supp}
 \|t^2R_t f\|_X\lesssim t^\eta\qquad (|f(x)|\le\wt^{2-N}).
\end{equation}
Indeed, the heat integral bounds the kernel by \(C|x|^{2-N}e^{-ct|x|}\). For \(r=|x|\le1/t\), splitting at \(2(1+r)\) yields
\[
 |R_t f(x)|\lesssim
 \begin{cases}1+\log_+(1/(t(1+r))),&N=4,\\(1+r)^{4-N},&N\ge5.\end{cases}
\]
For \(r>1/t\) use the kernel mass \(t^{-2}\) on \(|y|\ge r/2\) and the exponential bound on \(|y|<r/2\). This gives \(|R_tf(x)|\lesssim t^{-2}r^{2-N}\) and proves \eqref{supp}.
Subtract the equations with the common operator \(-\Delta+K^2\). Since \(K^2-k_2^2\le2K^2h\) and \(0\le\lambda_K-\lambda_{k_2}\le\delta h\lambda_K\), we obtain
\[
 w=R_K(A_0w)+\mathcal R,\qquad
 \|\mathcal R\|_X\lesssim LK^\eta(\|w\|_X+h).
\]
We claim that \(\|w\|_X\lesssim\|\mathcal R\|_X\) along these sequences.

In fact, if the estimate failed, we could pass to a subsequence with \(\|\mathcal R\|_X/\|w\|_X\to0\) as \(K\downarrow0\). Dividing the equation by \(\|w\|_X\) and setting \(\phi=w/\|w\|_X\), we obtain \(\phi=R_K(A_0\phi)+o_X(1)\). Since \(|A_0\phi|\lesssim\wt^{-N-2+\eta}\), the Newton potential bound gives \(|R_K(A_0\phi)|\lesssim\wt^{2-N}\). Put \(\psi=R_K(A_0\phi)\). The uniform local bound on its right side gives compactness of \(\psi\) in \(C^0\) on balls. Also
\[
 \sup_{|x|>R}\wt^{N-2-\eta}|\psi(x)|\le C R^{-\eta}.
\]
Thus local convergence on \(B_R\), followed by \(R\to\infty\), gives
\[
 \psi\to\phi_0\ \text{in }X,\qquad
 \|\phi-\psi\|_X=o(1)\quad\Longrightarrow\quad\|\phi_0\|_X=1.
\]
The limit is radial and solves
\[
 -\Delta\phi_0=(Q-1)W^{Q-2}\phi_0,\qquad \phi_0(0)=0
\]
since \(z_1(0)=z_2(0)=1\). Regularity at the origin gives \(\phi_0'(0)=0\). The radial equation yields
\(\sup_{0\le s\le r}|\phi_0(s)|\le Cr^2\sup_{0\le s\le r}|\phi_0(s)|\).
Thus \(\phi_0(r)=0\) for small \(r\), and ordinary uniqueness away from the origin gives \(\phi_0=0\) everywhere. This contradicts \(\|\phi_0\|_X=1\). The claim is proved.

Combining the claim with the estimate for \(\mathcal R\), we obtain
\[
 \|w\|_X\le C L K^\eta(\|w\|_X+h).
\]
Since \(LK^{\eta/2}\to0\) as \(K\downarrow0\), we absorb the term in \(\|w\|_X\) and obtain \(\|w\|_X\lesssim K^{\eta/2}h\).
\end{proof}
\paragraph{Mass comparison for \(N\ge5\).}
Since \(N\ge5\) and \(\eta<1/4\), we have \(2(N-2-\eta)>N\). Our choice of \(\eta\) also gives \(s(N-2-\eta)>N\). Consequently \(X\hookrightarrow L^2\cap L^s\). By Lemma~\ref{diff} and the Hardy--Littlewood--Sobolev inequality,
\[
 \left|\log\frac{M(z_1)}{M(z_2)}\right|
 +\left|\log\frac{\D(z_1)}{\D(z_2)}\right|\lesssim K^\sigma h.
\]
Both ratios tend to one by Lemma~\ref{sharp}. Taking the quotient of the two identities in \eqref{mass4} gives
\[
 0\le(\delta-2)h
   =\log\frac{M(z_1)\D(z_2)}{M(z_2)\D(z_1)}
   \le CK^\sigma h.
\]
Since \(\delta>2\) and \(K\to0\), we get \(h=0\). Lemma~\ref{diff} now gives \(z_1=z_2\).
\paragraph{The logarithmic mass in dimension four.}
Let \(N=4\). In this dimension \(W\notin L^2\) and the estimate of the shape in \(X\) no longer gives an estimate of the mass. There is a second difficulty. If \(k_1=K\ge k_2\) and \(h=\log(K/k_2)\), the individual equivalents only give
\[
 M(z_1)-M(z_2)
 =-C_4 h+o(\log(1/K))+o(\log(1/k_2)).
\]
The last two errors may exceed \(h\). We need an error proportional to \(h\), including when \(h\to0\). Fix the source at the second solution and vary the parameter of the resolvent. Set \(f=z_2^3\), \(g=F(z_2)\) and
\[
 U(t)=R_t f,\qquad V(t)=\lambda_t R_t g,\qquad k_2\le t\le K.
\]
By \eqref{sharp4}, \(f\to W^3\) in \(L^1\cap L^2\). Use the unitary Fourier transform. Uniformly for \(t\in[k_2,K]\),
\begin{equation}\label{fourier}
 \frac{d}{d\log t}M(U(t))
 =-4\int_{\R^4}\frac{t^2|\widehat f(\xi)|^2}{(|\xi|^2+t^2)^3}\,d\xi
 =-4\int_{\R^4}\frac{|\widehat f(t\zeta)|^2}{(1+|\zeta|^2)^3}\,d\zeta
 =-C_4+o(1).
\end{equation}
Indeed, for each fixed \(R>0\),
\[
 \sup_{\substack{k_2\le t\le K\\|\zeta|\le R}}
 |\widehat f(t\zeta)-\widehat{W^3}(0)|
 \le C\|f-W^3\|_1+
       \sup_{|\xi|\le KR}|\widehat{W^3}(\xi)-\widehat{W^3}(0)|
 \to0\quad(K\downarrow0)
\]
Also
\[
 \sup_{k_2\le t\le K}
 \int_{|\zeta|>R}\frac{|\widehat f(t\zeta)|^2}{(1+|\zeta|^2)^3}\,d\zeta
 \lesssim\|f\|_1^2 R^{-2}\qquad(R\ge1).
\]
Hence the error in \eqref{fourier} is uniform even if \(k_2/K\to0\). The value of the constant follows from
\[
 \widehat{W^3}(0)=(2\pi)^{-2}\int W^3=(2\pi)^{-2}32\pi^2=8,\qquad
 \int_{\R^4}(1+|\zeta|^2)^{-3}\,d\zeta=\tfrac14|\mathbb S^3|.
\]
Thus the limit in \eqref{fourier} is \(-4\cdot 8^2|\mathbb S^3|/4=-64|\mathbb S^3|\).

To estimate the remaining terms, choose \(4/(2+\eta)<q<2\), and let \(\tau=4(1/q-1/2)>0\). For \(t<1/2\),
\begin{equation}\label{norms}
 \|R_t d\|_2\lesssim(1+|\log t|)^{1/2}(\|d\|_1+\|d\|_2),\qquad
 \|t^2R_t d\|_2\lesssim t^\tau\|d\|_q.
\end{equation}
For the first estimate split the Fourier integral at \(|\xi|=1\). For the second apply Young's inequality to the kernel \(t^4R_1(tx,0)\), using \(R_1(\cdot,0)\in L^j\) for \(1\le j<2\) and \(1/j=3/2-1/q\). By \eqref{F}, \(g\) is bounded in \(L^q\). Let a dot denote \(d/d\log t\). Since
\[
 \dot R_t=-2t^2R_t^2,\qquad
 \dot U=-2t^2R_t U,\qquad
 \dot V=\delta V-2t^2R_tV,\qquad
 \|t^2R_t\|_{2\to2}\le1,
\]
the bounds \eqref{res} and \eqref{norms} give, uniformly for \(k_2\le t\le K\),
\[
 \|U\|_2+\|\dot U\|_2\lesssim\sqrt L,\qquad
 \|V\|_2+\|\dot V\|_2\lesssim LK^\tau.
\]
Consequently, by \eqref{fourier},
\begin{align*}
 \left|\frac d{d\log t}M(U+V)+C_4\right|
 &\le\left|\frac d{d\log t}M(U)+C_4\right|
      +2\|\dot U\|_2\|V\|_2+2\|U+V\|_2\|\dot V\|_2\\
 &\le o(1)+C L^{3/2}K^\tau+C L^2K^{2\tau}=o(1)
\end{align*}
uniformly on \([k_2,K]\) as \(K\downarrow0\). At \(K\), \eqref{F}, \eqref{norms} and Lemma~\ref{diff} yield
\[
 \|z_1-U(K)-V(K)\|_2
 \lesssim(\sqrt L+LK^\tau)\|w\|_X\lesssim\sqrt L K^\sigma h,
\]
where \(w=z_1-z_2\) and \(|z_1^3-z_2^3|\lesssim\|w\|_X\wt^{-6+\eta}\). Since \(\|z_1\|_2+\|U(K)+V(K)\|_2\lesssim\sqrt L\),
\[
 \left|M(z_1)-M(U(K)+V(K))\right|
 \le CLK^\sigma h=o(1)h .
\]
We record the comparison used again in Section~\ref{sec:fourfull}. It needs only a uniform \(o(1)\) error in the logarithmic derivative and an \(o(1)h\) error in the mass at \(K\).
Since \(M(U(k_2)+V(k_2))=M(z_2)\),
\[
 \left|M(z_1)-M(z_2)+C_4h\right|
 \le\left(CLK^\sigma+
       \sup_{k_2\le t\le K}\left|\frac d{d\log t}M(U(t)+V(t))+C_4\right|\right)h .
\]
Thus, with no lower bound on \(h\),
\begin{equation}\label{signed}
 M(z_1)-M(z_2)=(-C_4+o(1))h.
\end{equation}
On the other hand, \(X\hookrightarrow L^s\) and the Hardy--Littlewood--Sobolev inequality imply \(|\D(z_1)-\D(z_2)|\lesssim K^\sigma h\). By \eqref{mass4},
\[
 M(z_1)-M(z_2)
 =\theta\mu(K^{\delta-2}-k_2^{\delta-2})\D(z_2)+O(LK^\sigma h)
 \ge-o(1)h.
\]
This contradicts \eqref{signed} if \(h>0\). If \(h=0\), Lemma~\ref{diff} gives \(z_1=z_2\). Thus there is at most one large solution.

\begin{proof}[Proof of Theorem~\ref{thm:count} for \(N\ge4\) and \(p\ge2\)]
Theorem~\ref{thm:smallfull} gives exactly one small solution. Lemma~\ref{sharp} excludes large solutions outside \eqref{eq:casesN}. In the range \eqref{eq:casesN}, Theorem~\ref{thm:main} gives a second solution. Thus at least one solution is large in each case of \eqref{eq:casesN}. The mass comparisons above give at most one. This proves the count. For \(N\ge5\), Lemmas~\ref{sharp} and~\ref{lem:excess} also yield \eqref{eq:mainlimits}--\eqref{eq:excess}.
\end{proof}

\minorheading{The spectral gap at the limiting bubble}\label{sec:indices}
For bounded-domain problems with a slightly subcritical Hartree exponent, Chen and Wang \cite{CW} studied blow-up solutions, and Cingolani, Yang and Zhao \cite{CYZ} analyzed least-energy concentration. Cannone, Cingolani, Yang and Zhao \cite{CCYZ} studied the linearized spectrum at a single bubble. The comparisons in dimensions five and six and the tower construction require the following estimate at the limiting Sobolev bubble.

\begin{lemma}[Spectral gap at the Sobolev bubble]\label{lem:codim}
Let \(N\ge3\), \(a=(N-2)/2\), and let \(X_*\) be the orthogonal complement of
\[
 W,\qquad aW+x\cdot\nabla W,\qquad\partial_{x_1}W,\ldots,\partial_{x_N}W
\]
in \(D^{1,2}(\R^N)\) with respect to the Dirichlet inner product. Then
\begin{equation}\label{eq:spheregap}
 \|\nabla\phi\|_2^2-(Q-1)\int W^{Q-2}\phi^2
 \ge \frac{4}{N+4}\|\nabla\phi\|_2^2\qquad(\phi\in X_*).
\end{equation}
\end{lemma}
\begin{proof}
The proof does not require \(W\in L^2\). Dilate \(W\) to \([N(N-2)]^{(N-2)/4}(1+|x|^2)^{-a}\). In these coordinates let \(\Omega=2/(1+|x|^2)\), let \(\pi\) be inverse stereographic projection onto \(\mathbb S^N\) and write \(\phi=\Omega^a(\psi\circ\pi)\). With \(c_N=N(N-2)/4\), the identities are
\[
 \int|\nabla\phi|^2=\int_{\mathbb S^N}(|\nabla_{\mathbb S^N}\psi|^2+c_N\psi^2),
 \qquad \int W^{Q-2}\phi^2=c_N\int_{\mathbb S^N}\psi^2.
\]
They follow by integration by parts using \(-\Delta\Omega^a=c_N\Omega^{a+2}\) and \(dS=\Omega^N dx\), first for test functions and then by density. The excluded directions correspond to constants and the \(N+1\) coordinate functions. Since the next eigenvalue of \(-\Delta_{\mathbb S^N}\) is \(2(N+1)\), the quotient of the two sides before the constant in \eqref{eq:spheregap} is at least
\[
 \frac{2(N+1)-N}{2(N+1)+c_N}=\frac4{N+4}.
\]
This gives \eqref{eq:spheregap}.
\end{proof}

\subsubsection{Subquadratic powers and the action bound}\label{sec:subhigh}
Since \(u^{p-2}\) increases with the radius for \(p<2\), the sign argument of Lemma~\ref{lem:sign} no longer applies. We use \eqref{eq:core} to bound the concentration scale before imposing any restriction on the action.

\minorheading{An upper bound for the concentration scale}\label{sec:scalecap}
Let \(N\ge4\) and \(p_-<p<\min\{2,p_+\}\). By Theorem~\ref{thm:smallfull} the small solution is unique. For a large solution write \(H=u(0)\) and \(k=H^{-1/a}\).

\begin{lemma}[An upper bound on the scale]\label{excl}
Let \(N\ge4\), \(p_-<p<\min\{2,p_+\}\) and \(u\in\soll\) along a sequence \(\mu\to\infty\). Then
\begin{equation}\label{eq:scalecap}
 \mu k^{\delta-2}\lesssim\ell_N(k),\qquad
 \ell_4(k)=1+\log(1/k),\quad \ell_N(k)=1\quad(N\ge5).
\end{equation}
Consequently all positive solutions are small if \(N=4\) and \(\delta<2\), or \(N\ge5\) and \(\delta\le2\).
\end{lemma}
\begin{proof}
Suppose instead \(\mu k^{\delta-2}/\ell_N(k)\to\infty\). Fix \(L\) large. By \eqref{inner}, \(\dot Y(Lk)<0\) and \(Y(Lk)\lesssim L^{-a}\). We continue the estimate
\begin{equation}\label{fast}
 u(s)\le A k^a(k+s)^{-2a}\qquad(0\le s\le r)
\end{equation}
from \(r=Lk\) to a small fixed \(\rho\). Here \(A\) is a sufficiently large constant independent of \(L\). By \eqref{base}, \(u(s)\gtrsim k^a s^{-2a}\) for \(k\le s\le1\).

First we bound \(T\) under \eqref{fast}. Split \(P_v(r)\) at \(|y|=r/2\). On the outer part, \(v(y)\le C\min\{v(r),|y|^{-\beta}\}\) by \eqref{cap}, radial monotonicity and \eqref{base} applied from \(r/2\) to \(r\). By radial decrease of the convolution with this majorant, the contribution to \(T\) is at most
\[
 C r^2v(r)^{2p-2-\alpha/\beta}\lesssim r^\gamma.
\]
On the inner part, if \(2ap<N\), then \(\int_{B_{r/2}}v^p\lesssim_A r^N v(r)^p\) by \eqref{fast} and the lower bound. Thus its contribution is at most \(C_A r^{2+\alpha}v(r)^{2p-2}\lesssim_A r^\gamma\). If \(2ap\ge N\), the same integral for \(u^p\) is at most \(C_A k^{N-ap}(1+\log(r/k))\). Since \(p-2<0\), it is the lower bound on \(u(r)\) that controls \(u(r)^{p-2}\). In fact,
\[
 \mu r^2 r^{\alpha-N} k^{N-ap}(k^a r^{-2a})^{p-2}
 =\mu k^2r^{\delta-2}.
\]
Hence the inner contribution is bounded by
\[
 C_A\mu k^\delta (r/k)^{\delta-2}(1+\log(r/k))
 \lesssim_A
 \begin{cases}
  k^\gamma(1+\log(1/k)), &\delta\le2,\\
  \mu k^2(1+\log(1/k))r^{\delta-2},&\delta>2.
 \end{cases}
\]
For \(p<2\) we have \(k^2\lesssim M(u)\lesssim\mu^{-1/(p-1)}\) by \eqref{inner} and \eqref{cap}. Thus \(\mu k^2\lesssim k^{4-2p}\), which absorbs the logarithm when \(\delta>2\). Consequently, under \eqref{fast},
\begin{equation}\label{eq:smallT}
 T(r)\lesssim_A r^{\gamma_0}\quad(Lk\le r\le1),\qquad
 \gamma_0=\begin{cases}\gamma/2,&\delta\le2,\\
 \min\{\gamma/2,\delta-2\},&\delta>2.\end{cases}
\end{equation}
The bound \eqref{eq:smallT} so far uses \eqref{fast} but does not require the contradiction hypothesis on \(\mu k^{\delta-2}/\ell_N(k)\).
By \eqref{fast} the mass term in \eqref{eq:core} is at most \(C_A k^2\ell_N(k)\). Thus \(E(r)\ge c'\mu k^\delta\) by the contradiction hypothesis. Consequently,
\[
 (\dot Y/Y)^2\ge a^2-C(Y^{Q-2}+T),\qquad
 \dot Y/Y\le-a/2,\qquad
 \frac{d\log(r^{2a}u(r))}{d\log r}\le C(Y^{Q-2}+T).
\]
Indeed, \(Y\le A L^{-a}\) on this interval, so the negative sign persists for \(L\) large and \(\rho\) small. Integrating the last bound gives
\[
 \log\frac{r^{2a}u(r)}{(Lk)^{2a}u(Lk)}
 \le C Y(Lk)^{Q-2}+C_A\rho^{\gamma_0}.
\]
Choose \(A>8\sup_{t\ge0}(1+t)^{2a}W(t)\), then \(L\) large and \(\rho\) small. The right side is less than \(\log 2\), and \((1+1/L)^{2a}<2\). By \eqref{inner} this strictly improves \eqref{fast} up to \(\rho\), as required. At \(\rho\), \eqref{base} gives \(|\dot Y|\lesssim Y\). Hence
\[
 c'\mu k^\delta\le E(\rho)\lesssim_\rho k^{2a}.
\]
As \(2a\ge2\), this contradicts \(\mu k^{\delta-2}/\ell_N(k)\to\infty\). If \(N\ge5\) and \(\delta\le2\), then \(\mu k^{\delta-2}\ge\mu\). If \(N=4\) and \(\delta<2\), then \(k^{\delta-2}/\ell_4(k)\to\infty\). Hence \eqref{eq:scalecap} rules out \(H\to\infty\) in either case.
\end{proof}

\minorheading{Large solutions in dimensions five and higher}\label{sec:highbelow}
Let \(N\ge5\) and \(p_-<p<\min\{2,p_+\}\). If \(p\ge\pb\), then \(\delta\le2\) and Lemma~\ref{excl} excludes large solutions. Suppose \(p<\pb\). Put
\[
  \epsmu=\mu^{-1/(2p-2)},\qquad \rho=\mu^{-1/(\delta-2)},\qquad v=u/\epsmu.
\]
We let \(\mu\to\infty\), so \(\epsmu,\rho\to0\).
Since \(2<\delta<2p\), we have \(\rho=o(\epsmu)\). By Section~\ref{sec:second}, \(m_\mu\sim \epsmu^2\) and there exists a solution \(T_\mu\) with
\[
  0<J_\mu(T_\mu)-\ct\le C\rho^2=o(m_\mu).
\]
Hence \(T_\mu\in\soll\) by \eqref{eq:smallexact}. For each fixed \(K_*>0\), the inequality \(J_\mu(T_\mu)<\mcut\) follows for large \(\mu\) because \((\mcut-\ct)/m_\mu\to1\).

\paragraph{A single bubble in dimensions five and six.}
Let \(N=5\) or \(N=6\). For small fixed \(c_0>0\) put \(r_*=c_0 k^{1-1/a}\). Start \eqref{fast} at \(Lk\) as before. While it holds, \(E\ge-C_Ak^2\) by \eqref{local}, and \(Y(r)\gtrsim(k/r)^a\) by \eqref{base}. Thus by \eqref{eq:smallT},
\[
 (\dot Y/Y)^2\ge a^2-C_A\big(Y^{Q-2}+r^{\gamma_0}+k^{2-2a}r^{2a}\big).
\]
The last term at \(r_*\) is \(c_0^{2a}\). Choose \(A\) as in Lemma~\ref{excl}, then \(L\) large and \(c_0\) small. Since \(\dot Y(Lk)<0\), we obtain \(\dot Y/Y\le-a/2\). Integration yields
\[
 \log\frac{r^{2a}u(r)}{(Lk)^{2a}u(Lk)}
 \le C_A\big(Y(Lk)^{Q-2}+r^{\gamma_0}+k^{2-2a}r^{2a}\big)
 \qquad(Lk\le r\le r_*).
\]
This strictly improves \eqref{fast} up to \(r_*\). Since \(2-a=(6-N)/2\ge0\), we have \(u(r_*)\lesssim k^{2-a}\lesssim1\). Thus \eqref{cap} gives
\[
 \int_{|x|>r_*}u^Q\le u(r_*)^{Q-2}M(u)\lesssim \epsmu^2=o(1).
\]
On the inner ball, \(r_*/k\to\infty\), so \eqref{fast} and \eqref{inner} give \(B(u)\to S^{N/2}\) by dominated convergence. This conclusion requires no action bound. In dimension five alone we also have \(u(r_*)\lesssim k^{1/2}\). Hence for \(r\ge r_*\), \eqref{eq:scalecap} gives
\begin{equation}\label{eq:fivegain}
 v(r)\lesssim\mu^b k^{1/2}
 \lesssim k^{1/2-(\delta-2)/(2p-2)}
 =k^{(4p-4-\alpha)/(2p-2)}.
\end{equation}
The exponent is positive precisely when \(p>1+\alpha/4\).

\paragraph{Separation of the actions.}
We now return to arbitrary \(N\ge5\). Set
\begin{equation}\label{eq:rate}
 d=2\sig=\min\left\{Q-2,\frac{2p-\delta}{p(\delta-2)}\right\}>0.
\end{equation}
Since \(\theta=\delta/(2p)\) and \(2<\delta<2p\), we have
\[
 1+d\le\frac{(2p-2)\theta}{\delta-2}<\frac{2p-2}{\delta-2},
 \qquad \rho^\theta=\epsmu^{(2p-2)\theta/(\delta-2)}\le\epsmu^{1+d}\quad(\mu\ge1).
\]
Below, \(\|\cdot\|\) denotes the \(H^1\) norm. Write
\[
 F(v)=(I_\alpha*|v|^p)|v|^{p-2}v,\qquad
 R=(-\Delta+1)^{-1},\qquad J_0(w)=\tfrac12\|w\|^2-\tfrac1Q\|w_+\|_Q^Q.
\]
\begin{lemma}[Separation in action]\label{lem:cost}
Let \(N\ge5\), \(p_-<p<\min\{2,\pb\}\) and \(\mu\to\infty\) along large solutions with \(J_\mu(u)\to\ct\). Let \(k=u(0)^{-1/a}\), \(v=u/\epsmu\), and suppose \(v\to V_0\) in \(L^2\) with \(V_0\) a nonzero solution of \eqref{eq:pure}. Then, for some \(C=C(N,\alpha,p)>0\) and all sufficiently large \(\mu\) along this sequence,
\begin{equation}\label{eq:sharpsep}
 J_\mu(u)\ge\ct+m_\mu-C m_\mu^{1+\sig}.
\end{equation}
\end{lemma}
\begin{proof}
By the Nehari identity, \eqref{eq:action}, \eqref{eq:mass} and \eqref{cap}, \(B(u)\to S^{N/2}\) and \(A(u)\to S^{N/2}\). Hence the inner convergence in \eqref{inner} is strong in \(D^{1,2}\). Also \(\|u\|_2=O(\epsmu)\) and \(\|\Wb_k\|_2=O(k)\). Thus \(\|u-\Wb_k\|\to0\).
By Lemma~\ref{excl},
\[
 k\lesssim\rho,\qquad k^\theta\lesssim \rho^\theta\le\epsmu^{1+d}.
\]
By \eqref{eq:pic} and \eqref{eq:mass}, for every \(\phi\in H^1\),
\[
 |J_0'(u)[\phi]|=\mu\left|\int (I_\alpha*u^p)u^{p-1}\phi\right|
 \le(\mu\D(u))^{1/2}\|\phi\|\lesssim \epsmu\|\phi\|.
\]
By Lemma~\ref{lem:adjust} there is \(\lambda_0\simeq k\) with \(\|u-\Wb_{\lambda_0}\|\lesssim \epsmu\). Since \(\|\Wb_{\lambda_0}\|_s=\lambda_0^\theta\|W\|_s\), it follows that \(\|v\|_s\lesssim1\).

\proofstep{The two positive terms.}
Set
\begin{equation}\label{eq:positiveparts}
 g=R F(v),\qquad q=R(u^{Q-1}),\qquad u=q+\epsmu g.
\end{equation}
Both terms are positive. By the HLS inequality and H\"older's inequality, \(\|F(v)\|_{s'}\lesssim\|v\|_s^{2p-1}\lesssim1\). Thus
\[
 \|g\|+\|g\|_t\lesssim1,\qquad
 \frac1t=\frac1{s'}-\frac2N=\frac{a-\theta}{N}.
\]
Here \(1<s'<N/2\) and we used the Newton kernel bound for \(R\). Consequently
\begin{align}
 \|J_0'(q)\|_{H^{-1}}
 &\lesssim \|u^{Q-1}-q^{Q-1}\|_{Q'}
 \lesssim \epsmu\|g u^{Q-2}\|_{Q'}\notag\\
 &\lesssim \epsmu\left(\|g\|_t\|\Wb_{\lambda_0}^{Q-2}\|_{N/(2+\theta)}
       +\|g\|_Q\|u-\Wb_{\lambda_0}\|_Q^{Q-2}\right)
 \lesssim \epsmu^{1+d}.\label{eq:qrate}
\end{align}
Indeed, the bubble norm in the last line is \(O(k^\theta)\), since \(2+\theta<4\). As \(\|q-\Wb_k\|\to0\), another application of Lemma~\ref{lem:adjust} gives \(\lambda\simeq k\) with
\begin{equation}\label{eq:qs}
 \|q-\Wb_\lambda\|=O(\epsmu^{1+d}),\qquad
 \|v-g\|_2+\|v-g\|_s=\epsmu^{-1}(\|q\|_2+\|q\|_s)=O(\epsmu^d).
\end{equation}
Indeed, \(\lambda\simeq k\lesssim\rho\le\rho^\theta\le\epsmu^{1+d}\), so the \(o(\lambda)\) term in Lemma~\ref{lem:adjust} is absorbed by the bound in \eqref{eq:qrate}. Also
\[
 \|\Wb_\lambda\|_2+\|\Wb_\lambda\|_s
 =\lambda\|W\|_2+\lambda^\theta\|W\|_s
 \lesssim\rho^\theta\le\epsmu^{1+d}.
\]
Adding the \(H^1\) error and dividing by \(\epsmu\) gives the second estimate in \eqref{eq:qs}.
Taylor expansion at \(\Wb_\lambda\) yields \(J_0(q)=\ct+O(\epsmu^{2+2d})\), since \(J_0(\Wb_\lambda)=\ct+O(\lambda^2)\) and \(\|J_0'(\Wb_\lambda)\|_{H^{-1}}\lesssim\lambda\).

\proofstep{The interaction.}
The cross term in the \(H^1\) norm satisfies
\[
 0\le \epsmu(q,g)_{H^1}=\epsmu^2\int F(v)(v-g)=O(\epsmu^{2+d}).
\]
Since \(q=R(u^{Q-1})\) and \(u-q=\epsmu g\ge0\), convexity gives
\[
 0\le\int(u^Q-q^Q)\le Q\epsmu\int u^{Q-1}g
 = Q\epsmu(q,g)_{H^1}=O(\epsmu^{2+d}).
\]
Since \(\D(v)-\D(g)=O(\epsmu^d)\) by \eqref{eq:qs} and the HLS inequality, we obtain
\begin{equation}\label{eq:splitaction}
 J_\mu(u)=\ct+\epsmu^2 I(g)+O(\epsmu^{2+d}),\qquad
 \|g\|^2=\int F(v)g=\D(g)+O(\epsmu^d).
\end{equation}
The constants in \eqref{eq:splitaction} depend only on \(N,\alpha,p\). Since \(g\to V_0\ne0\) in \(L^2\), we have \(l=\liminf_{\mu\to\infty}\|g\|>0\). By \eqref{eq:splitaction} and the HLS inequality, \(\|g\|^2\le C_1\|g\|^{2p}+O(\epsmu^d)\), whence \(l\ge C_1^{-1/(2p-2)}\). Thus \(\D(g)\) is bounded away from zero independently of \(V_0\) for all sufficiently large \(\mu\) along the sequence. The maximum of \(I(tg)\) on \(t>0\) occurs at \(t_g=(\|g\|^2/\D(g))^{1/(2p-2)}=1+O(\epsmu^d)\). Therefore
\[
 m_\mu\le\max_{t>0}J_\mu(\epsmu tg)\le \epsmu^2 I(t_g g)
 =\epsmu^2 I(g)+O(\epsmu^{2+2d}).
\]
Use \(m_\mu\sim \epsmu^2\) and \(d=2\sig\) to obtain \eqref{eq:sharpsep}.
\end{proof}
\paragraph{Exterior limits.}
Lemma~\ref{peak} applies unchanged. On annuli the equation for \(v\) and \eqref{cap} give \(C^1\) compactness. Since \(v(r)\lesssim r^{-N/2}\) by its mass bound, convolution with \(|x|^{-Np/2}\) yields
\[
 P_v(r)\lesssim r^{\alpha-Np/2},\qquad
 \int_{|x|>R}P_vv^p\lesssim R^{N+\alpha-Np}.
\]
Here \(\alpha<Np/2<N\) and \(N+\alpha-Np<0\). Test the equation by \(v\) times the square of a cut-off vanishing on \(B_R\) and equal to one outside \(B_{2R}\). Since \(u^{Q-2}\le1/2\) on \(|x|\ge R\) for large \(R\), we obtain
\[
 \int_{|x|>2R}(|\nabla v|^2+v^2)\lesssim R^{-2}+R^{N+\alpha-Np}.
\]
At zero \(\int_{B_r}v^2\lesssim r^{N-2\beta}\). Thus \(v\to V_0\) strongly in \(L^2\) along a subsequence. Dominated convergence in the potential integral at fixed \(x\ne0\) follows from \eqref{cap} and \(\alpha<p\beta<N\). Hence \(V_0\) solves \eqref{eq:pure} off the origin if nonzero. By \eqref{base}, \(|V_0'(r)|\lesssim r^{-1-\beta}\) at zero. Since \(\beta<N-2\), its radial flux vanishes there.

If \(V_0(r)\lesssim r^{-d}\) near zero with \(0\le d\le\beta\), splitting the convolution at \(r/2\), \(2r\) and \(1\) gives, for \(0<r<1/2\),
\[
 P_{V_0}(r)\lesssim1+|\log r|+r^{\alpha-pd}.
\]
Consequently \(P_{V_0}(r)V_0(r)^{p-1}\lesssim r^{-d-2+\gamma/2}\) since
\(2+\alpha-(2p-2)d\ge\gamma\) and \(p<2\). Integrating the radial equation gives \(|V_0'(r)|\lesssim r^{-1-d+\gamma/2}\). Hence for \(d\ge\gamma/2\) the exponent \(d\) can be decreased by \(\gamma/4\), including the logarithmic case. For smaller \(d\) it gives boundedness. Applying the derivative bound once more with \(d=0\) gives finite Dirichlet energy near zero. In particular, \(\int_0^1r^{N-1}|V_0'(r)|^2\,dr<\infty\). At infinity, \(V_0\in L^2\) and the bound in \eqref{cap} give \(V_0\in L^s(\R^N)\), since \(V_0\) is now bounded. Test the equation off zero by \(\chi^2 V_0\), where \(\chi\) vanishes on \(B_1\), equals one on \(2<|x|<R\), and vanishes for \(|x|>2R\), with \(|\nabla\chi|\le C\). The HLS inequality gives
\[
 \int_{2<|x|<R}|\nabla V_0|^2\lesssim \|V_0\|_2^2+\D(V_0)
\]
uniformly in \(R>2\). Thus \(V_0\in H^1\). For \(\psi\in C_c^\infty(\R^N)\), integrate by parts on \(\{|x|>\eta\}\). The boundary term is bounded by
\(C\|\psi\|_\infty\eta^{N-1}|V_0'(\eta)|=o(1)\) as \(\eta\downarrow0\). Passing to the limit gives \eqref{eq:pure} in the weak sense on \(\R^N\).
Fix \(K_*>C(N,\alpha,p)\) as in \eqref{eq:sharpsep} and take \(u\in\soll\) with \(J_\mu(u)\le\mcut\). By \eqref{inner} and \eqref{eq:action}, \(\ct\le\liminf_{\mu\to\infty}J_\mu(u)\le\limsup_{\mu\to\infty}J_\mu(u)\le\ct\). If \(V_0\ne0\), comparison of Lemma~\ref{lem:cost} with \eqref{eq:edge} gives \(K_*\le C\), a contradiction. Thus every subsequential limit of \(u/\epsmu\) in \(L^2\) vanishes. By \eqref{eq:action},
\begin{equation}\label{eq:zeroV}
 B(u)\to S^{N/2},\qquad \|u\|_2=o(\epsmu).
\end{equation}

In dimension five, when \(p>1+\alpha/4\), we have already obtained \(B(u)\to S^{N/2}\) without an action bound. By \eqref{eq:fivegain}, \(V_0=0\) for every such sequence. Thus \eqref{eq:zeroV} holds for all large solutions in that case.
\minorheading{Uniqueness under the action bound}\label{sec:window}
\paragraph{Strong convergence on the common scale.}
Assume \eqref{eq:zeroV} along a sequence \(\mu\to\infty\). Put \(t=\|u\|_2\), \(y=t^a u(t\,\cdot)\) and \(F(y)=(I_\alpha*y^p)y^{p-1}\). Then \(\|y\|_2=1\), \(k\lesssim t\) and
\begin{equation}\label{eq:commonG}
 y=R_t(y^{Q-1})+\mu t^\delta R_t F(y),\qquad R_t=(-\Delta+t^2)^{-1}.
\end{equation}
Set \(1/q=1/2+p-1-\alpha/N\). We have \(0<p-1-\alpha/N<2/N\). Indeed, use \(p<\pb\) if \(\alpha\le N-2\) and \(p<2\) otherwise. Thus \(1<q<2\). The HLS inequality with exponent \(2/p\) and H\"older's inequality give \(\|F(y)\|_q\lesssim\|y\|_2^{2p-1}=1\). Young's inequality for the rescaled resolvent kernel yields
\begin{equation}\label{eq:gainG}
 \|t^2R_t f\|_2\lesssim t^{N(1/q-1/2)}\|f\|_q,\qquad
 \|\mu t^\delta R_t F(y)\|_2\lesssim\mu t^{2p-2}=(t/\epsmu)^{2p-2}=o(1).
\end{equation}
Here \(R_1(\cdot,0)\in L^j\) for \(1\le j<N/(N-2)\) and \(1/j=3/2-1/q\).

For \(\lambda>0\) write \(\Wb_\lambda=\lambda^{-a}W(\cdot/\lambda)\). With \(\lambda=k/t\), the Nehari identity, \eqref{inner}, \eqref{eq:mass} and \eqref{eq:zeroV} imply \(\|\nabla(y-\Wb_\lambda)\|_2\to0\). In particular \(\|y-\Wb_\lambda\|_Q\to0\). Set \(m=2N/(N+4)>1\). The Newton potential bound gives \(\|R_t f\|_2\lesssim\|f\|_m\) uniformly. If \(\lambda\to0\), interpolation between \(L^2\) and \(L^Q\) gives
\[
 \|y-\Wb_\lambda\|_{m(Q-1)}\to0,\qquad
 \|\Wb_\lambda^{Q-1}\|_m=\lambda\|W^{Q-1}\|_m\to0
\]
since \(2<m(Q-1)<Q\). By \eqref{eq:commonG}--\eqref{eq:gainG},
\[
 1=\|y\|_2\le C\|y^{Q-1}\|_m+o(1)\longrightarrow0,
\]
a contradiction. Thus, after extraction, \(\lambda\to\lambda_*>0\). The same interpolation gives \(y^{Q-1}\to \Wb_{\lambda_*}^{Q-1}\) in \(L^m\). Since \(R_t(-\Delta \Wb_{\lambda_*})\to \Wb_{\lambda_*}\) in \(L^2\) by Plancherel, we have
\[
 \|y-\Wb_{\lambda_*}\|_2\le C\|y^{Q-1}-\Wb_{\lambda_*}^{Q-1}\|_m
 +\|R_t(-\Delta\Wb_{\lambda_*})-\Wb_{\lambda_*}\|_2+o(1)\to0.
\]
Together with the gradient convergence this gives \(y\to\Wb_{\lambda_*}\) strongly in \(H^1\).

Consequently \(k^a u(k\,\cdot)\to W\) strongly in \(H^1\). The mass identity gives \eqref{eq:maink} for this solution. Thus, on the common scale,
\begin{equation}\label{eq:bubbleG}
 Z=\rho^a u(\rho\,\cdot)\longrightarrow \Wb_\kappa\quad\text{in }H^1,\qquad
 \kappa=\left(\frac{M(W)}{\theta\D(W)}\right)^{1/(\delta-2)}.
\end{equation}

\paragraph{Pointwise bounds on the common scale.}
We claim that
\begin{equation}\label{eq:Zdec}
 Z(r)\lesssim(1+r)^{2-N},\qquad
 Z(r)\gtrsim_R(1+r)^{2-N}\quad(0\le r\le 2R/\rho)
\end{equation}
for each fixed \(R>1\).

In fact, \eqref{inner} and \(k/\rho\to\kappa\) give \(Z(1)\to\Wb_\kappa(1)>0\). Use monotonicity for \(r\le1\) and \eqref{base} starting at the physical radius \(\rho\) for \(r\ge1\). For the upper bound start with \(Z(r)\lesssim(1+r)^{-N/2}\) by monotonicity, the mass bound and \(\rho/k\to1/\kappa\). Suppose \(Z(r)\lesssim(1+r)^{-d}\) with \(N/2\le d\le N-2\). Splitting the Riesz integral as above gives
\[
 F(Z)(r)\lesssim (1+r)^{-b_d}(1+\log(2+r)),\qquad
 b_d=\min\{pd,N\}-\alpha+d(p-1).
\]
We have
\[
 b_d-d\ge\min\{N(p-1)-\alpha,4-\delta\}>0,\qquad
 (Q-1)d-2-d\ge 4/(N-2).
\]
For \(0<f<N\) the bound
\(\rho^2R_\rho[(1+|\cdot|)^{-f}](x)\lesssim(1+|x|)^{-f}\)
follows by splitting at \(|y|=|x|/2\). On the inner ball use
\(C\rho^2 |x|^{2-N}e^{-c\rho|x|}\) for the kernel and on its complement use its unit mass after multiplication by \(\rho^2\). For the local term the radial Newton formula gives
\[
 \big(R_\rho Z^{Q-1}\big)(r)\lesssim(1+r)^{-\min\{N-2,(Q-1)d-2\}},
\]
with a factor \(1+\log(2+r)\) only if \((Q-1)d=N\). Apply these estimates to
\(Z=R_\rho Z^{Q-1}+\rho^2 R_\rho F(Z)\). Choose \(\zeta>0\) smaller than half of both lower bounds for the gains above. Set \(d'=\min\{d+\zeta,N-2\}\). Since \(b_d>d'\), the logarithmic factor in the bound for \(F(Z)\) is absorbed by the excess power. Apply the resolvent estimate with \(f=d'<N\). For the local term, equality \((Q-1)d=N\) implies \(d'<N-2\), so the logarithm is absorbed here too. Thus each step replaces \(d\) by \(d'\), and after finitely many steps we reach \(N-2\). The claim is proved.

Since \(p-2<0\), the lower bound for \(Z\) controls \(Z^{p-2}\) from above. Hence for some \(\xi>0\),
\begin{equation}\label{eq:localcoef}
 (I_\alpha*Z^p)(r)Z(r)^{p-2}\lesssim_R(1+r)^{-\xi}\qquad (r\le 2R/\rho)
\end{equation}
by the preceding estimate with \(d=N-2\) and the lower bound in \eqref{eq:Zdec}.

\paragraph{Uniqueness.}
Suppose that along a sequence \(\mu\to\infty\) two distinct large solutions at each \(\mu\) satisfy \eqref{eq:zeroV}. Their profiles \(Z_1,Z_2\) satisfy \eqref{eq:bubbleG} and \eqref{eq:Zdec}. Put \(l=\|Z_1-Z_2\|_{H^1}\), \(w=(Z_1-Z_2)/l\) and \(P_i=I_\alpha*Z_i^p\). Along a subsequence \(w\rightharpoonup w_0\) in \(H^1\). The difference equation is
\begin{equation}\label{eq:dwG}
 (-\Delta+\rho^2)w=A_0w+\rho^2(Dw+E),
 \qquad A_0=(Q-1)\int_0^1(\tau Z_1+(1-\tau)Z_2)^{Q-2}\,d\tau.
\end{equation}
On \(w>0\) use
\[
 D=P_2\frac{Z_1^{p-1}-Z_2^{p-1}}{Z_1-Z_2}
 \le(p-1)P_2Z_2^{p-2},\qquad E=Z_1^{p-1}(P_1-P_2)/l.
\]
On \(w<0\) use \(P_1\) and \(Z_2^{p-1}\) in the corresponding positions. On \(w=0\) take \(D=0\) and the same expression for \(E\). By the HLS inequality with exponent \(2/p\),
\[
 \|E\|_q\lesssim(\|Z_1\|_2+\|Z_2\|_2)^{2p-2}\|w\|_2\lesssim1.
\]
By \eqref{eq:localcoef}, \(D\) is locally bounded uniformly in \(\rho\). Also \(A_0\to(Q-1)\Wb_\kappa^{Q-2}\) in \(L^{N/2}\). Thus
\[
 -\Delta w_0=(Q-1)\Wb_\kappa^{Q-2}w_0.
\]
The regular radial kernel is generated by \(\partial_\kappa \Wb_\kappa\), by differentiation and uniqueness of the radial initial value problem. The identities \(M(Z_i)=\theta\D(Z_i)\) imply
\[
 \big(M-\theta\D\big)'(\Wb_\kappa)[w_0]=0
\]
as follows. Set \(B_0(Z)=M(Z)-\theta\D(Z)\) and \(Z_\tau=(1-\tau)Z_2+\tau Z_1\). By \eqref{eq:bubbleG} the entire segment tends to \(\Wb_\kappa\) in \(H^1\), uniformly in \(\tau\). Thus
\[
 \left|\frac{B_0(Z_1)-B_0(Z_2)}{l}-B_0'(\Wb_\kappa)[w]\right|
 \le\sup_{0\le\tau\le1}\|B_0'(Z_\tau)-B_0'(\Wb_\kappa)\|_{H^{-1}}\longrightarrow0.
\]
The quotient vanishes. Passing to the weak limit gives \(B_0'(\Wb_\kappa)[w_0]=0\). By \eqref{eq:bubbleG}, \(\theta\kappa^{\delta-2}\D(W)=M(W)\). Since
\[
 \left.\frac{d}{d\lambda}\left(\lambda^2M(W)-\theta\lambda^\delta\D(W)\right)\right|_{\lambda=\kappa}
 =(2-\delta)\kappa M(W)\ne0,
\]
we have \(w_0=0\).

It remains to exclude loss of the \(L^2\) norm. Put \(\mathcal E_\rho(f)=\|\nabla f\|_2^2+\rho^2\|f\|_2^2\). The positive solution inequality for \(Z_i\) applied to the corresponding positive and negative parts gives, for any bounded smooth cut-off \(\chi\) with bounded gradient,
\[
 \rho^2\int D\chi^2 w^2\le(p-1)\mathcal E_\rho(\chi w).
\]
Since \(2<s=2Np/(N+\alpha)<Q\), radial compactness yields \(w\to0\) in \(L^s\). Put \(Z_+=Z_1+Z_2\). We have \(|E|\le pZ_+^{p-1}\big(I_\alpha*(Z_+^{p-1}|w|)\big)\). Hence, uniformly for \(0\le\chi\le1\), the HLS inequality and H\"older's inequality give
\[
 \left|\int E\chi^2 w\right|
 \lesssim\big\|Z_+^{p-1}w\big\|_{2N/(N+\alpha)}^2
 \le\|Z_+\|_s^{2p-2}\|w\|_s^2=o(1).
\]
Testing \eqref{eq:dwG} by \(\chi^2w\) now yields
\begin{equation}\label{eq:cutG}
 (2-p)\mathcal E_\rho(\chi w)
 \le\int A_0\chi^2w^2+\int|\nabla\chi|^2 w^2+o(\rho^2).
\end{equation}
For \(\chi=1\), \(\int A_0w^2=o(1)\) by local compactness and \(L^{N/2}\) convergence. Hence \(\|\nabla w\|_2\to0\). Next take \(\chi=0\) inside \(B_{R/\rho}\), \(\chi=1\) outside \(B_{2R/\rho}\) and \(|\nabla\chi|\lesssim\rho/R\). By the small \(L^{N/2}\) norm of \(A_0\) on this exterior, absorb the first term by Sobolev's inequality. It follows that
\[
 \limsup_{\rho\to0}\|w\|_{L^2(|x|>2R/\rho)}\lesssim R^{-1}.
\]

For the interior take \(\psi=1\) on \(B_{R/\rho}\), supported in \(B_{2R/\rho}\), with derivatives of orders \(j=1,2\) bounded by \(C(\rho/R)^j\). Then
\[
 \psi w=R_\rho\big(A_0\psi w+\rho^2\psi(Dw+E)
 -2\operatorname{div}(w\nabla\psi)+w\Delta\psi\big).
\]
Fix \(R\) and choose an auxiliary radius \(L>1\) independent of \(\rho\). Since \(1/m=2/N+1/2\), we have
\[
 \|A_0\psi w\|_m\le C\|w\|_{L^2(B_L)}
   +\|A_0\|_{L^{N/2}(|x|>L)}\|w\|_2,\qquad
 \|\psi Dw\|_2\le C_R\big(\|w\|_{L^2(B_L)}+L^{-\xi}\big).
\]
Use \(\rho\to0\) first and then \(L\to\infty\). Local compactness, strong \(L^{N/2}\) convergence of \(A_0\) and \eqref{eq:localcoef} make both bounds tend to zero. The uniform \(L^m\)-to-\(L^2\) resolvent bound applies to the first term, and \(\|\rho^2R_\rho\|_{2\to2}\le1\) to the second. For the remaining nonlocal term \eqref{eq:gainG} gives
\(\|\rho^2 R_\rho(\psi E)\|_2\lesssim\rho^{N(1/q-1/2)}\|E\|_q=o(1)\).
For the cut-off terms use
\(\|R_\rho\|_{2\to2}\le\rho^{-2}\) and \(\|R_\rho\operatorname{div}\|_{2\to2}\le1/(2\rho)\) by Plancherel. Thus
\[
 \limsup_{\rho\to0}\|w\|_{L^2(B_{R/\rho})}\lesssim R^{-1}+R^{-2}.
\]
Use the exterior estimate with \(R/2\), then send \(R\to\infty\). This gives \(\|w\|_2\to0\), contradicting \(\|w\|_{H^1}=1\). Thus two distinct large solutions cannot both satisfy \eqref{eq:zeroV} along a sequence \(\mu\to\infty\).

Since \(J_\mu(T_\mu)<\mcut\), this uniqueness and Theorem~\ref{thm:smallfull} give \eqref{eq:winall}. In dimension five, \eqref{eq:fivegain} gives \eqref{eq:zeroV} for every large solution when \(1+\alpha/4<p<\min\{2,\pb\}\), so the action bound can be omitted. For \(p\ge\pb\), Lemma~\ref{excl} excludes large solutions. Finally, \eqref{eq:bubbleG} and Lemma~\ref{lem:excess} give \eqref{eq:mainlimits}--\eqref{eq:excess} for \(T_\mu\). This proves Theorem~\ref{thm:whole}.

\minorheading{The outer profile below the second critical level}\label{sec:background}
\begin{proof}[Proof of Proposition~\ref{prop:background}]
Let \(u\ne G_\mu,T_\mu\) be a sequence as in the proposition, with \(\mu\to\infty\). By Theorem~\ref{thm:smallfull} it consists of large solutions. For \(N\ge7\), Theorem~\ref{thm:large} and the strict upper bound on the limiting action leave only one bubble. For \(N=5,6\) the same conclusion holds without an action restriction by the estimate preceding \eqref{eq:fivegain} and \eqref{eq:action}. Thus
\[
 J_\mu(u)\to\ct,\qquad B(u)\to S^{N/2}.
\]
Set \(v=u/\epsmu\) and \(d=2\sig\) as in \eqref{eq:rate}. By the exterior compactness proved after Lemma~\ref{lem:cost}, we can extract a subsequence such that
\[
 v\to V_0\quad\text{in }L^2,\qquad
 V_0\in H^1_{\rm rad}(\R^N),\qquad
 -\Delta V_0+V_0=(I_\alpha*V_0^p)V_0^{p-1}.
\]
If \(V_0=0\), then \eqref{eq:zeroV} holds. The comparison in Section~\ref{sec:window} gives \(u=T_\mu\), a contradiction. Thus \(V_0>0\) by the strong maximum principle. By Theorem~\ref{thm:pure}\textup{(i)}, \(V_0=U_0\). Since every convergent subsequence has the same limit, \(v\to U_0\) in \(L^2\).

Write \(g=RF(v)\) and \(q=R(u^{Q-1})\) as in \eqref{eq:positiveparts}. By \eqref{eq:qs} in the proof of Lemma~\ref{lem:cost}, there is a scale \(\lambda\simeq k\) such that
\begin{equation}\label{eq:outererrors}
 v=g+h,\quad h=q/\epsmu\ge0,\quad
 \|h\|_2+\|h\|_s=O(\epsmu^d),\qquad
 \|q-\Wb_\lambda\|_{H^1}=O(\epsmu^{1+d}).
\end{equation}
The sequence \(g\) is bounded in \(H^1\) and tends to \(U_0\) in \(L^2\), hence in \(L^s\). Thus \(v\to U_0\) in \(L^s\), and \(g=RF(v)\to U_0\) in \(H^1\) by the HLS inequality.

\proofstep{Quantitative convergence of the outer term.}
We claim that \(\|g-U_0\|_{H^1}=O(\epsmu^d)\) as \(\mu\to\infty\).

In fact, if this estimate failed, then after passing to a subsequence we would have
\[
 t=\|g-U_0\|_{H^1},\quad t/\epsmu^d\to\infty,\quad
 w=(g-U_0)/t\rightharpoonup w_0\quad\text{in }H^1.
\]
Since \(\|w\|_{H^1}=1\), radial compactness gives \(w\to w_0\) in \(L^s\). By \eqref{eq:outererrors},
\[
 \frac{\|h\|_2+\|h\|_s}{t}\lesssim\frac{\epsmu^d}{t}\to0.
\]
Hence
\((v-U_0)/t=w+h/t\to w_0\) in \(L^s\). Put \(P_f=I_\alpha*f^p\).
Since \(g\to U_0\) uniformly on compact annuli and \(v\ge g\), the divided local powers are bounded there as multipliers of \((v-U_0)/t\). Along a subsequence they converge almost everywhere to the derivative at \(U_0\). Also
\[
 \frac{v^p-U_0^p}{t}\to pU_0^{p-1}w_0
 \quad\text{in }L^{2N/(N+\alpha)}.
\]
Arguing as in the proof of Lemma~\ref{pure:secant}, we can pass to the limit in \((-\Delta+1)w=(F(v)-F(U_0))/t\) on annuli and then use the zero \(H^1\) capacity of the origin. Hence
\[
 w_0\in\ker\mathcal L_{U_0}\cap\Hr=\{0\}
\]
by Theorem~\ref{thm:pure}\textup{(ii)}.

Test the equation by \(w\). On \(\{w>0\}\), \(v\ge g>U_0\). The local term, with \(P_{U_0}\) fixed, is at most
\[
 (p-1)\int P_{U_0}U_0^{p-2}w_+^2
 +(p-1)\|P_{U_0}U_0^{p-2}\|_\infty\|h/t\|_2\|w_+\|_2
 \le(p-1)\|w_+\|_{H^1}^2+o(1).
\]
On \(\{w<0\}\) keep \(P_v\) fixed. If \(v\ge U_0\), the local contribution is nonpositive. If \(v<U_0\), then \(0<U_0-v\le U_0-g\), so concavity and the rescaled form of \eqref{eq:pic} for \(v\) (using \(\mu\epsmu^{2p-2}=1\)) yield the bound
\[
 (p-1)\int P_v v^{p-2}w_-^2\le(p-1)\|w_-\|_{H^1}^2.
\]
The remaining terms are \(o(1)\) by the HLS inequality, since
\(\|(v^p-U_0^p)/t\|_{2N/(N+\alpha)}\to0\).
Adding the estimates on the two sign sets and using \(\|w\|_{H^1}=1\), we obtain \(1\le p-1+o(1)\) as \(\mu\to\infty\). This contradicts \(p<2\). The claim is proved.

Since \(u=q+\epsmu g\), \eqref{eq:outererrors} now gives \eqref{eq:bgprofile}.

\proofstep{Action comparison.}
By \eqref{power} at \(U_0\), boundedness of \(P_{U_0}U_0^{p-2}\) and the HLS inequality,
\[
 |I(g)-I(U_0)|\lesssim\|g-U_0\|_{H^1}^2.
\]
Indeed, the linear terms cancel, the local remainder is bounded by a constant times \(\int P_{U_0}U_0^{p-2}(g-U_0)^2\), and the self-interaction of \(g^p-U_0^p\) is \(O(\|g-U_0\|_s^2)\). Hence \eqref{eq:splitaction} gives
\(J_\mu(u)=\ct+\epsmu^2 I(U_0)+O(\epsmu^{2+d})\).
Combining this with \eqref{small:action} gives
\[
 \frac{J_\mu(u)-\ct-m_\mu}{\epsmu^2}
 =O(\epsmu^d)+\frac{\epsmu^{Q-2}}{Q}B(U_0)+O(\epsmu^{2Q-4}).
\]
Since \(d\le Q-2\) and \(m_\mu\sim \epsmu^2\), this proves \eqref{eq:bgaction}.
\end{proof}

\begin{proof}[Proof of \eqref{eq:outerpair} and Corollary~\ref{cor:masscut}]
If \(u_\mu\ne T_\mu\), then \eqref{eq:bgprofile} and \eqref{eq:bgaction} give
\[
 \left\|\frac{u_\mu-\Wb_{\lambda_\mu}}{\epsmu}-U_0\right\|_{H^1}
       =O(\epsmu^{2\sig}),\qquad
 \frac{J_\mu(u_\mu)-\ct}{m_\mu}=1+O(m_\mu^\sig).
\]
If \(u_\mu=T_\mu\), put \(k_T=T_\mu(0)^{-1/a}\). Since \(2<\delta<2p\), \eqref{eq:maink} gives
\[
 k_T\sim\mu^{-1/(\delta-2)}=o(\epsmu).
\]
By \eqref{eq:mainlimits}, the hypotheses of Lemma~\ref{lem:excess} hold. Arguing as in its proof, we can choose \(\lambda_\mu\simeq k_T\) such that
\[
 \|T_\mu-\Wb_{\lambda_\mu}\|_{H^1}=o(k_T)=o(\epsmu),\qquad
 \frac{J_\mu(T_\mu)-\ct}{m_\mu}=O(k_T^2/\epsmu^2)=o(1),
\]
where we used \eqref{eq:excess} and \eqref{eq:groundexp}. This proves \eqref{eq:outerpair}.

Finally \(\|G_\mu\|_2\simeq \epsmu\|U_0\|_2\) and \(\|T_\mu\|_2\simeq k_T\|W\|_2=o(\epsmu)\). For every other large solution under the action bound, \eqref{eq:bgprofile} gives \(\|u_\mu\|_2/\|G_\mu\|_2\to1\). Since \(J_\mu(T_\mu)\to\ct\) and \(0<\omega,\eta<1\), only \(T_\mu\) satisfies both bounds in Corollary~\ref{cor:masscut}. In dimensions five and six the argument requires no action bound.
\end{proof}

\subsubsection{The count and the concentration scale in dimension four}\label{sec:fourfull}
In dimension four the same logarithmic mass law holds on both sides of \(p=2\). Below \(2\) the proof requires a pointwise comparison with the harmonic function \(r^{-2}\).

\minorheading{Uniqueness of the large solution below the quadratic power}
Let \(N=4\) and \(1+\alpha/4<p<2\). Lemma~\ref{excl} excludes large solutions when \(p>\pb\). For the comparison below assume \(p\le\pb=1+\alpha/2\). Then
\[
 \delta=4+\alpha-2p\ge2,\qquad
 \xi=4p-4-\alpha=2p-\delta>0,\qquad \alpha<2p<4.
\]
Let \(u\) be any centered large solution, \(k=u(0)^{-1}\), \(l=\log(1/k)\),
\(z(x)=ku(kx)\), \(v=\mu^b u\), \(b=1/(2p-2)\). All limits are along \(\mu\to\infty\). In particular \(k\to0\) and \(\mu k^{\delta-2}\lesssim l\) by Lemmas~\ref{peak} and~\ref{excl}.

\begin{lemma}[Decay and mass in dimension four]\label{lem:fourbelow}
Let \(N=4\), \(p_-<p<2\) and \(p\le\pb\). If \(u\in\soll\) and \(z(r)=ku(kr)\), then
\begin{equation}\label{eq:fourweight}
 c(1+r)^{-2}e^{-kr}\le z(r)\le C(1+r)^{-2},
\end{equation}
\begin{equation}\label{eq:fourmass}
 z\to W\quad\text{in }D^{1,2}(\R^4)\cap L^s(\R^4),\qquad
 M(z)\simeq C_4 l,\qquad C_4=64|\mathbb S^3|.
\end{equation}
In particular \(\theta\mu k^{\delta-2}\D(W)\simeq C_4 l\).
\end{lemma}
\begin{proof}
\proofstep{An initial interval.}
Set \(r_*=c_0/\sqrt l\) with \(c_0>0\) small. We first claim that
\begin{equation}\label{eq:fourfirst}
 u(r)\le A k(k+r)^{-2}\qquad(0\le r\le r_*).
\end{equation}
In fact, take \(A>8\sup_{s\ge0}(1+s)^2W(s)\). For fixed large \(L_0\), \eqref{inner} starts the estimate at \(L_0 k\) with \(\dot Y(L_0 k)<0\), \(Y(r)=ru(r)\). While the estimate holds up to \(r\in[L_0 k,r_*]\), \eqref{eq:smallT} gives \(T(r)\lesssim_A r^{\gamma_0}\). Indeed, \(2ap=2p<4=N\), so the inner integral estimate in the proof of Lemma~\ref{excl} applies under \eqref{fast} alone, before the contradiction hypothesis is used. By \eqref{local} and \eqref{base},
\[
 E(r)\ge-\int_0^r s^3u(s)^2\,ds\ge-C_A k^2 l,\qquad
 Y(r)\gtrsim k/r.
\]
Consequently
\[
 (\dot Y/Y)^2\ge1-C_A(Y^2+r^{\gamma_0}+l r^2).
\]
Choose \(L_0\) large and then \(c_0\) small. Since \(Y(r)\le A k/r\), continuity gives \(\dot Y/Y\le-1/2\) and
\[
 \log\frac{r^2u(r)}{(L_0k)^2u(L_0k)}
 \le C_A\int_{L_0k}^r (Y(s)^2+s^{\gamma_0}+ls^2)\frac{ds}{s}
 \le C_A(L_0^{-2}+r_*^{\gamma_0}+c_0^2).
\]
The last side can be made less than \(\log 2\). As \((1+1/L_0)^2<2\), this strictly improves the proposed bound. Thus equality cannot occur at a first contact point in \([L_0k,r_*]\). The claim is proved.

\proofstep{The maximum of \(r^2v\).}
Put \(M_*=\max_{r>0}r^2v(r)\). The maximum exists by Theorem~\ref{thm:tail} and \(M_*\lesssim1\) by \eqref{cap} and radial decrease. Since \(v(s)\le M_*s^{-2}\), scaling gives
\[
 P_v(r)\le C M_*^p r^{\alpha-2p},
\]
where the integral defining the constant is finite since \(\alpha<2p<4\). If a maximum occurs at \(R\ge r_*\), the harmonic function \(M_* r^{-2}\) touches \(v\) from above at \(R\). Thus \(-\Delta v(R)\ge0\), and
\begin{equation}\label{eq:fourcontact}
 1\le u(R)^2+P_v(R)v(R)^{p-2}
 \le Ck^2l^2+C M_*^{2p-2}R^{-\xi}.
\end{equation}
Here \(u(R)\le u(r_*)\lesssim k l\) by \eqref{eq:fourfirst}. First \eqref{eq:fourcontact} implies \(R\lesssim1\). Hence by \eqref{inner}, since \(\theta=\beta-1<1\),
\[
 M_*=R^2v(R)\lesssim \mu^b k l\lesssim k^{1-\theta}l,\qquad
 M_*^{2p-2}R^{-\xi}\lesssim (k^{1-\theta}l)^{2p-2}l^{\xi/2}=o(1).
\]
This contradicts \eqref{eq:fourcontact}. The maximum lies inside \(r_*\), and \eqref{eq:fourfirst} gives \(M_*\lesssim\mu^b k\). Thus \(z(r)\lesssim(1+r)^{-2}\). The lower estimate follows from \eqref{inner} and comparison on \(r\ge1\) with \(c r^{-2}e^{-kr}\), a subsolution of \(-\Delta+k^2\).

\proofstep{The mass.}
Write \(F(z)=(I_\alpha*z^p)z^{p-1}\), \(R_t=(-\Delta+t^2)^{-1}\) and \(\lambda_t=\mu t^\delta\). By \eqref{eq:fourweight} and splitting the convolution at \(r/2\) and \(2r\),
\begin{equation}\label{eq:fourF}
 I_\alpha*z^p\lesssim\wt^{\alpha-2p},\qquad
 F(z)\lesssim\wt^{-2-\xi},\qquad \wt=1+|x|.
\end{equation}
Choose \(0<\tau<\min\{1,\xi/4\}\) and \(1/q=1/2+\tau/4\). Thus \(F(z)\) is bounded in \(L^q\). By \eqref{norms},
\[
 z=R_k z^3+\lambda_k R_k F(z),\qquad
 \|\lambda_k R_k F(z)\|_2\lesssim l k^\tau.
\]
By dominated convergence \(z^3\to W^3\) in \(L^1\cap L^2\) and \(z\to W\) in \(L^s\cap L^4\). Hence \(\|R_k(z^3-W^3)\|_2=o(\sqrt l)\). For the fixed input \(W^3\), the change of variables in \eqref{fourier} and dominated convergence give
\[
 \frac{d}{d\log t}M(R_t W^3)=-C_4+o(1)\qquad(t\downarrow0).
\]
Integrating in \(d\log t\) from \(k\) to \(1\) gives an error \(o(l)\), since the integral over any fixed interval \([t_0,1]\) is bounded and the error on \((0,t_0)\) is uniformly small as \(t_0\downarrow0\). Hence
\(M(R_k W^3)=C_4 l+o(l)\).
The preceding resolvent estimates now give the mass law. By the Nehari identity and \eqref{eq:mass},
\[
 A(z)=B(z)+(\theta^{-1}-1)k^2M(z)
 \longrightarrow A(W) .
\]
Thus \eqref{inner} gives strong gradient convergence. The last assertion follows from \eqref{mass4} and the HLS inequality.
\end{proof}

\begin{lemma}[Comparison in dimension four]\label{lem:fourcompare}
Let \(z_1,z_2\) correspond to two large solutions at the same coupling. Set
\[
 K=k_1\ge k_2,\qquad L=\log(1/K),\qquad h=\log(K/k_2).
\]
Then for some \(\sigma>0\),
\begin{equation}\label{eq:fourpair}
 |\D(z_1)-\D(z_2)|\lesssim K^\sigma h,\qquad M(z_1)-M(z_2)=(-C_4+o(1))h.
\end{equation}
If \(h=0\), then \(z_1=z_2\) for all sufficiently large \(\mu\).
\end{lemma}
\begin{proof}
The mass formula of Lemma~\ref{lem:fourbelow} gives
\(\log(1/k_2)/L\to1\) and \(\lambda_t\lesssim Lt^2\) on \([k_2,K]\), as in \eqref{res}. A bound on \(K/k_2\) is not needed. Put
\[
 w=z_1-z_2,\quad A_0=z_1^2+z_1 z_2+z_2^2,\quad
 \mathcal E_K(\psi)=\|\nabla\psi\|_2^2+K^2\|\psi\|_2^2.
\]
Fix \(0<d<\min\{1,\xi\}\) and set \(X(w)=\|\wt^{-d}w\|_2\).
In the estimates below \(\sigma\) is a positive constant which may decrease from line to line to absorb logarithms. We keep \(q,\tau\) from the preceding proof.

\proofstep{The nonlocal difference.}
We claim that
\begin{equation}\label{eq:fourremainder}
 \left\|R_K\big(\lambda_KF(z_1)-\lambda_{k_2}F(z_2)\big)\right\|_2
 \lesssim K^\sigma(\|w\|_2+h).
\end{equation}
In fact, if \(h\ge1\), \eqref{norms} and \eqref{eq:fourF} bound the two terms separately by \(CLK^\tau\). Since \(K\downarrow0\) and \(L=\log(1/K)\), we have \(LK^\tau\lesssim K^{\tau/2}h\). We may therefore assume \(0\le h<1\), so \(K\exp(-1)\le k_2\le K\). Write \(P_i=I_\alpha*z_i^p\) and
\[
 F(z_1)-F(z_2)=D w+E\quad\text{on }\{w>0\},\qquad
 D=P_2\frac{z_1^{p-1}-z_2^{p-1}}{z_1-z_2},\qquad
 E=z_1^{p-1}(P_1-P_2).
\]
On \(\{w<0\}\) use \(P_1\) in \(D\) and \(z_2^{p-1}\) in \(E\). At equality take \(D=0\) and the same expression for \(E\). The term
\((\lambda_K-\lambda_{k_2})F(z_1)\) contributes at most \(CL K^\tau h\) after \(R_K\).
With \(a_0(x)=\wt^{-2(p-1)}\),
\[
 |E|\lesssim a_0(I_\alpha*(a_0|w|)),\qquad
 \|E\|_q+\|E\|_2\lesssim\|w\|_2,\qquad
 \|E\|_{L^2(|x|>s_0)}\lesssim s_0^{-\xi/2}\|w\|_2
 \quad(s_0\ge1).
\]
Indeed, \(a_0\in L^{8/\alpha}\cap L^{8/(\alpha+2\tau)}\). Apply the HLS inequality from \(L^{8/(4+\alpha)}\) to \(L^{8/(4-\alpha)}\) and use
\(\|a_0\|_{L^{8/\alpha}(|x|>s_0)}\lesssim s_0^{-\xi/2}\).
Thus \(\|\lambda_{k_2}R_KE\|_2\lesssim L K^\tau\|w\|_2\).

By concavity, \(D\le(p-1)P_i z_i^{p-2}\) on the region where \(z_i\) is smaller. Choose \(R=cL\) with \(0<c(2-p)<\xi/4\). From \eqref{eq:fourweight} and \eqref{eq:fourF},
\[
 D\lesssim \wt^{-\xi}e^{(2-p)K|x|}\lesssim\wt^{-\xi/2}
 \qquad (|x|\le R/K).
\]
For the last inequality split at \(K^{-1/2}\). Since \(\wt^{-\xi/2}\in L^{4/\tau}\), the contribution of this part of \(Dw\) to \eqref{eq:fourremainder} is at most \(CLK^\tau\|w\|_2\).

\proofstep{The exterior part of \(Dw\).}
The identity for a positive solution, applied separately to \((\chi w)_+\) and \((\chi w)_-\), gives for every nonnegative bounded Lipschitz cut-off \(\chi\)
\begin{equation}\label{eq:fourpic}
 \lambda_{k_2}\int D(\chi w)^2\le(p-1)\mathcal E_K(\chi w).
\end{equation}
Here \(\lambda_{k_2}\le\lambda_{k_i}\) and \(k_i\le K\). For a general test \(\psi\) the sum of the two positive solution estimates gives
\(\lambda_{k_2}\int D\psi^2\le2(p-1)\mathcal E_K(\psi)\).
The coefficient in \eqref{eq:fourpic} is smaller because the two sign parts have disjoint supports and their energies add up to \(\mathcal E_K(\chi w)\). For an arbitrary \(\psi\) each comparison uses its full energy.

Put \(\Omega=\{|x|>R/(2K)\}\). Then
\begin{equation}\label{eq:fourtails}
 \|z_2\|_{L^2(\Omega)}\lesssim K^\sigma.
\end{equation}
Indeed, the nonlocal part of \(z_2\) is \(O_{L^2}(LK^\tau)\). For \(R_{k_2}z_2^3\) split the input at radius \(R/(4K)\). Its outer part has \(L^1\) and \(L^2\) norms \(O((K/R)^2)\), so use \eqref{norms}. The inner part has bounded \(L^1\) norm. On \(\Omega\) its convolution is bounded by \(C|x|^{-2}e^{-c_1K|x|}\), by the resolvent kernel bound and \(k_2\ge K/\exp(1)\). Its \(L^2\) norm is \(O(e^{-c_2 R})\) for some \(c_2>0\). Since \(R=cL=c\log(1/K)\), we have \(e^{-c_2R}=K^{cc_2}\). Thus each contribution is bounded by a positive power of \(K\).

The difference equation reads
\[
 (-\Delta+K^2)w=A_0 w+\lambda_{k_2}Dw+H,\qquad
 H=\lambda_{k_2}E+(\lambda_K-\lambda_{k_2})F(z_1)
       -(K^2-k_2^2)z_2.
\]
By \eqref{eq:fourtails}, the estimate of \(E\), and \(\|F(z_1)\|_{L^2(\Omega)}\lesssim(K/R)^\xi\),
\[
 \|H\|_{L^2(\Omega)}\lesssim K^{2+\sigma}(\|w\|_2+h).
\]
Choose \(0\le\chi\le1\), vanishing off \(\Omega\) and equal to one for \(|x|\ge R/K\), with
\[
 |\nabla\chi|\le \epsilon K\chi+C K e^{-\epsilon R/4}.
\]
For instance multiply \(\exp(-\epsilon(R-K|x|)_+)\) by a cut-off increasing linearly from zero to one for \(R/2\le K|x|\le3R/4\).
Testing by \(\chi^2w\) and using \eqref{eq:fourpic} yields
\[
 (2-p)\mathcal E_K(\chi w)\le
 \int A_0(\chi w)^2+\int|\nabla\chi|^2 w^2
 +K^{-1}\|H\|_{L^2(\Omega)}\mathcal E_K(\chi w)^{1/2}.
\]
Since \(\sup_{\Omega}A_0\lesssim(K/R)^4\), the first term and the term in \(\epsilon^2\) are absorbed for fixed small \(\epsilon>0\). Thus
\[
 \mathcal E_K(\chi w)^{1/2}\lesssim K^{1+\sigma}(\|w\|_2+h).
\]
By Cauchy--Schwarz and the two bounds following from the positive solution identity,
\[
 \lambda_{k_2}\left|\int_{|x|\ge R/K}Dw\psi\right|
 \lesssim\mathcal E_K(\chi w)^{1/2}\mathcal E_K(\psi)^{1/2}.
\]
Let \(\psi=R_K(\lambda_{k_2}\mathbf1_{\{|x|\ge R/K\}}Dw)\). Testing the resolvent equation by \(\psi\) gives
\[
 K\|\psi\|_2\le\mathcal E_K(\psi)^{1/2}
 \lesssim \mathcal E_K(\chi w)^{1/2}
 \lesssim K^{1+\sigma}(\|w\|_2+h).
\]
Dividing by \(K\) gives the required exterior bound. Combining it with the interior estimate for \(Dw\) and the bounds for \(E\) and \((\lambda_K-\lambda_{k_2})F(z_1)\), we obtain \eqref{eq:fourremainder}. The claim is proved.

\proofstep{Comparison on bounded sets.}
By subtraction,
\[
 w=R_K(A_0w)+\mathcal R_0,\qquad
 \mathcal R_0=R_K\big(\lambda_K F(z_1)-\lambda_{k_2} F(z_2)-(K^2-k_2^2)z_2\big).
\]
The multiplier \(K^2 R_K\) is contractive on \(L^2\). Since \(K^2-k_2^2\le 2K^2h\), \eqref{eq:fourremainder} gives
\[
 \|\mathcal R_0\|_2\lesssim K^\sigma\|w\|_2+\sqrt L h,\qquad
 X(\mathcal R_0)\lesssim K^\sigma(\|w\|_2+h).
\]
For the second estimate choose \(2<r_1<r_2<4/(2-d)\). The weight \(\wt^{-d}\) maps \(L^{r_2}\) to \(L^2\) by multiplication. Young's inequality and scaling give
\[
 X(K^2R_K z_2)\lesssim K^{4/r_1-4/r_2}\|z_2\|_{r_1}\lesssim K^{4/r_1-4/r_2}.
\]
Since \(A_0\lesssim\wt^{-4}\) and \(d<1\), we have
\(\|A_0 w\|_1+\|A_0w\|_2\lesssim X(w)\). Hence \eqref{norms} gives
\begin{equation}\label{eq:fourrough}
 \|w\|_2\lesssim\sqrt L\big(X(w)+h\big).
\end{equation}
We next claim that for some \(\sigma_1>0\),
\begin{equation}\label{eq:fourcore}
 X(w)\lesssim K^{\sigma_1}(\|w\|_2+h).
\end{equation}
In fact, fix \(0<\sigma_1<\min\{\sigma,1\}\). If this fails, take a sequence with
\(X(w)/(K^{\sigma_1}(\|w\|_2+h))\to\infty\).
For \(\phi=w/X(w)\) we obtain
\[
 X(\phi)=1,\qquad \phi(0)=0,\qquad
 \phi=R_K(A_0\phi)+o_X(1).
\]
The last resolvent term is precompact in the weighted norm. Indeed, its input is bounded in \(L^1\cap L^2\), so the kernel bound \(C|x|^{-2}\), split at one, gives a uniform \(L^{r_2}\) bound by Young's inequality. The \(X\)-norm on \(\{|x|>M\}\) is therefore uniformly small for large \(M\), by the strict choice of \(r_2\). Interior \(W^{2,2}\) bounds give compactness on balls.

We justify preservation of the value at zero. On each fixed ball the lower and upper estimates in \eqref{eq:fourweight} give bounded local divided coefficients. The inhomogeneous terms divided by \(X(w)\) are \(o(1)\) in \(L^2\) there. Indeed, \(\|E\|_2\lesssim\|w\|_2\) holds regardless of \(h\), and both coefficient differences are \(O(K^2 L h)\). Thus \(\phi\) is bounded in \(W^{2,2}_{\mathrm{loc}}\) and hence in every finite \(L^j_{\mathrm{loc}}\). For the nonlocal term use
\[
 |E|/X(w)\lesssim a_0\big(I_\alpha*(a_0|\phi|)\big).
\]
On \(B_M\) the integral over \(B_{2M}\) is bounded by the local \(L^j\) bound for \(j>4/\alpha\). The remaining integral is \(O_M(\|\phi\|_2)\), since \(4-\alpha+2(p-1)>2\). Its coefficient is \(O(K^2L)\), so the far contribution is \(O_M(K^2L)\|\phi\|_2=o_M(K^{2-\sigma_1}L)\) as \(K\downarrow0\) at fixed \(M\). Thus the right-hand side of the equation for \(\phi\) is locally bounded in \(L^j\) for any fixed finite \(j>2\). Interior \(W^{2,j}\) estimates and compact embedding into \(C^0\) give locally uniform convergence along a subsequence. The limit is radial and satisfies
\[
 -\Delta\phi_0=3W^2\phi_0,\qquad \phi_0(0)=0,\qquad X(\phi_0)=1.
\]
Arguing as in the proof of Lemma~\ref{diff}, we obtain \(\phi_0=0\), contrary to \(X(\phi_0)=1\). The claim is proved.

Substituting \eqref{eq:fourcore} into \eqref{eq:fourrough}, we obtain
\[
 \|w\|_2\le C\sqrt L\,K^{\sigma_1}\|w\|_2+C\sqrt L\,h .
\]
Since \(\sqrt L\,K^{\sigma_1}\to0\) as \(K\downarrow0\), absorb the first term and substitute into \eqref{eq:fourcore}. Thus, with \(0<\sigma<\sigma_1\),
\begin{equation}\label{eq:fourfinaldiff}
 \|w\|_2\lesssim\sqrt L h,\qquad X(w)\lesssim K^\sigma h.
\end{equation}
For \(z_t=tz_1+(1-t)z_2\), \eqref{eq:fourF} and \(d<\xi\) yield
\[
 |\D(z_1)-\D(z_2)|\le2p\sup_{0\le t\le1}\|\wt^d F(z_t)\|_2\,X(w)
 \lesssim K^\sigma h .
\]
This proves the first estimate in \eqref{eq:fourpair}.

\proofstep{The sign of the mass difference.}
Freeze the inputs at \(z_2\) and put
\[
 U(t)=R_t z_2^3,\qquad V(t)=\lambda_tR_t F(z_2),\qquad k_2\le t\le K.
\]
As in the derivation of \eqref{signed}, use \(z_2^3\to W^3\) in \(L^1\cap L^2\) and \(\lambda_t\lesssim Lt^2\). By \eqref{eq:fourF}, \eqref{fourier} and \eqref{norms}, uniformly on this interval,
\[
 \|V(t)\|_2+\|tV'(t)\|_2\lesssim LK^\tau,\qquad
 \frac{d}{d\log t}M(U(t)+V(t))=-C_4+o(1).
\]
At \(k_2\) we have \(U+V=z_2\). At \(K\), the contribution of \(A_0w\) to \(z_1-U(K)-V(K)\) has \(L^2\) norm \(O(\sqrt L X(w))\). The other contribution is bounded by \eqref{eq:fourremainder} plus
\((\lambda_K-\lambda_{k_2})\|R_K F(z_2)\|_2\lesssim LK^\tau h\).
Thus by \eqref{eq:fourfinaldiff}, after decreasing \(\sigma\) if necessary,
\[
 \|z_1-U(K)-V(K)\|_2
 \lesssim \sqrt L\,X(w)+K^\sigma(\|w\|_2+h)+LK^\tau h
 \lesssim K^{\sigma'}h\qquad(0<\sigma'<\min\{\sigma,\tau\}).
\]
Since \(\|z_1\|_2+\|U(K)+V(K)\|_2\lesssim\sqrt L\), the error in the squared norm is \(O(\sqrt L K^{\sigma'}h)=o(1)h\) as \(K\downarrow0\). Integrating the uniform derivative estimate over \([\log k_2,\log K]\) and adding this endpoint error as in \eqref{signed}, we obtain the second estimate in \eqref{eq:fourpair}. If \(h=0\), \eqref{eq:fourfinaldiff} gives \(w=0\).
\end{proof}

\begin{proof}[Completion of the four-dimensional count for \(p<2\)]
If \(p>\pb\), Lemma~\ref{excl} excludes large solutions. If \(p\le\pb\), Theorems~\ref{thm:main} and~\ref{thm:smallfull} provide at least one large solution. With the notation of Lemma~\ref{lem:fourcompare}, \eqref{mass4} and the first estimate in \eqref{eq:fourpair} give
\[
 M(z_1)-M(z_2)
 =\theta\mu(K^{\delta-2}-k_2^{\delta-2})\D(z_2)
    +O(LK^\sigma h).
\]
If \(h>0\) along a subsequence, the second estimate in \eqref{eq:fourpair} and division by \(h\) give
\[
 -C_4+o(1)
 =\theta\mu K^{\delta-2}\D(z_2)\,
       \frac{1-e^{-(\delta-2)h}}{h}+O(LK^\sigma).
\]
For \(\delta>2\) the first term on the right is positive. For \(\delta=2\) it vanishes identically. In both cases \(LK^\sigma\to0\) as \(K\downarrow0\), which would imply \(-C_4\ge0\). Hence \(h=0\) and \(k_1=k_2\). Lemma~\ref{lem:fourcompare} gives \(z_1=z_2\). This proves \eqref{eq:count} for \(N=4\) and \(p<2\), including the endpoint \(\delta=2\).
\end{proof}

\renewcommand{\runmark}{The transition in dimension five}
\subsection{The transition in dimension five}\label{sec:five}

Let \(N=5\) and \(p_-<p<\min\{2,\pb\}\). Then \(\xi=\alpha-3(p-1)\in(0,2p-2)\).
Set \(\epsmu=\mu^{-1/(2p-2)}\) and \(\rho=\mu^{-1/\xi}=o(\epsmu)\) as \(\mu\to\infty\). Write
\[
 M(W)=\int W^2,\qquad D_0=\theta\D(W),\qquad
 L=\tfrac32 U_0(0)\int W^{7/3}.
\]
\begin{theorem}[The five-dimensional transition]\label{five:count}
Let \(N=5\), \(0<\alpha<5\), \(p_-<p<\min\{2,\pb\}\) and let \(G_\mu,T_\mu\) be as in Theorem~\ref{thm:whole}. Then for all sufficiently large \(\mu\),
\begin{equation}\label{five:all}
 \pcl=\begin{cases}
 \{G_\mu,T_\mu\},&p\ge1+\alpha/4,\\
 \{G_\mu,T_\mu,H_{\mu,-},H_{\mu,+}\},&p<1+\alpha/4.
 \end{cases}
\end{equation}
If \(p<1+\alpha/4\), then \(\epsmu^2=o(\rho)\). The two additional solutions satisfy
\begin{align}
 H_{\mu,\pm}&=G_\mu+\Wb_{k_\pm}+o_{H^1}(k_\pm),\qquad
 k_\pm\simeq H_{\mu,\pm}(0)^{-2/3},\label{five:profiles}\\
 k_-&\simeq (L/M(W))^2\epsmu^2,\qquad k_+\simeq(M(W)/D_0)^{1/\xi}\rho.\label{five:scales}
\end{align}
Their actions are separated by the level \(\ct+m_\mu\), with
\begin{align}
 J_\mu(H_{\mu,-})-\ct-m_\mu&=-\tfrac16 M(W) k_-^2+o(k_-^2),\label{five:actminus}\\
 J_\mu(H_{\mu,+})-\ct-m_\mu&=\tfrac{\xi}{2\delta}M(W) k_+^2+o(k_+^2).\label{five:actplus}
\end{align}
\end{theorem}
For \(p<1+\alpha/4\), \eqref{five:actminus}--\eqref{five:actplus}, \(k_-^2=o(m_\mu)\) and \(J_\mu(T_\mu)-\ct=o(m_\mu)\) give, for large \(\mu\),
\[
 J_\mu(G_\mu)<J_\mu(T_\mu)<J_\mu(H_{\mu,-})<\ct+m_\mu<J_\mu(H_{\mu,+}).
\]
The two scales in \eqref{five:scales} arise from the interaction of the bubble with the nonzero outer profile in \eqref{eq:outerpair}. The height \(U_0(0)\) enters the reduced equation \eqref{fv:reduced} through \(L\). At \(p=1+\alpha/4<2\), the scales \(\epsmu^2\) and \(\rho\) coincide. Proposition~\ref{fv:heightprop} then excludes an additional solution by a strict comparison with the maximum in \eqref{fv:scalar}.
Section~\ref{sec:high} gives the count for \(p\ge2\), including the transition at \(p=2\) when \(4\le\alpha<5\). Lemma~\ref{excl} excludes large solutions for \(p<2\) and \(p\ge\pb\). It remains to count the solutions in addition to \(G_\mu\) and \(T_\mu\) in the range
\begin{equation}\label{fv:five:range}
 N=5,\quad p_-<p<\min\{2,\pb\},\quad a=\tfrac32,\quad Q=\tfrac{10}3,
 \qquad \xi=\delta-2=\alpha-3(p-1)>0.
\end{equation}
Let \(G=G_\mu\), \(U=U_0\), and use \(\epsmu,\rho,L,D_0\) of Theorem~\ref{five:count}. In the estimates for additional solutions we let \(\mu\to\infty\) with \(\alpha,p\) fixed. Both \(\epsmu\) and \(\rho\) then tend to zero.
In this section \(W_k\) denotes the uncut bubble \(k^{-a}W(\cdot/k)\).

\subsubsection{Reduction to a scalar equation}\label{sec:five-reduction}
We determine the possible scales of any solution distinct from \(G_\mu\) and \(T_\mu\). The equation in the dilation direction will distinguish the two scales.

\minorheading{The form of an additional solution}
By \eqref{eq:outerpair}, the only large solution with zero rescaled remainder is \(T_\mu\). Call \(u\in\pcl\setminus\{G,T_\mu\}\) an additional solution. Then for a suitable \(k\simeq u(0)^{-1/a}\),
\[
 \frac{u-W_k}{\epsmu}\to U,\qquad \frac{G}{\epsmu}\to U
 \quad\text{in }H^1,
\]
where the second limit follows from Theorem~\ref{thm:smallfull}. Subtraction and Lemmas~\ref{peak} and~\ref{excl} give
\begin{equation}\label{fv:in}
 u=G+W_k+o_{H^1}(\epsmu),\qquad k\simeq u(0)^{-1/a},\qquad
 k\lesssim\rho,\qquad k^au(k\,\cdot)\to W\ \text{in }C^1_{\mathrm{loc}}.
\end{equation}
No action bound is needed. Indeed, the estimate preceding \eqref{eq:fivegain} gives
\(u(r)\lesssim\sqrt{k}\) for \(r\ge C k^{1/3}\). Since \(\|W_k\|_2=k\|W\|_2=o(\epsmu)\), we have \(u/\epsmu\to U\) in \(L^2\). On the fixed annulus \(D=\{1<|x|<2\}\), the limit \(U\) is nonzero. Thus
\[
 0<c\epsmu\le\|u\|_{L^2(D)}\le C\sqrt{k},
\]
where the upper bound uses the pointwise estimate above. Thus an additional solution must have
\begin{equation}\label{fv:scaleinterval}
 \epsmu^2\lesssim k\lesssim\rho,\qquad \rho=o(\epsmu),\qquad
 \rho^\theta/\epsmu=\epsmu^{(2p-\delta)/(p(\delta-2))}\to0.
\end{equation}
The interval is empty for large \(\mu\) if \(p>1+\alpha/4\).
We will use \eqref{coerce} on the radial orthogonal complement of \(U\) in \(H=H^1_{\mathrm{rad}}(\R^5)\) and the spherical estimate of Section~\ref{sec:indices} on the radial Dirichlet orthogonal complement of \(W\) and \(Z=-aW-x\cdot\nabla W\).
The corresponding negative directions are \(U\) and \(W\), respectively.

Set \(\B(f,g)=\int (I_\alpha*f)g\). Write \(P_v=I_\alpha*(v_+)^p\), \(s=2Np/(N+\alpha)\), \(m=s/p\). By the Riesz identity and the HLS inequality, \(\rI{f}=\B(f,f)^{1/2}\lesssim\|f\|_m\). Pairings in the completion for this norm will be used below. The inequality
\begin{equation}\label{fv:mixed}
 \rI{\sqrt{fg}}^2\le\B(f,g)\qquad(f,g\ge0)
\end{equation}
follows by applying the arithmetic-geometric mean inequality to \(f(x)g(y)\) and \(f(y)g(x)\).

\proofstep{Uniform background estimates.}
Put \(g=G/\epsmu\), \(d=N-\alpha\). Then
\begin{equation}\label{fv:gb}
 g\to U\ \text{locally uniformly},\quad
 g(x)\lesssim(1+|x|)^{-d/(2-p)},\qquad
 P_g(x)\sim(1+|x|)^{-d}.
\end{equation}
Indeed, \(g\) is bounded in \(H^1\) and solves
\(-\Delta g+g=G^{Q-2}g+P_g g^{p-1}\).
If \(A=g(0)\to\infty\), the bounds in \eqref{cap} give
\(P_g(0)\lesssim A^{p-\alpha/\beta}\), \(\beta=(N+\alpha)/(2p)\).
At the half-height radius \(r_0\lesssim A^{-1/\beta}\), radial integration gives
\[
 1\lesssim r_0^2(1+A^{2p-2-\alpha/\beta})=o(1),
\]
because \(2p-2-(2+\alpha)/\beta<0\). Thus \(g\) is uniformly bounded. Local elliptic estimates and \(g\to U\) in \(H^1\) give the first convergence. In particular, \(\|G\|_\infty=\epsmu\|g\|_\infty=o(1)\). Starting with \(g(r)\lesssim r^{-N/2}\), apply the exterior comparison in Section~\ref{sec:decay} with \(1-G^{Q-2}\ge1/2\). While \(p\ell\le N\), the exponent \(\ell\) improves to \((2p-1)\ell-\alpha\), with an arbitrarily small loss if \(p\ell=N\). Before this loss the gain is at least \(N(p-1)-\alpha>0\). Once \(p\ell>N\), splitting the convolution gives \(P_g(r)\lesssim(1+r)^{-d}\). Integration over the unit ball gives the matching lower bound. Finally,
\[
 P_g g^{p-1}\le(p-1)g+(2-p)P_g^{1/(2-p)},\qquad
 \|G\|_\infty^{Q-2}\le(2-p)/2
\]
for large \(\mu\). Hence \((-\Delta+(2-p)/2)g\le(2-p)P_g^{1/(2-p)}\), and exterior comparison proves \eqref{fv:gb}.

Write \(A_G=\mu P_G G^{p-2}=P_g g^{p-2}\). Then \(A_G\ge c_1>0\), \(A_G\) is uniformly bounded on compact sets and
\begin{equation}\label{fv:picone}
 \int A_G\phi^2\le\|\phi\|_H^2.
\end{equation}
The positive lower bound follows from the upper bound on \(g\) and the lower bound on its potential in \eqref{fv:gb}. The last inequality follows by testing with \(\phi^2/(G+\epsilon)\) and letting \(\epsilon\downarrow0\). If \(v_+/\epsmu\to U\) in \(L^s\) as \(\mu\to\infty\), then
\begin{equation}\label{fv:potential}
 P_v\ge(1-o(1))P_G\quad\text{on }\R^N.
\end{equation}
Put \(h_\mu=(g^p-(v_+/\epsmu)^p)_+\). Then \(\|h_\mu\|_m=o(1)\) and \(0\le h_\mu(y)\lesssim(1+|y|)^{-\lambda}\), where \(\lambda=pd/(2-p)>N\) by \eqref{fv:gb}. Truncation therefore gives \(\|h_\mu\|_1=o(1)\). For \(r=|x|\ge1\), splitting at \(|x-y|=r/2\) yields
\[
 r^d(I_\alpha*h_\mu)(x)\lesssim\|h_\mu\|_1+r^{N-\lambda}.
\]
On every fixed ball, splitting at \(|x-y|=\eta\) gives
\((I_\alpha*h_\mu)(x)\lesssim\eta^\alpha+\eta^{-d}\|h_\mu\|_1\).
Choose the exterior radius large and then \(\eta\) small. Letting \(\mu\to\infty\) and using \eqref{fv:gb}, we obtain \(I_\alpha*h_\mu=o(P_g)\) uniformly. Since \(P_v/\epsmu^p\ge P_g-I_\alpha*h_\mu\), this proves \eqref{fv:potential}.

\proofstep{A positive lower bound.}
Fix \(0<c<1\) so close to one that \(\ell=(p-1)c^{p-2}<1\). For a real function \(v\) use the modified residual
\begin{equation}\label{fv:mod}
 \F(v)=-\Delta v+v-v_+^{Q-1}
 -\mu P_v v_+^{p-1}-\mu P_G\big[(cG)^{p-1}-v_+^{p-1}\big]_+.
\end{equation}
If \(v_+/\epsmu\to U\) in \(L^s\) and \(\F(v)=0\), then \(v\ge cG\) for large \(\mu\). Indeed, on \(\{v<cG\}\) the two Hartree terms on the right sum to at least
\[
 (1-o(1))c^{p-1}\mu P_G G^{p-1}\ge c(-\Delta G+G),
\]
by \eqref{fv:potential}, \(A_G\ge c_1\), \(\|G\|_\infty=o(1)\) and the strict inequality \((1-o(1))c^{p-1}>c(1+\|G\|_\infty^{Q-2}/c_1)\) for large \(\mu\). Thus \((-\Delta+1)(cG-v)\le0\) on \(\{v<cG\}\). Testing with \((cG-v)_+\) yields \(\|(cG-v)_+\|_H^2\le0\). Hence \(v\ge cG\), so the last term in \eqref{fv:mod} vanishes.

Every actual solution satisfying \eqref{fv:in} also satisfies \(u\ge cG\). Indeed, \(u/\epsmu\to U\) in \(L^s\) because \(k^\theta=o(\epsmu)\). The function \(w=cG\) satisfies \((-\Delta+1)w\le\mu P_u w^{p-1}\) by the same strict inequality. Test the difference on \((w-u)_+\). Concavity and the positive solution inequality for \(u\) give
\[
 \|(w-u)_+\|_H^2
 \le(p-1)\mu\int P_u u^{p-2}(w-u)_+^2\le(p-1)\|(w-u)_+\|_H^2.
\]
Since \(p-1<1\), this implies \((w-u)_+=0\). Thus \(u\ge cG\) and \(\F(u)=0\).

\minorheading{Concentrated densities}
Fix a smooth radial cut-off \(0\le\chi\le1\), equal to one on \(B_1\) and zero outside \(B_2\). In the rest of Section~\ref{sec:five} write
\[
 B=B_k=\chi W_k,\quad Z_k=\partial_{\log k}B_k,\quad
 Y_k=\partial_{\log k}Z_k,\quad R_k=-\Delta B_k-B_k^{Q-1}.
\]
The scale \(k\) satisfies
\begin{equation}\label{fv:admiss}
 k\to0,\qquad k\lesssim\rho,\qquad \epsmu k^a=O(k^2).
\end{equation}
The last bound is equivalent to \(\epsmu\lesssim\sqrt k\). For all such scales,
\begin{align}
 |Z_k|+|Y_k|&\lesssim B,\quad \|B\|_2\lesssim k,\quad
 \|B\|_s\lesssim k^\theta,\quad \|B\|_{H^{-1}}=o(k),\label{fv:b1}\\
 \|\partial_{\log k}^j R_k\|_{H^{-1}}&=O(k^a),\qquad
 |\langle\partial_{\log k}^j R_k,Z_k\rangle|
 +|\langle R_k,Y_k\rangle|=O(k^{2a})\quad(j=0,1).
 \label{fv:b2}
\end{align}
Indeed, \(B/k\) is bounded in \(L^2\), supported in \(B_2\) and converges weakly to zero. Compactness of \(L^2(B_2)\hookrightarrow H^{-1}(\R^5)\) by extension by zero gives the negative norm estimate. In fact \(\|B\|_{10/7}=O(k^{3/2})\), since \(B\lesssim k^{3/2}|x|^{-3}\) on its support. The errors in \eqref{fv:b2} are supported on \(1\le |x|\le2\), where both factors are \(O(k^a)\). The same estimates for the negative norm in \eqref{fv:b1} hold for \(Z_k,Y_k\).

The two density estimates needed are
\begin{equation}\label{fv:mixD}
 \sqrt\mu\,\rI{B^p}=O(k),\qquad \mu\B(G^p,B^p)=o(k^2).
\end{equation}
The first follows from scaling and \(\mu k^\delta=O(k^2)\). The second is bounded by a constant times
\[
 \epsmu^{2-p} k^{\min\{ap,N-ap\}}(1+|\log k|).
\]
Here \(N-ap>2\). Use \(\epsmu\lesssim\sqrt k\) and \(ap+(2-p)/2=1+p>2\).

For \(v=G+B+l h\), \(\|h\|_H\le C\), \(k\lesssim l=o(\epsmu)\), we have the following expansion in the interaction norm as \(\mu\to\infty\).
\begin{equation}\label{fv:dens}
 \sqrt\mu\,(v_+^p-G^p)=\sqrt\mu\,B^p+p l\,g^{p-1}h+o_I(l).
\end{equation}
Indeed, \(|(G+B)^p-G^p-B^p|\lesssim (GB)^{p/2}\), so \eqref{fv:mixed} and \eqref{fv:mixD} apply. Here and below \(o_I(l)\) means a quantity whose interaction norm divided by \(l\) tends to zero as \(\mu\to\infty\). The error in differentiating the density in \(lh\) is at most \(C l^p|h|^p\), and
\[
 \sqrt\mu\,l^p=l(l/\epsmu)^{p-1}=o(l),\qquad
 \frac{\|B\|_s}{\epsmu}\lesssim\frac{k^\theta}{\epsmu}
 \lesssim(k/\epsmu)^{1/p}=o(1).
\]
In the second estimate we used \(k^{p\theta}=k^{\delta/2}\lesssim k\epsmu^{p-1}\). Thus
\[
 \Big\|\sqrt\mu\big((G+B)^{p-1}-G^{p-1}\big)h\Big\|_m
 \lesssim(\|B\|_s/\epsmu)^{p-1}\|h\|_s=o(1).
\]
Together these bounds give \eqref{fv:dens}.

We record the weak convergence needed when a concentrated density is paired with a varying outer test. Suppose that \(|d_k|\le C\sqrt\mu B^p/k\). By scaling,
\[
 \|d_k\|_m\lesssim\frac{\sqrt\mu k^{\delta/2}}k\|W\|_s^p\lesssim1,\qquad
 \|d_k\|_{L^m(|x|>\epsilon)}
 \lesssim\|W\|_{L^s(|y|>\epsilon/k)}^p\to0
 \quad(k\downarrow0)
\]
for every \(\epsilon>0\). Hence, for \(\psi\in L^{m'}\),
\[
 \limsup_{k\downarrow0}\left|\int d_k\psi\right|
 \le C\|\psi\|_{L^{m'}(B_\epsilon)}\longrightarrow0
 \quad(\epsilon\downarrow0).
\]
Thus \(d_k\rightharpoonup0\) in \(L^m\). In particular, this holds for \(\sqrt\mu B^p/k\) and \(\sqrt\mu B^{p-1}Z_k/k\). If \(\mathcal A\) is relatively compact in \(L^m\), then
\begin{equation}\label{fv:uniformweak}
 \sup_{a_0\in\mathcal A}|\B(d_k,a_0)|=o(1)\qquad(k\downarrow0).
\end{equation}
Indeed, take a finite \(\epsilon\)-net \(a_1,\ldots,a_J\) for \(\mathcal A\) in \(L^m\). The HLS inequality gives
\[
 \sup_{a_0\in\mathcal A}|\B(d_k,a_0)|
 \le \max_{1\le j\le J}|\B(d_k,a_j)|+C\epsilon\|d_k\|_m .
\]
First let \(k\downarrow0\) with the net fixed and then let \(\epsilon\downarrow0\). We shall use \eqref{fv:uniformweak} also in dimension six, with the corresponding \(m,s\).
In particular, \(\{U^{p-1}\psi:\|\psi\|_H\le1\}\) is relatively compact in \(L^m\) by local compactness and the \(L^s\) tail of \(U\). It is this compactness that permits the finite-net argument.

\minorheading{The equation transverse to dilations}
Let \((\ ,\ )_H\) be the \(H^1\) inner product. For \(k_*\) satisfying \eqref{fv:admiss} define
\[
 X_*=\{Z_{k_*}\}^{\perp_H},\quad
 E_*=\operatorname{span}\{\Pi_*U,\Pi_* B_{k_*}\},\quad
 T_*=1-2\Pi_{E_*}\quad\text{on }X_*,
\]
where \(\Pi_*\) projects onto \(X_*\) and \(\Pi_{E_*}\) onto \(E_*\). Extend \(T_*\) by the identity on \(\operatorname{span}\{Z_{k_*}\}\). The two spanning vectors of \(E_*\) have limiting Gram matrix \(\operatorname{diag}(\|U\|_H^2,\|\nabla W\|_2^2)\). This follows from weak convergence of the dilates and \(\int\nabla W\cdot\nabla Z=0\).

\begin{lemma}[Coercivity after reflection]\label{fv:trans}
Assume \eqref{fv:admiss}. Then there exist \(c_2,\tau>0\) such that, along every sequence with
\[
  |\log(k/k_*)|\le\tau,\qquad k\lesssim l=o(\epsmu),\qquad
  h\in X_*,\quad\|h\|_H=1,
\]
we have
\[
 \liminf_{\mu\to\infty} l^{-1}\langle\F(G+B_k+lh),T_*h\rangle\ge c_2.
\]
\end{lemma}
\begin{proof}
We first treat \(k/k_*\to1\). Pass to weak limits
\[
 h\rightharpoonup h_0\ \text{in }H,\qquad k_*^a h(k_*\,\cdot)\rightharpoonup h_1
 \ \text{in }D^{1,2}.
\]
Then \(h_1\perp_{\nabla} Z\) and
\(D_{\rm loss}=1-\|h_0\|_H^2-\|\nabla h_1\|_2^2\ge0\).
The weak profiles of \(T_*h\) are \(T_U h_0\) and \(T_W h_1\), where the reflections change the sign of the component along \(U\) and \(W\) in the respective inner products. Choose smooth radial approximations \(P_0,P_1\) to \(h_0,h_1\) in \(H,D^{1,2}\), respectively, with compact support away from zero. Write
\[
 P_{1,*}=k_*^{-a}P_1(\cdot/k_*),\qquad r_*=h-P_0-P_{1,*}.
\]
For fixed approximations the two supports eventually separate and \(\|P_{1,*}\|_2=k_*\|P_1\|_2\to0\). The weak convergences at the two scales give
\[
 \|r_*\|_H^2=D_{\rm loss}+\|P_0-h_0\|_H^2+
              \|\nabla(P_1-h_1)\|_2^2+o(1).
\]
In particular \(D_{\rm loss}\ge0\) on passing to the approximation limit. Since the limiting Gram matrix is invertible,
\[
 \|\Pi_{E_*}r_*\|_H
 \le C\big(|(r_*,\Pi_*U)_H|+|(r_*,\Pi_*B_{k_*})_H|\big)
 \le C\big(\|P_0-h_0\|_H+\|\nabla(P_1-h_1)\|_2\big)+o(1).
\]
Hence the reflection leaves the remainder unchanged in the successive limits.

\proofstep{The local critical term.}
With \(v=G+B+lh\),
\begin{equation}\label{fv:loc}
 v_+^{Q-1}-G^{Q-1}-B^{Q-1}
 =(Q-1)l B^{Q-2}h+o_{H^{-1}}(l).
\end{equation}
In fact
\[
 \int B^{Q-2}G^2\lesssim k^2 \epsmu^2\int_{B_2}|x|^{-4}\,dx=o(k^2).
\]
Thus \(\|B^{Q-2}G\|_{H^{-1}}=o(k)\) by Cauchy--Schwarz and Sobolev. The other mixed term is bounded by \(C\|G\|_\infty^{Q-2}\|B\|_2=o(k)\). Taylor expansion in \(lh\) holds uniformly on bounded sets of \(L^Q\), since the derivative of the positive power is uniformly continuous there as a map to \(L^{N/2}\). Also \((G+B)^{Q-2}-B^{Q-2}\to0\) in \(L^{N/2}\). This proves \eqref{fv:loc}. After division by \(l\), the residual of \(B\) tends to zero by \eqref{fv:b1}--\eqref{fv:b2}. The critical multiplier paired with \(T_*h\) converges to the one at \(W\) on the inner profiles by local compactness and the \(L^{N/2}\) tail bound.

\proofstep{The Hartree term.}
Set \(j_x(t)=\max\{t,cG(x)\}^{p-1}\). The modified Hartree term minus the term at \(G\) is
\[
 \mu P_G[j_x(v)-j_x(G)]+\mu(P_v-P_G)v_+^{p-1}.
\]
The first expression equals \(l a_h h+o_{H^{-1}}(l)\), where
\[
 a_h=\mu P_G\,\frac{j_x(G+B+lh)-j_x(G+B)}{lh},\qquad
 0\le a_h\le\ell A_G.
\]
Use the derivative at zero increment. The contribution of \(B\) in this difference is \(o(k)\) in \(H^{-1}\) by \eqref{fv:b1}, since \(A_G\) is bounded on \(B_2\). On fixed annuli \(a_h\to(p-1)P_U U^{p-2}\) almost everywhere after extraction. At the inner scale \(k_*^2 a_h(k_*\,\cdot)\to0\) locally uniformly. For any bounded sequence \(\psi\rightharpoonup\psi_0\) in \(H\), the second expression divided by \(l\), tested against \(\psi\), converges to
\[
 p\B(U^{p-1}h_0,U^{p-1}\psi_0).
\]
Indeed, \eqref{fv:dens} applies and \((v_+/\epsmu)^{p-1}\psi\to U^{p-1}\psi_0\) in \(L^m\) by radial compactness in \(L^s\). The bubble density pairs to zero by weak convergence.

\proofstep{Coercivity.}
On the support of \(P_0\) the multipliers converge almost everywhere and are uniformly bounded. On the inner support, \(\int a_h P_{1,*}^2\to0\) by the estimate for \(k_*^2 a_h(k_*\,\cdot)\). Keep the two approximating annuli fixed as \(\mu\to\infty\). They are then disjoint in physical coordinates. On the outer annulus \(r_*\to h_0-P_0\) in \(L^2\), whence
\[
 \int a_h P_0 r_*\longrightarrow (p-1)\int P_U U^{p-2}P_0(h_0-P_0).
\]
On the inner annulus,
\[
 \left|\int a_h P_{1,*}r_*\right|
 \le\left(\int a_h P_{1,*}^2\right)^{1/2}
     \left(\int a_h r_*^2\right)^{1/2}=o(1).
\]
The same bounds apply to the reflected profiles by linearity and approximation. Upon improving the approximations in \(H\) and \(D^{1,2}\), the outer limit vanishes since \(P_U U^{p-2}\) is bounded, and the projection error tends to zero by the Gram matrix estimate above. By \eqref{fv:picone},
\[
  \int a_h r_*^2\le\ell\|r_*\|_H^2,\qquad
  \left|\int a_h r_*\,\Pi_{E_*}r_*\right|
       \le\ell\|r_*\|_H\|\Pi_{E_*}r_*\|_H.
\]
Let \(\mu\to\infty\) first and then improve both approximations. The identity part of the form contributes \(D_{\rm loss}\) on the remainder, while the multiplier can remove at most \(\ell D_{\rm loss}\). Hence
\[
 \liminf_{\mu\to\infty} l^{-1}\langle\F(v),T_*h\rangle
 \ge\langle\mathcal L_U h_0,T_U h_0\rangle
 +\langle[-\Delta-(Q-1)W^{Q-2}]h_1,T_W h_1\rangle
 +(1-\ell)D_{\rm loss}.
\]
Write \(h_0=\beta U+h_0^\perp\) in \(H\) and \(h_1=\gamma W+h_1^\perp\) in the Dirichlet inner product. The equation for \(U\) gives \(\int P_U U^{p-1}h_0^\perp=0\), and \(h_1^\perp\) is also orthogonal to \(Z\). Symmetry cancels the mixed terms in each reflected pairing. By \eqref{coerce} and \eqref{eq:spheregap} the lower bound is at least
\[
 c_{\rm gap}\big(\|h_0\|_H^2+\|\nabla h_1\|_2^2+D_{\rm loss}\big)=c_{\rm gap}>0,
\]
where \(c_{\rm gap}=\min\{2(p-1),c_U,Q-2,4/(N+4),1-\ell\}\). For \(k/k_*\to t\) near one, only the inner critical multiplier changes, from \(W^{Q-2}\) to \(W_t^{Q-2}\). The error is bounded by \(C\|W_t^{Q-2}-W^{Q-2}\|_{N/2}\) since both tests have bounded Dirichlet norm. Dilation continuity therefore gives a fixed \(\tau>0\) and a fixed \(c_2>0\), independently of the constant in \(k\lesssim l\).
\end{proof}

\begin{corollary}[Choice of the concentrating scale]\label{fv:improve}
Let \(u\) be an additional solution as in \eqref{fv:in}. Then one can choose \(k\simeq u(0)^{-1/a}\) such that
\begin{equation}\label{fv:sharp}
 u=G+B_k+w,\qquad (w,Z_k)_H=0,\qquad \|w\|_H=o(k).
\end{equation}
\end{corollary}
\begin{proof}
Let \(k_0\) be the scale in \eqref{fv:in} and set \(b(t)=(u-G-B_{k_0\exp t},Z_{k_0\exp t})_H\). The cut-off error is \(O(k_0^a)=o(\epsmu)\) in \(H\), so \(b(0)=o(\epsmu)\). At \(k=k_0\exp t\),
\[
 b'(t)=-\|Z_k\|_H^2+(u-G-B_k,Y_k)_H.
\]
Since \(\|Z_k\|_H^2\to\|\nabla Z\|_2^2>0\) and \(\|Y_k\|_H\lesssim1\),
\[
 \|u-G-B_k\|_H\le o(\epsmu)+C|t|
 \quad\Longrightarrow\quad b'(t)\le-c_0<0
\]
for \(|t|\le t_0\) with \(t_0>0\) fixed and small. Hence \(b(-t_0)>0>b(t_0)\) and the unique zero satisfies
\[
 |t|\le |b(0)|/c_0=o(\epsmu),\qquad
 w=u-G-B_k\perp_H Z_k,\qquad \|w\|_H=o(\epsmu).
\]
Suppose \(k\lesssim l:=\|w\|_H\) on a subsequence. Since \(u\ge cG\), \(\F(u)=0\). With \(h=w/l\) and \(k_*=k\), Lemma~\ref{fv:trans} gives
\[
 0=\liminf_{\mu\to\infty}l^{-1}\langle\F(u),T_*h\rangle\ge c_2>0,
\]
a contradiction.
\end{proof}

\minorheading{The scalar equation}
\begin{lemma}[The reduced equation]\label{fv:scale}
Let \eqref{fv:admiss} hold and \(v=G+B_k+w\), \(\|w\|_H\le R k\), \(0<R\le1\). Then, uniformly on each fixed range of the constants in \eqref{fv:admiss},
\begin{equation}\label{fv:balance}
 \langle\F(v),Z_k\rangle
 = M(W) k^2-D_0\mu k^\delta-L \epsmu k^a+O(R^2k^2)+o(k^2).
\end{equation}
\end{lemma}
\begin{proof}
Here \(k\to0\) as \(\mu\to\infty\) under \eqref{fv:admiss}. Subtract the equation for \(G\). Since \(Z_k\) is the derivative of \(B_k\), the linear critical terms in \(w\) cancel up to
\[
 \langle w,\partial_{\log k}R_k\rangle+\int w Z_k=o(k^2).
\]
The residual of the cut-off is \(O(k^{2a})\) by \eqref{fv:b2}. Also \(\int B_k Z_k=M(W) k^2+O(k^{2a})\). The term linear in \(G\) has size
\begin{equation}\label{fv:localG}
 (Q-1)\int B^{Q-2}G Z_k
 = \epsmu k^a\left(U(0)(Q-1)\int W^{Q-2} Z+o(1)\right)
 = L \epsmu k^a+o(k^2).
\end{equation}
Use \eqref{fv:gb} and differentiate \(\int W_k^{Q-1}=k^a\int W^{Q-1}\). For \(y=G+w\), the Taylor error in \((B+y)_+^{Q-1}\) after multiplication by \(Z_k\) is bounded by
\begin{equation}\label{fv:taylor}
 C B^{Q-2} y^2+C{\bf1}_{\{Q>3\}}B |y|^{Q-1}.
\end{equation}
Split at \(|y|=B/2\) to obtain this inequality. Its integral is \(O(R^2 k^2)+o(k^2)\), using \(\int B^{Q-2}G^2=O(\epsmu^2k^2)\), \(\int BG^{Q-1}=O(k^a \epsmu^{Q-1})\) and, when \(Q>3\), \(\int B|w|^{Q-1}=O(k^{Q-1})\). The subtracted \(G^{Q-1}\) contributes \(o(k^2)\) as well.

For the part with \(P_G\), the change from \(G+B\) to \(v\) contributes at most \(C\int_{B_2}B|w|=o(k^2)\) by \eqref{fv:b1}. For the change from \(G\) to \(G+B\) use
\[
 0\le (G+B)^{p-1}-G^{p-1}
 \le C G^{p-2}B\min\{1,(G/B)^{2-p}\}.
\]
Thus the integral against \(\mu P_G |Z_k|\) is \(o(k^2)\), by rescaling and domination by \(CW^2\). The integrand tends to zero after division by \(k^2\) in these variables.

It remains to pair \(\sqrt\mu(v_+^p-G^p)\) with \(\sqrt\mu\,v_+^{p-1}Z_k\). We have
\begin{equation}\label{fv:second}
 \sqrt\mu\,v_+^{p-1}Z_k=\sqrt\mu\,B^{p-1}Z_k+o_I(k).
\end{equation}
Indeed, the absolute error before multiplication by \(\sqrt\mu\) is bounded by \(C[B\,(G+|w|)]^{p/2}\) by splitting at \(G+|w|=B/2\). Use \eqref{fv:mixed}, \eqref{fv:mixD} and \(\sqrt\mu\,\rI{|w|^p}=o(k)\). Equation \eqref{fv:dens} with \(l=k\) now gives
\[
 \mu\B(v_+^p-G^p,v_+^{p-1}Z_k)
 =\mu\B(B^p,B^{p-1}Z_k)+o(k^2)=D_0\mu k^\delta+o(k^2).
\]
Here \(g^{p-1}w/k\) is precompact in \(L^m\) and the scaled test density is weakly null. In using \eqref{fv:dens} here one writes \(w=k h\) with \(\|h\|_H\le R\). In the last identity use dilation, the HLS inequality and \(\partial_{\log k}\D(W_k)=\delta k^\delta \D(W)\). The same argument with \(Y_k\) shows that the last cut-off error has logarithmic derivative \(o(k^2)\), since the first two dilation derivatives of \(W_k\) are bounded by \(C W_k\). This proves \eqref{fv:balance}.
\end{proof}

\proofstep{The possible scales.}
By Corollary~\ref{fv:improve} and Lemma~\ref{fv:scale}, every additional solution satisfies
\begin{equation}\label{fv:reduced}
 \focusmath{ M(W)=D_0(k/\rho)^\xi+L\,\frac{\epsmu}{\sqrt{k}}+o(1).}
\end{equation}
Indeed, \(\|w\|_H=o(k)\), so \(\|w\|_H\le Rk\) eventually for every fixed \(R>0\). After division by \(k^2\), the upper limit of the absolute error in \eqref{fv:balance} is at most \(CR^2\). Letting \(R\downarrow0\) gives \eqref{fv:reduced}.
The two leading terms in \eqref{fv:reduced} are nonnegative and their sum tends to \(M(W)>0\). Thus both are bounded above and their maximum is bounded away from zero. For all sufficiently large \(\mu\) we obtain
\[
 \epsmu^2\lesssim k\lesssim\rho,\qquad
 \max\left\{(k/\rho)^\xi,\epsmu/\sqrt{k}\right\}\gtrsim1 .
\]
In particular
\[
 \frac{\epsmu^2}{\rho}\to\infty\ \Longrightarrow\
 \text{no additional solution},\qquad
 \frac{\epsmu^2}{\rho}\to0\ \Longrightarrow\
 k\sim \epsmu^2\ \text{or}\ k\sim\rho
\]
along subsequences in the second case.
Write \(\epsmu=\rho^\zeta\), with \(\zeta=\xi/(2p-2)\). Since \(\xi=\alpha-3(p-1)\),
\[
  2\zeta-1=\frac{\alpha-4(p-1)}{p-1}.
\]
If \(p<1+\alpha/4\), then \(\epsmu^2=o(\rho)\). By \eqref{fv:scaleinterval} the ratio \(k/\rho\) stays bounded. Pass to a subsequence along which \(k/\rho\) converges as \(\mu\to\infty\). Equation \eqref{fv:reduced} yields
\[
 \begin{aligned}
 k/\rho\to0
 &\ \Longrightarrow\ L\epsmu/\sqrt{k}\to M(W)
 \ \Longrightarrow\ k\simeq (L/M(W))^2\epsmu^2,\\
 \lim_{\mu\to\infty}\frac{k}{\rho}>0
 &\ \Longrightarrow\ \epsmu/\sqrt{k}\to0
 \ \Longrightarrow\ k\simeq (M(W)/D_0)^{1/\xi}\rho.
 \end{aligned}
\]
In particular \(\epsmu^2/k\to0\) and \(k/\rho\to0\) cannot hold simultaneously, since both terms on the right of \eqref{fv:reduced} would vanish whereas \(M(W)>0\).
At \(p=1+\alpha/4<2\), put \(x=\alpha/4\). Then \(\xi=x\), \(\rho=\epsmu^2\), and \(k/\epsmu^2\) has a positive finite limit \(t\) along a subsequence. Hence
\begin{equation}\label{fv:scalar}
 \sqrt t\,(M(W)-D_0t^x)=L,\qquad
 L_*:=\max_{t>0}\sqrt t\,(M(W)-D_0t^x)
 =\frac{2xM(W)}{1+2x}\left(\frac{M(W)}{(1+2x)D_0}\right)^{1/(2x)}.
\end{equation}
Indeed, the derivative of \(t^{1/2}(M(W)-D_0t^x)\) has the sign of \(M(W)-(1+2x)D_0t^x\). Thus \eqref{fv:scalar} requires \(L\le L_*\). Proposition~\ref{fv:heightprop} excludes this inequality.

\subsubsection{Existence, uniqueness and action on the two branches}\label{sec:five-branches}
Assume \(p<1+\alpha/4\). The two limiting scalar equations have simple positive roots. To prove uniqueness near either root, we estimate the difference of the remainders at nearby scales.

\minorheading{Existence at each of the two scales}
Put \(\Phi(k)=M(W) k^2-D_0\mu k^\delta-L\epsmu k^a\), \(r_-=\epsmu^2\) and \(r_+=\rho\). Since \(\mu\rho^\xi=1\), \(a=3/2\) and \(\delta=2+\xi\),
\[
 r_-^{-2}\Phi(r_-t)
 = M(W) t^2-Lt^{3/2}-D_0(\epsmu^2/\rho)^\xi t^\delta,\qquad
 r_+^{-2}\Phi(r_+t)
 = M(W) t^2-D_0t^\delta-L(\epsmu^2/\rho)^{1/2}t^{3/2}.
\]
Thus, as \(\mu\to\infty\), the two functions converge in \(C^1_{\rm loc}(0,\infty)\) to
\[
 f_-(t)=M(W) t^2-Lt^{3/2},\qquad f_+(t)=M(W) t^2-D_0t^\delta .
\]
This convergence concerns the explicit functions \(\Phi(r_\pm t)/r_\pm^2\). The error in \eqref{fv:balance} is a bound on values. We shall use it for existence, and estimate differences separately for uniqueness.
The only positive zeros of \(f_-\) and \(f_+\) are \(t_-=(L/M(W))^2\) and \(t_+=(M(W)/D_0)^{1/\xi}\), respectively. Differentiation gives
\begin{equation}\label{fv:simple}
 t_- f_-'(t_-)=\tfrac12 M(W) t_-^2,\qquad
 t_+ f_+'(t_+)=-\xi M(W) t_+^2.
\end{equation}
\begin{proposition}[Realization of a simple root]\label{fv:exist}
Let \(r=\rho\) or \(r=\epsmu^2\) be one of the reference scales above satisfying \eqref{fv:admiss}. Define
\[
 f(t)=\lim_{\mu\to\infty}r^{-2}
  \left(M(W) (rt)^2-D_0\mu(rt)^\delta-L \epsmu(rt)^a\right).
\]
Then every simple positive root \(t_0\) yields an additional solution with \(k\simeq rt_0\).
\end{proposition}
\begin{proof}
Set \(k_*=rt_0\). Choose \(t_{\rm l}<t_0<t_{\rm r}\) sufficiently close to \(t_0\) that \(|\log(t/t_0)|\le\tau\) and that \(f(t_{\rm l}),f(t_{\rm r})\) are nonzero and of opposite signs. By continuity of dilation and convergence of the rescaled cut-off profiles, choose the interval small enough that \(\inf_{t_{\rm l}\le t\le t_{\rm r}}(Z_{rt},Z_{k_*})_H\ge c>0\) for all sufficiently large \(\mu\). Let \(v=G+B_{rt}+w\), \(w\in X_*\), \(\|w\|_H\le\epsilon r\). By Lemma~\ref{fv:scale}, for \(\epsilon\) small and then \(\mu\) large, \(\langle\F(v),Z_{rt}\rangle\) has opposite signs at the two ends, uniformly over this ball. On its lateral boundary Lemma~\ref{fv:trans} gives
\[
 \langle\F(v),T_* w\rangle>0.
\]
To see the order of these choices, let \(\eta_0=\min\{|f(t_{\rm l})|,|f(t_{\rm r})|\}>0\). Since \(k=rt\) and \(t\) stays in a compact subinterval of \((0,\infty)\), \eqref{fv:balance} gives
\[
 \sup_{\|w\|_H\le\epsilon r}
 \left|r^{-2}\langle\F(G+B_{rt}+w),Z_{rt}\rangle-f(t)\right|
 \le C\epsilon^2+o(1).
\]
Choose \(C\epsilon^2<\eta_0/4\) and then take \(\mu\) large enough that the error is below \(\eta_0/4\). On \(\|w\|_H=\epsilon r\) put \(l=\epsilon r\), \(h=w/l\). Since \(k\lesssim_\epsilon l\) and \(l=o(\epsmu)\), Lemma~\ref{fv:trans} gives
\[
 \langle\F(v),T_*w\rangle\ge\tfrac12c_2\epsilon^2r^2 .
\]
Otherwise a violating sequence would contradict the lower limit in that lemma. All these estimates hold before choosing a finite-dimensional subspace.

Choose increasing finite-dimensional subspaces \(X_j\subset X_*\) containing \(E_*\) whose union is dense in \(X_*\). Use the continuous map on \([t_{\rm l},t_{\rm r}]\times\overline{B_{\epsilon r}(X_j)}\) with scalar component \(\pm\langle\F(v),Z_{rt}\rangle\), negative on the left and positive on the right, and vector component defined by
\((F_j,\phi)_H=\langle\F(v),T_*\phi\rangle\) for \(\phi\in X_j\).
Let \(D_j\) denote the scalar component. On the boundary of the product,
\[
 t\in\{t_{\rm l},t_{\rm r}\}
 \ \Longrightarrow\ (t-t_0)D_j>0,\qquad
 \|w\|_H=\epsilon r
 \ \Longrightarrow\ (F_j,w)_H\ge\tfrac12c_2\epsilon^2r^2.
\]
Both signs persist along the homotopy
\[
 (1-\lambda)(D_j,F_j)+\lambda(t-t_0,w),\qquad 0\le\lambda\le1,
\]
on their respective faces. Hence the Brouwer degree is one. This gives a zero \((t_j,w_j)\) for every \(j\). In particular, we do not need to choose \(w\) as a function of \(t\).

For fixed \(\mu\), take \(t_j\to t\), \(w_j\rightharpoonup w\) in \(H\). Weak lower semicontinuity gives \(\|w\|_H\le\epsilon r\). The Hartree term converges strongly in \(H^{-1}\) by radial compactness in \(L^s\). The correction in \eqref{fv:mod} converges by dominated convergence, being bounded by \(C\mu P_G G^{p-1}\in L^{s/(s-1)}\). The critical term converges weakly in \(L^{Q/(Q-1)}\) by almost everywhere convergence and boundedness. For each \(\phi\in\bigcup_j X_j\), the identity \(\langle\F(v_j),T_*\phi\rangle=0\) holds eventually and passes to the limit. Since \(T_*X_*=X_*\), density gives \(\F(v)|_{X_*}=0\). Also \(Z_{rt_j}\to Z_{rt}\) strongly in \(H\), so the scalar equation gives \(\langle\F(v),Z_{rt}\rangle=0\). By the choice of the interval, \((Z_{rt},Z_{k_*})_H\ge c>0\). For every \(\psi\in H\),
\[
 \psi-\frac{(\psi,Z_{k_*})_H}{(Z_{rt},Z_{k_*})_H}Z_{rt}\in X_*.
\]
Thus the residual vanishes on all radial tests and hence on arbitrary tests by rotation averaging. Now \(v_+/\epsmu\to U\) in \(L^s\) and the comparison following \eqref{fv:mod} gives \(v\ge cG\). Therefore \(v\) solves \eqref{eq:Q}.

The correction is \(o_H(r)\) as \(\mu\to\infty\), with \(r\) the chosen reference scale. Otherwise apply Lemma~\ref{fv:trans} with \(l=\|w\|_H\) and \(h=w/l\). Consequently \eqref{fv:balance} gives \(t\to t_0\), taking the interval to contain only this root. Since \(v/\epsmu\to U\) in \(L^2\), this solution differs from \(T_\mu\). Also \(\|\nabla(v-G)\|_2\to\|\nabla W\|_2\) and \(J_\mu(v)\to\ct\), by Sobolev and \eqref{fv:dens}. It is distinct from \(G\) by its gradient norm. Two different limiting scales yield distinct solutions, since two dilates of \(W\) can approach each other in Dirichlet norm only if the ratio of their scales tends to one. This follows by continuity at finite ratios and weak convergence at ratios tending to zero or infinity.
\end{proof}

\minorheading{Uniqueness at each simple root}

Suppose \(u_i=G+B_i+w_i\), \(i=1,2\), are two solutions as in \eqref{fv:sharp} with \(k_i/r\to t_0>0\) as \(\mu\to\infty\). In particular, \(k_1/k_2\to1\). Write \(k=k_1\), \(B_i=B_{k_i}\), \(Z_i=Z_{k_i}\) and \(d_0=|\log(k_1/k_2)|\). We have
\begin{equation}\label{fv:lower}
 u_i\ge c_3 B_1,\qquad
 |B_1-B_2|+|Z_1-Z_2|\lesssim d_0 B_1,\qquad
 B_1\sim B_2\quad\text{where }\chi>0.
\end{equation}
The first bound follows from \eqref{fv:in} and exterior comparison with \(u_i(k_i)(k_i/|x|)^{N-2}\exp(k_i-|x|)\). The remaining bounds follow from \(k_1/k_2\to1\) and \(|Z_k|+|Y_k|\lesssim B_k\) by integration in \(\log k\).

\begin{lemma}[Relative size of the correction]\label{fv:lip}
Let \(u_1,u_2\) satisfy the preceding assumptions. If \(k_1=k_2\), then \(u_1=u_2\) for all sufficiently large \(\mu\). If \(k_1\ne k_2\), then
\begin{equation}\label{fv:smallw}
 \|w_1-w_2\|_H=o(k d_0).
\end{equation}
\end{lemma}
\begin{proof}
Suppose the assertion fails. After extraction,
\[
 l=\|w_1-w_2\|_H>0,\qquad kd_0\lesssim l,\qquad
 h=(w_1-w_2)/l,\qquad\|h\|_H=1 .
\]
This includes the case \(d_0=0\) and \(w_1\ne w_2\). By \eqref{fv:sharp},
\[
 |(h,Z_1)_H|=\frac{|(w_2,Z_2-Z_1)_H|}{l}
 \le\frac{C\|w_2\|_H d_0}{l}=o(1).
\]
Hence, for \(k_*=k\), \(\|h-\Pi_*h\|_H=o(1)\) and \(\|\Pi_*h\|_H\to1\). The difference to be estimated is
\[
 \frac{u_1-u_2}{l}=h+\frac{B_1-B_2}{l},\qquad
 \left\|\frac{B_1-B_2}{l}\right\|_H\lesssim\frac{d_0}{l}.
\]
The second bound can be of order \(1/k\). We therefore subtract the equations of the two cut-off bubbles before testing by \(T_*\Pi_*h\).

\proofstep{Critical term.}
Let \(B(t)=(1-t)B_2+tB_1\), \(w(t)=(1-t)w_2+tw_1\), \(u(t)=G+B(t)+w(t)\). Then \(u(t)=(1-t)u_2+tu_1>0\). Since \(k_1/k_2\to1\) and the cut-off is common, \(B(t)\sim B_1\) on their common support, uniformly in \(t\). We claim that uniformly on \(0\le t\le1\),
\begin{equation}\label{fv:derloc}
 \|[u(t)^{Q-2}-B(t)^{Q-2}] B_1\|_{H^{-1}}=o(k).
\end{equation}
In fact, put \(D_t=G+|w(t)|\). The mean value theorem and H\"older's inequality give
\[
 \|[u(t)^{4/3}-B(t)^{4/3}]B_1\|_{H^{-1}}
 \lesssim \|B_1^{4/3}D_t+B_1D_t^{4/3}\|_{10/7}
 \lesssim k^{3/2}(\epsmu+\epsmu^{4/3})+\|w(t)\|_Q+\|w(t)\|_Q^{4/3}=o(k).
\]
Indeed, \(B_1(r)\lesssim k^{-3/2}\) for \(r<k\) and \(B_1(r)\lesssim k^{3/2}r^{-3}\) for \(k\le r\le2\). Thus
\[
 \int B_1^{10/7}\lesssim k^{20/7}
       +k^{15/7}\int_k^2 r^{-2/7}\,dr=O(k^{15/7}).
\]
Also \(W^{40/21}\in L^1(\R^5)\), so scaling gives \(\int B_1^{40/21}=O(k^{15/7})\). Hence \(\|B_1\|_{10/7}+\|B_1^{4/3}\|_{10/7}=O(k^{3/2})\). This proves \eqref{fv:derloc}. Integrating the derivative along the segment and using \eqref{fv:derloc} gives
\[
 \frac{u_1^{Q-1}-u_2^{Q-1}-B_1^{Q-1}+B_2^{Q-1}}{l}
 =(Q-1)B_1^{Q-2}h+o_{H^{-1}}(1).
\]
The error from the cut-off and mass terms in the equation for \(B_1-B_2\) is \(o(k)d_0=o(l)\) by \eqref{fv:b1}--\eqref{fv:b2}.

\proofstep{The divided local power.}
Put \(P_i=P_{u_i}\). Where \(u_i\le u_j\) put \(P_{\rm lo}=P_i\), choosing \(P_1\) at equality. For \(u_{\rm hi}=\max(u_1,u_2)\), set
\[
 a_{12}=\mu P_{\rm lo}\frac{u_1^{p-1}-u_2^{p-1}}{u_1-u_2}.
\]
At equality use the derivative. Then
\[
 \mu(P_1u_1^{p-1}-P_2u_2^{p-1})
 =a_{12}\,(u_1-u_2)+\mu(P_1-P_2)u_{\rm hi}^{p-1},\qquad
 \int a_{12}\phi^2\le(p-1)\|\phi\|_H^2.
\]
Indeed, let \(z=\min(u_1,u_2)\), \(d=u_1-u_2\), and take a smooth
nonincreasing function \(\eta\) equal to one on \((-\infty,0]\) and
zero on \([1,\infty)\). For \(\varepsilon>0\) and a nonnegative smooth
compactly supported test \(\psi\), test the two equations with
\(\eta(d/\varepsilon)\psi\) and \((1-\eta(d/\varepsilon))\psi\), respectively.
On adding, the extra gradient term on the left is
\[
 \frac1\varepsilon\int \eta'(d/\varepsilon)|\nabla d|^2\psi\le0.
\]
Dropping it and the nonnegative critical term on the right, and then
letting \(\varepsilon\downarrow0\), gives
\[
 (-\Delta+1)z\ge\mu P_{\rm lo}z^{p-1}
 \quad\text{weakly},\qquad
 P_{\rm lo}=P_1\mathbf1_{\{d\le0\}}+P_2\mathbf1_{\{d>0\}} .
\]
Here we used the Sobolev chain rule for the minimum. By concavity,
\(0\le a_{12}\le(p-1)\mu P_{\rm lo}z^{p-2}\). The positive solution
inequality now gives the asserted form bound.

On compact annuli \(u_i/\epsmu\to U\) uniformly by monotonicity, continuity of \(U\) and \(L^2\) convergence. Thus \(P_{u_i/\epsmu}\to P_U\) uniformly there. Indeed, a ball of radius \(\epsilon\) about the evaluation point contributes \(O(\epsilon^\alpha)\) as \(\epsilon\downarrow0\), uniformly for large \(\mu\). For fixed \(\epsilon>0\), on its complement the kernel is in \(L^{2N/(N-\alpha)}\), so use strong \(L^s\) convergence. Hence \(a_{12}\to(p-1)P_U U^{p-2}\) uniformly on compact annuli. On \(|x|\le Rk\) one has \(k^2 a_{12}=o(1)\) uniformly by \eqref{fv:lower} and \eqref{cap} and \eqref{inner}. With \(\beta=(N+\alpha)/(2p)\),
\[
 k^2 P_{u_i/\epsmu}(0)(u_i(0)/\epsmu)^{p-2}
 \lesssim k^2(u_i(0)/\epsmu)^{(2-\delta/p)/\beta}
 \lesssim k^{\delta/p}.
\]
Moreover
\begin{equation}\label{fv:Ab}
 \|a_{12} B_1\|_{H^{-1}}=o(k).
\end{equation}
In fact, \(a_{12} B_1^2\lesssim\mu(P_1+P_2)B_1^p\). By \eqref{fv:mixD}, \eqref{fv:dens} and \(\|w_i\|_H=o(k)\), the integral on the right is \(O(k^2)\). On \(|x|>Rk\) it is \(o_R(1)k^2+o(k^2)\), where we first let \(k\to0\) with \(R\) fixed and then \(R\to\infty\). Indeed, the rescaled \(B_i^p\) have uniformly small \(L^m\) tails and the \(G^p\) contribution is \(o(k^2)\). For \(\|\phi\|_H\le1\), use Cauchy--Schwarz on each part to bound \(\int a_{12} B_1|\phi|\). On the inner ball \(\int_{B_{Rk}} a_{12}\phi^2=o(1)\) as \(k\to0\) at fixed \(R\), by the bound for \(k^2a_{12}\) and Sobolev. On the exterior use the form bound and then let \(R\to\infty\). More explicitly, uniformly for \(\|\phi\|_H\le1\),
\[
 \frac1k\int a_{12}B_1|\phi|
 \lesssim \left(\int_{B_{Rk}}a_{12}\phi^2\right)^{1/2}
 +\left(k^{-2}\int_{|x|>Rk}a_{12}B_1^2\right)^{1/2}.
\]
Taking the upper limit as \(k\to0\) and then letting \(R\to\infty\) gives \eqref{fv:Ab} and removes \(a_{12}\,(B_1-B_2)/l\).

\proofstep{The divided density.}
For \(v(t)=G+B(t)+w(t)\) as above,
\[
 \sqrt\mu\,(u_1^p-u_2^p)
 =\sqrt\mu\,(B_1^p-B_2^p)+p l\, U^{p-1}h+o_I(l).
\]
Indeed, integrate the derivative along the segment. The \(w_1-w_2\) term uses \(v(t)/\epsmu\to U\) in \(L^s\). The error on \(B_1-B_2\) is \(o_I(k)d_0\) by the geometric mean bound in \eqref{fv:second}. Put \(D_k=\sqrt\mu(B_1^p-B_2^p)/l\). Since \(kd_0\lesssim l\), \eqref{fv:lower} implies
\[
 |D_k|\lesssim \frac{\sqrt\mu\,d_0}{l} B_1^p
         \lesssim\frac{\sqrt\mu}{k}B_1^p .
\]
For \(\psi\rightharpoonup\psi_0\) in \(H\), radial compactness and \(u_{\rm hi}/\epsmu\to U\) in \(L^s\) give
\[
 \big\|(u_{\rm hi}/\epsmu)^{p-1}\psi-U^{p-1}\psi_0\big\|_m
 \lesssim\|u_{\rm hi}/\epsmu-U\|_s^{p-1}\|\psi\|_s
       +\|U\|_s^{p-1}\|\psi-\psi_0\|_s\to0 .
\]
Hence by \eqref{fv:uniformweak} the pairing with \(D_k\) tends to zero uniformly on the unit ball of \(H\). Since \(\sqrt\mu\,\epsmu^{p-1}=1\), the surviving pairing is \(p\B(U^{p-1}h,U^{p-1}\psi)\) up to \(o(1)\).

Combining the estimates, we obtain for \(\psi=T_*\Pi_*h\)
\[
 0=(h,\psi)_H-(Q-1)\int B_1^{Q-2}h\psi-\int a_{12} h\psi
 -p\B(U^{p-1}h,U^{p-1}\psi)+o(1).
\]
All four forms are bounded uniformly on \(H\times H\). Thus replacing \(h\) by \(\Pi_*h\) in the first entry costs \(o(1)\). Let \(h_0,h_1\) be the outer and inner weak limits as in Lemma~\ref{fv:trans}. By the two local limits of \(a_{12}\) and its global form bound, the argument of that lemma gives
\[
 \begin{aligned}
 0&\ge\langle\mathcal L_U h_0,T_Uh_0\rangle
   +\langle(-\Delta-(Q-1)W^{Q-2})h_1,T_Wh_1\rangle
   +(2-p)D_{\rm loss}\\
 &\ge \min\{2(p-1),c_U,Q-2,4/(N+4),2-p\}
       \big(\|h_0\|_H^2+\|\nabla h_1\|_2^2+D_{\rm loss}\big)>0.
 \end{aligned}
\]
Here the expression in parentheses equals one. This contradiction gives \(w_1=w_2\) if \(d_0=0\) and \(\|w_1-w_2\|_H/(kd_0)\to0\) otherwise.
\end{proof}

\begin{lemma}[Difference of the scale equations]\label{fv:diff}
With \(k_1\ne k_2\), put \(\Phi(k)=M(W) k^2-D_0\mu k^\delta-L \epsmu k^a\). Then
\[
 0=\Phi(k_1)-\Phi(k_2)+o(k^2d_0).
\]
\end{lemma}
\begin{proof}
Use the expansion of Lemma~\ref{fv:scale} after subtracting the equation for \(G\) at each scale. We verify the smaller error needed here. Interpolate \(\log k(t)\) affinely between \(\log k_2,\log k_1\), and interpolate \(w(t)\) affinely as before. In this proof \(B(t)=B_{k(t)}\), \(Z(t)=Z_{k(t)}\), \(v(t)=G+B(t)+w(t)\). A prime denotes \(d/dt\). By \eqref{fv:lower}, \eqref{fv:smallw} and \(|B(t)-B_i|\le C d_0 B_i\),
\[
 v(t)\ge c_4 B(t),\qquad v(t)\ge c_4 G,\quad
 |B'|+|Z'|\lesssim d_0 B,\qquad \|w'\|_H=o(kd_0).
\]
Indeed, \(v(t)\) differs from the straight interpolation of \(u_i\) by \(O(d_0)B\) and the latter interpolation dominates both \(G\) and \(B\) up to constants.
On the common support \(B(t)\sim B_1\) and \(|Z(t)|\lesssim B_1\), uniformly in \(t\). Also \(\sup_t\|w(t)\|_H=o(k)\). Hence, arguing as in the proof of Lemma~\ref{fv:lip}, we obtain
\[
 \|[v(t)^{4/3}-B(t)^{4/3}]B_1\|_{10/7}
 \lesssim k^{3/2}(\epsmu+\epsmu^{4/3})+\|w(t)\|_Q+\|w(t)\|_Q^{4/3}=o(k).
\]
Since \(|Z(t)|\lesssim B_1\), the same bound holds with \(Z(t)\) in place of \(B_1\). Thus the pairing with \(w'(t)\) is \(o(k^2d_0)\) by \eqref{fv:smallw}.
Throughout the differentiation we use
\(\langle J_\mu'(v(t)),Z(t)\rangle\). The auxiliary truncation in the
construction of the solutions does not enter this pairing.

\proofstep{Local terms.}
The cut-off and mass errors have differences \(o(k^2d_0)\) by \eqref{fv:b1}--\eqref{fv:b2} and \eqref{fv:smallw}. For the term with \(w\partial_{\log k} R_k\), the same annular estimate holds for \(\partial_{\log k}^2 R_k\) by direct differentiation. In \eqref{fv:localG} the logarithmic derivative of the left side is \(aL \epsmu k^a+o(k^2)\) by rescaling the differentiated integrand. Indeed, the two differentiated factors are bounded by \(C W^{Q-1}\) after scaling, and the limiting integral is obtained by differentiating the identity for the constant background. For the remainder set
\[
 R(B,y)=(B+y)^{Q-1}-B^{Q-1}-(Q-1)B^{Q-2}y,\qquad y=G+w(t).
\]
When \(B+y\ge c_4B\), both \(B|R|\) and \(B^2|\partial_B R|\) are bounded by \eqref{fv:taylor} with a larger constant. This follows by Taylor expansion for \(|y|\le B/2\) and the power bounds on its complement. Their integrals are \(o(k^2)\) since \(w(t)=o_H(k)\). The \(y'\) contribution against \(Z\) is \(o(k^2d_0)\) by \eqref{fv:derloc} and \eqref{fv:smallw}. The term with \(G^{Q-1}Z'\) is \(O(d_0 k^a \epsmu^{Q-1})\). This proves the required bound for all local errors.

\proofstep{The fixed potential.}
For the derivative of \(\mu\int P_G(v^{p-1}-G^{p-1})Z\), the term containing \(Z'\) is \(o(k^2d_0)\) by the estimate used for \eqref{fv:balance}. The one containing \(w'\) is bounded by \(C\int_{B_2} B|w'|=o(k^2d_0)\). Finally
\[
 \mu\int P_G v^{p-2}B^2
 \lesssim \int_{B_2} B^2\min\{1,(G/B)^{2-p}\}=o(k^2)
\]
by dominated convergence on the inner scale. Since \(|B'|\lesssim d_0 B\) and \(|Z|\lesssim B\), the term containing \(B'\) is \(o(k^2d_0)\).

\proofstep{The varying potential.}
Put \(X=\sqrt\mu(v^p-G^p)\), \(Y=\sqrt\mu\,v^{p-1}Z\), \(X_b=\sqrt\mu B^p\), \(Y_b=\sqrt\mu B^{p-1}Z\). Uniformly on the path,
\[
 \rI{X-X_b}+\rI{Y-Y_b}=o(k),\qquad
 \rI{X'-X_b'}+\rI{Y'-Y_b'}=o(kd_0).
\]
The first assertion follows from \eqref{fv:dens} and \eqref{fv:second} with \(l=k\), \(h=w/k=o_H(1)\). For the second, the terms containing \(w'\) are at most \(C\sqrt\mu\|v\|_s^{p-1}\|w'\|_s=o(kd_0)\) since \(|Z|\lesssim v\). For the others apply the estimate in \eqref{fv:second} and
\begin{equation}\label{fv:negative-power}
 |v^{p-2}-B^{p-2}| B^2
 \lesssim [B\,(G+|w|)]^{p/2}\qquad(B>0).
\end{equation}
Indeed, for \(|v-B|\le B/2\), the mean value theorem bounds the left side by \(CB^{p-1}|v-B|\le C(B|v-B|)^{p/2}\). Otherwise \(v\ge c_4B\) gives the bound \(CB^p\le C(B|v-B|)^{p/2}\). The proof uses only \(1<p<2\), \(v\gtrsim B\) and \(|v-B|\le G+|w|\). All terms containing \(Z\) vanish off the support of \(B\). These bounds also justify integration of the derivatives by the HLS inequality. By Cauchy--Schwarz in the Riesz pairing,
\begin{align*}
 \left|\frac d{dt}\big(\B(X,Y)-\B(X_b,Y_b)\big)\right|
 &\le\rI{X'-X_b'}\rI Y+\rI{X_b'}\rI{Y-Y_b}\\
 &\quad+\rI{X-X_b}\rI{Y'}+\rI{X_b}\rI{Y'-Y_b'}
  =o(k^2d_0).
\end{align*}
Indeed, the two undifferentiated norms are \(O(k)\), and the differentiated norms are \(O(kd_0)\). The differentiated cut-off error is estimated at the end of Lemma~\ref{fv:scale}. Hence, uniformly for \(0\le t\le1\),
\[
 \left|\frac d{dt}\big(\langle J_\mu'(v(t)),Z(t)\rangle-\Phi(k(t))\big)\right|
 \le o(1) k^2d_0 .
\]
Since \(J_\mu'(v(0))=J_\mu'(v(1))=0\), integration gives the assertion.
\end{proof}

\minorheading{Action on the two branches}
\begin{lemma}[The action at an additional solution]\label{fv:energyfive}
Let \(u\) be an additional solution satisfying \eqref{fv:sharp}. Then
\begin{equation}\label{fv:actionbalance}
 J_\mu(u)-m_\mu-\ct
 =\tfrac12 M(W) k^2-\tfrac{D_0}{\delta}\mu k^\delta
          -\tfrac{L}{a}\epsmu k^a+o(k^2).
\end{equation}
\end{lemma}
\begin{proof}
Write \(y=B+w\) and subtract the linear term \(\langle J_\mu'(G),y\rangle=0\).
The local energy at \(y\) equals \(\ct+M(W) k^2/2+o(k^2)\).
Indeed, truncating the Dirichlet and critical integrals at \(B\) costs \(O(k^{2a})\). The first variation at \(B\) has norm \(o(k)\) by \eqref{fv:b1}--\eqref{fv:b2}, and the Taylor error is \(O(\|w\|_H^2)\).
For the critical interaction write
\[
 C(y)=\tfrac1Q\int\big[(G+y)_+^Q-G^Q-y_+^Q-QG^{Q-1}y\big].
\]
By \eqref{fv:loc} at \(w=0\), \(\|C'(B)\|_{H^{-1}}=o(k)\). The first derivative is Lipschitz on bounded sets in \(H\), so \(C(y)=C(B)+o(k^2)\). For \(B\ge G\), Taylor expansion bounds the error after subtracting \(Q B^{Q-1}G\) in the integrand by \(C B^{Q-2}G^2\). On \(B<G\) the bound is \(C G^{Q-2} B^2\), since \(Q>3\). Hence
\[
 C(y)=\int B^{Q-1}G+o(k^2)
 =\tfrac{L}{a}\epsmu k^a+o(k^2)
\]
by \eqref{fv:gb}, \eqref{fv:admiss} and dominated convergence.

For the remaining interaction set \(X=\sqrt\mu(u^p-G^p)\). Its contribution before subtraction from the energy is
\[
 \tfrac1{2p}\B(X,X)
   +\tfrac\mu p\int P_G\big[u^p-G^p-pG^{p-1}y\big].
\]
By \eqref{fv:dens} with \(l=k\), the first term is
\(\mu k^\delta \D(W)/(2p)+o(k^2)\). For the second use
\[
 0\le u^p-G^p-pG^{p-1}y\lesssim B^p+G^{p-2}w^2.
\]
If \(2|w|\ge B\), use the quadratic bound at the positive base \(G\), splitting at \(|y|=G/2\). Otherwise use the H\"older bound on the power derivative. Now \eqref{fv:mixD}, \eqref{fv:picone} and \(\|w\|_H=o(k)\) give \(o(k^2)\). Since \(D_0/\delta=\D(W)/(2p)\), this proves \eqref{fv:actionbalance}.
\end{proof}

\subsubsection{The strict comparison at the transition}\label{sec:five-transition}
For the rest of the section write \(x=\alpha/4\), \(p=1+x\), \(0<x<1\) and
\[
 h=U(0),\quad \theta=\frac{2+x}{2+2x},\qquad
 D_0=\theta \D(W),\quad L=\tfrac32 h\int W^{7/3}.
\]
\begin{proposition}[Height of the outer profile]\label{fv:heightprop}
Let \(0<x<1\), \(p=1+x\) and \(\alpha=4x\). Then \(L>L_*\), where \(L_*\) is defined in \eqref{fv:scalar}.
\end{proposition}
The proof uses the convexity in Proposition~\ref{conv} and the decay in \eqref{tail}. All estimates in the proof concern the pure equation \eqref{eq:pure} in dimension five. In the curvature estimates \(Q\) denotes a local curvature bound.
\proofstep{Normalization.}

Set \(d=5/2\), \(H=d+2x\), \(\sigma=(1+x)/(1+4x/5)\) and
\[
 c=\frac{x}{d(2+x)},\qquad v(y)=h^{-1}U(y/\sqrt c),\qquad \Lambda=h^{2x}c^{-2x}.
\]
By the total mass identity used in \eqref{average}, \(\D(U)/M(U)=1/\theta\). Hence \(A(U)/M(U)=1/\theta-1=x/(2+x)\). In the new variables,
\begin{align}
 -c\Delta v+v&=\Lambda(I_{4x}*v^p)v^x,\qquad v(0)=1,\label{fv:normeq}\\
 A(v)&=dM(v),\qquad \theta\Lambda\D(v)=M(v).\label{fv:normid}
\end{align}
The sharp Hardy--Littlewood--Sobolev inequality \cite{Lieb} gives
\begin{equation}\label{fv:hls}
 \D(v)\le C_x\|v\|_{2\sigma}^{2p},\qquad
 C_x=\frac{\Gamma(5/2-2x)}{2^{4x}\Gamma(5/2+2x)}
       \left(\frac{\pi^3}{32}\right)^{-4x/5}.
\end{equation}
In this normalization the constant is obtained by using the extremal density \((1+|y|^2)^{-H}\).
Define
\begin{equation}\label{fv:AE}
 \widehat M(v)=\frac{M(v)}{\pi^d},\qquad
 E=\frac1x\log\frac{C_x\sigma^{-H}M(v)^{1+4x/5}}{\D(v)}.
\end{equation}
By Proposition~\ref{conv}, \(s\mapsto\log v(\sqrt s)\) is convex and vanishes at zero. Since \(\sigma>1\), we have \(v(r)^\sigma\le v(\sqrt\sigma r)\). Thus
\[
 \int v^{2\sigma}\le\sigma^{-d}M(v),\qquad E\ge0,
\]
since \(p/\sigma=1+4x/5\) and \(dp/\sigma=H\).

\proofstep{Evaluation of the interactions.}
For \(b>0\) put \(f_b(y)=(1+|y|^2)^{-b}\). If \(b>2x\) and \(2b>H\), then
\begin{equation}\label{fv:beta}
 \B(f_b,f_b)=
 \frac{\pi^{5/2}\Gamma(5/2-2x)}{2^{4x}\Gamma(5/2)}
 \frac{\Gamma(2b-H)\Gamma(b-2x)^2}
      {\Gamma(b)^2\Gamma(2b-4x)}.
\end{equation}
Indeed, for the two Gaussian densities with parameters \(s,t>0\) direct integration gives
\[
 \B(\exp(-s|\cdot|^2),\exp(-t|\cdot|^2))=
 \frac{\pi^{5/2}\Gamma(5/2-2x)}{2^{4x}\Gamma(5/2)}
 (st)^{-2x}(s+t)^{-5/2+2x}.
\]
Integrate against \((st)^{b-1}\exp(-s-t)/\Gamma(b)^2\) and use the variables \(s+t\) and \(s/(s+t)\). Tonelli's theorem and the gamma and beta integrals give \eqref{fv:beta}. Thus
\[
 d_W:=\frac{\D(W)}{M(W)}=15^{2x}
 \frac{\B(f_{3p/2},f_{3p/2})}{\pi^3/2},\qquad
 \int f_{3/2}^2=\frac{\pi^3}{2},\qquad
 \frac{L}{M(W)}=\frac8{5\pi}h.
\]
Put
\begin{equation}\label{fv:RF}
 R(x)=\frac{4(1+2x)}{5\pi^2 d(2+x)}
 \left(\frac{(1+2x)d_W\,\sigma^H}{C_x}\right)^{1/(2x)},
 \qquad F(x)=2x\log R(x).
\end{equation}
Since \(h=c\Lambda^{1/(2x)}\) and \(D_0/M(W)=\theta d_W\), \eqref{fv:scalar} yields
\begin{align}
 2\log\frac{L}{L_*}
 &=\frac{F(x)+\log(\theta\Lambda C_x)-H\log\sigma}{x}+2\log\pi\label{fv:height1}\\
 &=\frac{F(x)}x+\frac45\log\frac1{\widehat M(v)}+E.\label{fv:height2}
\end{align}
Indeed, by \eqref{fv:normid} and \eqref{fv:AE},
\[
 \log(\theta\Lambda C_x)-H\log\sigma
 =xE-\frac{4x}{5}\log M(v).
\]
Since \(M(v)=\pi^{5/2}\widehat M(v)\), the term \(-\tfrac45\cdot\tfrac52\log\pi\) cancels \(2\log\pi\) in \eqref{fv:height1}.
In particular, a possible root at the transition would have to satisfy
\[
 L\le L_*
 \ \Longrightarrow\
 \frac45\log \widehat M(v)\ge\frac{F(x)}x+E\ge\frac{F(x)}x .
\]
By \eqref{fv:AE}, \eqref{fv:hls} and the preceding bound on \(\int v^{2\sigma}\),
\[
 xE=\log\frac{C_x\|v\|_{2\sigma}^{2p}}{\D(v)}
   +\frac p\sigma\log\frac{\sigma^{-d}M(v)}{\int v^{2\sigma}},
 \qquad
 \log\frac{C_x\|v\|_{2\sigma}^{2p}}{\D(v)}\ge0,\qquad
 \log\frac{\sigma^{-d}M(v)}{\int v^{2\sigma}}\ge0 .
\]
Thus any upper bound on \(\widehat M(v)\) and any lower bound on either logarithm can be used simultaneously. This is useful for small \(x\), where the sign of \(F(x)\) alone does not decide the comparison.

\begin{lemma}[Bounds for the scalar function]\label{fv:elem}
Let \(0<x<1\). Then \(F\) extends continuously to \(F(0)=0\) and
\begin{equation}\label{fv:Fb}
 F(x)/x\text{ is strictly increasing},\qquad
 F'(0)>-0.134,\qquad F(1/16)>0.
\end{equation}
\end{lemma}
\begin{proof}
Write \(\ddg{a}{b}=\log\Gamma(a+b)-\log\Gamma(a)\).
Applying the duplication formula to the last gamma factor in the denominator of \eqref{fv:beta} gives
\[
 \frac{\Gamma(b-2x)^2}{\Gamma(2b-4x)}
 =2^{1-2b+4x}\sqrt{\pi}\,
 \frac{\Gamma(b-2x)}{\Gamma(b-2x+1/2)}.
\]
Take \(b=3p/2\). Since \((1+2x)\Gamma(1/2+x)=2\Gamma(3/2+x)\), collecting the factors in \eqref{fv:RF} gives
\begin{equation}\label{fv:expansion}
\begin{aligned}
 F(x)={}&2x\log\frac{6(1+2x)}{5(2+x)}+x\log2-\frac{8x}5\log\pi+H\log\sigma\\
 &+\ddg{3/2}{x}+\ddg{3/2}{-x/2}-2\ddg{3/2}{3x/2}
  -\ddg{2}{-x/2}+\ddg{5/2}{2x}.
\end{aligned}
\end{equation}
In particular \(F(0)=0\). The digamma recurrence and duplication formulas give
\[
 F'(0)=2\log(6/5)-\tfrac85\log\pi+\tfrac43.
\]
Write \(\trig(t)=(\log\Gamma)''(t)=\sum_{j=0}^\infty(t+j)^{-2}\).
Trapezoidal integration on \([t+j,t+j+1]\) and midpoint integration on
\([t+j-1/2,t+j+1/2]\) give, for \(t>1/2\),
\begin{equation}\label{fv:trig}
 \frac1t+\frac1{2t^2}<\trig(t)<\frac1{t-1/2}.
\end{equation}
The series is strictly decreasing, so \(\trig(3/2-x/2)>\trig(2-x/2)\). Also
\[
 (H\log\sigma)''=\frac{3+4x}{2(1+x)^2}-\frac{4}{H},\qquad
 4\trig(H)-\frac4H>\frac{2}{H^2}.
\]
Differentiate \eqref{fv:expansion} twice and apply \eqref{fv:trig}. Then
\begin{equation}\label{fv:rational}
 F''(x)>\frac{8(1+x)}{(1+2x)^2}-\frac{2(4+x)}{(2+x)^2}
 +\frac{4(2+x)}{(3+2x)^2}
 -\frac9{2+3x}+\frac8{(5+4x)^2}+\frac{3+4x}{2(1+x)^2}.
\end{equation}
After multiplication by the product of the six denominators, including the factor two in the last one, the right side has numerator
\[
 15152+108428x+332820x^2+570373x^3+590286x^4
 +366312x^5+119832x^6+7600x^7-6912x^8-1536x^9.
\]
As \(6912x^8+1536x^9\le8448x^6\) on \([0,1]\), this is positive.
Hence \(F''>0\), which proves the monotonicity. The rational bounds in Subsection~\ref{fv:const5} give the two signs in \eqref{fv:Fb}.
\end{proof}

\minorheading{Mass and moment estimates}\label{fv:layers5}
Use \(s=r^2\) temporarily. Set \(q(s)=-2\log v(\sqrt{s})\) and \(T=q^{-1}\). The function \(q\) is increasing and concave, \(q(0)=0\), and \(q(s)\to\infty\). In particular \(T(z)/z\) is nondecreasing. Polar integration over superlevel balls gives
\begin{equation}\label{fv:layer}
 \frac{\int v^{2b}}{\pi^d}
 =\frac{b}{\Gamma(d+1)}\int_0^\infty e^{-bz}T(z)^d\,dz,\qquad b\ge1.
\end{equation}
Since \(v'(r)=-r q'(r^2)v(r)\), the substitution \(z=q(s)\) yields
\begin{equation}\label{fv:energy}
 \frac{\int|\nabla v|^2}{d\pi^d}
 =\frac1{\Gamma(d+1)}\int_0^\infty e^{-z}\frac{T(z)^d}{T'(z)}\,dz=\widehat M(v).
\end{equation}

\begin{lemma}[A weighted moment inequality]\label{fv:layerlemma}
Let \(S(0)=0\), \(S'>0\), \(S''\ge0\), and suppose \(B=T/S\) is nondecreasing. Assume \(C_S<\infty\), where we set
\[
 C_S=\frac{\int_0^\infty e^{-z}S(z)^d\,dz}{\Gamma(d+1)},\qquad
 d\nu=\frac{e^{-z}S(z)^d\,dz}{C_S\Gamma(d+1)}.
\]
Then
\begin{equation}\label{fv:layerbound}
 \widehat M(v)\le C_S\left(\int\frac{d\nu}{S'}\right)^d,\qquad
 \frac{\int v^{2b}}{M(v)}\le b\int e^{-(b-1)z}\,d\nu,\quad b\ge1.
\end{equation}
\end{lemma}
\begin{proof}
By \eqref{fv:layer}--\eqref{fv:energy}, \(T'\ge BS'\) and the opposite monotonicities of \(B\) and \(1/S'\),
\[
 \frac{\widehat M(v)}{C_S}=\int B^d\,d\nu=\int\frac{B^d}{T'}\,d\nu
 \le\int\frac{B^{d-1}}{S'}\,d\nu
 \le\left(\int B^d\,d\nu\right)^{1-1/d}\int\frac{d\nu}{S'}.
\]
Here the covariance inequality follows by integrating the product of the two differences against \(d\nu(z)d\nu(w)\), and the last power follows by H\"older. The same covariance inequality applied to \(B^d\) and \(e^{-(b-1)z}\) proves the other bound.
\end{proof}

Taking \(S(z)=z\) gives \(\widehat M(v)\le1\). Hence \eqref{fv:height2}, \(E\ge0\) and Lemma~\ref{fv:elem} prove \(L>L_*\) for \(1/16\le x<1\).

\begin{proposition}[Strict comparison from concavity]\label{fv:power}
Assume \(0<x\le1/16\) and \(s\mapsto v(\sqrt{s})^{-1/16}\) is concave. Then
\[
 \log \widehat M(v)<-0.138,\qquad E\ge\frac{7}{256\sigma},\qquad L>L_*.
\]
\end{proposition}
\begin{proof}
Put \(n=32\), \(S(z)=n(e^{z/n}-1)\). Then \(S(q(s))=n(v(\sqrt{s})^{-1/16}-1)\) is concave and vanishes at zero. Thus \(S(z)/T(z)\) is nonincreasing. Substituting \(u=e^{-z/n}\) in the integrals gives
\[
 C_S=n^d\frac{\Gamma(n-d)}{\Gamma(n)},\qquad
 \int\frac{d\nu}{S'}=\frac{n-d}{n+1}.
\]
By \eqref{fv:layerbound},
\begin{equation}\label{fv:A32}
 \widehat M(v)\le A_{32}:=\left(\frac{n(n-d)}{n+1}\right)^d\frac{\Gamma(n-d)}{\Gamma(n)},\qquad
 \frac{\int v^{2b}}{M(v)}\le\frac{\Gamma(nb-d)\Gamma(n)}{\Gamma(nb)\Gamma(n-d)}.
\end{equation}
Subsection~\ref{fv:const5} gives the stated estimate for \(\log A_{32}\). Write \(\psi=(\log\Gamma)'\). By \eqref{fv:trig}, for \(b\ge1\),
\[
 n\big(\psi(nb)-\psi(nb-d)\big)
 > n\int_0^d\left(\frac1{nb}+\frac{u+1/2}{(nb)^2}\right)du
 =\frac{d}{b}+\frac{d(d+1)}{2nb^2}.
\]
Integration from \(1\) to \(\sigma\) and \eqref{fv:A32} imply
\[
 \log\frac{\sigma^{-d}M(v)}{\int v^{2\sigma}}
 \ge\frac{d(d+1)}{2n}(1-1/\sigma).
\]
Hence by \eqref{fv:hls} and \eqref{fv:AE},
\[
 E\ge\frac{1+4x/5}{x}\frac{d(d+1)}{2n}(1-1/\sigma)
 =\frac{7}{256\sigma}.
\]
As \(\sigma\le17/16\), \eqref{fv:height2} and \eqref{fv:Fb} yield
\begin{equation}\label{fv:margin}
 2\log\frac{L}{L_*}>-0.134+\frac45\cdot0.138+\frac7{272}>0.
\end{equation}
\end{proof}

\minorheading{A curvature inequality for the Riesz potential}
From here on \(t=r^2/2\). We use the same letter for a radial function and its profile in \(t\). Primes denote \(t\)-derivatives unless another variable is indicated. For a positive decreasing function set
\[
 \mathcal K(f)=\frac{(\log f)''}{((\log f)')^2}
 =\left(\frac1{-(\log f)'}\right)'.
\]
For \(j>0\), \(\mathcal K(f)\ge j\) is equivalent to concavity of \(f^{-j}\). At \(j=0\) it means convexity of \(\log f\).

\begin{lemma}[Curvature transfer]\label{fv:transfer}
Let \(0<\beta\le1/8\), \(0\le j\le1/16\). Suppose \(f>0\) is smooth, radial, bounded and integrable in \(\R^5\), \(f'<0\) and \(\mathcal K(f)\ge j\). Put \(P=I_{2\beta}*f\). Then
\begin{equation}\label{fv:transferbound}
 P P''\ge(1+\mathfrak q(j))(P')^2,\qquad
 1+\mathfrak q(j)=\left(1+\frac{j}{1-\beta j}\right)
       \left(1+\frac{\beta}{(d+1)(d-\beta)}\right).
\end{equation}
\end{lemma}
\begin{proof}
Fix a point \(t_0>0\) and put \(a=-(\log f)'(t_0)>0\). The tangent inequality for \(f^{-j}\), or for \(\log f\) if \(j=0\), gives
\begin{equation}\label{fv:touch}
 f(t)\ge f_0(t):=
 \begin{cases}
 f(t_0)(1+ja(t-t_0))^{-1/j}, &j>0,\\
 f(t_0)e^{-a(t-t_0)},&j=0.
 \end{cases}
\end{equation}
The affine factor at \(t=0\) is positive since the tangent dominates \(f^{-j}(0)>0\). Hence \(h_0=f-f_0\ge0\) and \(h_0(t_0)=h_0'(t_0)=0\). We prove \eqref{fv:transferbound} at \(t_0\) for each part. The inequality is preserved under addition and positive integration by Cauchy--Schwarz.

\proofstep{The tangent profile.}
Write \(\nu=d-\beta\). For \(\lambda>0\) the heat representation gives
\begin{equation}\label{fv:gaussR}
 I_{2\beta}*e^{-\lambda t}
 =\frac{(2\lambda)^{-\beta}}{\Gamma(\beta)}
 \int_0^1 e^{-\lambda t z}z^{\nu-1}(1-z)^{\beta-1}\,dz.
\end{equation}
Indeed, the heat evolution at time \(s\) equals
\((1+2\lambda s)^{-d}\exp(-\lambda t/(1+2\lambda s))\).
Integrate it against \(s^{\beta-1}ds/\Gamma(\beta)\) and put \(z=(1+2\lambda s)^{-1}\).

For \(j>0\), write \(f_0(t)=C(1+\omega t)^{-\ell}\) with \(\omega>0\), \(\ell=1/j\). Integrating \eqref{fv:gaussR} with \(\lambda=\omega u\) against \(u^{\ell-1}e^{-u}du/\Gamma(\ell)\) shows that \(P_0=I_{2\beta}*f_0\) is a positive constant times
\[
 \int_0^1 (1+\omega t z)^{-(\ell-\beta)}
 z^{\nu-1}(1-z)^{\beta-1}\,dz.
\]
At a fixed \(t\), normalize this integrand to a probability density and put
\[
 Y=\frac{(1+\omega t)z}{1+\omega t z},\qquad
 \rho=\frac{\omega t}{1+\omega t}.
\]
The law of \(Y\) has density proportional to
\(y^{\nu-1}(1-y)^{\beta-1} w(y)\), where \(w(y)=(1-\rho y)^{\ell-\beta-d}\).
Differentiating before the substitution gives
\[
 \frac{P_0P_0''}{(P_0')^2}
 =\left(1+\frac1{\ell-\beta}\right)\frac{\mathbb E Y^2}{(\mathbb E Y)^2}.
\]
For \(j=0\), formula \eqref{fv:gaussR} gives the same relation with first factor one, \(Y=z\) and \(w(y)=e^{-aty}\).

In both cases \(b(y)=-(1-y)w'(y)/w(y)\) is nonnegative and nonincreasing. Put \(m_i=\mathbb E Y^i\). Integrate the derivatives of \(y^\nu(1-y)^\beta w(y)\) and \(y^{\nu+1}(1-y)^\beta w(y)\) over \((0,1)\). Then
\[
 d m_1=\nu-\mathbb E[Yb(Y)],\qquad
 (d+1)m_2=(\nu+1)m_1-\mathbb E[Y^2 b(Y)].
\]
Since \(b\ge0\), the first identity gives \(m_1\le\nu/d\). Under the probability measure of density \(Y/m_1\), the functions \(Y\) and \(b(Y)\) are oppositely ordered. Thus their covariance is nonpositive, and
\[
 \mathbb E[Y^2 b(Y)]\le\frac{m_2}{m_1}\mathbb E[Y b(Y)]
 =\frac{m_2}{m_1}(\nu-dm_1).
\]
Hence \((d+1)m_2\ge(\nu+1)m_1-(m_2/m_1)(\nu-dm_1)\), so
\[
 \frac{m_2}{m_1^2}\ge\frac{\nu+1}{\nu+m_1}
 \ge\frac{d(\nu+1)}{\nu(d+1)}
 =1+\frac{\beta}{\nu(d+1)}.
\]
Since \(\nu=d-\beta\), multiplying by \(1+1/(\ell-\beta)=1+j/(1-\beta j)\) gives \eqref{fv:transferbound} for \(P_0\) when \(j>0\). For \(j=0\) the Gaussian formula gives the same moment ratio with first factor one, as shown in \eqref{fv:gaussR}.

\proofstep{The nonnegative remainder.}
For \(t\ne s\) write \(T=\max(t,s)\), \(S=\min(t,s)\). With normalized surface measure, the angular average of the Riesz power is
\begin{equation}\label{fv:angular}
 \int_{\mathbb S^4}|\sqrt{2t}\,\mathbf{e}_1-\sqrt{2s}\,\omega|^{-2\nu}\,d\omega
 =2^{-\nu}\int_0^1 (T-zS)^{-\nu}
 \frac{z^{-\beta}(1-z)^{d+\beta-2}}{\mathrm B(1-\beta,d+\beta-1)}\,dz.
\end{equation}
To verify this identity, set \(u=\sqrt{S/T}<1\) and expand the spherical mean of \(|\mathbf{e}_1-u\omega|^{-2\nu}\) at \(u=0\). Odd terms integrate to zero. The coefficient of \(u^{2i}\) is
\[
 \frac{\Delta^i|y|^{-2\nu}\big|_{y=\mathbf{e}_1}}{4^i i!(d)_i}
 =\frac{(\nu)_i(1-\beta)_i}{i!(d)_i},
 \qquad (b)_i=\Gamma(b+i)/\Gamma(b).
\]
Indeed, the normalized spherical moment is \(\int\omega_1^{2i}d\omega=(1/2)_i/(d)_i\). By rotation invariance the corresponding average of \((\omega\cdot\nabla)^{2i}\) is \((1/2)_i\Delta^i/(d)_i\). Since \((1/2)_i/(2i)!=1/(4^i i!)\), this gives the stated coefficient. The zeros of \(1-2u\omega_1+u^2\) have modulus one, so the expansion converges uniformly in \(\omega\) for \(|u|\le u_0<1\). The beta moments on the right of \eqref{fv:angular} give the same coefficients.

On either side of \(t=s\) each factor \(K(t)=(T-zS)^{-\nu}\) satisfies \(KK''=(1+1/\nu)(K')^2\). Moreover \(\mathfrak q(j)<1/\nu\) by the bounds on \(\beta,j\). We can integrate this inequality at \(t_0\) against \(h_0(s)s^{d-1}ds\) and the beta measure. Indeed, at an evaluation point \(\xi\) with \(|\xi|^2=2t_0\), the frozen remainder \(h_0(|y|^2/2)\) and its gradient are respectively \(O(|y-\xi|^2)\) and \(O(|y-\xi|)\) as \(y\to\xi\). Thus the second derivatives of the kernel times the remainder are locally bounded by \(C|y-\xi|^{2\beta-5}\), which is integrable.

To justify differentiation, localize near \(\xi\), transfer up to two Cartesian derivatives by integration by parts outside a ball of radius \(\epsilon\), and let \(\epsilon\downarrow0\). Here \(t_0\) and the tangent profile defining \(h_0\) are held fixed. On the boundary the kernel and its first derivative are \(O(\epsilon^{2\beta-5})\) and \(O(\epsilon^{2\beta-6})\), while \(h_0=O(\epsilon^2)\) and \(\nabla h_0=O(\epsilon)\). The two boundary integrals are therefore bounded by
\[
 C\epsilon^4\big(\epsilon^{2\beta-6}\epsilon^2+\epsilon^{2\beta-5}\epsilon\big)=O(\epsilon^{2\beta}).
\] Away from \(\xi\) the derivatives are integrable against \(h_0\). As \(t_0>0\), the same argument applies to \(t\)-derivatives by the chain rule. Consequently there is no additional diagonal term. Cauchy--Schwarz proves \eqref{fv:transferbound} for \(I_{2\beta}*h_0\) at \(t_0\), and addition proves it for \(P\). Continuity gives the inequality at zero.
\end{proof}

\minorheading{The small-order comparison}\label{fv:small5}
Assume, towards a contradiction, that
\begin{equation}\label{fv:bad}
 0<x\le1/16,\qquad L\le L_*.
\end{equation}
Put \(\beta=2x\), \(P=I_{2\beta}*v^p\), and in the variable \(t=r^2/2\) write
\[
 a=-(\log v)',\qquad \kappa=(1/a)',\qquad u=ta,\qquad V=\Lambda P v^{x-1}.
\]
Thus \(a>0\), \(a'=-\kappa a^2\) and \(\kappa\ge0\). In particular \(a(0)>0\) by monotonicity of \(a\) and strict decrease of \(v\) away from zero. The radial Laplacian is \(2t\partial_t^2+5\partial_t\), so by \eqref{fv:normeq},
\begin{equation}\label{fv:V}
 V=1+cJ,\qquad J=-\frac{\Delta v}{v}=5a-2t(1+\kappa)a^2.
\end{equation}

\begin{lemma}[Bounds at the center and along the profile]\label{fv:center}
Assume \eqref{fv:bad}. Then \(a(0)<2\), \(\Lambda>1\) and \(cau<1/3\) on \([0,\infty)\).
\end{lemma}
\begin{proof}
Since \((\log C_x)''=4(\trig(d-2x)-\trig(d+2x))\ge0\), its tangent at zero gives
\(-\log C_x\le x(4\psi(d)+\tfrac{12}5\log\pi)\).
Also \(-\log\theta\le x/2\) and \(H\log\sigma\le H(\sigma-1)=x/2\). Therefore \eqref{fv:height1}, \eqref{fv:Fb} and \eqref{fv:bad} imply
\begin{equation}\label{fv:Lambda}
 \log\Lambda\le x\big(1+4\psi(d)+\tfrac25\log\pi-F'(0)\big).
\end{equation}

Use \(T\) of Subsection~\ref{fv:layers5}, defined in the variable \(s=r^2\). Since \(T(z)/z\) is nondecreasing, \eqref{fv:layer} gives
\[
 1\ge \widehat M(v)\ge \left(\frac{T(z)}{z}\right)^d
 \int_z^\infty\frac{w^d e^{-w}}{\Gamma(d+1)}\,dw
 \ge \left(\frac{T(z)}{z}\right)^d e^{-z}.
\]
The last inequality follows by translating \(w\) by \(z\). Put
\[
 Y(z)=(T(z)/z)^d,\quad \varepsilon=\beta/d,\quad
 d\nu=\frac{z^d e^{-z}}{\Gamma(d+1)}\,dz,\quad
 d\mu_0=\frac{(p/2)^{1+\beta}}{\Gamma(1+\beta)}z^\beta e^{-pz/2}\,dz.
\]
Then \(Y\) is nondecreasing, \(Y(z)\le e^z\) and \(\int Y\,d\nu=\widehat M(v)\le1\). Integrating the kernel over superlevel balls gives
\begin{equation}\label{fv:rawcenter}
 P(0)=\frac{\Gamma(d-\beta)}{4^\beta\Gamma(d)\Gamma(1+\beta)}
 \frac p2\int_0^\infty e^{-pz/2}T(z)^\beta\,dz
 =\frac{\Gamma(d-\beta)}{\Gamma(d)(2p)^\beta}\int Y^\varepsilon\,d\mu_0.
\end{equation}

We compare the restriction of \(\mu_0\) to \((0,10)\) with \(\nu\)
on the whole half-line. For \(z\ge10\), convexity of \(\log\Gamma\) at one gives
\[
 \log\frac{d\mu_0}{\tfrac12e^{-z/2}dz}
 \le x\big(1+2\log(17z/32)-z/2+2\gamma\big)\le x,
\]
where \(\gamma\) is Euler's constant. The bracket decreases there and is less than one at ten. Thus \(d\mu_0\le(8/15)e^{-z/2}dz\) on this tail. In particular
\[
 \frac{d\mu_0}{d\nu}(10)\le
 \frac{8\Gamma(d+1)e^5}{15\cdot10^d}<1.
\]
The density ratio is proportional to \(z^{\beta-d}e^{(1-p/2)z}\). It decreases and then increases. Hence \(\mathbf1_{(0,10)}d\mu_0-d\nu\) changes sign once, from positive to negative, and has negative total mass. Subtracting the value of \(Y\) at the crossing gives \(\int_0^{10}Y\,d\mu_0\le\int Y\,d\nu\le1\).

Since \(0<\varepsilon\le1/20\), use \(Y^\varepsilon\le1-\varepsilon+\varepsilon Y\) on \((0,10)\) and \(Y^\varepsilon\le e^{\varepsilon z}\) on the tail. It follows that
\begin{equation}\label{fv:tailcomp}
 \int Y^\varepsilon d\mu_0
 \le1+\int_{10}^\infty(e^{\varepsilon z}-1+\varepsilon)\,d\mu_0
 \le1+\frac{8\varepsilon}{15}
 \int_{10}^\infty(z+1)e^{-9z/20}\,dz<1+0.15x.
\end{equation}
Indeed, the integral is \(e^{-9/2}(220/9+400/81)\) and \(e^{9/2}>89\).

By \eqref{fv:trig},
\[
 \log\frac{\Gamma(d-\beta)}{\Gamma(d)}
 \le-\beta\psi(d)+\frac{\beta^2}{2(d-\beta-1/2)}
 \le-\beta\psi(d)+\frac{16}{15}x^2.
\]
The last term is bounded by \(2x\log p\), since \(\log(1+x)\ge x/(1+x)\). From \eqref{fv:rawcenter}--\eqref{fv:tailcomp},
\[
 \log P(0)\le x\big(-2\psi(d)-2\log2+0.15\big)<0.
\]
Since \(\Lambda P(0)=1+5ca(0)>1\), we obtain \(\Lambda>1\). Also \eqref{fv:Lambda} gives
\begin{align*}
 \log(1+5ca(0))
 &\le x\big(1+2\psi(d)+\tfrac25\log\pi-F'(0)-2\log2+0.15\big)
 <1.8x.
\end{align*}
Here \(0.70<\psi(d)=8/3-\gamma-2\log2<0.71\), \(\log\pi<1.15\) and \(\log2>0.69\). Consequently
\[
 a(0)\le(1+x/2)\frac{e^{1.8x}-1}{x}
 \le\frac{1.8(1+x/2)}{1-0.9x}<2,
\]
using \(e^y\le(1+y/2)/(1-y/2)\) for \(0\le y<2\).

It remains to control \(cau\). Since \(a\) decreases, \(e^{-2t}\le v(t)\le e^{-u}\). Integrate \(P\) on the unit ball and apply Jensen's inequality to the convex function \(z^{\beta-d}\) of the squared distance. Since the mean squared distance is at most \(2t+1\),
\begin{equation}\label{fv:lbpot}
 P(t)\ge\frac{\Gamma(d-\beta)e^{-p}}{4^\beta\Gamma(\beta)\Gamma(d+1)}
 (2t+1)^{\beta-d}>\frac{x}{10}(2t+1)^{-d}.
\end{equation}
We used \(\Gamma(d-\beta)>1\), \(\Gamma(1+\beta)\le1\), \(4^\beta<6/5\), \(\Gamma(d+1)<4\) and \(e^p<3\).
If \(cau\ge1/3\), then \(c<x/5\), \(a<2\) and \(u=ta\) give
\[
 u\ge\frac5{6x}\ge\frac{40}3,\qquad
 t\le3cu^2,\qquad 2t+1\le\tfrac32 x u^2.
\]
Thus \eqref{fv:lbpot} implies
\[
 V\ge\frac{e^{15u/16}}{10(3/2)^d x^{d-1}u^5}
 \ge\frac{64e^{25/2}}{10(3/2)^d(40/3)^5}>1.
\]
The second inequality uses monotonicity of \(e^{15u/16}/u^5\) for \(u\ge40/3\). But \eqref{fv:V} gives \(V\le1+5ca-2cau<1+1/8-2/3<1\), a contradiction.
\end{proof}

\begin{proposition}[Concavity of the negative power]\label{fv:kappa}
Assume \eqref{fv:bad}. Then \(t\mapsto v(t)^{-1/16}\) is concave.
\end{proposition}
\begin{proof}
Suppose \(k=\inf_{t\ge0}\kappa(t)<1/16\). Then \(\mathcal K(v^p)=\kappa/p\ge k/p\). The decay in \eqref{tail} gives \(v^p\in L^1\). Lemma~\ref{fv:transfer} with \(j=k/p\) yields, for \(\mathfrak q_*=\mathfrak q(k/p)\),
\begin{equation}\label{fv:curvP}
 (\log P)''\ge \mathfrak q_*((\log P)')^2,\qquad
 1+\mathfrak q_*=\left(1+\frac{k}{1+x-2xk}\right)
 \left(1+\frac{2x}{(d+1)(d-2x)}\right).
\end{equation}
Put \(D_*=(1-x)\mathfrak q_*-k\). Then
\begin{align}
 \frac{D_*}x
 &=-\frac{2k(1-k)}{1+x-2xk}
 +\frac{2(1-x)}{(d+1)(d-2x)}
 \left(1+\frac{k}{1+x-2xk}\right)\notag\\
 &\ge-2k(1-k)+\frac{30}{133}\left(1+\frac{16}{17}k\right)>\frac3{25}.\label{fv:gain}
\end{align}
The last quadratic is decreasing on \([0,1/16]\) and its minimum exceeds \(3/25\).

\proofstep{The infimum at infinity.}
For later use differentiate \eqref{fv:V}. With \(B=2+7\kappa-4(1+\kappa)\kappa u\) we have
\begin{align}
 J'&=-a^2 B-2t a^2\kappa',\label{fv:J1}\\
 J''&=a^3\kappa\big(8+18\kappa-12(1+\kappa)\kappa u\big)
  +a^2\big(-9+4(1+3\kappa)u\big)\kappa'-2ta^2\kappa''.\label{fv:J2}
\end{align}
If \(k\) is not attained, choose \(s_i\to\infty\) such that \(\kappa(e^{s_i})<k+i^{-2}\). Minimize \(\kappa(e^s)+i^{-1}(s-s_i)^2\) on \([s_i-1,s_i+1]\). The minima are interior for \(i>1\), and the corresponding \(t_i=e^s\) satisfy
\[
 t_i\to\infty,\quad \kappa(t_i)\to k,\quad
 t_i\kappa'(t_i)\to0,\quad t_i^2\kappa''(t_i)\ge-o(1)\quad(i\to\infty).
\]
Equation \eqref{tail} gives \(-\log v(t)=\ell\log t+C+o(1)\) as \(t\to\infty\), where \(\ell=(5-\alpha)/(2(2-p))\). Since \(a\) decreases, integrating it on \([t,bt]\) and \([t/b,t]\) for \(b>1\) gives
\[
 \ell\frac{\log b}{b-1}\le\liminf_{t\to\infty} ta(t)\le\limsup_{t\to\infty} ta(t)
 \le\ell\frac{b\log b}{b-1}.
\]
Letting \(b\downarrow1\) gives \(ta(t)\to\ell\) as \(t\to\infty\). Along the selected sequence, \eqref{fv:V}, \eqref{fv:J1} and \eqref{fv:J2} yield
\[
 V(t_i)\to1,\qquad \frac{V'(t_i)}{a(t_i)}\to0,\qquad
 \limsup_{i\to\infty}\frac{V''(t_i)}{a(t_i)^2}\le0.
\]
Since
\begin{equation}\label{fv:PV}
 \log P=\log V+(1-x)\log v-\log\Lambda,
\end{equation}
dividing \eqref{fv:curvP} by \(a^2\) and passing to the limit along \(t_i\) gives \((1-x)k\ge \mathfrak q_*(1-x)^2\), contradicting \eqref{fv:gain}.

\proofstep{A finite minimum.}
Let \(\kappa(t)=k\) at a minimum. If \(t>0\), then \(\kappa'=0\), \(\kappa''\ge0\). If \(t=0\), the right derivative satisfies \(\kappa'\ge0\), and its coefficient in \eqref{fv:J2} is negative. Put
\[
 z=ku,\quad R_0=\frac{ca}{V},\quad
 B=2+7k-4(1+k)z,\qquad C=k(8+18k-12(1+k)z).
\]
Then \(J'=-a^2B\) and \(J''\le a^3 C\) in both cases. Since \((1/a)'\ge k\), we have
\begin{equation}\label{fv:z}
 0\le z<1,\qquad a\le a(0)(1-z)<2(1-z),\qquad
 V\ge1-2(1+k)cau>7/24>1/4.
\end{equation}
By \eqref{fv:V} and \eqref{fv:PV},
\[
 \frac{(\log P)'}{a}=-(1-x+R_0B),\qquad
 \frac{(\log P)''}{a^2}\le R_0 C-R_0^2B^2+(1-x)k.
\]
Substituting these inequalities into \eqref{fv:curvP} gives
\begin{align}
 0&\ge \mathfrak q_*(1-x+R_0B)^2-(1-x)k-R_0 C+R_0^2B^2\notag\\
  &= (1-x+2R_0B)D_*-4k(1+k)(1-z)R_0+(1+\mathfrak q_*)R_0^2B^2.\label{fv:ineqmin}
\end{align}
Indeed, \(2kB-C=-4k(1+k)(1-z)\).

We estimate the negative term. Put \(h_1=(17/20)xz(1-z)\). From \eqref{fv:V} and \eqref{fv:z},
\(k V\ge k-h_1\). If \(k\le2h_1\), then
\[
 \frac{k(1-z)^2}{V}\le 8h_1(1-z)^2
 \le\frac{17}{40}z(1-z)^3.
\]
If \(k>2h_1\), the function \(y^2/(y-h_1)\) increases for \(y>2h_1\). Thus
\[
 \frac{k(1-z)^2}{V}\le
 \frac{(1-z)^2}{16(1-16h_1)}\le\frac{1-z}{16},
\]
since \(16h_1\le z\). The maximum of \(z(1-z)^3\) is \(27/256\), and on \([1/2,1]\) it is \(1/16\). In either case,
\begin{equation}\label{fv:minus}
 4k(1+k)(1-z)R_0
 \le\frac{17x}{10}\frac{k(1-z)^2}{V}
 \le\begin{cases}
 17x/160,&0\le z\le1/2,\\
 17x/320,&1/2<z<1.
 \end{cases}
\end{equation}
For \(z\le1/2\), \(B\ge0\), so \(1-x+2R_0B\ge15/16\). For \(z>1/2\), \(B\ge-2\) and \(R_0\le(8/5)x(1-z)\le1/20\), so \(1-x+2R_0B\ge15/16-1/5\). By \eqref{fv:gain} and \eqref{fv:minus}, the right side of \eqref{fv:ineqmin} is bounded below, respectively, by
\[
 x\left(\frac{15}{16}\frac3{25}-\frac{17}{160}\right)=\frac{x}{160}>0,\qquad
 x\left[\left(\frac{15}{16}-\frac15\right)\frac3{25}-\frac{17}{320}\right]=\frac{283x}{8000}>0.
\] This contradiction proves \(\kappa\ge1/16\).
\end{proof}

\begin{proof}[Proof of Proposition~\ref{fv:heightprop}]
For \(x\ge1/16\) the conclusion follows from Lemmas~\ref{fv:elem} and~\ref{fv:layerlemma} and \eqref{fv:height2}. For \(0<x<1/16\), assumption \eqref{fv:bad} implies concavity by Proposition~\ref{fv:kappa}. Since \(t=r^2/2\), Proposition~\ref{fv:power} then gives \eqref{fv:margin}, contradicting \eqref{fv:bad}.
\end{proof}

\minorheading{Bounds for the constants}\label{fv:const5}
We give rational enclosures for the three constants used in \eqref{fv:Fb} and \eqref{fv:A32}.
\begin{equation}\label{fv:signs}
 \begin{array}{@{}lrr@{}}
 \toprule
 \text{Quantity} & \text{Lower bound} & \text{Upper bound}\\
 \midrule
 F'(0)&-0.133592&-0.133591\\
 F(1/16)&0.00003823&0.00003825\\
 \log A_{32}&-0.139097&-0.139096\\
 \bottomrule
 \end{array}
\end{equation}
Use \eqref{fv:expansion} for \(F\), and use
\[
 \log A_{32}=\tfrac52\log(944/33)+\ddg{32}{-5/2},\qquad
 \log\pi=2\ddg{1}{-1/2}.
\]
For each gamma argument \(y\) set \(Z=y+32\). By the gamma recurrence and Stirling's formula,
\begin{equation}\label{fv:stirling}
\begin{aligned}
 \log\Gamma(y)-\tfrac12\log(2\pi)
 &=(Z-\tfrac12)\log Z-Z+\frac1{12Z}-\frac1{360 Z^3}+\frac1{1260 Z^5}\\
 &\quad-\sum_{j=0}^{31}\log(y+j)+r_Z,\qquad
 -\frac1{1680 Z^7}<r_Z<0.
\end{aligned}
\end{equation}
Indeed, the remainder estimate follows by inserting
\[
 0<u-u^3/3+u^5/5-\arctan u=\int_0^u\frac{s^6}{1+s^2}\,ds<u^7/7
\]
in Binet's integral \(2\int_0^\infty \arctan(t/Z)(e^{2\pi t}-1)^{-1}\,dt\) for the correction to Stirling's leading term. The constant \(\tfrac12\log(2\pi)\) cancels in each difference.

For every rational logarithm write \(q=2^jv\), \(1\le v<2\). Use the following bounds both for \(v\) and for \(2\), with \(s=(v-1)/(v+1)\),
\begin{equation}\label{fv:logs}
 0\le\log v-2\sum_{i=0}^{22}\frac{s^{2i+1}}{2i+1}
 \le\frac{2s^{47}}{47(1-s^2)}.
\end{equation}
They follow by summing the geometric majorant for the tail. Substitution of \eqref{fv:logs} into \eqref{fv:stirling} and then into the displayed formulas gives \eqref{fv:signs}. For a negative multiplier the two ends of its interval are exchanged. All endpoints may be rounded outwards to multiples of \(10^{-32}\) after each term.

For the auxiliary estimates in Subsection~\ref{fv:small5} one may use
\[
 H_{32}-\log32-\frac{1}{64}<\gamma<
 H_{32}-\log32-\frac{1}{64}+\frac{1}{12\cdot32^2},
 \qquad H_n=\sum_{j=1}^n\frac1j.
\]
Indeed, the difference \(\gamma-H_n+\log n+1/(2n)\) is the sum of trapezoidal errors for \(1/t\) over the unit intervals starting at \(n\). On \([j,j+1]\), this error is
\(\int_0^1 u(1-u)(j+u)^{-3}\,du\).
It is at most \(\tfrac16\int_0^1(j+u)^{-3}\,du\), by pairing \(u\) with \(1-u\) and using opposite monotonicities on \([0,1/2]\). Thus \(0.577<\gamma<0.578\). The remaining elementary exponential comparisons follow from \eqref{fv:logs}.

\begin{proof}[Proof of Theorem~\ref{five:count}]
\proofstep{Exclusion at and above the transition.}
If \(p>1+\alpha/4\), then \eqref{fv:scaleinterval} excludes additional solutions. At equality any additional solution would imply \(L\le L_*\) by \eqref{fv:scalar}, contradicting Proposition~\ref{fv:heightprop}.

\proofstep{The two simple roots.}
Suppose \(p<1+\alpha/4\).
Every additional solution has one of the two scales in \eqref{five:scales}, by \eqref{fv:reduced}. Conversely, Proposition~\ref{fv:exist} constructs a solution near each of the positive zeros \(t_-\) of \(f_-\) and \(t_+\) of \(f_+\), which are simple by \eqref{fv:simple}. Its scale agrees to leading order with the scale fixed by \eqref{fv:sharp}. Indeed, two approximating dilates at Dirichlet distance \(o(1)\) have scale ratio tending to one.
Suppose two distinct solutions have the same limiting root \(t_0\) along a sequence of couplings. By Lemma~\ref{fv:lip}, \(k_1\ne k_2\). Write \(r=\epsmu^2\) or \(r=\rho\), as appropriate. By Lemma~\ref{fv:diff},
\[
 \frac{\Phi(k_1)-\Phi(k_2)}{r^2\log(k_1/k_2)}=o(1).
\]
Set \(t_i=k_i/r\) and \(F_r(t)=r^{-2}\Phi(rt)\). By the mean value theorem there is a \(\tilde t\) between \(t_1,t_2\) such that
\[
 \frac{\Phi(k_1)-\Phi(k_2)}{r^2\log(k_1/k_2)}
 =\tilde t F_r'(\tilde t)\longrightarrow t_0f_\pm'(t_0)\ne0
\]
by local \(C^1\) convergence and \eqref{fv:simple}. This contradicts the preceding limit. The factor \(d_0\) in Lemma~\ref{fv:diff} permits division even when \(d_0\to0\).

Fix \(0<\varepsilon<1/2\) and put \(r_-=\epsmu^2,\ r_+=\rho\),
\[
 I_\pm(\mu)=\{k>0:|k/(r_\pm t_\pm)-1|<\varepsilon\}.
\]
Since \(\epsmu^2/\rho\to0\), the intervals are disjoint for large \(\mu\). By \eqref{fv:reduced}, every sequence of additional solutions has a subsequence with \(k/(r_-t_-)\to1\) or \(k/(r_+t_+)\to1\). Hence no sequence can stay outside both intervals. Two solutions in the same interval along a sequence would have the same limiting root, contrary to the comparison above. Thus Proposition~\ref{fv:exist} gives exactly one additional solution in each interval. Since the cut-off error is \(O(k^{3/2})=o(k)\) in \(H^1\), \eqref{five:profiles} follows.

\proofstep{Ordering of the actions.}

At the smaller scale in \eqref{five:scales}, \(\mu k_-^\xi\to0\) and \(L\epsmu/\sqrt{k_-}\to M(W)\). At the larger one, \(D_0\mu k_+^\xi\to M(W)\) and \(\epsmu/\sqrt{k_+}\to0\). Inserting these limits in \eqref{fv:actionbalance} gives \eqref{five:actminus} and \eqref{five:actplus}, since
\[
 \frac12-\frac1a=-\frac16,\qquad
 \frac12-\frac1\delta=\frac{\xi}{2\delta}.
\]
Finally, as \(\mu\to\infty\), \(m_\mu\sim \epsmu^2\), \(J_\mu(T_\mu)-\ct=O(\rho^2)=o(\epsmu^2)\), and \(k_-^2=o(\epsmu^2)\). These relations give the asserted ordering. Together with the counts for \(p\ge2\) and \(p\ge\pb\), this proves the five-dimensional part of \eqref{eq:count}.
\end{proof}

\renewcommand{\runmark}{Multiplicity in higher dimensions}
\subsection{Multiplicity in dimensions six and higher}\label{sec:highcounts}
Assume for the next two results that
\begin{equation}\label{tw:range}
 N\ge6,\quad 0<\alpha<N,\quad
 p_-<p<\min\{2,\pb\},\qquad
 \xi=\delta-2,\quad \rho=\mu^{-1/\xi},\quad \epsmu=\mu^{-1/(2p-2)}.
\end{equation}
Then \(0<\xi<2p-2\) and \(\rho\le\rho^\theta=o(\epsmu)\) as \(\mu\to\infty\).
In terms of the bubble \(W\), put
\begin{equation}\label{tw:data}
 M(W)=\int W^2,\qquad D_0=\theta\D(W),\qquad
 \kappa=(M(W)/D_0)^{1/\xi},\qquad C_W=\frac{\xi}{2\delta} M(W)\kappa^2.
\end{equation}

\begin{theorem}[The three solutions in dimension six]\label{six:three}
Let \(N=6\) and assume \eqref{tw:range}. Then for sufficiently large \(\mu\) there are exactly three centered positive solutions \(G_\mu,T_\mu,H_\mu\).
They are nondegenerate modulo translations and their Morse indices are respectively \(1,2,3\). There are \(k_T\simeq k_H\simeq\kappa\rho\) such that, in \(H^1(\R^6)\),
\begin{equation}\label{six:forms}
 T_\mu=\Wb_{k_T}+o(\rho),\qquad
 H_\mu=G_\mu+\Wb_{k_H}+o(\rho),\qquad G_\mu/\epsmu\to U_0.
\end{equation}
Moreover
\begin{equation}\label{six:actions}
 J_\mu(T_\mu)-\ct=C_W\rho^2+o(\rho^2),\qquad
 J_\mu(H_\mu)-\ct-m_\mu=C_W\rho^2+o(\rho^2).
\end{equation}
\end{theorem}

Since \(\|\Wb_k\|_2=k\|W\|_2\) and \(\rho=o(\epsmu)\), the two branches in \eqref{six:forms} have different masses.
In particular, \(\|T_\mu\|_2\simeq\kappa\rho\|W\|_2\) and
\(\|H_\mu\|_2\simeq\|G_\mu\|_2\simeq \epsmu\|U_0\|_2\).
By \eqref{six:actions}, \(J_\mu(T_\mu)<\ct+m_\mu<J_\mu(H_\mu)\) for large \(\mu\).
The construction alone gives at least three solutions. For the upper bound we use uniqueness of \(U_0\) to fix the outer profile and its radial nondegeneracy to control the error in that profile.

For \(N\ge7\) let \(\omega=\Om\), \(D=[N(N-2)]^a\) and
\(\cs=2a^2\omega D=a\int W^{Q-1}\), by integration of the radial equation.
\begin{theorem}[Positive towers]\label{tw:tower}
Let \(N\ge7\) and assume \eqref{tw:range}. Then there exists
\(\mu_0=\mu_0(N,\alpha,p)>0\) such that, for every \(\mu\ge\mu_0\) and every
integer \(m\ge1\), equation \eqref{eq:Q} has a radial solution \(u_{\mu,m}\) with
\begin{align}
 u_{\mu,m}&=\sum_{i=1}^m \Wb_{k_i}+w,\qquad
 0<k_1<\cdots<k_m,\qquad \|w\|_{H^1}=o(\rho), \label{tw:towerform}\\
 k_m&\simeq \kappa\rho,\qquad
 k_i^{a-2}\simeq (M(W)/\cs) k_{i+1}^a\quad(1\le i<m). \label{tw:law}
\end{align}
Moreover, with \(c_*=B(W)/N\) and \(J_\mu\) the action of \eqref{eq:Q},
\begin{equation}\label{tw:energy}
 J_\mu(u_{\mu,m})=m c_*+C_W\rho^2+o(\rho^2).
\end{equation}
The errors in \eqref{tw:towerform}, \eqref{tw:energy} and the relative errors in \eqref{tw:law} are uniform in \(m\) and in the indicated indices. For each such \(\mu\) there are infinitely many positive solutions, distinct modulo translations, with unbounded action.
\end{theorem}

For \(m=2\), \eqref{tw:energy} gives \(J_\mu(u_{\mu,2})\to2\ct\) as \(\mu\to\infty\). Thus even this family falls outside the strict action bound in Proposition~\ref{prop:background}.
The construction of towers does not require uniqueness for \eqref{eq:pure}. In fact, the solutions in Theorem~\ref{tw:tower} satisfy
\[
 \sup_{m\ge1}\frac{\|u_{\mu,m}\|_2}{\|G_\mu\|_2}\longrightarrow0.
\]
Thus no nonzero outer profile persists on the scale of \(G_\mu\) in this family. The exponent \(a-2=(N-6)/2\) in \eqref{tw:law} explains the change at dimension six. Only for \(N\ge7\) does the inner scale satisfy
\[
 \frac{k_i}{k_{i+1}}\simeq
 \left(\frac{M(W)}{\cs}\right)^{1/(a-2)}
 k_{i+1}^{\,2/(a-2)}\longrightarrow0.
\]
The convergence is uniform in the layer and in the length of the tower.

Premoselli \cite{Pre} constructed positive towers for a perturbed Yamabe equation on locally conformally flat manifolds. Musso and Rago \cite{MR} constructed positive towers for a conformally invariant equation in which the local and nonlocal critical terms have opposite signs. In \eqref{eq:Q} the two nonlinearities have the same sign and \(p<p_+\). The outermost scale is selected by the nonlocal term. At each inner scale the mass term balances the interaction with the next bubble. Uniform control of these balances allows us to choose \(\mu_0\) before the number of layers \(m\). Hence a single equation at fixed \(\mu\ge\mu_0\) has positive solutions of unbounded action. We make no assertion of uniqueness at a prescribed length.

When \(a=2\), a bound at a local minimum prevents a second concentration scale.

\subsubsection{Three positive solutions in dimension six}\label{sec:six}

\minorheading{The height at a minimum}
Assume \eqref{tw:range}. For a centered positive solution \(u\), set
\[
 r=|x|,\quad t=\log r,\quad z(t)=r^au(r),\quad
 v=u/\epsmu,\quad P=I_\alpha*v^p,\quad T(r)=r^2P(r)v(r)^{p-2}.
\]
The equation and the associated energy are
\[
 -z''+(a^2+r^2)z=z^{Q-1}+Tz,\qquad
 E=\frac{(z')^2-a^2z^2}{2}+\frac{z^Q}{Q}-\frac{r^2z^2}{2}+\frac{Tz^2}p.
\]
Primes denote \(t\)-derivatives. We use \eqref{local} from Section~\ref{sec:large}.

\begin{lemma}[Radial comparison]\label{tw:comp}
Let \(u\in\HH\) be a positive radial weak supersolution of \((-\Delta+1)u\ge0\), of class \(C^1\) away from zero. Fix \(R>0\). For \(0<s\le r\le R\) and \(t=\log r\), we have
\begin{equation}\label{tw:compare}
 u(r)\lesssim_R u(s)\lesssim_R(r/s)^{2a}u(r),\qquad
 |z'(t)|\lesssim_R z(t).
\end{equation}
If \(u\) solves \eqref{eq:Q}, then \(z(t)+T(r)\lesssim1\) for \(0<r\le2\).
\end{lemma}
\begin{proof}
For the interior comparison at \(r\) and the exterior comparison at \(s\), respectively, set
\[
 b_{\rm in}(\varrho)=u(r)\exp\big((\varrho^2-r^2)/(2N)\big),\qquad
 b_{\rm out}(\varrho)=u(s)(s/\varrho)^{2a}\exp(s-\varrho).
\]
As in \eqref{base},
\[
 (-\Delta+1)b_{\rm in}=-\frac{\varrho^2}{N^2}b_{\rm in}\le0,\qquad
 (-\Delta+1)b_{\rm out}=-\frac{N-3}{\varrho}b_{\rm out}\le0 .
\]
In \(B_r\) the function \((b_{\rm in}-u)_+\) has zero trace. In \(\R^N\setminus\overline B_s\) the same holds for \((b_{\rm out}-u)_+\), which also belongs to \(H^1\) there. Testing each difference by its positive part gives
\[
 u(r)\exp\big((s^2-r^2)/(2N)\big)\le u(s)
 \le u(r)(r/s)^{2a}\exp(r-s)\qquad(0<s\le r).
\]
Both inequalities are equalities at \(s=r\). Taking the one-sided derivatives there yields
\[
 -2a-r\le\frac{ru'(r)}{u(r)}\le\frac{r^2}{N},\qquad
 \frac{z'(t)}{z(t)}=a+\frac{ru'(r)}{u(r)} .
\]
This proves \eqref{tw:compare} for every fixed \(R\), with constants independent of the supersolution.

Now let \(u\) solve \eqref{eq:Q} and \(0<r\le2\). Use \eqref{tw:compare} with \(R=4\), since \(2r\) can be as large as \(4\). For \(r/2\le |x|\le r\) we have
\[
 \int_{r/4<|y|<2r}I_\alpha(x-y)v(y)^p\,dy
 \sim v(r)^p\int_{r/4<|y|<2r}I_\alpha(x-y)\,dy
 \sim r^\alpha v(r)^p.
\]
Indeed, \(v(y)\sim v(r)\) on the annulus, and the translated integration region contains \(B_{r/4}(0)\) and lies in \(B_{3r}(0)\). On its complement \(|x-y|\sim\max\{r,|y|\}\). Hence \(P(x)\sim P(r)\) throughout \(r/2\le|x|\le r\).
Take \(0\ne\psi\in C_c^\infty(B_1\setminus\overline B_{1/2})\) and \(\psi_r(x)=\psi(x/r)\). Since \(\mu \epsmu^{2p-2}=1\), \eqref{eq:pic} gives
\[
 \big(u(r)^{Q-2}+P(r)v(r)^{p-2}\big)\|\psi_r\|_2^2
 \lesssim\|\psi_r\|_{H^1}^2
 \lesssim (1+r^{-2})\|\psi_r\|_2^2 .
\]
Multiplying by \(r^2/\|\psi_r\|_2^2\) and using \(a(Q-2)=2\) gives \(z(t)^{Q-2}+T(r)\lesssim1\), as required.
\end{proof}

\begin{lemma}[Uniform control of the potential]\label{tw:local}
For \(0<r\le1\) put \(\beta=(N+\alpha)/(2p)=a+\theta\). Then
\begin{equation}\label{tw:univ}
 v(r)\lesssim r^{-\beta},\qquad T(r)\lesssim r^{2\theta}.
\end{equation}
\end{lemma}
\begin{proof}
Here the estimates are local and uniform in the solution, without taking a large-\(\mu\) limit. The physical radius \(r=1\) corresponds to \(t=0\).
Put \(M_1(v)=\int_{B_1}v^2\). By Lemma~\ref{tw:comp}, \(|z'(0)|\lesssim u(1)\) and \(u(1)+T(1)\lesssim1\), so \(E|_{r=1}\lesssim u(1)^2\lesssim\epsmu^2 M_1(v)\).
Thus \eqref{local} at \(r=1\) and restriction to \(B_r\times B_r\) give
\[
 r^{N+\alpha}v(r)^{2p}\lesssim \int_{B_1}Pv^p\lesssim M_1(v),\qquad
 M_1(v)\lesssim M_1(v)^{1/p}\int_0^1 r^{N-1-2\beta}\,dr.
\]
Since \(2\beta<N\), we have \(M_1(v)\lesssim1\). This proves the first bound in \eqref{tw:univ}.

Let \(0<r<1/4\) and \(|x|=r\). For \(|y|\ge1\) the potential is bounded by \(CP(1)\), by comparison of kernels with those evaluated at a unit vector. Hence its contribution to \(T\) is \(O(r^2)\) as \(r\downarrow0\), by \(v(r)\gtrsim v(1)\) and \(T(1)\lesssim1\).
On \(r/2<|y|<1\), use \(v(y)\lesssim\min\{v(r),|y|^{-\beta}\}\).
The convolution of this radial decreasing majorant raised to \(p\) is largest at zero. Splitting the radial integral at \(v(r)^{-1/\beta}\) bounds this part of \(T\) by
\[
 C r^2 v(r)^{2p-2-\alpha/\beta}\lesssim r^{2\theta},
 \qquad 2p-2-\alpha/\beta=(2-2\theta)/\beta>0.
\]
Here \(p\beta>\alpha\). On \(B_{r/2}\) set \(h=r^\beta v(r)\lesssim1\). By \eqref{tw:compare},
\[
 v(rs)\lesssim r^{-\beta}\min\{s^{-\beta},h s^{-2a}\}\quad(0<s<1/2).
\]
Splitting at \(s=h^{1/(2a-\beta)}\) when this lies in the interval gives
\begin{equation}\label{tw:mins}
 \int_{B_{r/2}}v^p\lesssim r^{N-p\beta} h^\nu(1+|\log h|),\qquad
 \nu=\min\left\{p,\frac{N-p\beta}{2a-\beta}\right\}.
\end{equation}
The same bound follows by enlarging the constant if the split point is larger. Since
\[
 \nu+p-2=\min\left\{2p-2,\frac{2-2\theta(p-1)}{2a-\beta}\right\}>0,
\]
multiplying \eqref{tw:mins} by \(r^{2+\alpha-N}v(r)^{p-2}\) gives \(O(r^{2\theta})\). This proves \eqref{tw:univ}.
\end{proof}

\begin{proposition}[Valley estimate]\label{tw:valley}
If \(z\) has a local minimum at \(t=\log r\) and \(r\) is sufficiently small, then
\begin{equation}\label{tw:val}
 z(t)\lesssim r^{a/(a-1)},\qquad
 u(r)\lesssim r^{a(2-a)/(a-1)}.
\end{equation}
\end{proposition}
\begin{proof}
At the minimum \(z'(t)=0\) and \(z(t)^{Q-2}\le a^2+r^2-T(r)\). Thus
\[
 E(r)\le z(t)^2\left[-(a^2+r^2)(1/2-1/Q)+(1/p-1/Q)T(r)\right]\le-c z(t)^2
\]
by \eqref{tw:univ}. On the other hand \eqref{tw:compare} implies, for \(0<s<1\),
\(
 u(rs)\lesssim r^{-a}\min\{s^{-a},z(t)\,s^{-2a}\}.
\)
By \eqref{local}, splitting at \(s=\min\{1,z(t)^{1/a}\}\) gives
\[
 c z(t)^2\le\int_0^r u(s)^2s^{N-1}\,ds
 \lesssim r^2\int_0^1\min\{s,z(t)^2s^{1-2a}\}\,ds\lesssim r^2 z(t)^{2/a}.
\]
This proves \eqref{tw:val}.
\end{proof}

\begin{corollary}[Local maxima in dimension six]\label{tw:six}
Let \(N=6\) and assume \eqref{tw:range}. Then there are \(r_0,C>0\), independent of \(\mu\) and \(u\), such that if
\(r^2u(r)\) has a local minimum at \(r_*\in(0,r_0)\), then
\[
 u(r_*)\le C,\qquad
 r^2u(r)\le C r^2\quad (r_*\le r\le r_0).
\]
In particular \(r^2u(r)\) has at most one local maximum on \((0,r_0)\).
\end{corollary}
\begin{proof}
Since \(a=2\), the last exponent in \eqref{tw:val} is zero. Hence \(u(r_*)\lesssim1\), and \eqref{tw:compare} gives \(u(r)\lesssim1\) for \(r_*\le r\le1\). At a local maximum \(t=\log r\) of \(z\), we have \(z''(t)\le0\). By \eqref{tw:univ},
\[
 z(t)^{Q-2}\ge a^2+r^2-T(r)\ge a^2/2
\]
for small \(r\). On the other hand \(z(t)\le Cr^2\) for \(r\ge r_*\). Taking \(r_0\) sufficiently small excludes such a maximum at any radius \(r\in(r_*,r_0)\). Two local maxima in \((0,r_0)\) would have a local minimum between them.
\end{proof}

\minorheading{Degree of the outer equation}\label{six:degree}
For the rest of Section~\ref{sec:six} take \(N=6\) and \eqref{tw:range}, so \(Q=3\), \(a=2\) and \(0<\xi<2p-2\).
The construction of three solutions uses only the degree of the outer equation. Uniqueness of its positive solution enters later, in the exclusion of further solutions. Put
\[
 H=H^1_{\mathrm{rad}}(\R^6),\quad X=H\cap C_0(\R^6),\quad
 R=(-\Delta+1)^{-1},\quad m=\frac{12}{6+\alpha},\quad s=pm.
\]
Use the sum norm on \(X\) and the usual \(H^1\) norm on \(H\). Write
\[
 P_v=I_\alpha*v_+^p,\qquad F(v)=P_v v_+^{p-1},\qquad
 K(v)=RF(v),\qquad K_2(v)=R(v_+^2).
\]
Here \(K:H\to X\) and \(K_2:X\to X\) are compact.
Indeed, \(2<s<3\) and radial compactness in \(L^s\) gives convergence of \(F(v)\) in \(H^{-1}\) on weakly convergent sequences in \(H\). For the uniform norm choose \(2<q_1,q_2<3\) so that
\[
 0<\frac p{q_1}-\frac\alpha6,\qquad
 \frac1d=\frac p{q_1}-\frac\alpha6+\frac{p-1}{q_2}<\frac13.
\]
For \(\alpha<2p\) take both near three since the limiting sum is \((2-\xi)/6\). Otherwise take \(q_1\) just below \(6p/\alpha>2\) and \(q_2\) near three. The HLS inequality gives strong convergence of \(F(v)\) in \(L^d\). The resolvent maps this space continuously to \(C_0\) since \(d>3\). On bounded sets of \(X\) interpolation with the uniform bound gives compactness in every \(L^q\), \(2<q<\infty\), and hence the assertion for \(K_2\).

\begin{lemma}[The degree at the outer profile]\label{six:outer}
Let \(K:X\to X\) be the restriction of the operator defined above. Then there is a bounded open set \(\Omega\subset X\), with \(0\notin\overline\Omega\), containing every nonzero fixed point of \(K\), such that
\[
 \deg(I-K,\Omega,0)=-1,\qquad \inf_{g\in\overline\Omega}\ \min_{\overline B_2}g>0.
\]
\end{lemma}
\begin{proof}
Fix a nonzero smooth nonnegative radial nonincreasing function \(f\) supported in \(B_1\). Consider
\(v=K(v)+tRf\), \(t\ge0\). Every nonzero solution is positive and radial decreasing. Indeed, the proof of Lemma~\ref{lem:rad} applies for planes to the left of the origin, since the reflected forcing is larger. For \(t=0\) the symmetry center is zero by radiality, and for \(t>0\) symmetry about an earlier plane would force the same symmetry of \(f\). Picone's inequality gives
\(\int P_v v^{p-2}\phi^2\le\|\phi\|_H^2\).
On the unit annulus \(1/2<r<1\) one has \(v(r)\sim v(1)\) by \eqref{tw:compare} and \(P_v(r)\gtrsim v(1)^p\). Testing there gives \(v(1)^{2p-2}\lesssim1\). Since \(v\ge tRf\), we have \(t\lesssim1\).

The dilation identity and testing by \(v\) give
\begin{equation}\label{six:forced}
 |M(v)-\theta\D(v)|\lesssim\sqrt{M(v)},\qquad
 \|v\|_H^2=\D(v)+t\int f v.
\end{equation}
Indeed, the forcing term in the dilation test is \(t\int f(2v+x\cdot\nabla v)\), bounded by \(C\sqrt{M(v)}\) after integration by parts. The cut-off proof in Lemma~\ref{lem:bound} applies unchanged outside \(B_1\) and adds only this term in the interior. More explicitly, for \(L>2\) the derivative comparison and radial decrease give
\(\int_{|x|>L}|\nabla v|^2\lesssim M(v)/L\), so exterior testing gives
\(\int_{|x|>L}P_v v^p\le(1+C/L)M(v)\). The localized dilation test with cut-off equal to one on \(B_L\), zero outside \(B_{2L}\), gives
\[
 \theta\int_{B_L}P_v v^p\le C_L\int_{B_{3L}}v^2+C\sqrt{M(v)}.
\]
The annular error is controlled by the derivative bound and the Picone test with a cut-off multiple of \(v\), as in Lemma~\ref{lem:bound}. Taking the cut-off to infinity in the global identity is justified by \(v\in H\), \(\D(v)<\infty\), and the bounded symmetrized kernel multiplier in that proof.
Choose \(L\) such that \(\theta(1+C/L)<1\). By restriction to \(B_r\times B_r\),
\[
 r^{6+\alpha}v(r)^{2p}\lesssim\D(v)\lesssim M(v)+\sqrt{M(v)}.
\]
In fact, since \(p>1+\alpha/6\),
\[
 \beta:=\frac{6+\alpha}{p}<6,\qquad
 \int_{B_{3L}}v^2\lesssim (M(v)+\sqrt{M(v)})^{1/p}
             \int_0^{3L}r^{5-\beta}\,dr
 \lesssim_L(M(v)+\sqrt{M(v)})^{1/p}.
\]
By the two estimates on \(B_L\) and its complement,
\[
 [1-\theta(1+C/L)]M(v)
 \le C_L(M(v)+\sqrt{M(v)})^{1/p}+C\sqrt{M(v)} .
\]
If \(M(v)\to\infty\) for this fixed \(L\), division by \(M(v)\) gives
\(0<1-\theta(1+C/L)\le o(1)\), since \(p>1\).
Thus \eqref{six:forced} gives \(\|v\|_H\lesssim1\). By compactness of \(K:H\to X\) and the bound on \(t\),
\[
 \|v\|_X\le\|K(v)\|_X+t\|Rf\|_X\lesssim1.
\]

Choose \(R,T\) larger than the bounds for \(\|v\|_X,t\), respectively, on this family of solutions. Since \(T>0\), zero does not solve \(v=K(v)+TRf\). The bound on \(t\) excludes every nonzero solution at \(T\) as well. Hence
\[
 v-K(v)-tRf\ne0 \quad (v\in\partial B_R^X,\ 0\le t\le T),\qquad
 v-K(v)-TRf\ne0 \quad (v\in\overline{B_R^X}).
\]
By homotopy invariance of the Leray--Schauder degree,
\[
 \deg(I-K,B_R^X,0)=\deg(I-K-TRf,B_R^X,0)=0.
\]
For \(r>0\) small, \(\sup_{\|v\|_X=r}\|K(v)\|_X\le Cr^{2p-1}<r\). Hence
\[
 \deg(I-K,B_r^X,0)=1,\qquad
 \deg(I-K,B_R^X\setminus\overline{B_r^X},0)=-1.
\]
In particular the set \(\mathcal Z\) of fixed points in the closed annulus is nonempty. If \(v_j\in\mathcal Z\), compactness of \(K\) gives, after extraction, \(v_j=K(v_j)\to v\) in \(X\). Then \(K(v)=v\) and \(v\in\mathcal Z\). Thus \(\mathcal Z\) is compact. Since each fixed point in the annulus is strictly positive and
\[
 \left|\min_{\overline B_2}g-\min_{\overline B_2}\widetilde g\right|
 \le\|g-\widetilde g\|_\infty\le\|g-\widetilde g\|_X,
\]
the minimum over \(\mathcal Z\) is positive. Hence
\[
 m_0:=\min_{g\in\mathcal Z}\min_{\overline B_2}g>0,\qquad
 \Omega:=\{g:r<\|g\|_X<R,\ \min_{\overline B_2}g>m_0/2\}
\]
contains \(\mathcal Z\). By excision the degree on \(\Omega\) is \(-1\), and the minimum on \(\overline B_2\) is at least \(m_0/2\) for every \(g\in\overline\Omega\).
\end{proof}

It follows already that \(g=K(g)+\epsmu K_2(g)\) has a solution in \(\Omega\) for small \(\epsmu\), because \(\inf_{\partial\Omega}\|g-K(g)\|_X>0\). Otherwise compactness of \(K\) would give a subsequence converging to a fixed point on the boundary. Since \(K_2\) is bounded on \(\overline\Omega\), the homotopy \(I-K-\lambda \epsmu K_2\), \(0\le\lambda\le1\), preserves the degree for small \(\epsmu\).
Then \(\epsmu g\) solves \eqref{eq:Q} and tends to zero in \(H\) and uniformly.

\minorheading{Construction with and without an outer profile}
Fix a radial cut-off \(0\le\chi\le1\), equal to one on \(B_1\), supported in \(B_2\), and set
\[
 B=B_k=\chi\Wb_k,\quad Z_k=\partial_{\log k}B_k,\quad
 Y_k=\partial_{\log k}Z_k,\quad R_k=-\Delta B_k-B_k^2.
\]
As \(k\to0\) we obtain
\begin{gather}
 |Z_k|+|Y_k|\lesssim B,\quad \|B\|_2=O(k),\quad \|B\|_s=O(k^\theta),\quad
 \|B\|_{3/2}=O(k^2(1+|\log k|)^{2/3})=o(k),\label{six:cut}\\
 \|\partial_{\log k}^j R_k\|_{H^{-1}}=O(k^2)\quad(0\le j\le2),\quad
 \int B Z_k=M(W) k^2+O(k^4).\label{six:cut2}
\end{gather}
They follow by scaling and the bound \(O(k^2)\) on the annulus supporting the cut-off errors. Products of these errors with \(B,Z_k,Y_k\) integrate to \(O(k^4)\).

We now let \(\mu\to\infty\), so \(\rho\to0\). Let \(k\lesssim\rho\), \(G=\epsmu g\) with \(g\in\overline\Omega\cup\{0\}\), and \(w\in H\) with \(\|w\|_H\le Ck\). Set \(v=G+w+B\). For \(g\in\overline\Omega\) define
\[
 \mathcal R_k(g,w)=(-\Delta+1)(B+w)-(v_+^2-G_+^2)
 -\mu\big[F(v)-F(G+w)\big].
\]
For \(g=0\) define \(\mathcal R_k(0,w)=(-\Delta+1)(B+w)-v_+^2-\mu F(v)\).
If \(g\in\overline\Omega\) we impose in addition
\begin{equation}\label{six:g}
 g=K(g+w/\epsmu)+\epsmu K_2(g).
\end{equation}
Indeed, since \(\mu \epsmu^{2p-2}=1\), the outer equation reads
\[
 (-\Delta+1)G=\mu F(G+w)+G_+^2.
\]
Adding it to \(\mathcal R_k(g,w)=0\) gives \((-\Delta+1)v=v_+^2+\mu F(v)\). For \(g=0\) the latter equation is precisely \(\mathcal R_k(0,w)=0\). The term \(F(G+w)\) is kept in the outer equation so that no expansion of \(v_+^{p-1}\) at a vanishing background is needed.

\begin{lemma}[The residual and its dilation component]\label{six:res}
Let \(k\lesssim\rho\), \(g\in\overline\Omega\cup\{0\}\), \(\|w\|_H\le Ck\) and \(L_k^0=-\Delta+1-2B_k\). Then, uniformly in this range,
\begin{align}
 \|\mathcal R_k(g,w)-L_k^0 w\|_{H^{-1}}&=o(k),\label{six:trans}\\
 \la\mathcal R_k(g,w),Z_k\ra
 &=M(W) k^2-D_0\mu k^\delta+O(\|w\|_H^2)+o(k^2).\label{six:scalar}
\end{align}
The same scalar estimate holds if the subtracted \(F(G+w)\) is replaced by \(F(G)\).
\end{lemma}
\begin{proof}
For the local square the change at \(G\) due to \(B\) differs from \(B^2\) by \(2GB\) on \(\supp B\). The remaining error after subtracting \(2Bw\) is bounded by \(C(|G||w|+w^2)\). Thus the error in the dual is \(o(k)\). Paired with \(Z_k\), these three terms contribute at most
\(C(\epsmu k^2+\epsmu k\|w\|_H+\|w\|_H^2)\). Also \(L_k^0 Z_k=Z_k+\partial_{\log k} R_k\) has dual norm \(o(k)\). This proves the local assertions by \eqref{six:cut}--\eqref{six:cut2}.

For the nonlocal term write \(\B(f_1,f_2)=\int(I_\alpha*f_1)f_2\). We have
\begin{equation}\label{six:density}
 \sqrt\mu\big[v_+^p-(G+w)_+^p\big]=\sqrt\mu B^p+o_{L^m}(k),\qquad
 \sqrt\mu\, v_+^{p-1}Z_k=\sqrt\mu B^{p-1} Z_k+o_{L^m}(k).
\end{equation}
Indeed, both errors are bounded in absolute value by \(C\sqrt\mu[B\,(|G|+|w|)]^{p/2}\). This follows by splitting at \(|G+w|=B/2\). Since \(s/2<3/2\), we have \(\|B\|_{s/2}=O(k^2)\). Therefore
\[
 \sqrt\mu\|(B|G|)^{p/2}\|_m\lesssim \epsmu^{1-p/2}k^p=o(k),\quad
 \sqrt\mu\|B^p\|_m=O(k),\quad \sqrt\mu\||w|^p\|_m=o(k).
\]
Cauchy--Schwarz gives the remaining estimate. Both leading densities in \eqref{six:density} divided by \(k\) are weakly null in \(L^m\), by dilation and tightness on the \(k\)-scale. For bounded tests \(\phi\in H\), the family
\(\sqrt\mu\,v_+^{p-1}\phi=(v_+/\epsmu)^{p-1}\phi\) is precompact in \(L^m\), uniformly for \(g\in\overline\Omega\cup\{0\}\) along \(k\lesssim\rho\to0\). Indeed, \(B/\epsmu,w/\epsmu\to0\) in \(L^s\), and radial compactness gives subsequential strong convergence of \(g,\phi\) in \(L^s\). Hence the two factors converge strongly in \(L^{s/(p-1)}\) and \(L^s\), respectively. Thus the varying potential paired with \(v_+^{p-1}\) is \(o(k)\) in the dual. Against \(Z_k\) it gives
\[
 \mu\B(B^p,B^{p-1}Z_k)+o(k^2)=D_0\mu k^\delta+o(k^2)
\]
by differentiation of \(\D(\Wb_k)=k^\delta\D(W)\). The cut-off changes the result by \(o(k^2)\), also after one logarithmic derivative, since both dilation derivatives are dominated by \(C\Wb_k\).

For \(g\in\overline\Omega\) the remaining term is
\(\mu P_{G+w}[v_+^{p-1}-(G+w)_+^{p-1}]\).
The family \(\sqrt\mu[(G+w)_+^p-G_+^p]/k\) is precompact in \(L^m\) by radial compactness of \(w/k,g\) and the \(C^1\) power map from \(L^s\) to \(L^m\).
Its contribution is \(o(k)\) in the dual since \(\sqrt\mu\|B\|_s^{p-1}=o(1)\). Against \(Z_k\) it gives \(o(k^2)\) by weak convergence of any density dominated by \(C\sqrt\mu B^p/k\).
For \(P_G\), use \(\mu P_G\lesssim \epsmu^{2-p}\) on \(B_2\) by the \(X\)-bound and H\"older's inequality away from the diagonal. On \(B_2\), \(g\ge c>0\), whence
\[
 \epsmu^{2-p}|v_+^{p-1}-(G+w)_+^{p-1}|\lesssim B+|w|^2/\epsmu.
\]
Indeed, use the derivative for \(|w|\le c\epsmu/2\) and \(\epsmu^{2-p} B^{p-1}\lesssim B+\epsmu\) otherwise. This gives \(o(k)\) in the dual by \eqref{six:cut} and \(k=o(\epsmu)\). The pairing with \(Z_k\) is bounded by
\begin{equation}\label{six:mix}
 C \epsmu^{2-p}\int B^p\lesssim \epsmu^{2-p}k^{\min\{2p,6-2p\}}(1+|\log k|)=o(k^2).
\end{equation}
Indeed, \(\min\{2p,6-2p\}-2>0\) for fixed \(1<p<2\), so the positive power of \(k\) absorbs the logarithm. This gain need not be uniform as \(p\uparrow2\).
If \(F(G)\) is subtracted instead, the change of potential is paired with \(\sqrt\mu v_+^{p-1}Z_k\), still weakly null after division by \(k\). For the fixed potential the extra term is bounded on \(B_2\) by \(C|w|\), since \(|(G+w)_+^{p-1}-G^{p-1}|\le C G^{p-2}|w|\). Its pairing is \(o(k^2)\) by \eqref{six:cut}. For \(g=0\) the term \(\sqrt\mu\,w_+^p\) has norm \(o(k)\), and the first calculation applies directly.
\end{proof}

\begin{proposition}[Existence of three solutions]\label{six:construct}
Let \(N=6\) and assume \eqref{tw:range}. Then \eqref{eq:Q} has at least three distinct positive radial solutions for all sufficiently large \(\mu\).
\end{proposition}
\begin{proof}
Let \(k_*=\kappa\rho\), \(X_*=\{Z_{k_*}\}^{\perp_H}\), and write \(\Pi_*\) for the orthogonal projection onto \(X_*\). On \(X_*\) let \(T_*\) be the reflection changing the sign of the component along \(\Pi_* B_{k_*}\). For \(k=\rho t\), \(t\) in a fixed sufficiently small neighborhood of \(\kappa\), we have
\begin{equation}\label{six:reflect}
 \la L_k^0 h,T_* h\ra\ge c\|h\|_H^2\qquad(h\in X_*).
\end{equation}
Indeed, at \(k=k_*\), rescale any sequence of unit vectors by \(k_*^2 h(k_*\,\cdot)\rightharpoonup h_1\) in \(D^{1,2}\). Then \(h_1\perp_\nabla Z\), \(Z=-2W-x\cdot\nabla W\). The potential term converges on this scale by local compactness and the \(L^3\) tail of \(W\). The reflected direction converges after dilation in Dirichlet norm to \(W\), because \(\int\nabla W\cdot\nabla Z=0\). Thus the lower limit is at least
\[
 \la(-\Delta-2W)h_1,T_W h_1\ra+1-\|\nabla h_1\|_2^2,
\]
where \(T_W\) reflects the Dirichlet component along \(W\). Write \(h_1=\gamma W+h_1^\perp\), with \(h_1^\perp\perp_\nabla W,Z\). Since
\[
 \langle(-\Delta-2W)W,h_1^\perp\rangle
 =-\int W^2 h_1^\perp=-\int\nabla W\cdot\nabla h_1^\perp=0,
\]
\eqref{eq:spheregap} gives
\[
 \langle(-\Delta-2W)h_1,T_Wh_1\rangle
 \ge\gamma^2\|\nabla W\|_2^2+\tfrac25\|\nabla h_1^\perp\|_2^2
 \ge\tfrac25\|\nabla h_1\|_2^2 .
\]
Thus the lower limit is at least \(2/5\), including when \(h_1=0\). For \(k=\rho t\) and \(k_*=\rho\kappa\),
\[
 |\langle(L_k^0-L_{k_*}^0)h,T_*h\rangle|
 \le C\|B_k-B_{k_*}\|_3\|h\|_H^2
 \le C\|\Wb_{t/\kappa}-W\|_3\|h\|_H^2 .
\]
Dilation is continuous in \(L^3\). Hence \eqref{six:reflect} holds on a fixed interval about \(\kappa\), with the same space \(X_*\) and the same reflection \(T_*\).

Choose \(0<t_-<\kappa<t_+\) in this neighborhood. Take \(w\in X_*\), \(\|w\|_H\le\epsilon\rho\), and either set \(g=0\) or take \(g\in\overline\Omega\). By \eqref{six:trans}--\eqref{six:reflect} for small fixed \(\epsilon\) and then large \(\mu\),
\[
 \la\mathcal R_k(g,w),T_* w\ra>0\quad(\|w\|_H=\epsilon\rho),\qquad
 (t-\kappa)\la\mathcal R_k(g,w),Z_k\ra<0\quad(t=t_\pm).
\]
Indeed, by \eqref{six:trans}, on \(\|w\|_H=\epsilon\rho\),
\[
 \la\mathcal R_k(g,w),T_*w\ra
 \ge c\epsilon^2\rho^2-o(\rho)\epsilon\rho .
\]
By \eqref{six:scalar}, on \(t=t_\pm\),
\[
 \rho^{-2}\la\mathcal R_k(g,w),Z_k\ra
 =t^2(M(W)-D_0 t^\xi)+O(\epsilon^2)+o(1).
\]
Since \(D_0\kappa^\xi=M(W)\) and \(\xi>0\), take first \(\epsilon\) so small that the \(O(\epsilon^2)\) bound is less than half the smaller absolute endpoint value. Then take \(\mu\) large at this fixed \(\epsilon\). This gives the two strict signs. Moreover,
\[
 \sup_{g\in\overline\Omega,\ \|w\|_H\le\epsilon\rho}
 \|K(g+w/\epsmu)+\epsmu K_2(g)-K(g)\|_X=o(1).
\]
Indeed, along any sequence \(\mu_n\to\infty\), after extraction,
\[
 g_n\rightharpoonup g\ \text{in }H,\qquad
 \|w_n/\varepsilon_{\mu_n}\|_H\le\epsilon\rho_n/\varepsilon_{\mu_n}\to0 .
\]
Hence the compactness estimates preceding Lemma~\ref{six:outer} give
\[
 K(g_n+w_n/\varepsilon_{\mu_n})\to K(g),\qquad K(g_n)\to K(g),\qquad
 \varepsilon_{\mu_n} K_2(g_n)\to0\quad\text{in }X.
\]
Thus the estimate is uniform.

Choose increasing finite-dimensional subspaces \(Y_j\subset X_*\) with dense union. On the product of the \(t\)-interval, the indicated ball in \(Y_j\) and, in the nonzero case, \(\Omega\), take the components
\[
 -\la\mathcal R_k,Z_k\ra,\qquad
 (\mathcal V_j,h)_H=\la\mathcal R_k,T_*h\ra\quad(h\in Y_j),\qquad
 g-K(g+w/\epsmu)-\epsmu K_2(g).
\]
Omit the last component when \(g=0\). For fixed \(\mu,j\), the first two components take values in finite-dimensional spaces. In the third component \(g+w/\epsmu\) is bounded in \(H\) and \(g\) is bounded in \(X\). Thus the map is the identity minus a compact map. Let \(D_j=-\la\mathcal R_k,Z_k\ra\) and \(E(g,w)=K(g+w/\epsmu)+\epsmu K_2(g)-K(g)\). Consider the homotopy, \(0\le\lambda\le1\),
\[
 \big((1-\lambda)D_j+\lambda(t-\kappa),\
      (1-\lambda)\mathcal V_j+\lambda w,\
      g-K(g)-(1-\lambda)E(g,w)\big).
\]
At \(t=t_\pm\) the first component times \(t-\kappa\) is strictly positive. At \(\|w\|_H=\epsilon\rho\) the second component paired with \(w\) is strictly positive. For \(g\in\partial\Omega\),
\[
 \|g-K(g)-(1-\lambda)E(g,w)\|_X
 \ge \inf_{\partial\Omega}\|g-K(g)\|_X-\sup\|E(g,w)\|_X>0 .
\]
Thus there are no boundary zeros, including at intersections of faces. By the product formula the degree equals
\[
 \deg(t-\kappa,(t_-,t_+),0)\,
 \deg(I,B_{\epsilon\rho}^{Y_j},0)
 \begin{cases}
  1,&g=0,\\
  \deg(I-K,\Omega,0),&g\in\Omega
 \end{cases}
 =
 \begin{cases}1,&g=0,\\-1,&g\in\Omega .\end{cases}
\]
Each problem therefore has a zero.

For fixed \(\mu\) let \(j\to\infty\). After extraction \(t_j\to t\) and \(w_j\rightharpoonup w\) in \(H\). In the second problem the right-hand side of \eqref{six:g} lies in a relatively compact set of \(X\). Thus \(g_j\to g\) in \(X\). Since \(\epsmu>0\) is fixed, radial compactness gives
\[
 g_j+w_j/\epsmu\to g+w/\epsmu\quad\text{in }L^s,\qquad
 K(g_j+w_j/\epsmu)\to K(g+w/\epsmu)\quad\text{in }X .
\]
Hence \eqref{six:g} passes to the limit. With \(k_j=\rho t_j\) and \(v_j=\epsmu g_j+B_{k_j}+w_j\), in either problem
\[
 v_j\to v\quad\text{in }L^s,\qquad
 F(v_j)\to F(v)\quad\text{in }H^{-1},\qquad
 (v_j)_+^2\rightharpoonup v_+^2\quad\text{in }L^{3/2}.
\]
For the last assertion use almost everywhere convergence and boundedness in \(L^3\) of \(v_j\). Each \(h\in\bigcup_jY_j\) is an admissible test for all sufficiently large \(j\). Hence
\[
 \langle\mathcal R_k(g,w),T_*h\rangle=0
 \quad(h\in X_*),\qquad
 \langle\mathcal R_k(g,w),Z_k\rangle=0,
\]
by density and \(Z_{k_j}\to Z_k\) in \(H\). Since \(T_*X_*=X_*\) and \((Z_k,Z_{k_*})_H>0\), we have \(H=X_*+\operatorname{span}\{Z_k\}\). Thus the residual vanishes. Adding the outer equation when present and taking spherical averages of arbitrary tests gives the full equation. Testing by \(v_-\) gives \(v_-=0\), and \(\|\nabla v\|_2\ge\|\nabla B_k\|_2-O(\epsmu+\rho)>0\) for large \(\mu\). Hence \(v>0\) by the strong maximum principle.
At a zero, \eqref{six:trans} and \eqref{six:reflect} give
\[
 c\|w\|_H^2\le\langle L_k^0w-\mathcal R_k(g,w),T_*w\rangle
 \le o(k)\|w\|_H.
\]
Thus \(\|w\|_H=o(k)=o(\rho)\). Dividing \eqref{six:scalar} by \(k^2\) yields \(M(W)-D_0t^\xi=o(1)\), because \(\mu\rho^\xi=1\). The only positive limit is \(t=\kappa\).

Set \(u=v\). The two choices of outer equation give different limits at the scale \(\epsmu\). Indeed,
\[
 \frac{\|B_k+w\|_2}{\epsmu}
 \le C\frac{\rho}{\epsmu}+o(\rho/\epsmu)\longrightarrow0.
\]
If \(g=0\), then \(u/\epsmu\to0\) in \(L^2\). If \(g\in\overline\Omega\), \eqref{six:g} and the uniform compactness estimate give, along a subsequence,
\[
 g\to g_0=K(g_0)\quad\text{in }X,\qquad
 \min_{\overline B_2}g_0\ge m_0/2,\qquad u/\epsmu\to g_0\quad\text{in }L^2 .
\]
In the second case \(g_0\ne0\), so positivity and Theorem~\ref{thm:pure} identify the centered fixed point as \(U_0\).
In both cases \(\|\nabla u\|_2\to\|\nabla W\|_2>0\), whereas the solution of Section~\ref{six:degree} has norm \(O(\epsmu)\). This proves distinctness.
\end{proof}

\minorheading{Comparison at the concentrating scale}
For the solution constructed with \(g=0\), we have \(\|u\|_2=O(\rho)=o(\epsmu)\) as \(\mu\to\infty\). Since \(G_\mu/\epsmu\to U_0\) in \(L^2\), we have
\[
 \frac{\|u\|_2}{\|G_\mu\|_2}=O(\rho/\epsmu)\to0.
\]
Corollary~\ref{cor:masscut} therefore identifies this solution as \(T_\mu\). For any other large solution, \eqref{eq:outerpair} gives the same nonzero remainder \(U_0\) as in dimension five. Since \(G_\mu/\epsmu\to U_0\) in \(H^1\), we obtain
\begin{equation}\label{six:initial}
 u=G_\mu+B_k+o_H(\epsmu),\qquad k\simeq u(0)^{-1/2},\quad k\lesssim\rho,\qquad
 u/\epsmu\to U_0\quad\text{in }L^s.
\end{equation}
Indeed, Lemma~\ref{excl} gives \(k\lesssim\rho\), so the cut-off error is \(O(k^2)=o(\epsmu)\) in \(H\). Also \(\|B_k\|_s=O(k^\theta)=o(\epsmu)\), which gives the \(L^s\) convergence.
In the following let \(G=G_\mu\), \(U=U_0\). By adjusting the scale in \(\log k\) we can write
\begin{equation}\label{six:mod}
 u=G+B_k+w,\qquad (w,Z_k)_H=0,\qquad \|w\|_H=o(\epsmu).
\end{equation}
Arguing as in the proof of Corollary~\ref{fv:improve}, we can show that the change in \(\log k\) is \(o(\epsmu)\). Indeed, here \(a=2\), \(k^2=o(\epsmu)\) and, by scaling,
\[
 \|Y_k\|_H=O(1),\qquad \|Z_k\|_H^2\to\|\nabla Z\|_2^2>0 .
\]
On \(B_2\) we have \(u\gtrsim \epsmu+B_k\), since \(u/\epsmu\to U\) uniformly on fixed compact annuli by radial monotonicity and \(L^s\) convergence, and \(u\gtrsim B_k\) by \eqref{inner} and \eqref{base}. We also have \(G\sim \epsmu\) on \(B_2\), by the degree construction and Theorem~\ref{thm:smallfull}.

We record the linear bounds needed for differences. For two positive solutions \(u_1,u_2\) let \(u_{\rm lo}\) and \(u_{\rm hi}\) be the pointwise minimum and maximum. Put \(P_{\rm lo}=P_{u_j}\) where \(u_j=u_{\rm lo}\), with \(j=1\) at equality. Then
\begin{align}
 \mu\big(F(u_1)-F(u_2)\big)&=a_{12}\,(u_1-u_2)+\mu(P_{u_1}-P_{u_2})u_{\rm hi}^{p-1},\nonumber\\
 a_{12}=\mu P_{\rm lo}\frac{u_1^{p-1}-u_2^{p-1}}{u_1-u_2},&\qquad
 \int a_{12}\phi^2\le(p-1)\|\phi\|_H^2 .\label{six:A}
\end{align}
At equality use the derivative. Arguing as in the proof of Lemma~\ref{fv:lip}, we can show that
\[
 (-\Delta+1)u_{\rm lo}\ge\mu P_{\rm lo}u_{\rm lo}^{p-1},\qquad
 0\le a_{12}\le(p-1)\mu P_{\rm lo}u_{\rm lo}^{p-2}.
\]
Hence the positive solution inequality gives \eqref{six:A}.

If both solutions have \eqref{six:initial}, or one is \(G\) and the other has \eqref{six:initial}, then \(a_{12}\to(p-1)P_U U^{p-2}\) uniformly on compact annuli. Indeed, \(u_j/\epsmu\to U\) locally uniformly there. The part of the rescaled potential with \(|x-y|<\eta\) is \(O(\eta^\alpha)\) uniformly. On the complement use H\"older's inequality, since \(I_\alpha\mathbf1_{\{|x|\ge\eta\}}\in L^{12/(6-\alpha)}\) and \((u_j/\epsmu)^p\to U^p\) in \(L^m\). For any pair, \eqref{tw:univ} for the smaller solution gives, on \(r\le1\),
\begin{equation}\label{six:Ainner}
 0\le a_{12}(r)\lesssim r^{2\theta-2},\qquad
 \int_{B_{Lk}}a_{12}\phi^2\lesssim (Lk)^{2\theta}\|\phi\|_H^2
\end{equation}
by Hardy's inequality for fixed \(L\).

For \eqref{six:gap} we assume that both solutions satisfy
\eqref{six:initial}, or that one is \(G\) and the other satisfies
\eqref{six:initial}. We treat the coincident pair
\((T_\mu,T_\mu)\) separately below.
Let \(X_k=\{Z_k\}^{\perp_H}\) and \(T_k\) be the reflection in \(X_k\) reversing the components in the span of the projections of \(U,B_k\) onto \(X_k\), leaving the orthogonal complement unchanged. With \(\phi\in X_k\), \(\|\phi\|_H=1\), put \(\psi=T_k\phi\). Then for \(k\to0\) one has the uniform inequality
\begin{equation}\label{six:gap}
 (\phi,\psi)_H-2\int B_k\phi\psi-\int a_{12}\phi\psi
 -p\B(U^{p-1}\phi,U^{p-1}\psi)\ge c>0.
\end{equation}
To prove \eqref{six:gap}, take any sequence \(k\downarrow0\) and \(\phi=\phi_k\) as above. Pass to a subsequence realizing the lower limit of the left-hand side and take weak limits at the two scales,
\[
 \phi\rightharpoonup\phi_0\ \text{in }H,\qquad
 k^2\phi(k\,\cdot)\rightharpoonup\phi_1\ \text{in }D^{1,2},\qquad
 \phi_1\perp_\nabla Z.
\]
Let \(T_U\) reverse the \(U\)-component in \(H\), and let \(T_W\) reverse the \(W\)-component in the Dirichlet inner product. We first identify the two weak limits of \(\psi\). Since \(B_k,Z_k\rightharpoonup0\) in \(H\) and
\[
 (B_k,Z_k)_H\longrightarrow \int\nabla W\cdot\nabla Z=0,
\]
the Gram matrix of \(U,B_k,Z_k\) converges to the diagonal matrix with entries \(\|U\|_H^2,\|\nabla W\|_2^2,\|\nabla Z\|_2^2\). The last integral vanishes by dilation invariance of the Dirichlet norm. Moreover, \((\phi,B_k)_H\to\int\nabla\phi_1\cdot\nabla W\). Thus the projection formula gives
\[
 \psi\rightharpoonup T_U\phi_0\quad\text{in }H,\qquad
 k^2\psi(k\,\cdot)\rightharpoonup T_W\phi_1\quad\text{in }D^{1,2}.
\]
Since \(W\in L^3\), local compactness on the inner scale and H\"older's inequality on its complement give
\(\int B_k\phi\psi\to\int W\phi_1T_W\phi_1\).
On the outer scale multiplication by \(U^{p-1}\) maps weakly convergent sequences in \(H\) to strongly convergent sequences in \(L^m\). Indeed, approximate \(U\) in \(L^s\) by bounded functions of compact support and use \(1/m=(p-1)/s+1/s\) and \(2<s<3\). Hence the Riesz term converges by the HLS inequality.

It remains to estimate the terms containing \(a_{12}\) and the \(H\)-inner product. Choose smooth radial functions \(a_j,b_j\) supported in compact annuli such that \(a_j\to\phi_0\) in \(H\) and \(b_j\to\phi_1\) in \(D^{1,2}\). Put
\[
 b_{j,k}=k^{-2}b_j(\,\cdot\,/k),\qquad r_{j,k}=\phi-a_j-b_{j,k}.
\]
For fixed \(j\) the two supports are disjoint for small \(k\), and \(\|b_{j,k}\|_2=k\|b_j\|_2\). Expanding the square gives
\[
 \lim_{k\downarrow0}\|r_{j,k}\|_H^2
 =1-\|\phi_0\|_H^2-\|\nabla\phi_1\|_2^2
 +\|\phi_0-a_j\|_H^2+\|\nabla(\phi_1-b_j)\|_2^2 .
\]
In the following estimates we let \(k\downarrow0\) first and then \(j\to\infty\). The scalar products of \(r_{j,k}\) with \(U,B_k,Z_k\) tend to zero in this order. Extend \(T_k\) by the identity on the span of \(Z_k\). The projection formula then gives \(T_kr_{j,k}=r_{j,k}+o_H(1)\). Hence \eqref{six:A} yields
\[
 (r_{j,k},T_kr_{j,k})_H-\int a_{12} r_{j,k}T_kr_{j,k}
 \ge (2-p)\|r_{j,k}\|_H^2+o(1).
\]
For fixed \(j\), \eqref{six:Ainner} gives \(\int a_{12} b_{j,k}^2\to0\), so every mixed integral with \(b_{j,k}\) vanishes by Cauchy--Schwarz. On the support of \(a_j\) we have
\[
 \lim_{k\downarrow0}\int a_{12} a_j r_{j,k}
 =(p-1)\int P_U U^{p-2}a_j(\phi_0-a_j)\longrightarrow0
 \quad(j\to\infty).
\]
The same bounds hold for the reflected profiles. Indeed, the projection formula replaces \(a_j,b_j\) by \(T_Ua_j,T_Wb_j\) at their respective scales, up to errors tending to zero in \(H\) after insertion of the cut-off on the inner scale. Approximation of \(U,W\) by annular test functions is justified by \eqref{six:A}. It follows that the lower limit of the left-hand side of \eqref{six:gap} is at least
\[
 \la\mathcal L_U\phi_0,T_U\phi_0\ra+
 \la(-\Delta-2W)\phi_1,T_W\phi_1\ra
 +(2-p)(1-\|\phi_0\|_H^2-\|\nabla\phi_1\|_2^2).
\]
By \eqref{coerce} and \eqref{eq:spheregap} this is at least \(\min\{2(p-1),c_U,1,2/5,2-p\}>0\). This proves \eqref{six:gap}.

The next estimate holds for any pair of centered positive solutions,
including \((T_\mu,T_\mu)\). Indeed, at a point where \(u_j=u_{\rm lo}\)
we have \(a_{12}\le(p-1)\mu P_{u_j}u_j^{p-2}\).
Lemma~\ref{tw:comp} bounds this expression on \(1\le r\le2\), while
\eqref{six:Ainner} applies on \(0<r\le1\). Since \(B_k\) is supported
in the ball of radius two and \(1/2<\theta<1\), we obtain
\begin{equation}\label{six:AB}
 \|a_{12} B_k\|_{H^{-1}}\lesssim
 \||x|^{2\theta-2}B_k\|_{3/2}\lesssim k^{2\theta}=o(k).
\end{equation}
Indeed, \(|x|^{2\theta-2}W\in L^{3/2}(\R^6)\).

\begin{lemma}[The scale and the correction]\label{six:w}
Let \(u=G+B_k+w\) satisfy \eqref{six:mod}. Then \(\|w\|_H=o(k)\) and \(k\simeq\kappa\rho\).
For two such solutions with \(d=|\log(k_1/k_2)|\), either \(d=0\) and the two solutions agree, or
\begin{equation}\label{six:wdiff}
 \|w_1-w_2\|_H=o(k_1d).
\end{equation}
\end{lemma}
\begin{proof}
First suppose \(l=\|w\|_H\gtrsim k\) along a subsequence. Put \(h=w/l\).
Subtract the equation at \(G\) from that at \(u\) and then subtract the equation of \(B\). The mass and cut-off errors are \(o(l)\) by \eqref{six:cut}--\eqref{six:cut2}. We have
\[
 (u^2-G^2-B^2)/l=2B h+o_{H^{-1}}(1)
\]
since \(\|GB\|_{3/2}\lesssim \epsmu\|B\|_{3/2}=o(k)\) and \(l\to0\).
In \eqref{six:A} the local part divided by \(l\) is \(a_{12} h+o_{H^{-1}}(1)\) by \eqref{six:AB}. For the density,
\begin{equation}\label{six:deltadens}
 \sqrt\mu\,(u^p-G^p)/l=\sqrt\mu B^p/l+pU^{p-1}h+o_{L^m}(1).
\end{equation}
Indeed, separate \((G+B)^p-G^p\) by the geometric mean estimate in \eqref{six:density}. The increment in \(lh\) has remainder bounded in \(L^m\) by \(C\sqrt\mu\,l^p=o(l)\), since \(\sqrt\mu\,l^{p-1}=(l/\epsmu)^{p-1}\to0\) by \eqref{six:mod}. Its linear term uses \((G+B)/\epsmu\to U\) in \(L^s\). Since the first density on the right of \eqref{six:deltadens} is weakly null and \((u_{\rm hi}/\epsmu)^{p-1}\phi\) is precompact in \(L^m\) for bounded \(\phi\in H\), testing the divided equation with \(T_k h\) contradicts \eqref{six:gap}.
Now use \eqref{six:scalar} with \(F(G)\) subtracted and the equation for \(G\). It follows that \(M(W)=D_0\mu k^\xi+o(1)\), and hence \(k\simeq\kappa\rho\).

For the second assertion set \(k=k_1\), \(B_i=B_{k_i}\), \(Z_i=Z_{k_i}\). If \(l=\|w_1-w_2\|_H>0\) and \(kd\lesssim l\), put \(h=(w_1-w_2)/l\). We have
\[
 |B_1-B_2|+|Z_1-Z_2|\lesssim d B_1,\quad B_1\sim B_2,\quad
 |(h,Z_1)_H|\le l^{-1}\|w_2\|_H\|Z_1-Z_2\|_H=o(1).
\]
The difference of the bubble errors is \(o(k)d=o(l)\) by logarithmic differentiation. Expanding the squares now gives
\[
 (u_1^2-u_2^2-B_1^2+B_2^2)/l=2B_1h+o_{H^{-1}}(1).
\]
Indeed, the terms containing \((B_1-B_2)(G+w_2)\) are \(o(k)d\) in the dual. By \eqref{six:AB}, \(a_{12}\,(B_1-B_2)=o_{H^{-1}}(l)\). Along the straight segment between the two solutions the same density calculation gives
\[
 \sqrt\mu\,(u_1^p-u_2^p)/l
 =\sqrt\mu\,(B_1^p-B_2^p)/l+pU^{p-1}h+o_{L^m}(1).
\]
Here the remainder is estimated along the segment before division by \(l\). Two separate errors of order \(o(k)\) would not suffice since \(d\) can tend to zero.
For the term containing \(B_1-B_2\), replace the power of the interpolated solution by the power of the interpolated bubble. The absolute error before division by \(l\) is bounded by
\(C d\sqrt\mu[B_1(G+|w_1|+|w_2|)]^{p/2}\), of norm \(o(k)d\) by \eqref{six:density}. The displayed bubble quotient is dominated by \(C\sqrt\mu B_1^p/k\), hence is weakly null. The equation divided by \(l\), tested by \(T_k\Pi_k h\) with \(\Pi_k\) the projection onto \(X_k\), again contradicts \eqref{six:gap}. Here \(h-\Pi_k h=o_H(1)\), and all the divided terms after cancellation are bounded in the dual. This also excludes distinct solutions at equal scales.
\end{proof}

\minorheading{The scale derivative and the Morse indices}
We need the error in the scalar equation relative to a change of scale. Write \(\mathcal E_\mu(v)=J_\mu'(v)\) and set
\[
 \Phi(k)=M(W) k^2-D_0\mu k^\delta.
\]
In the next calculation \(G\) is either \(G_\mu\) or zero. The zero case will be used for \(T_\mu\), for which the construction gives a decomposition with \(\|w\|_H=o(k)\), without any need for orthogonality. In the following variation, \(\mu\to\infty\) and \(t\in[0,1]\) parametrizes the segment.

\begin{lemma}[Variation of the scalar equation]\label{six:derivative}
Let \(v(t)=G+B_{k(t)}+w(t)\) for \(0\le t\le1\), where \(k(t)\simeq\kappa\rho\), \(\|w(t)\|_H=o(k(t))\), and \(v(t)>0\), \(v(t)\gtrsim B_{k(t)}\) on \(\supp B_{k(t)}\).
Suppose \(\log k(t)\) and \(w(t)\) are affine, \(|(\log k)'|\le d\) and
\(\|w'\|_H=o(kd)\). Then, uniformly on the segment,
\begin{equation}\label{six:C1}
 \frac{d}{dt}\left[\la\mathcal E_\mu(v(t)),Z_{k(t)}\ra-\Phi(k(t))\right]=o(k^2d).
\end{equation}
The same estimate holds at a single point for variation of \(\log k\) at unit speed and fixed \(w\), provided \(v\) is positive and dominates \(B_k\) there.
\end{lemma}
\begin{proof}
Write \(B=B_{k(t)}, Z=Z_{k(t)}\), so \(|B'|+|Z'|\lesssim dB\). Subtract \(\mathcal E_\mu(G)=0\). In the local part the terms linear in \(w\) paired with \(Z\) reduce to
\(\la w,Z+\partial_{\log k}R_k\ra-2\int GwZ\).
Their derivatives are \(o(k^2d)\) by \eqref{six:cut}--\eqref{six:cut2}. The remaining errors are \(\la R_k,Z\ra\), the \(O(k^4)\) mass error, \(-2\int GBZ\) and \(-\int w^2 Z\). Their derivatives are \(O(k^4d)+O(\epsmu k^2d)+o(k^2d)\) by the same bounds and H\"older.

For \(G\ne0\) the fixed potential term \(\mu\int P_G(v^{p-1}-G^{p-1})Z\) has derivative \(o(k^2d)\). For \(Z'\) use \eqref{six:mix} for the change due to \(B\), and \(C\int |w|B=o(k^2)\) for the change from \(G\) to \(G+w\) with the positive part. For the term containing \(B'\), use \(v\gtrsim B\) to obtain
\[
 \mu\int P_G v^{p-2}|Z||B'|\lesssim d\epsmu^{2-p}\int B^p=o(k^2d).
\]
For the term containing \(w'\), split \(B_2\) into \(v\ge G/2\) and \(v<G/2\). On the former set the contribution of \(w'\) is at most \(C\int B|w'|\). On the latter \(B\lesssim v\lesssim G\) and \(|w|\ge G/2\), so \(\epsmu^{2-p}v^{p-2}|Z|\lesssim \epsmu\lesssim |w|\). Thus the contribution is bounded by \(C(\|B\|_2+\|w\|_2)\|w'\|_2=o(k^2d)\).

For the varying potential put
\[
 X=\sqrt\mu(v^p-G^p),\quad Y=\sqrt\mu\,v^{p-1}Z,\quad
 X_b=\sqrt\mu B^p,\quad Y_b=\sqrt\mu B^{p-1}Z.
\]
By \eqref{six:density} and \(\|w\|_H=o(k)\),
\[
 \|X-X_b\|_m+\|Y-Y_b\|_m=o(k),\qquad
 \|X'-X_b'\|_m+\|Y'-Y_b'\|_m=o(kd).
\]
Indeed, the differentiated terms with \(w'\) are bounded by
\(C\sqrt\mu\|v\|_s^{p-1}\|w'\|_s=o(kd)\) since \(|Z|\lesssim v\) and \(\|v\|_s=O(\epsmu)\).
For the remaining terms use the geometric mean bound in \eqref{six:density} and \eqref{fv:negative-power}, which applies since \(v\gtrsim B\) and \(|v-B|\le G+|w|\). These bounds justify differentiation by dominated convergence, or integration of the pointwise derivatives and the HLS inequality. Since the two bubble densities have norms \(O(k)\) and derivatives \(O(kd)\), the derivative of \(\B(X,Y)-\B(X_b,Y_b)\) is \(o(k^2d)\). The derivative of the cut-off error was estimated in Lemma~\ref{six:res}. This proves \eqref{six:C1}. For variation at one point, the relative lower bound persists under a small change of \(\log k\), so the same calculation applies.
\end{proof}

\begin{proof}[Proof of Theorem~\ref{six:three}]
\proofstep{Exact count.}
There is exactly one small solution by Theorem~\ref{thm:smallfull}. Theorem~\ref{thm:whole} selects \(T_\mu\) by its action, and Proposition~\ref{six:construct} gives at least one additional solution. By Proposition~\ref{prop:background}, each additional solution has outer profile \(U_0\) after division by \(\epsmu\).

Suppose two such solutions exist. Interpolate \(w_i\) and \(\log k_i\) affinely as in Lemma~\ref{six:derivative}. On \(B_2\) the interpolated profile differs from the straight segment between the solutions by \(O(d)B_{k_1}\), where \(d=|\log(k_1/k_2)|=o(1)\). Both endpoints dominate \(c(B_{k_1}+\epsmu)\) there. Outside \(B_2\) the interpolation is positive. Thus for \(d>0\), Lemmas~\ref{six:w} and~\ref{six:derivative} give
\[
 0=\Phi(k_1)-\Phi(k_2)+o(k_1^2 d),\qquad
 \partial_{\log k}\Phi(k)=-\xi M(W) k^2+o(k^2)\quad(k\simeq\kappa\rho).
\]
The mean value theorem in \(\log k\) gives
\[
 \frac{\Phi(k_1)-\Phi(k_2)}{k_1^2\log(k_1/k_2)}
   \longrightarrow-\xi M(W)<0,
\]
whereas the first equality above forces the quotient to tend to zero. Thus \(d=0\), and Lemma~\ref{six:w} gives equality of the two solutions. This proves the exact count. The cut-off error is \(O(k^2)\) in \(H\), so \eqref{six:forms} follows.

\proofstep{Action.}
For the two large solutions write \(u=G+B+w\), \(G=0\) or \(G_\mu\). By \eqref{six:cut}, \eqref{six:density} and \(\|w\|_H=o(k)\),
\[
 J_\mu(u)-J_\mu(G)
 =\ct+\tfrac12 M(W) k^2-\frac{\mu}{2p}k^\delta\D(W)+o(k^2)
 =\ct+C_W\rho^2+o(\rho^2).
\]
To justify the expansion, subtract the linear variation at \(G\). With \(y=B+w\) the local cubic remainder is \(-\int Gy^2-\int y^3/3\). The first integral is \(O(\epsmu k^2)\). In the pure local part at \(B\) the variation in \(w\) is \(o(k^2)\) by \eqref{six:cut}--\eqref{six:cut2}. The cut-off error in the Dirichlet and cubic integrals is \(O(k^4)\). For the Riesz term the self-pairing of \(\sqrt\mu(u^p-G^p)\) equals \(\mu\D(B)+o(k^2)\) by \eqref{six:density}. The fixed potential remainder is zero if \(G=0\). Otherwise its absolute value is bounded by
\[
 C\mu\int P_G\big[B^p+G^{p-2}w^2\big]=o(k^2)
\]
by \eqref{six:mix} and \eqref{eq:pic}. The pointwise estimate follows from \eqref{power} if \(|w|\ge B/2\), and the H\"older bound on the power derivative otherwise. This gives \eqref{six:actions}.

\proofstep{Negative directions.}
Let \(\mathcal L=\mathcal L_{\mu,u}\). On \(X_k\), the restriction of the form of \(\mathcal L\) is uniformly invertible and has index two for \(H_\mu\) and one for \(T_\mu\). Indeed, for \(H_\mu\) use \eqref{six:gap} at the coincident pair \(u_1=u_2=u\). The error from \(2(u-B)\) tends to zero in \(L^3\), and \((u/\epsmu)^{p-1}\to U^{p-1}\) in \(L^{s/(p-1)}\). For \(T_\mu\) the latter limit is zero. Indeed, by \eqref{six:forms},
\[
 \|T_\mu/\epsmu\|_s\lesssim\rho^\theta/\epsmu+o(\rho/\epsmu)=o(1),\qquad
 \|(T_\mu/\epsmu)^{p-1}\psi\|_m
 \le\|T_\mu/\epsmu\|_s^{p-1}\|\psi\|_s.
\]
In this case the integral term has form norm bounded by
\(C\|u/\epsmu\|_s^{2p-2}=o(1)\) by the HLS inequality. For the local multiplier we retain the positive solution bound. Reflect only along the projection of \(B_k\). The proof of \eqref{six:gap} then leaves the positive lower bound
\[
 \la(-\Delta-2W)\phi_1,T_W\phi_1\ra+
 (2-p)(1-\|\nabla\phi_1\|_2^2),
\]
using \eqref{six:Ainner} on the inner scale and \eqref{six:A} on the entire remainder. In either case denote the reflected subspace by \(E\subset X_k\) and the reflection by \(T=I-2\Pi_E\). For \(v,w\in X_k\) set \(b(v,w)=\la\mathcal L v,Tw\ra\). Since \(b(v,v)\ge c\|v\|_H^2\), Lax--Milgram gives, for each \(\ell\in X_k^*\), a unique \(v\in X_k\) such that
\[
 b(v,w)=\ell(Tw)\quad(w\in X_k),\qquad \|v\|_H\le c^{-1}\|\ell\|.
\]
Since \(T^2=I\), we have \(\la\mathcal L v,w\ra=\ell(w)\) on \(X_k\). Moreover,
\[
 \la\mathcal L v,v\ra\le-c\|v\|_H^2\quad(v\in E),\qquad
 \la\mathcal L v,v\ra\ge c\|v\|_H^2\quad(v\in X_k\cap E^\perp).
\]
A negative subspace of dimension greater than \(\dim E\) would meet \(E^\perp\) nontrivially. Thus the restricted index is exactly \(\dim E\).

The dilation direction satisfies
\begin{equation}\label{six:smallmode}
 \|\mathcal L Z_k\|_{H^{-1}}=o(k),\qquad
 \la\mathcal L Z_k,Z_k\ra=-\xi M(W) k^2+o(k^2).
\end{equation}
We verify both estimates. Since \(u=G+B_k+w\) and \(G\) stands for \(0\) or \(G_\mu\), set
\[
 A_u=\mu(p-1)P_u u^{p-2},\qquad
 d_k=\frac{\sqrt\mu}{k}u^{p-1}Z_k .
\]
By \eqref{six:cut}--\eqref{six:cut2}, \(\|w\|_H=o(k)\) and \eqref{six:AB},
\begin{align*}
 \|L_k^0 Z_k\|_{H^{-1}}
 &\le\|Z_k\|_{H^{-1}}+\|\partial_{\log k}R_k\|_{H^{-1}}=o(k),\\
 \|(G+w)Z_k\|_{3/2}
 &\le\|G\|_\infty\|Z_k\|_{3/2}+\|w\|_3\|Z_k\|_3=o(k),\qquad
  \|A_u Z_k\|_{H^{-1}}=o(k).
\end{align*}
For the last inequality use \(|Z_k|\lesssim B_k\) and test \(A_u B_k\) against \(|\psi|\). By \eqref{six:density},
\[
 d_k=\frac{\sqrt\mu}{k}B_k^{p-1}Z_k+o_{L^m}(1)
 \rightharpoonup0\quad\text{in }L^m.
\]
For any sequence of radial tests with \(\|\psi\|_H\le1\), extract \(\psi\rightharpoonup\psi_0\) in \(H\). Then \(\psi\to\psi_0\) in \(L^s\). Since \(\|B_k\|_s/\epsmu+\|w\|_s/\epsmu=o(1)\),
\[
 (u/\epsmu)^{p-1}\psi\longrightarrow
 \begin{cases}
  0,&u=T_\mu,\\
  U_0^{p-1}\psi_0,&u=H_\mu
 \end{cases}
 \quad\text{in }L^m .
\]
Thus \eqref{fv:uniformweak} gives
\[
 \sup_{\|\psi\|_H\le1}
 \big|\mu p\B(u^{p-1}Z_k,u^{p-1}\psi)\big|
 =pk\sup_{\|\psi\|_H\le1}|\B(d_k,(u/\epsmu)^{p-1}\psi)|=o(k).
\]
Spherical averaging preserves the pairing and decreases the norm of a test. This proves the first estimate in \eqref{six:smallmode} on the full space.

For the second estimate, vary \(k\) at fixed \(\mu,G,w\). For \(H_\mu\) we have \(u\gtrsim B_k\) on its support by the inner comparison. For \(T_\mu\) this follows from radial convergence on the annulus at scale \(k\), \eqref{six:forms} and \eqref{base}. Hence the pointwise variation in Lemma~\ref{six:derivative} applies. Since \(J_\mu'(u)=0\),
\begin{align*}
 \langle\mathcal L Z_k,Z_k\rangle
 &=\left.\frac d{dt}
   \langle J_\mu'(G+B_{ke^t}+w),Z_{ke^t}\rangle\right|_{t=0}
   -\langle J_\mu'(u),Y_k\rangle\\
 &=2M(W) k^2-\delta D_0\mu k^\delta+o(k^2)
  =(2-\delta)M(W) k^2+o(k^2).
\end{align*}
In the last equality we used \(D_0\mu k^{\delta-2}=M(W)+o(1)\). Since \(\delta-2=\xi>0\), the sign is strictly negative.

By the inverse bound choose \(q_k\in X_k\) with \(\|q_k\|_H=o(k)\) and
\(\la\mathcal L(Z_k+q_k),X_k\ra=0\). Here the right side in the restricted equation for \(q_k\) is \(-\mathcal L Z_k|_{X_k}\). Since \(q_k\perp_H Z_k\), we have the direct sum \(H=X_k\oplus\operatorname{span}\{Z_k+q_k\}\), orthogonal for the quadratic form. By symmetry and the restricted equation,
\[
 \la\mathcal L(Z_k+q_k),Z_k+q_k\ra
 =\la\mathcal L Z_k,Z_k\ra+\la\mathcal L Z_k,q_k\ra,
 \qquad |\la\mathcal L Z_k,q_k\ra|\le o(k)\|q_k\|_H=o(k^2).
\]
The scalar block is therefore
\(-\xi M(W) k^2+o(k^2)<0\). In fact, put \(z_k=Z_k+q_k\). For \(h=x+\gamma z_k\), \(x\in X_k\),
\[
 \langle\mathcal Lh,h\rangle
 =\langle\mathcal Lx,x\rangle+\gamma^2\langle\mathcal Lz_k,z_k\rangle .
\]
If \(\mathcal L h=0\), testing first by \(z_k\) gives \(\gamma=0\) and testing on \(X_k\) gives \(x=0\). Moreover \(E\oplus\operatorname{span}\{z_k\}\) is negative definite. Its dimension is \(\dim E+1\), and the positive subspace \(X_k\cap E^\perp\) has precisely this codimension. Hence
\[
 \operatorname{ind}_{\rm rad}(\mathcal L_{\mu,T_\mu})=1+1=2,\qquad
 \operatorname{ind}_{\rm rad}(\mathcal L_{\mu,H_\mu})=2+1=3 .
\]
Theorem~\ref{thm:ker} identifies the full index and kernel. The assertions for \(G_\mu\) follow from Theorem~\ref{thm:smallfull}.
\end{proof}

\subsubsection{Positive towers in dimensions seven and higher}\label{sec:towers}
Assume \(N\ge7\) and \eqref{tw:range}. We use the constants in \eqref{tw:data} and Theorem~\ref{tw:tower}. Since \(a>2\) and \(2<Q<3\), the interaction with the next bubble determines each inner scale. We solve the equation up to \(m\) scalar conditions and keep the estimates uniform in \(m\). We let \(\mu\to\infty\), or equivalently \(\rho\downarrow0\).

\minorheading{Scales and cylindrical coordinates}
For \(i<m\) the mass has order \(k_i^2\), whereas the interaction has order \((k_i/k_{i+1})^a\). Balancing these orders suggests the following choice of scales, which Proposition~\ref{tw:sign} will justify for the projected solutions
\[
 k_i^{a-2}\sim k_{i+1}^a .
\]
For \(a=2\) this formal balance gives \(1\sim k_{i+1}^2\), which is impossible as the scales tend to zero. This observation concerns only the proposed scales. The count in dimension six was proved separately. If \(a>2\), it gives \(k_i\sim k_{i+1}^{a/(a-2)}=o(k_{i+1})\). The outermost scale is instead determined by the term \(\mu k_m^\delta\). To impose the signs independently at each scale, for \(\sigma\in[-1,1]^m\) choose the scales recursively by
\begin{equation}\label{tw:box}
 D_0\mu k_m^\xi=M(W) \exp(\sigma_m),\qquad
 \cs(k_i/k_{i+1})^a=M(W) \exp(\sigma_i)k_i^2\quad(i<m).
\end{equation}
Since \(a>2\), these determine unique positive scales with
\begin{equation}\label{tw:geom}
 k_m\sim\rho,\qquad k_i/k_{i+1}\lesssim\rho^{2/(a-2)},\qquad
 \sum_{i\le j}k_i^\gamma\lesssim_\gamma k_j^\gamma\quad(\gamma>0).
\end{equation}
Indeed, \eqref{tw:box} gives
\[
 k_m=\kappa\rho\,\exp(\sigma_m/\xi),\qquad
 \frac{k_i}{k_{i+1}}
 =\left(\frac{M(W) \exp(\sigma_i)}{\cs}\right)^{1/(a-2)}
   k_{i+1}^{\,2/(a-2)}.
\]
Since \(|\sigma_i|\le1\), induction from the outermost scale gives \(k_i/k_{i+1}\le q_\rho:=C\rho^{2/(a-2)}<1\). For every \(\gamma>0\),
\[
 \sum_{i=1}^j k_i^\gamma
   \le k_j^\gamma\sum_{l=0}^{j-1}q_\rho^{\gamma l}
   \le\frac{k_j^\gamma}{1-q_\rho^\gamma}.
\]
In particular, for \(m\ge2\),
\[
 \sum_{i<m}k_i^2\le\frac{q_\rho^2}{1-q_\rho^2}\,k_m^2=o(k_m^2)
 \qquad(\rho\downarrow0)
\]
uniformly in \(m\) and \(\sigma\).

Two consequences of \eqref{tw:geom} will be used below. For \(1\le i<m\) and \(\gamma>0\),
\[
 \sum_{j>i}(k_i/k_j)^\gamma
 \le (k_i/k_{i+1})^\gamma\sum_{\ell\ge0}q_\rho^{\ell\gamma}
 \le\frac{(k_i/k_{i+1})^\gamma}{1-q_\rho^\gamma},\qquad
 \sum_{j<i}(k_j/k_i)^\gamma
 \le\frac{q_\rho^\gamma}{1-q_\rho^\gamma}.
\]
In the first line the sum over \(j\ge i+2\) is \(O(q_\rho^\gamma)\) times the first term. Also \(\mu k_m^\xi\sim1\), so
\[
 \sup_{i<m}\mu k_i^\xi\lesssim q_\rho^\xi=o(1),\qquad
 \sum_{i<m}k_i^\gamma\lesssim q_\rho^\gamma k_m^\gamma=o(k_m^\gamma)
 \quad(\mu\to\infty).
\]
Here and below an estimate on inner indices is void for \(m=1\). These bounds are uniform even when \(m\) varies with \(\mu\).
Set \(t_i=\log k_i\) and write \(h_i(t)=h(t-t_i)\) for a translated function. Define
\[
 \vp(t)=e^{at} W(e^t),\qquad S=\sum_{i=1}^m\vp_i,\qquad B=\sum_{i=1}^m \Wb_{k_i}.
\]
The function \(\vp\) is even about \(t_*=\tfrac12\log(N(N-2))\) and satisfies
\begin{equation}\label{tw:ends}
 -\vp''+a^2\vp=\vp^{Q-1},\qquad
 \vp(t)\simeq e^{at}\ (t\to-\infty),\qquad
 \vp(t)\simeq D e^{-at}\ (t\to+\infty).
\end{equation}
The two asymptotics also hold after differentiation of the leading terms.

Let \(\cH\) be the real space of functions with
\[
 \|z\|^2=\|z\|_0^2+\int_{\R}e^{2t}z^2\,dt<\infty,\qquad
 \|z\|_0^2=\int_{\R}(|z'|^2+a^2z^2)\,dt.
\]
The map \(u\mapsto z\) identifies \(\Hr\) with \(\cH\), with
\(\|u\|_{H^1}^2=\omega\|z\|^2\). We denote the inverse of \(h\) by \(\widehat h(r)=r^{-a}h(\log r)\). For \(z\in\cH\), \(u=\widehat z\), define
\begin{equation}\label{tw:F}
 \la\F(z),h\ra=(z,h)_{\cH}-\int_{\R}z_+^{Q-1}h\,dt
 -\frac{\mu}{\omega}\int_{\R^N}(I_\alpha*u_+^p)u_+^{p-1}\widehat h\,dx.
\end{equation}
With \(s=2Np/(N+\alpha)\) one has \(2<s<Q\) and \(N/s-a=\theta\).
The Hardy--Littlewood--Sobolev inequality bounds the last term by
\(C\mu\|u\|_s^{2p-1}\|\widehat h\|_s\). In particular \(\F:\cH\to\hd\) is continuous.

\minorheading{Reflection of the negative directions}
Let \(\chi\) be a smooth compactly supported cut-off, even about \(t_*\), equal to one in a sufficiently large neighborhood of \(t_*\), and \(0\le\chi\le1\). Put
\[
 f=\chi(Q-1)\vp^{Q-2}\vp',\qquad g=\chi\vp^{Q-1},\qquad
 d=\frac{\chi\vp}{\int_{\R}g\chi\vp},\qquad A_f=\int_{\R}f\vp'>0.
\]
All integrals of functions of \(t\) are over \(\R\) unless limits are displayed. For large \(\mu\) the translated supports with different indices are disjoint. Set
\begin{equation}\label{tw:X}
 X_\sigma=\left\{h\in\cH:\int f_i h=0\ (1\le i\le m)\right\},\qquad
 R_\sigma h=h-2\sum_i d_i\int g_i h.
\end{equation}
By parity \(\int f d=0\), and \(\int gd=1\). Thus \(R_\sigma^2=1\) and \(R_\sigma X_\sigma=X_\sigma\).
Let \(I_i\) be the translate of a fixed interval containing \(\supp\chi\). Then \(\|d_i\|\le C\), since \(e^{2t}\lesssim k_i^2\) on \(I_i\). By disjointness,
\[
 \|(I-R_\sigma)h\|^2
 =4\sum_{i=1}^m\|d_i\|^2\left|\int g_i h\right|^2
 \lesssim\sum_{i=1}^m\|h\|_{L^2(I_i)}^2
 \le\|h\|_2^2 .
\]
Hence \(\|R_\sigma h\|\lesssim\|h\|\). The same estimate holds for the norm \(\|\cdot\|_0\).

\begin{lemma}[Uniform coercivity after reflection]\label{tw:gap}
Let \(\sigma\in[-1,1]^m\) and \(\cA_\sigma=-\partial_t^2+a^2+e^{2t}-(Q-1)S^{Q-2}\). Then
\[
 \la\cA_\sigma h,R_\sigma h\ra\ge c\|h\|^2 \qquad(h\in X_\sigma)
\]
with \(c>0\) independent of \(m,\sigma\) and all sufficiently large \(\mu\).
\end{lemma}
\begin{proof}
Set \(L=-\partial_t^2+a^2-(Q-1)\vp^{Q-2}\). The radial change of variables in \eqref{tw:F} carries the Dirichlet inner product to \(\omega(\cdot,\cdot)_0\) and the two radial modes \(W,\mathcal D W\) to \(\vp,\vp'\). Thus \eqref{eq:spheregap} gives
\[
 h\perp_0\{\vp,\vp'\}\quad\Longrightarrow\quad
 \la Lh,h\ra\ge\frac4{N+4}\|h\|_0^2.
\]
Since \(\la L\vp,h\ra=(2-Q)(\vp,h)_0\) and \(L\vp'=0\), reflection along \(\vp\) gives a positive form on \((\vp')^{\perp_0}\).
Since
\[
 (h,\vp)_0=\int h\vp^{Q-1},\qquad (h,\vp')_0=\int h(Q-1)\vp^{Q-2}\vp',
\]
the uncut functionals give exactly this reflection and constraint. As the cut-off radius increases, the two functionals converge in the dual of \(\|\cdot\|_0\) and \(d\to\vp/\|\vp\|_0^2\) in that norm. For \(\int f h=0\) the coefficient along \(\vp'\) is therefore \(o(1)\|h\|_0\). More precisely, let \(R_\infty\) denote the exact reflection along \(\vp\) and \(R_\chi\) the one obtained from \(d,g\). If the three cut-off errors in the two functionals and the reflecting vector are at most \(\varepsilon\), then
\[
 \|(R_\chi-R_\infty)h\|_0\le C\varepsilon\|h\|_0,\qquad
 |(h,\vp')_0|\le\varepsilon\|h\|_0\quad\text{when }\int f h=0.
\]
The component along \(\vp'\) has zero form and is orthogonal to \(\vp\). The exact reflected form on its orthogonal complement is bounded below by \(c_0=\min\{Q-2,4/(N+4)\}\) times the squared norm. Boundedness of \(L\) gives \(\la Lh,R_\chi h\ra\ge(c_0-C\varepsilon)\|h\|_0^2\) for such \(h\). Fix the cut-off once so that \(C\varepsilon<c_0/2\).

Take a smooth partition \(\eta_0^2+\sum_i\eta_i^2=1\), where \(\eta_i=1\) for \(|t-t_i-t_*|\le R\), vanishes for \(|t-t_i-t_*|\ge2R\), and \(\sum_{i=0}^m|\eta_i'|^2\lesssim R^{-2}\). Use sine and cosine on each transition interval. First fix \(R\) large enough to contain the translated cut-offs, then take \(\rho\) small enough for disjointness. On the \(i\)-th support \(S-\vp_i=o(1)\) as \(\rho\downarrow0\) for fixed \(R\), uniformly by \eqref{tw:geom}, while \(S\lesssim e^{-aR}\) on \(\supp\eta_0\).
Since \(\eta_i=1\) on \(I_i\) and the supports are disjoint,
\[
 \int f_i\eta_i h=\int f_i h=0,\qquad
 \eta_iR_\sigma h=R_{\chi,i}(\eta_i h),\qquad
 \eta_0R_\sigma h=\eta_0h,
\]
where \(R_{\chi,i}\) is the translate of \(R_\chi\). Thus every interior piece satisfies the exact cut-off constraint. Write \(V_\sigma=(Q-1)S^{Q-2}\). By \(\sum\eta_j^2=1\) and \(\sum\eta_j\eta_j'=0\),
\[
 \sum_{j=0}^m\langle(-\partial_t^2+a^2-V_\sigma)\eta_jh,\eta_jR_\sigma h\rangle
 =\langle(-\partial_t^2+a^2-V_\sigma)h,R_\sigma h\rangle
 +\int\sum_{j=0}^m|\eta_j'|^2hR_\sigma h .
\]
The absolute value of the last integral is at most \(CR^{-2}\|h\|_0^2\), uniformly in \(m\).
The error in the mass term also has no factor \(m\). Indeed, by the disjoint supports,
\[
 \left|\int e^{2t} h(R_\sigma h-h)\right|
 \le C\sum_{i=1}^m k_i^2\|h\|_{L^2(\supp d_i)}^2
 \le C\rho^2\|h\|_0^2 .
\]
On each interior interval, since \(0<Q-2<1\),
\[
 \sup_{\supp\eta_i}|V_\sigma-(Q-1)\vp_i^{Q-2}|
 \le C\sup_{\supp\eta_i}|S-\vp_i|^{Q-2}\le\varepsilon_R(\rho),
 \qquad \varepsilon_R(\rho)\to0\quad(\rho\downarrow0).
\]
Here the same \(\varepsilon_R\) works for all \(i,m\) by the two geometric sums above. Hence
\[
 \sum_{i=1}^m
 \left|\int \big(V_\sigma-(Q-1)\vp_i^{Q-2}\big)
 \eta_i h\,R_{\chi,i}(\eta_i h)\right|
 \le C\varepsilon_R(\rho)\sum_{i=1}^m\|\eta_i h\|_0^2
 \le C'\varepsilon_R(\rho)\|h\|_0^2 .
\]
On the exterior \(\sup_{\supp\eta_0}V_\sigma\le Ce^{-a(Q-2)R}\). Summing the positive lower bounds uses
\(\sum_{i=0}^m\|\eta_i h\|_0^2=\|h\|_0^2+O(R^{-2})\|h\|_0^2\).
Thus for a constant \(c_1>0\) independent of \(m\),
\[
 \la\cA_\sigma h,R_\sigma h\ra\ge
 \big[c_1-C R^{-2}-Ce^{-a(Q-2)R}-o_\rho(1)\big]\|h\|_0^2
 +\int e^{2t}h^2.
\]
Choose \(R\) first and then \(\rho\) to make the bracket at least \(c_1/2\). Both choices are independent of \(m\).
\end{proof}

\minorheading{The residual and positivity}
\begin{lemma}[The residual of a tower]\label{tw:res}
Let \(\sigma\in[-1,1]^m\) and \(\|h\|\le\rho\). Then, uniformly in \(m,\sigma,h\),
\begin{equation}\label{tw:expan}
 \|\F(S+h)-\cA_\sigma h\|_{\hd}=o(\rho).
\end{equation}
Consequently \(\la\F(S+h),R_\sigma h\ra>0\) for \(h\in X_\sigma\), \(\|h\|=\rho\).
If \(h\in X_\sigma\), \(\|h\|\le\rho\), and
\begin{equation}\label{tw:proj}
 \F(S+h)=\sum_{i=1}^m c_i f_i
\end{equation}
in the dual space, identifying functions with their \(dt\)-pairings, then
\begin{equation}\label{tw:small}
 \|h\|+\max_i|c_i|=o(\rho),\qquad z=S+h>0,\qquad
 (-\Delta+1)\widehat z\ge0.
\end{equation}
\end{lemma}
\begin{proof}
Write \(Q'=Q/(Q-1)\). Since \(N>6\), \(W\in L^{Q'}\). The mass error is at most
\(C\sum_i\|\Wb_{k_i}\|_{Q'}\lesssim\sum_i k_i^2=O(\rho^2)\).
Also \(\|B+\widehat h\|_s\lesssim\sum_i k_i^\theta+\rho\lesssim\rho^\theta\).
Thus the nonlocal term is \(O(\mu\rho^{(2p-1)\theta})=O(\rho^{2-\theta})\) in \(\hd\).
The derivative of \(x\mapsto x_+^{Q-1}\) is H\"older continuous of order \(Q-2\), so the local Taylor remainder is \(O(\|h\|^{Q-1})\) in \(\hd\).

It remains to estimate the interaction. For \(1<q=Q-1<2\),
\[
 0\le S^q-\sum_i\vp_i^q\le C\sum_{i<j}(\vp_i\vp_j)^{q/2}.
\]
This follows by adding one term at a time and using subadditivity of the power \(q/2\). Since \(aq=a+2\), for \(L=t_j-t_i>0\), \eqref{tw:ends} gives
\[
 \|(\vp_i\vp_j)^{q/2}\|_{L^{Q'}(\R)}
 \lesssim (1+L)^{1/Q'}e^{-(a+2)L/2}
 \lesssim e^{-\gamma L},\qquad \gamma=(a+1)/2.
\]
For each \(i\), the terms with \(j>i\) are bounded by a geometric series with ratio at most \(q_\rho^\gamma\). Summing first in \(j\) and then using \eqref{tw:box} and \eqref{tw:geom} gives
\[
 \sum_{i<j}e^{-\gamma(t_j-t_i)}
 \le C\sum_{i<m}(k_i/k_{i+1})^\gamma
 \le C\sum_{i<m}k_i^{2\gamma/a}
 \le C\rho^{2\gamma/a}.
\]
Since \(2\gamma/a=1+1/a\), the embedding \(\cH\hookrightarrow L^Q(\R)\) gives, for \(\|h\|\le\rho\),
\[
 \|\F(S+h)-\cA_\sigma h\|_{\hd}
 \le C\big(\rho^2+\rho^{2-\theta}+\rho^{Q-1}+\rho^{1+1/a}\big)
 \le C\rho^{1+\beta},\qquad
 \beta=\min\{1-\theta,Q-2,1/a\}>0 .
\]
Here \(C\) and \(\beta\) are independent of \(m,\sigma\). This proves \eqref{tw:expan}. By Lemma~\ref{tw:gap},
\[
 \langle\F(S+h),R_\sigma h\rangle
 \ge c\|h\|^2-C\rho^{1+\beta}\|h\|.
\]
On \(\|h\|=\rho\) the lower bound is \(\rho^2(c-C\rho^\beta)>0\) for small \(\rho\). If \eqref{tw:proj} holds, then \(R_\sigma h\in X_\sigma\), so
\[
 0=\langle\F(S+h),R_\sigma h\rangle
 \quad\Longrightarrow\quad
 \|h\|\le C\rho^{1+\beta}.
\]
Also, by the support condition,
\[
 |c_i|\int f^2=|\langle\F(S+h),f_i\rangle|
 \le C(\|h\|+\rho^{1+\beta})\|f_i\|\lesssim\rho^{1+\beta}.
\]
Indeed, \(\sup_i\|f_i\|\lesssim1\) and \(\|\cA_\sigma\|\lesssim1\) since \(\sup S\lesssim1\). Hence \(\|h\|_\infty+\max_i|c_i|\lesssim\rho^{1+\beta}\).

Put \(b_0=\min_{\supp f}\vp>0\). If \(t\in\supp f_i\), then
\[
 z(t)\ge b_0-\|h\|_\infty\ge b_0/2,\qquad
 z_+^{Q-1}+\sum_j c_j f_j
 \ge (b_0/2)^{Q-1}-\|f\|_\infty\max_j|c_j|>0 .
\]
Outside these supports the same sum is nonnegative. Hence \(u=\widehat z\) satisfies \((-\Delta+1)u\ge0\) weakly by \eqref{tw:F}. Testing by the negative part gives \(u\ge0\), and the lower bound on the supports gives \(u\not\equiv0\).

We verify the regularity needed for the comparisons. Fix one projected solution and a compact annulus \(K\subset\R^N\setminus\{0\}\). Since \(z\in H^1_{\rm loc}(\R)\), the function \(u\) is continuous and bounded on a slightly larger compact annulus \(K'\) with \(K\subset\operatorname{int}K'\). Choose \(d>0\) smaller than the distance from \(K\) to the complement of \(K'\). Put \(q=2N/(N+\alpha)\), so \(pq=s\). Then
\[
 I_\alpha\mathbf1_{B_d}\in L^1,\qquad
 I_\alpha\mathbf1_{\R^N\setminus B_d}\in L^{q'},\qquad
 u^p\mathbf1_{K'}\in L^\infty,\qquad u^p\in L^q .
\]
On \(K\) the near part of \(I_\alpha*u^p\) uses only \(u^p\mathbf1_{K'}\). Translation continuity of the two kernels in \(L^1\) and \(L^{q'}\), respectively, therefore gives continuity of the potential on \(K\). By \eqref{tw:proj}, with \(r=\exp(t)\),
\[
 -z''+(a^2+r^2)z
 =z^{Q-1}+\mu r^{a+2}(I_\alpha*u^p)(r)u(r)^{p-1}+\sum_i c_i f_i(t).
\]
The right side is continuous on compact intervals. Thus \(z\in C^2_{\rm loc}(\R)\), and the strong maximum principle on annuli gives \(u>0\). In particular Lemma~\ref{tw:comp} applies to \(u\) before any uniform bound on \(z'\) is used.
\end{proof}

\begin{lemma}[Potential on the inner scales]\label{tw:pot}
Let \(h\in X_\sigma\) solve \eqref{tw:proj} with \(\|h\|\le\rho\). Put
\[
 u=\widehat z,\qquad V(r)=\mu(I_\alpha*u^p)(r)u(r)^{p-2}.
\]
Then
\begin{equation}\label{tw:V}
 \sup_{0<r\le k_m}V(r)\lesssim1,\qquad
 \max_{1\le i<m}\ \sup_{|\tau|\le R} V(k_i\exp(\tau))=o(1)\quad(m\ge2)
\end{equation}
for each fixed \(R>0\) as \(\mu\to\infty\). The first bound holds also for \(m=1\). In addition \(z(t_i+\cdot)\to\vp\) in \(C^1([-R,R])\) uniformly over all \(i\), and \(|z'|\lesssim1\) for \(t\le t_m\).
\end{lemma}
\begin{proof}
By \eqref{tw:small} and the annular regularity proved above, \(u\) is a supersolution to which \eqref{tw:compare} applies. We use only the supersolution part of Lemma~\ref{tw:comp}, since the projection terms have not yet been eliminated. Since \(z(t_m)=\vp(0)+o(1)\), they imply
\begin{equation}\label{tw:pin}
 u(r)\lesssim r^{-a}\quad(r>0),\qquad
 u(r)\gtrsim \rho^{-a}\quad(0<r\le2 k_m).
\end{equation}
The first inequality follows from \(\sup S\lesssim1\) and \eqref{tw:small}.
For \(|x|=r\le k_m\), split the potential into three regions.

On \(|y|\le 2r\) use the annular comparison and the calculation in \eqref{tw:mins} with exponent \(a\) in place of \(\beta\) and \(z(t)=r^a u(r)\) in place of \(h\). The bound for this contribution to \(V\) is
\[
 C\mu r^\xi\big[z^{2p-2}+z^{\min\{2p-2,\,2/a\}}(1+|\log z|)\big]
 \lesssim (r/\rho)^\xi.
\]
On \(2r<|y|\le2k_m\) we have \(u(y)\lesssim\min\{u(r),|y|^{-a}\}\).
Set \(H=\rho^a u(r)\gtrsim1\). Scaling by \(\rho\) shows that this contribution is at most
\begin{align*}
 C H^{p-2}\int_0^{C} s^{\alpha-1}\min\{H,s^{-a}\}^p\,ds
 \lesssim
 \begin{cases}
 H^{-\xi/a},&\alpha<ap,\\
 H^{p-2}(1+\log_+ H),&\alpha=ap,\\
 H^{p-2},&\alpha>ap.
 \end{cases}
\end{align*}
Each bound tends to zero as \(H\to\infty\), since \(\xi>0\) and \(p<2\). This includes the logarithmic case \(\alpha=ap\).
Finally, H\"older's inequality with exponents \(s/p\) and \(2N/(N-\alpha)\) gives
\[
 \int_{|y|>2k_m}I_\alpha(x-y)u(y)^p\,dy
 \lesssim \rho^{(\alpha-N)/2}\|u\|_s^p
 \lesssim \rho^{\alpha-ap}.
\]
After multiplication by \(\mu u(r)^{p-2}\) this gives \(O(H^{p-2})\), which tends to zero as \(H\to\infty\).
For \(m\ge2\), \(r=k_i\exp(\tau)\), \(i<m\), \(|\tau|\le R\), as \(\mu\to\infty\) with \(R\) fixed, we have uniformly \(r/\rho\to0\) and \(H\to\infty\) since \(z(t_i+\tau)\to\vp(\tau)>0\). Thus \eqref{tw:V} follows.

The bound \(|z'|\lesssim1\) follows from the derivative comparison in Lemma~\ref{tw:comp}. On the outer translated compact intervals \(r\sim_R k_m\) the same bounds for the potential hold with constants depending on \(R\), by splitting the last integral at \(2\max\{r,k_m\}\) and using \(z(t_m+\tau)\gtrsim_R1\). In the equation
\begin{equation}\label{tw:projectedode}
 -z''+a^2z=z^{Q-1}-e^{2t}(1-V)z+\sum_i c_i f_i,
\end{equation}
the last two terms therefore tend uniformly to zero on each translated compact interval. Together with uniform convergence of \(z\) this proves the \(C^1\) assertion.
\end{proof}

\minorheading{The scale equations}
For the rest of the proof consider the projected solutions of \eqref{tw:proj} with \(h\in X_\sigma\) and \(\|h\|\le\rho\). Let
\[
 \cE(t)=\frac{z'(t)^2-a^2 z(t)^2}{2}+\frac{z(t)^Q}{Q},\qquad
 \ell_i=t_{i+1}-t_i,\qquad \tau_i=\frac{t_i+t_{i+1}}2\quad(i<m).
\]
The flux \(\cE\) omits the two lower order terms of the local dilation inequality \eqref{local}. By \eqref{tw:projectedode},
\begin{equation}\label{tw:flux}
 \cE'=e^{2t}(1-V)zz'-\sum_j c_j f_j z'.
\end{equation}

\begin{lemma}[Interaction across a gap]\label{tw:neck}
Let \(m\ge2\) and let \(z=S+h\) be a projected solution as above. Then, uniformly for \(1\le i<m\),
\begin{equation}\label{tw:neckvalue}
 e^{a\ell_i/2}\big(z(\tau_i),z'(\tau_i)\big)
   =\big(D+1,a(1-D)\big)+o(1),\qquad
 \cE(\tau_i)=-\frac{\cs}{\omega}e^{-a\ell_i}(1+o(1)).
\end{equation}
\end{lemma}
\begin{proof}
Fix \(R\) large enough that \(f\) vanishes outside \((-R,R)\). On
\([A,B_1]=[t_i+R,t_{i+1}-R]\) one has
\[
 -z''+a^2z=q(t)z,\qquad q=z^{Q-2}-e^{2t}(1-V).
\]
Here \(z\lesssim e^{-aR}+o(1)\) by separation and \eqref{tw:small}. For large \(R\) and then small \(\rho\), \(a^2-q\ge a^2/4\) by Lemma~\ref{tw:pot}. By comparison,
\[
 z(t)\le z(A)e^{-a(t-A)/2}+z(B_1)e^{-a(B_1-t)/2}.
\]
Hence \(\|q\|_1\lesssim z(A)^{Q-2}+z(B_1)^{Q-2}+k_m^2\), which tends to zero as \(R\to\infty\) after taking the upper limit in \(\mu\), uniformly in the gap.

Let \(z_0\) solve the homogeneous equation with the same two boundary values. Put
\[
 H(t)=z(A)e^{-a(t-A)}+z(B_1)e^{-a(B_1-t)}.
\]
The Dirichlet Green function of \(-\partial_t^2+a^2\) and its first derivative are bounded by \(Ce^{-a|t-s|}\) on intervals of length at least one. As \(e^{-a|t-s|}H(s)\le H(t)\), representation gives
\[
 \sup\frac{|z-z_0|+|z'-z_0'|}{H}
 \le C\|q\|_1\sup\frac zH.
\]
The formula
\[
 z_0(t)=\frac{z(A)\sinh(a(B_1-t))+z(B_1)\sinh(a(t-A))}
                  {\sinh(a(B_1-A))}
\]
yields \(|z_0|+|z_0'|\lesssim H\). Absorption therefore bounds \(z+|z'|\) by \(CH\), with error \(O(\|q\|_1)\) for the approximation by \(z_0,z_0'\) in this weight. 
Put \(d=\ell_i/2-R\). At the midpoint the homogeneous solution satisfies
\[
 z_0(\tau_i)=\frac{z(A)+z(B_1)}{2\cosh(ad)},\qquad
 z_0'(\tau_i)=\frac{a[z(B_1)-z(A)]}{2\sinh(ad)} .
\]
Moreover,
\[
 e^{a\ell_i/2}H(\tau_i)=e^{aR}[z(A)+z(B_1)].
\]
For fixed \(R\), the two scaled boundary values converge uniformly to
\(e^{aR}\vp(R)\) and \(e^{aR}\vp(-R)\), respectively. By \eqref{tw:ends}
these limits tend to \(D\) and \(1\) as \(R\to\infty\). The scaled
error in both midpoint formulas is bounded by
\(C\|q\|_1 e^{aR}[z(A)+z(B_1)]\). Its upper limit as \(\mu\to\infty\)
therefore tends to zero as \(R\to\infty\), uniformly in the gap and
the number of layers. Since \(d\to\infty\) uniformly for fixed \(R\),
\[
 e^{a\ell_i/2}(z(\tau_i),z'(\tau_i))
   =(D+1,a(1-D))+o(1)\qquad(\mu\to\infty).
\] Since \(Q>2\), the leading coefficient of the flux is
\(
 \frac{a^2}2((1-D)^2-(D+1)^2)=-2a^2D
\),
as claimed.
\end{proof}

\begin{proposition}[Signs of the scalar equations]\label{tw:sign}
Let \(h\in X_\sigma\) solve \eqref{tw:proj} with \(\|h\|\le\rho\). Then
\begin{equation}\label{tw:signs}
 \focusmath{\omega A_f c_i=M(W) k_i^2\big(\exp(\sigma_i)-1+o(1)\big)
 \qquad (1\le i\le m).}
\end{equation}
The error tends to zero uniformly in \(m,\sigma,i\).
\end{proposition}
\begin{proof}
\proofstep{The inner indices.}
Set \(\tau_0=-\infty\), so that \(\cE(\tau_0)=0\) by comparison and \(z(-\infty)=0\).
For each \(i<m\) we claim that, as \(\mu\to\infty\),
\begin{equation}\label{tw:innerint}
 k_i^{-2}\int_{\tau_{i-1}}^{\tau_i}e^{2t}(1-V)zz'\,dt
   =\int_{\R}e^{2s}\vp(s)\vp'(s)\,ds+o(1)=-M(W)/\omega+o(1).
\end{equation}
In fact, set \(s=t-t_i\). Since \(e^{t_i}=k_i\), the weight \(k_i^{-2}e^{2t}\) becomes \(e^{2s}\). Lemma~\ref{tw:pot} gives convergence on compact intervals, uniformly in \(i<m\), the length \(m\) and the scale parameters. On the negative half-line the bound \(Ce^{2s}\) gives an integrated error at most \(Ce^{-2R}\) for \(s<-R\). Fix \(R\) sufficiently large. Since the limiting translate decays as \(e^{-a|s|}\), Lemma~\ref{tw:pot} gives
\[
 \sup_{i<m} e^{aR}\big(z(t_i+R)+z(t_{i+1}-R)\big)\le C
\]
for \(\mu\ge\mu_R\), with \(C\) independent of \(R,m,i\) and the scale parameters. The Green estimate for \(H\) in the proof of Lemma~\ref{tw:neck} now gives, for \(R\le s\le\ell_i/2\),
\[
 |z(t_i+s)|+|z'(t_i+s)|\le C(e^{-as}+e^{-a(\ell_i-s)})\le 2Ce^{-as}.
\]
Consequently, with \(V\) evaluated at \(k_i e^s\) and \(z,z'\) at \(t_i+s\),
\[
 \int_R^{\ell_i/2}e^{2s}|(1-V)zz'|\,ds\le C e^{-(2a-2)R}.
\]
Since \(a>2\), both tail bounds vanish as \(R\to\infty\). We may therefore first let \(\mu\to\infty\) on \([-R,R]\) and then let \(R\to\infty\). Since \(e^{2s}\vp(s)^2\to0\) at both ends, integration by parts yields
\[
 \int_{\R}e^{2s}\vp(s)\vp'(s)\,ds
 =-\int_{\R}e^{2s}\vp(s)^2\,ds=-M(W)/\omega .
\]
More explicitly, write \(I_i\) for the left-hand side of
\eqref{tw:innerint}. For each sufficiently large fixed \(R\) and
\(\mu\ge\mu_R\), the preceding bounds give
\[
 \sup_{\substack{m\ge2,\ 1\le i<m\\ \sigma,h\ {\rm admissible}}}
 \left|I_i+\frac{M(W)}{\omega}\right|
 \le C\big(e^{-2R}+e^{-(2a-2)R}\big)+\varepsilon_R(\mu),
 \qquad \lim_{\mu\to\infty}\varepsilon_R(\mu)=0 .
\]
Here the supremum is over the projected solutions in the proposition.
Taking the upper limit in \(\mu\) and then letting \(R\to\infty\)
proves the asserted uniformity.
The claim is proved.

Since the support of \(f_i\) lies in \((\tau_{i-1},\tau_i)\), integration of \eqref{tw:flux} gives
\begin{align*}
 \omega c_i\int f_i z'
 &=\omega\big(\cE(\tau_{i-1})-\cE(\tau_i)\big)
    +\omega\int_{\tau_{i-1}}^{\tau_i}e^{2t}(1-V)zz'\,dt .
\end{align*}
For \(i>1\), \eqref{tw:neckvalue} and \eqref{tw:box} give
\[
 \frac{|\cE(\tau_{i-1})|}{k_i^2}
 \lesssim \frac{(k_{i-1}/k_i)^a}{k_i^2}
 \lesssim\frac{k_{i-1}^2}{k_i^2}\le q_\rho^2=o(1).
\]
For \(i=1\) the incoming term is zero. Since \(\int f_i z'=A_f+o(1)\), \eqref{tw:neckvalue} and \eqref{tw:innerint} yield
\[
 \omega c_i(A_f+o(1))=\cs(k_i/k_{i+1})^a-M(W) k_i^2+o(k_i^2).
\]
This proves \eqref{tw:signs} for \(i<m\) by \eqref{tw:box}.

\proofstep{The outermost index.}
Test \eqref{tw:proj} with \(\vp_m'\) and multiply by \(\omega\). In physical coordinates the test is
\[
 \Psi_k=a\Wb_k+x\cdot\nabla \Wb_k=-\partial_{\log k} \Wb_k,\qquad k=k_m.
\]
Since \(|\Psi_k|\le a\Wb_k\), \(\|\Psi_k\|_2=O(k)\) and \(\|\Psi_k\|_s=O(k^\theta)\).
By \eqref{tw:geom} and \eqref{tw:small},
\[
 \|u-\Wb_k\|_2=o(\rho),\qquad \|u-\Wb_k\|_s=o(\rho^\theta).
\]
It follows that
\begin{equation}\label{tw:outertest}
 \int u\Psi_k=-M(W) k^2+o(\rho^2),\qquad
 -\mu\int (I_\alpha*u^p)u^{p-1} \Psi_k
 =D_0\mu k^\delta+o(\rho^2).
\end{equation}
Indeed, the difference in the second line upon replacing \(u\) by \(\Wb_k\) is at most
\[
 C\mu\|\Psi_k\|_s\left[
 (\|u\|_s+\|\Wb_k\|_s)^{2p-2}\|u-\Wb_k\|_s+
 \|\Wb_k\|_s^p\|u-\Wb_k\|_s^{p-1}\right]=o(\mu\rho^{2p\theta}).
\]
The leading terms follow by differentiating \(M(W) k^2\) and
\(\int(I_\alpha*\Wb_k^p)\Wb_k^p=k^\delta D_0/\theta\) in \(\log k\).

To estimate the critical part put \(y=u-\Wb_k=\widehat h+B_-\), \(B_-=\sum_{j<m}\Wb_{k_j}\).
The constant and linear terms vanish by the equations for \(\Wb_k,\Psi_k\). The absolute value of the remaining integrand is bounded by
\[
 C\min\{\Wb_k^{Q-2}|y|^2,\Wb_k|y|^{Q-1}\}.
\]
This follows by Taylor expansion for \(|y|\le \Wb_k/2\) and the power bound elsewhere. On \(\{|\widehat h|\ge B_-\}\) the first bound integrates to \(O(\|\widehat h\|_Q^2)=o(\rho^2)\). On the complement the second gives, for \(m>1\),
\[
 C\int \Wb_k B_-^{Q-1}
 \lesssim k^{-a}\left(\sum_{j<m} k_j^{a/(Q-1)}\right)^{Q-1}
 \lesssim(k_{m-1}/k_m)^a=O(k_{m-1}^2)=o(\rho^2).
\]
Here \(W\in L^{Q-1}\). The cross terms in the forcing satisfy
\[
 \sum_{j<m}|c_j|\left|\int f_j\vp_m'\right|
 \lesssim \max_j|c_j|\sum_{j<m}(k_j/k_m)^a=o(\rho^2).
\]
For \(m=1\) the inner sums are empty. Thus
\(
 \omega A_f c_m=-M(W) k_m^2+D_0\mu k_m^\delta+o(\rho^2).
\)
Since \(k_m\sim\rho\), \eqref{tw:box} gives \eqref{tw:signs} also for \(i=m\).
\end{proof}

\minorheading{A common coupling threshold}
\begin{proof}[Proof of Theorem~\ref{tw:tower}]
For a projected solution with \(\|h\|\le\rho\), put
\[
 r_i=\frac{\omega A_f c_i}{M(W) k_i^2}-\big(\exp(\sigma_i)-1\big).
\]
By Proposition~\ref{tw:sign},
\[
 \sup_{m\ge1}\ \sup_{\sigma,h}\ \max_{1\le i\le m}|r_i|
 \longrightarrow0\qquad(\mu\to\infty),
\]
where the second supremum is taken over these solutions. Choose \(\mu_0\) independently of \(m\) so that Lemmas~\ref{tw:gap} and~\ref{tw:res} apply and \(\max_i|r_i|\le(1-\exp(-1))/2\) for \(\mu\ge\mu_0\). On \(|\sigma_i|=1\),
\begin{equation}\label{tw:faces}
 \frac{\omega A_f}{M(W) k_i^2}\sigma_i c_i
 \ge\min\{\exp(1)-1,1-\exp(-1)\}-|r_i|
 \ge\tfrac12(1-\exp(-1)) .
\end{equation}
Thus \(\sigma_i c_i>0\) on either face. The normalization by \(k_i^2\) in \eqref{tw:innerint} is essential, since \(k_i/\rho\) can be arbitrarily small. Fix \(\mu\ge\mu_0\) and \(m\ge1\).

\proofstep{Identification of the constraint spaces.}
For each \(\sigma\) there is an increasing piecewise affine bijection
\(\psi_\sigma:\R\to\R\) which translates neighborhoods of the supports at \(\sigma=0\) to the corresponding neighborhoods at \(\sigma\).
Indeed, choose disjoint intervals \(t_i+[-R,R]\) containing the cut-offs, translate each of them, interpolate linearly on the gaps and extend by translations on the two half-lines.
Then
\[
 L_\sigma h=h\circ\psi_\sigma^{-1},\qquad
 L_\sigma:X_0\longrightarrow X_\sigma
\]
is an isomorphism, since the Jacobian is one on the cut-off intervals.
The slopes and inverse slopes are bounded and the displacements are bounded on this fixed parameter box. Thus the operators and inverses are uniformly bounded for fixed \(\mu,m\), including the weighted part of the norm. They are strongly continuous by approximation with smooth compactly supported functions.
For example, let \(D_{\mu,m}=\sup_{\sigma,t}|\psi_\sigma(t)-t|\) and \(C_{\mu,m}=\sup_\sigma\|\psi_\sigma'\|_\infty\). Then
\[
 \int e^{2t}|L_\sigma h(t)|^2\,dt
 =\int e^{2\psi_\sigma(s)}|h(s)|^2\psi_\sigma'(s)\,ds
 \le C_{\mu,m}e^{2D_{\mu,m}}\int e^{2s}|h(s)|^2\,ds .
\]
The derivative term is bounded by \(\|(\psi_\sigma^{-1})'\|_\infty\int|h'|^2\). Moreover \(\int f_i^\sigma L_\sigma h=\int f_i^0 h\), where the superscript indicates the parameter. This proves the assertion about the constraints in both directions. These bounds are used for fixed \(\mu,m\) only.

\proofstep{Finite-dimensional equations.}
Take increasing finite-dimensional spaces \(Y_j\) with dense union in \(X_0\).
For \(y\in Y_j\), \(\|y\|\le1\), set
\[
 h=\rho\|y\|\frac{L_\sigma y}{\|L_\sigma y\|}\quad(y\ne0),\qquad
 h=0\quad(y=0),\qquad z=S+h.
\]
Define a continuous map on this closed ball times the cube \([-1,1]^m\) by
\begin{equation}\label{tw:gal}
 (G_j,y_1)_{\cH}=\la\F(z),R_\sigma L_\sigma y_1\ra\quad(y_1\in Y_j),
 \qquad d_{j,i}=\frac{\la\F(z),f_i\ra}{\int f^2}.
\end{equation}
Here \(G_j\in Y_j\), \(d_j\in\R^m\). On \(\|y\|=1\), Lemma~\ref{tw:res} gives
\[
 (G_j,y)_{\cH}
 =\frac{\|L_\sigma y\|}{\rho}
     \la\F(S+h),R_\sigma h\ra>0 .
\]
The sign of \(d_{j,i}\) on a face requires a separate argument, since \(G_j=0\) gives only finitely many of the equations defining a projected solution.

With \(\mu\) and \(m\) fixed, we claim that for all sufficiently large \(j\),
\begin{equation}\label{tw:claim}
 G_j=0,\quad |\sigma_i|=1\quad\Longrightarrow\quad
 \sigma_i d_{j,i}>0.
\end{equation}
In fact, suppose the assertion fails along a sequence \(j\to\infty\). Since the cube has only \(2m\) faces, we may pass to a subsequence on which \(G_j=0\), \(|\sigma_i|=1\) and \(\sigma_i d_{j,i}\le0\) on one fixed face.
After extraction \(\sigma\to\sigma^*\) and \(h\rightharpoonup h^*\) in \(\cH\), with
\(\|h^*\|\le\rho\), \(h^*\in X_{\sigma^*}\).
The sum \(S\) converges strongly for this fixed \(m\). The corresponding physical functions converge strongly in \(L^s\) by radial compactness. Indeed, local compactness holds since \(s<Q\), and the radial \(H^1\) estimate
\(|u(r)|\lesssim r^{-(N-1)/2}\|u\|_{H^1}\) gives uniformly small \(L^s\) tails since \(s>2\).
The critical terms converge weakly in \(L^{Q'}\) by almost everywhere convergence and boundedness. Thus the residuals converge weakly in the dual to
\(\F(S_{\sigma^*}+h^*)\).
For every fixed \(y_1\in\bigcup_jY_j\) the corresponding tests in \eqref{tw:gal} converge strongly. Since \(\bigcup_jY_j\) is dense in \(X_0\), the limit residual vanishes on
\(R_{\sigma^*}L_{\sigma^*} X_0=X_{\sigma^*}\).
Write \(f_i^*\) for the translates at \(\sigma^*\). For every test \(\psi\in\cH\),
\[
 \psi-\sum_{i=1}^m\frac{\int\psi f_i^*}{\int f^2}f_i^*\in X_{\sigma^*}
\]
by disjointness. Thus the limiting residual has the form \eqref{tw:proj}. Since the tests converge strongly,
\[
 d_{j,i}\longrightarrow
 \frac{\la\F(S_{\sigma^*}+h^*),f_i^*\ra}{\int f^2}=c_i,\qquad
 |\sigma_i^*|=1,\qquad \sigma_i^*c_i\le0 .
\]
But \eqref{tw:faces} gives \(\sigma_i^*c_i>0\) on this face, a contradiction. The claim is proved.

\proofstep{Degree and passage to the equation.}
For \(j\) sufficiently large consider the homotopies
\[
 (G_j,(1-t)d_j+t\sigma),\qquad ((1-t)G_j+ty,\sigma),
 \qquad 0\le t\le1.
\]
On \(\|y\|=1\), the scalar product of the first component with \(y\) is positive. On a face \(|\sigma_i|=1\) with \(G_j=0\), \eqref{tw:claim} gives
\[
 \sigma_i\bigl((1-t)d_{j,i}+t\sigma_i\bigr)
   =(1-t)\sigma_i d_{j,i}+t>0.
\]
The second homotopy has nonzero second component on every face. Hence the degree equals that of the identity, namely one. Let \((y_j,\sigma_j)\) be zeros. For fixed \(\mu,m\) take a convergent subsequence of \(\sigma_j\) and a weakly convergent subsequence of \(h_j\). As in the proof of \eqref{tw:claim},
\[
 \langle\F(S_{\sigma^*}+h^*),X_{\sigma^*}\rangle=0,\qquad
 c_i=\lim_{j\to\infty}d_{j,i}=0\quad(1\le i\le m).
\]
Thus \(\F(S_{\sigma^*}+h^*)=0\) in \(\hd\). Spherical averaging gives the weak equation for arbitrary tests, and Lemma~\ref{tw:res} gives positivity. Dropping the stars, by \eqref{tw:small} and \eqref{tw:signs}, as \(\mu\to\infty\),
\[
 \|\widehat h\|_{H^1}=o(\rho),\qquad \max_i|\sigma_i|=o(1).
\]
Indeed, \(c_i=0\) and \eqref{tw:signs} give \(\max_i|\exp(\sigma_i)-1|=o(1)\). On \([-1,1]\) this bounds \(\max_i|\sigma_i|\) up to a fixed factor. Inserting these estimates directly into \eqref{tw:box} proves \eqref{tw:towerform}--\eqref{tw:law}. The approximation index \(j\) may depend on \(m\), whereas the lower bound on \(\mu\) is common to all \(m\).

\proofstep{An additional geometric property of the towers.}
Let \(\lambda=\tfrac12\max\vp\). The two crossings of level \(\lambda\) by \(\vp\) are transverse.
Choose disjoint closed neighborhoods of the two crossing points on which \(|\vp'|\ge c>0\) and \(\vp'\) has constant sign on each. On the compact set obtained by removing the interiors of these neighborhoods from a sufficiently large closed bounded interval, \(|\vp-\lambda|\) has a positive minimum. Uniform \(C^1\) convergence in Lemma~\ref{tw:pot} preserves the derivative signs on the two neighborhoods and the signs of \(\vp-\lambda\) off them. Thus each translated interval contains exactly two crossings. Outside the union of these intervals, \eqref{tw:ends}, \eqref{tw:geom} and \(\|h\|_\infty=o(\rho)\) give \(z<\lambda\). Increasing \(\mu_0\) independently of \(m\) if necessary, \(\{t:z(t)>\lambda\}\) has exactly \(m\) components. A nonzero \(L^2\) function cannot be radial about two distinct centers, since the composition of the central reflections would give a nonzero period. Thus the solutions remain distinct modulo translations.

\proofstep{Uniform expansion of the action.}
The norm of \(\cA_\sigma\) is uniformly bounded. Integrating \eqref{tw:expan} on \(S+\lambda h\), \(0\le\lambda\le1\), and using \(\|h\|=o(\rho)\) gives
\[
 J_\mu(u_{\mu,m})=J_\mu(B)+o(\rho^2).
\]
By \eqref{tw:geom} and \eqref{tw:ends}, at each point \(S\lesssim\max_i\vp_i\), since on either side of that point the exponential tails form geometric sums. Selecting a largest term and applying the mean value theorem gives
\[
 0\le S^Q-\sum_i\vp_i^Q\lesssim\sum_{i\ne j}\vp_i^{Q-1}\vp_j.
\]
The right side integrates to \(o(\rho^2)\). Indeed
\[
 (\vp_i,\vp_j)_0=\int\vp_i^{Q-1}\vp_j\lesssim e^{-a|t_i-t_j|},\qquad
 \sum_{i<j}e^{-a(t_j-t_i)}\lesssim\sum_{i<m} k_i^2=o(\rho^2)
\]
by \eqref{tw:box} and \eqref{tw:geom}. These estimates also control the cross terms in the Dirichlet integral. The local critical part of \(J_\mu(B)\) is consequently \(m c_*+o(\rho^2)\).
The mass and the nonlocal term are determined by \(\Wb_{k_m}\), since
\(\|B_-\|_2=o(\rho)\) and \(\|B_-\|_s=o(\rho^\theta)\), with the latter estimate used in the Hardy--Littlewood--Sobolev inequality. Hence
\[
 J_\mu(u_{\mu,m})-m c_*
 =\frac{M(W)}2 k_m^2-\frac{D_0}{2p\theta}\mu k_m^\delta+o(\rho^2)
 =M(W)\left(\frac12-\frac1\delta\right) k_m^2+o(\rho^2).
\]
Here \(B_-=\sum_{j<m}\Wb_{k_j}\) as in Proposition~\ref{tw:sign}. Since \(k_m\simeq\kappa\rho\), we obtain \eqref{tw:energy}. Its error is uniform in \(m\), so after increasing \(\mu_0\) once,
\[
  J_\mu(u_{\mu,m+1})-J_\mu(u_{\mu,m})
   =\ct+o(\rho^2)\ge\tfrac12\ct
   \qquad(\mu\ge\mu_0,\ m\ge1).
\]
Hence \(J_\mu(u_{\mu,m})\to\infty\) as \(m\to\infty\) for each fixed \(\mu\ge\mu_0\).
\end{proof}

\renewcommand{\runmark}{Classification in dimension three}
\subsection{Classification in dimension three}\label{sec:threecount}
Let \(N=3\) and \(0<\alpha<3\). The lower bound for \(p_-<p<\ptfive\) was proved in Section~\ref{sec:exist}. We now assume \(\ptfive=\min\{2,1+\alpha/2\}\le p<3+\alpha\). Theorem~\ref{thm:smallfull} gives exactly one small solution. For large solutions the bubble decays like \(r^{-1}\), so its \(s\)-th power is integrable at infinity precisely when \(s>3\), or equivalently \(p>(3+\alpha)/2\). Equality produces a logarithm in the mass identity. Below this exponent the outer profile solves the same radial equation as the pure Choquard profile, but with a different condition at the origin.

\subsubsection{Concentration and the logarithmic exponent}\label{sec:three}
Throughout this subsection,
\[
 d=3-\alpha,\quad\delta=3+\alpha-p,\quad \theta=\frac{\delta}{2p},\quad
 p_0=\frac{3+\alpha}{2},\quad b=u(1),\quad V=I_\alpha*u^p.
\]

\minorheading{Uniform bounds and the two classes of solutions}\label{sec:classes}
For a nearly critical nonlocal power and \(3\le q<4\),
Ma~\cite[Proposition~6.2]{V38} excludes a second turning point of
the rescaled profile in the blow-up regime considered there. Here the local power is fixed at \(Q=6\). We give a direct argument by bounding the nonlocal term uniformly and then applying the local Poho\v zaev inequality at a possible turning point.

\begin{lemma}[The mass and the potential]\label{lem:pot}
Let \(u\) be a centered solution. Then, uniformly in \(\mu>0\),
\begin{equation}\label{eq:b}
M(u)\sim b^2,\qquad \mu b^{2p-2}\lesssim1,\qquad
 T(r):=\mu r^2 V(r)u(r)^{p-2}\lesssim r^\gamma\quad(0<r\le1),
\end{equation}
where \(\gamma=\min\{(1+\alpha)/2,\delta/p\}>0\). The constants can be taken uniform for fixed \(\alpha\) and \(p\) in compact subintervals of the admissible range.
\end{lemma}
\begin{proof}
By exterior comparison, \(b\le u(r)\le e\,b/r\) for \(r\le1\). Hence by \eqref{eq:tail} and monotonicity,
\[
 b^2\lesssim M(u)\lesssim\int_0^1 b^2\,dr+b^2\int_1^R r^2\,dr\lesssim b^2.
\]
Since \(\D(u)\gtrsim b^{2p}\) on restricting the integral to \(B_1\times B_1\), \eqref{eq:mass} gives \(\mu b^{2p}\lesssim M(u)\sim b^2\). For \(r>0\),
\[
 V(r)\lesssim r^{-d/2}\D(u)^{1/2},\qquad
 r^3 V(r)u(r)^p\lesssim \D(u).
\]
For the first inequality average \(V\) over \(B_r\), using radial decrease of the convolution. Cauchy--Schwarz for the positive Riesz form and the self-interaction of \(\mathbf1_{B_r}\) give the bound. The second follows by integrating over \(B_r\). Thus, for \(0<r\le1\), with \(x=u(r)/b\ge1\),
\[
 T(r)\lesssim \min\{r^{(1+\alpha)/2}x^{p-2},\,r^{-1}x^{-2}\}.
\]
If \(p\le2\), then \(x^{p-2}\le1\). If \(p>2\), the weighted geometric mean gives
\[
 T(r)\lesssim(r^{(1+\alpha)/2}x^{p-2})^{2/p}
 (r^{-1}x^{-2})^{(p-2)/p}=r^{\delta/p}.
\]
\end{proof}

\begin{lemma}[A single concentration scale]\label{lem:single}
Let \(\mu\to\infty\) along a sequence of centered solutions and set \(H=u(0)\). Then, along a subsequence, \(H\to0\) or \(H\to\infty\). In the latter case put \(k=H^{-2}\) and \(W(x)=(1+|x|^2/3)^{-1/2}\). Then
\begin{align}
 &\sqrt k\,u(k\,\cdot)\longrightarrow W
 \quad\text{locally uniformly and strongly in }D^{1,2}(\R^3),\label{eq:inner}\\
&u(r)\sim\frac{\sqrt k}{k+r}
 \quad(0\le r\le1),\qquad M(u)\sim k,\label{eq:sharp}\\
 &\lim_{\rho\downarrow0}\lim_{L\to\infty}\limsup_{\mu\to\infty}
 \sup_{Lk\le r\le\rho}\left|\frac{ru(r)}{\sqrt k}-\sqrt3\right|=0.\label{eq:neck}
\end{align}

\end{lemma}
\begin{proof}
The height alternatives and local convergence follow from Lemma~\ref{peak}. For uniformity at fixed \(\alpha\) on compact subintervals of \(p_-<p<p_+\) within \eqref{eq:scope}, note that \eqref{eq:b} gives \(b\to0\), \(M(u)\to0\). For bounded \(H\) the integrated equation gives \(|u(r)-H|\lesssim H(r^2+r^\gamma)\) on \(0<r<1\). Hence \(H^2\lesssim M(u)\). For \(H\to\infty\), \(z(t)=\sqrt k\,u(kt)\) satisfies
\[
 -(t^2z')'=t^2(z^5-k^2z)+T(kt)z.
\]
Since \(T(kt)\lesssim(kt)^\gamma\), integration twice gives, for \(0\le t\le L\),
\[
 |z(t)-W(t)|\lesssim_L k^\gamma+k^2+\int_0^t s|z(s)-W(s)|\,ds.
\]
Hence \(z\to W\) in \(C[0,L]\) by Gronwall's inequality and in \(C^1_{\mathrm{loc}}(0,\infty)\) by the equation.

Put \(Y(r)=\sqrt r\,u(r)\) and use a dot for \(d/d\log r\). The local Poho\v zaev inequality is
\begin{equation}\label{eq:localP}
 \frac{\dot Y^2}{2}-\frac{Y^2}{8}+\frac{Y^6}{6}
 -\frac{r^2Y^2}{2}+\frac{T(r)Y^2}{p}
 \ \ge\ -\int_0^r s^2u(s)^2\,ds\ \ge\ -e^{2r}r^2 Y^2.
\end{equation}
Indeed, the first inequality is \eqref{local} with the nonnegative term omitted. The second follows from \(su(s)\le e^{r-s}ru(r)\) for \(s\le r\).

For fixed large \(L\), at \(Lk\) we have \(\dot Y(Lk)<0\) and \(Y(Lk)\) small by the inner limit. For small fixed \(\rho\) inequality \eqref{eq:localP} implies, while \(Y\) stays small,
\[
 (\dot Y/Y)^2\ge1/4-C(Y^4+r^\gamma),\qquad
 \dot Y/Y\le-1/4\quad(Lk\le r\le\rho).
\]
The sign persists by continuity, since no first zero is possible. More precisely
\[
 -r\le\frac{d\log(ru(r))}{d\log r}\le C(Y^4+r^\gamma).
\]
The lower bound follows from exterior comparison. Since \(Y(r)\le Y(Lk)(Lk/r)^{1/4}\), integration gives
\[
 \sup_{Lk\le r\le\rho}\left|\log\frac{ru(r)}{Lk\,u(Lk)}\right|
 \lesssim\int_{Lk}^\rho (Y(s)^4+s^\gamma+s)\frac{ds}{s}
 \lesssim Y(Lk)^4+\rho^\gamma+\rho.
\]
Now \(L\sqrt k\,u(Lk)\to LW(L)\) and \(LW(L)\to\sqrt3\). Hence \eqref{eq:neck} follows. By the inner limit on \([0,Lk]\) and exterior comparison on \([\rho,1]\), \eqref{eq:sharp} holds on \([0,1]\). In particular \(b\sim\sqrt k\).

By \eqref{eq:sharp},
\[
 \int_{Lk<r<1}u^6\lesssim\int_L^\infty\frac{t^2}{(1+t)^6}\,dt,\qquad
 \int_{r>1}u^6\le b^4 M(u)\to0.
\]
Thus \(B(u)\to B(W)=S^{3/2}\). Since \(A(u)=B(u)+(\theta^{-1}-1)M(u)\to S^{3/2}\), the gradient convergence is strong and \(J_\mu(u)\to\ct\). If \(H\to0\), then \(B(u)\le H^4M(u)\) and \(A(u)+M(u)=B(u)+M(u)/\theta\to0\). The bounds are uniform on compact subintervals of admissible powers.
\end{proof}

For \(p<2+\alpha\), Theorem~\ref{thm:main} and \eqref{eq:smallexact} give a small solution and a large solution.

\minorheading{Sharp scales and the exterior limit}\label{sec:scales}
For a large solution set
\[
 f=u/\sqrt k,\quad \tau=\mu k^{p-1},\quad
 \mathcal B(g,h)=\int(I_\alpha*g)h,\quad V_f=I_\alpha*f^p.
\]
By \eqref{eq:mass}, \eqref{eq:sharp} and radial monotonicity,
\[
 M(f)=\theta\tau\D(f)\sim1,\qquad
 f(r)\sim(k+r)^{-1}\quad(0\le r\le1),\qquad f(r)\lesssim r^{-3/2}\quad(r\ge1).
\]
Hence \(\tau\lesssim1\). Write \(m=6/(3+\alpha)\), so \(s=mp\).

\begin{lemma}[The mass law at and above \(p_0\)]\label{lem:scale}
Let \(p\ge p_0\) and \(\mu\to\infty\) along large solutions. Then
\[
\D(f)\simeq K(k),\qquad
 K(k)=\begin{cases}
  k^{3+\alpha-2p}\D(W),&p>p_0,\\
  C_0\log(1/k),&p=p_0,
 \end{cases}
\]
where \(C_0=4\pi\,3^p (I_\alpha*|\cdot|^{-p})(\mathbf{e}_1)>0\) at \(p=p_0\). Moreover
\begin{equation}\label{eq:masslaw}
 f\longrightarrow F(r)=\sqrt3\,e^{-r}/r\quad\text{in }L^2,\qquad
 \theta\mu k^{p-1}K(k)\longrightarrow 6\pi.
\end{equation}
\end{lemma}
\begin{proof}
If \(p>p_0\), then \(s>3\). For \(k|x|\le1\), \eqref{eq:sharp} gives \(kf(kx)\lesssim(1+|x|)^{-1}\). For \(k|x|\ge1\), radial decrease and the \(L^2\) bound give \(kf(kx)\lesssim k^{-1/2}|x|^{-3/2}\le |x|^{-1}\). Since the common majorant belongs to \(L^s\), \eqref{eq:inner} and dominated convergence imply \(kf(k\,\cdot)\to W\) in \(L^s\). Hence by the HLS inequality,
\[
 k^{2p-3-\alpha}\D(f)=\D(kf(k\,\cdot))\to\D(W).
\]
If \(p=p_0\), then \(\alpha<p<3\) and
\[
 V_f(r)\lesssim (k+r)^{\alpha-p}\quad(0<r\le1).
\]
This follows by splitting the integral into \(|y|<r/2\), \(r/2\le|y|\le2r\), \(|y|>2r\) when \(r\ge k\), and using \(V_f(0)\) for \(r<k\). Along any sequence \(r\to0\), \(k/r\to0\), \eqref{eq:neck} gives
\[
 r^{p-\alpha}V_f(r)\to 3^{p/2}(I_\alpha*|\cdot|^{-p})(\mathbf{e}_1)
\]
by scaling and domination by \(C I_\alpha(\mathbf{e}_1-y)|y|^{-p}\). Therefore \(4\pi r^3V_f(r) f(r)^p\to C_0\) throughout this intermediate range. Its integral against \(dr/r\) from \(k\) to one is \((C_0+o(1))\log(1/k)\) as \(k\downarrow0\), by dominated convergence with \(r=k^t\), \(0<t<1\). The part below \(k\) is bounded. Put \(g_1=f^p\mathbf1_{B_1}\) and \(g_2=f^p-g_1\). Positivity gives \(\B(g_1,g_1)\le\int_{B_1}V_f f^p=O(\log(1/k))\), and the HLS inequality gives \(\B(g_2,g_2)=O(1)\). Thus
\[
 |\B(g_1,g_2)|\le\B(g_1,g_1)^{1/2}\B(g_2,g_2)^{1/2}
 =O\big(\sqrt{\log(1/k)}\big)=o(\log(1/k)).
\]

Thus \(\tau\to0\). On each compact annulus, \(\tau V_f(r)\le C_r\tau\D(f)^{1/2}\to0\) by the ball average estimate. The equation
\[
 -\Delta f+f=k^2 f^5+\tau V_f f^{p-1}
\]
gives local \(C^1\) convergence after extraction away from zero to a radial \(L^2\) solution of the homogeneous equation. Write the limit as \((a_1e^{-r}+a_2e^r)/r\). Square integrability gives \(a_2=0\). To determine \(a_1\), take \(r_j\downarrow0\) and choose members of the converging subsequence so late that \(k_{n_j}/r_j<1/j\) and \(|r_j f_{n_j}(r_j)-a_1e^{-r_j}|<1/j\). This is possible by convergence at each fixed \(r_j\). Now \eqref{eq:neck} gives \(r_j f_{n_j}(r_j)\to\sqrt3\), so \(a_1=\sqrt3\). The mass below \(\rho\) is \(O(\rho)\) as \(\rho\downarrow0\), uniformly in \(k\). For a cut-off \(\chi_R\) vanishing below \(R\) and equal to one above \(2R\), \(|\nabla\chi_R|\le C/R\), testing with \(\chi_R^2 f\) gives
\[
 \|\chi_R f\|_{H^1}^2\le C/R^2+Ck^2+
 \tau\D(f)^{1/2}\mathcal B(\chi_R^2 f^p,\chi_R^2 f^p)^{1/2}
 \le C/R^2+o(1)
\]
as \(k\downarrow0\) for fixed \(R>1\). Letting \(R\to\infty\), we obtain \(f\to F\) in \(L^2\) and \(\theta\mu k^{p-1}K(k)\to M(F)=12\pi\int_0^\infty e^{-2r}\,dr=6\pi\).
\end{proof}

For \(p>p_0\), \eqref{eq:masslaw} gives \(\theta\mu k^{2+\alpha-p}\D(W)\to6\pi\). Since \(k\to0\), this excludes \(p\ge2+\alpha\). At \(p=p_0\), taking logarithms first yields \(\log(1/k)\simeq\log\mu/(p-1)\). Hence
\[
 k\simeq
 \begin{cases}
 \displaystyle\left(\frac{6\pi}{\theta\D(W)\mu}\right)^{1/(2+\alpha-p)},&p_0<p<2+\alpha,\\[6pt]
 \displaystyle\left(\frac{6\pi(p-1)}{\theta C_0\mu\log\mu}\right)^{1/(p-1)},&p=p_0.
 \end{cases}
\]
Thus for \(p_0\le p<2+\alpha\), any two large solutions at the same coupling satisfy \(k_1\simeq k_2\) as \(\mu\to\infty\).

\begin{lemma}[The exterior limit below \(p_0\)]\label{lem:outer}
Let \(\min\{2,1+\alpha/2\}\le p<p_0\) and \(\mu\to\infty\) along large solutions. Then, along a subsequence,
\[
 \tau\to\tau_*>0,\qquad f\to f_*\quad\text{in }L^2\cap L^s\text{ and in }C^1_{\mathrm{loc}}(\R^3\setminus\{0\}).
\]
The function \(y(r)=r f_*(r)\) satisfies
\begin{equation}\label{eq:outer}
 -y''+y=\tau_*r^{2-p}(I_\alpha*f_*^p)y^{p-1},\qquad
 y(0)=\sqrt3,\quad y'(0)=0,\quad y(\infty)=0.
\end{equation}
In particular \(k\sim\mu^{-1/(p-1)}\).
\end{lemma}
\begin{proof}
Since \(p_-<p<p_0\), we have \(2<s<3\). The pointwise estimates above give
\[
 \int_0^\varepsilon f(r)^s r^2\,dr\lesssim\varepsilon^{3-s},
 \qquad
 \int_R^\infty f(r)^s r^2\,dr\lesssim R^{3-3s/2}
 \quad(0<\varepsilon<1<R).
\]
The lower bound on a fixed annulus and the HLS inequality give \(\D(f)\sim1\), so \(\tau\sim1\). The potential bound yields compactness on annuli. The two estimates imply strong \(L^s\) convergence and allow passage to the nonlocal term.

In the exterior cut-off estimate the last term is bounded by \(C\|f\|_{L^s(|x|>R)}^p\), which tends to zero uniformly as \(R\to\infty\). Thus \(f\to f_*\) in \(L^2\) and \(M(f_*)=\theta\tau_*\D(f_*)\). By \eqref{eq:neck}, \(y(0)=\sqrt3\), and radial decay gives \(y(\infty)=0\). Splitting the potential at \(r/2\) and \(2r\) yields \(V_{f_*}(r)=O(1+r^{\alpha-p}+|\log r|)\) near zero. Hence \(y''\in L^1(0,1)\) because \(p<3\) and \(2+\alpha-2p>-1\). Consequently \(y'(0)\) exists, but its value remains to be determined. The exterior cut-off test gives \(y\in H^1(1,\infty)\).

Write \(P=\int_0^\infty |y'|^2\), \(L=\int_0^\infty y^2\), \(D=\D(f_*)/(4\pi)\). In the first test we retain the boundary term at zero. In the second, \(ry'(r)\to0\) as \(r\downarrow0\). Testing by \(y\) and \(ry'\) therefore gives
\[
 P+L+y(0)y'(0)=\tau_*D,\qquad
 P-L=\frac{2p-3-\alpha}{p}\tau_*D.
\]
Indeed, \(y(r)\mapsto y(\lambda r)\) corresponds to \(f_*(x)\mapsto\lambda f_*(\lambda x)\), so the Riesz energy scales as \(\lambda^{2p-3-\alpha}\). To justify the dilation test, cut off \(ry'\) at zero and infinity and symmetrize as in Lemma~\ref{lem:bound}. The vector fields have uniformly bounded first derivatives. Dominated convergence therefore applies to the Riesz term, and the local errors vanish by integrability of \(y^2+|y'|^2\).

Subtract the second identity from the first. Since \(L=\theta\tau_*D\),
\[
 y(0)y'(0)=\frac{3+\alpha-p}{p}\tau_*D-2L=0.
\]
As \(y(0)=\sqrt3\), we obtain the Neumann condition \(y'(0)=0\).
\end{proof}

\minorheading{Uniqueness at and above \texorpdfstring{\(p_0\)}{p0}}\label{sec:inner}
Fix \(p_0\le p<2+\alpha\). Suppose two different centered large solutions \(u_1,u_2\) exist along \(\mu\to\infty\). Use the common scale \(k=u_1(0)^{-2}\), and put
\[
 f_i=u_i/\sqrt k,\quad V_i=I_\alpha*f_i^p,\quad w=(f_1-f_2)/l,\quad
 l=\|f_1-f_2\|_2+\sup_{r\ge0}(k+r)|f_1(r)-f_2(r)|.
\]
Since \(k_2\simeq k\), Lemmas~\ref{lem:single} and~\ref{lem:scale} apply to both profiles at this scale. Thus
\[
 l\lesssim1,\qquad \|w\|_2+\sup_{r\ge0}(k+r)|w(r)|=1.
\]
Subtracting the equations gives
\[
 -\Delta w+w=k^2 a w+E,\quad
 a=\sum_{j=0}^4 f_1^{4-j}f_2^j,\qquad
 E=\tau(V_1 f_1^{p-1}-V_2 f_2^{p-1})/l.
\]

\paragraph{The inner limit and matching.}
On \(0<r<1/2\),
\begin{equation}\label{eq:secbound}
 |E(r)|\lesssim r^{-2+\gamma}(k+r)^{-1}.
\end{equation}
Indeed, \(|w|\lesssim f_i\) on \(B_1\), and there \(|f_1^p-f_2^p|/l\lesssim f_1^p\). The part of the potential difference quotient from outside \(B_1\) is uniformly bounded for \(r<1/2\). Indeed, use \(f_i(t)\lesssim t^{-3/2}\), \(\|w\|_2\le1\) and Cauchy--Schwarz, since \(3p>2\alpha\). Also \(V_i\gtrsim 1\) on \(B_1\) by integration on a fixed annulus. Comparability of the two functions and \eqref{eq:b} prove \eqref{eq:secbound}, including \(p<2\).

Put \(\psi(t)=kw(kt)\). By \eqref{eq:secbound},
\[
 |k^3E(kt)|\lesssim k^\gamma t^{-2+\gamma}(1+t)^{-1},\qquad
 \int_0^L t|k^3E(kt)|\,dt\lesssim_L k^\gamma.
\]
Take a subsequence with \(\psi(0)\to c\). On \([0,L]\) the coefficients \(k^4 a(k\,\cdot)\) converge uniformly to \(5W^4\), since the two inner profiles have scale ratio tending to one. Let \(\psi_*\) be the regular radial solution of \(-\Delta\psi_*=5W^4\psi_*\), \(\psi_*(0)=c\). In the integrated three-dimensional radial equation the kernel on \(0<s<t\) is \(s(1-s/t)\le s\). Consequently, for \(0\le t\le L\),
\[
 |\psi(t)-\psi_*(t)|\le o(1)+C_L\int_0^t s|\psi(s)-\psi_*(s)|\,ds,
\]
where \(o(1)\) is taken as \(k\downarrow0\) for fixed \(L\). Indeed, the initial and coefficient errors tend to zero and the remaining term is \(O_L(k^2+k^\gamma)\). Gronwall's inequality gives locally uniform convergence. Differentiating \(\lambda W(\lambda^2t)\) at \(\lambda=1\) yields
\[
 \psi_*(t)=c Z(t),\qquad Z(t)=W(t)+2tW'(t),\qquad \lim_{t\to\infty}tZ(t)=-\sqrt3.
\]
On compact exterior annuli \(E\to0\) uniformly. To see this, the inner contribution to \(|V_1-V_2|/l\) is bounded by \(C(V_1+V_2)\). Outside \(B_1\) local boundedness of \(w,f_i\) and the same far integral estimate apply. Use \(\tau V_i\to0\) and the positive annular lower bounds on \(f_i\). Consequently \(w\) converges locally in \(C^1\) off zero to \(C_* e^{-r}/r\), by its \(L^2\) bound.

For \(\phi(r)=rw(r)\) and \(Lk\le r\le\rho<1/2\),
\[
 |\phi''(r)|\lesssim (1+k^2/r^4+r^{-2+\gamma}).
\]
We record the estimate for later use. For any \(h\) satisfying the preceding bound on \(h''\) in place of \(\phi''\), integration backwards from \(\rho\) gives
\[
 |h(r)-h(\rho)|\le\rho |h'(\rho)|+\int_r^\rho(s-r)|h''(s)|\,ds,\qquad
 \int_r^\rho(s-r)(1+k^2s^{-4}+s^{-2+\gamma})\,ds
 \le \frac{\rho^2}{2}+\frac{k^2}{2r^2}+\frac{\rho^\gamma}{\gamma}.
\]
Since \(r\ge Lk\), we obtain
\begin{equation}\label{eq:backward}
 \sup_{Lk\le r\le\rho}|\phi(r)-\phi(\rho)|
 \le\rho|\phi'(\rho)|+C(\rho^2+L^{-2}+\rho^\gamma).
\end{equation}
Taking \(r=Lk\) and passing to the limit gives
\[
 |cLZ(L)-C_*e^{-\rho}|\le \rho|C_*|e^{-\rho}+C(\rho^2+L^{-2}+\rho^\gamma).
\]
Thus \(C_*=-c\sqrt3\) as \(L\to\infty\) and \(\rho\downarrow0\). The same estimate gives \(rw(r)\to-c\sqrt3\) whenever \(r\to0\) and \(r/k\to\infty\).

\paragraph{Control of the normalized difference at infinity.}
Let \(\chi=\chi_R\) be the exterior cut-off used in Lemma~\ref{lem:scale}, with \(R>2\). On \(\{w>0\}\) write
\[
 E=\tau V_2(f_1^{p-1}-f_2^{p-1})/l+
 \tau f_1^{p-1}(V_1-V_2)/l.
\]
For \(w<0\) interchange the indices and use \(-w\). If \(p<2\), the first term tested against \(\chi^2w_+\) is bounded by \((p-1)\|\chi w_+\|_{H^1}^2\) by concavity and \eqref{eq:pic} for \(u_2\). For \(p\ge2\) its contribution is \(o(1)\) by \(\tau V_i(r)\lesssim \sqrt\tau\) for \(r>1\) and boundedness of \(f_i\) there.

For the second term put \(g=|f_1^p-f_2^p|/l\). On \(B_1\), \(g\lesssim f_1^p\). Outside, \(\|g\|_m\lesssim 1\) by H\"older since \(w,f_i\) are bounded in \(L^s\) there. Hence
\[
 \tau\mathcal B(g,\chi^2 f_i^{p-1}|w|)
 \lesssim \tau\left(\D(f_1)^{1/2}+1\right)=o(1).
\]
Testing both signs and using \(k^2a=o(1)\) on the exterior yields
\[
 (2-p)\|\chi w\|_{H^1}^2\le C/R^2+o(1)\quad(p<2)
\]
as \(k\downarrow0\) for fixed \(R\). For \(p\ge2\) the coefficient on the left is one. The radial inequality \(\sup r|v(r)|\lesssim \|v\|_{H^1}\) controls the exterior supremum. Since \(\int_{B_\rho} w^2\lesssim\rho\), the annular convergence and the exterior estimate yield \(w\to-cF\) strongly in \(L^2\).

Suppose \(c=0\). For fixed \(L>1\), \(\sup_{0\le r\le Lk}(k+r)|w(r)|\to0\) by inner convergence. On \([Lk,\rho]\), use \(k+r\le(1+1/L)r\) and the estimate for \(\phi\) above. Since \(\phi(\rho),\phi'(\rho)\to0\), we obtain
\[
 \limsup_{k\to0}\sup_{Lk\le r\le\rho}(k+r)|w(r)|
 \le C(\rho^2+L^{-2}+\rho^\gamma).
\]
By annular convergence and the radial inequality,
\[
 \sup_{\rho\le r\le2R}(k+r)|w(r)|\to0,\qquad
 \limsup_{k\to0}\sup_{r\ge2R}(k+r)|w(r)|\le C/R.
\]
Hence \(1\le C(\rho^2+L^{-2}+\rho^\gamma+R^{-1})\). Let \(L,R\to\infty\) and then \(\rho\downarrow0\). This contradiction proves \(c\ne0\).

\paragraph{Elimination of the dilation mode.}
Subtracting the two mass identities at the common scale gives
\begin{equation}\label{eq:subtract}
 \int(f_1+f_2)w=\theta\tau\,\frac{\D(f_1)-\D(f_2)}l.
\end{equation}
Since \(f_i\to F\) and \(w\to-cF\) in \(L^2\), the left-hand side tends to \(-2cM(F)\). To compute the right-hand side, we claim that, as \(\mu\to\infty\),
\begin{equation}\label{eq:der}
 \frac{\D(f_1)-\D(f_2)}{l K(k)}\longrightarrow -2\delta c.
\end{equation}
In fact, suppose first that \(p>p_0\). Then \(s=6p/(3+\alpha)>3\), so \((1+r)^{-1}\in L^s(\R^3)\). The pointwise bounds and dominated convergence yield \(kf_i(k\,\cdot)\to W\) and \(kw(k\,\cdot)\to cZ\) in \(L^s\). Since \(\D\in C^1(L^s)\), the integral mean value formula gives
\[
 \lim_{\mu\to\infty}\frac{\D(f_1)-\D(f_2)}{lK(k)}
 =c\frac{\D'(W)[Z]}{\D(W)}
 =c\left.\frac{d}{d\lambda}\lambda^{-2\delta}\right|_{\lambda=1}=-2\delta c.
\]
Here we used \(\D(\lambda W(\lambda^2\cdot))=\lambda^{-2\delta}\D(W)\).

If \(p=p_0\), then \(s=3\) and the same majorant fails to belong to \(L^3(\R^3)\). We therefore write the numerator divided by \(l\) as
\(\int(V_1+V_2)(f_1^p-f_2^p)/l\). The exterior part is \(O(\sqrt{K(k)})\) by the preceding Riesz estimate. On \(r<k\) the contribution is bounded by \eqref{eq:sharp} and \(V_i(r)\lesssim (k+r)^{\alpha-p}\). On \(k<r<1\) the density against \(dr/r\) is uniformly bounded. For fixed \(0<t<1\), take \(r=k^t\) and let \(k\downarrow0\). Then \(rf_i(r)\to\sqrt3\), \(rw(r)\to-c\sqrt3\). More explicitly, put \(d_l(r)=(f_1(r)^p-f_2(r)^p)/l\). At these radii the mean value formula gives
\[
 r^p d_l(r)=p\,rw(r)\int_0^1\big((1-s)rf_2(r)+srf_1(r)\big)^{p-1}\,ds
 \longrightarrow -pc\,3^{p/2}.
\]
The potential limit in Lemma~\ref{lem:scale} applies to each \(V_i\), since \(k_i/k\to1\). Because \(3+\alpha-2p=0\), the two powers of \(r\) cancel in
\[
 4\pi r^3\big(V_1(r)+V_2(r)\big)d_l(r)
   =4\pi\,r^{p-\alpha}\big(V_1(r)+V_2(r)\big)\,r^p d_l(r)\longrightarrow-2pc C_0.
\]
After division by \(\log(1/k)\), the integral on \(k<r<1\) is the average of this bounded density over \(0<t<1\). The two omitted regions contribute at most \(C(1+\sqrt{K(k)})/\log(1/k)=o(1)\) as \(k\downarrow0\). Since \(K(k)=C_0\log(1/k)\) and \(\delta=p\), dominated convergence gives \eqref{eq:der}. This proves the claim in both cases.

Since \(\theta\tau K(k)\to M(F)\) by \eqref{eq:masslaw}, multiplying \eqref{eq:der} by \(\theta\tau K(k)\) and using \eqref{eq:subtract} gives
\[
 -2cM(F)=-2\delta cM(F),\qquad (\delta-1)c=0.
\]
Since \(\delta-1=2+\alpha-p>0\) and \(c\ne0\), this is impossible. Hence \(\#\mathcal L_\mu=1\) for \(p_0\le p<2+\alpha\) and sufficiently large \(\mu\).

\subsubsection{The Neumann problem for \texorpdfstring{\(2\le p<p_0\)}{2 <= p < p0}}\label{sec:half}
We relate the limit in \eqref{eq:outer} to \eqref{eq:pure} for \(2\le p<p_0\). Set
\[
 Y_D(r)=rU_0(r),\qquad Y_N(r)=\tau_*^{1/(2p-2)}y(r).
\]
Since \(-r\Delta U=-(rU)''\) for radial functions in dimension three, both profiles satisfy
\[
 -Y''+Y=r^{2-p}(I_\alpha*U^p)Y^{p-1},\qquad U(x)=Y(|x|)/|x|,\quad r>0.
\]
The boundary conditions are
\[
 Y_D(0)=0,\quad Y_D'(0)=U_0(0),\qquad
 Y_N(0)=\sqrt3\,\tau_*^{1/(2p-2)}>0,\quad Y_N'(0)=0 .
\]
Thus \(Y_N/r\) has a pole at the origin and lies outside the class in Theorem~\ref{thm:pure}. To compare two large solutions we need uniqueness and nondegeneracy for the Neumann problem. We first assume \(2\le p<p_0\), so \(1<\alpha<3\).

\minorheading{Uniqueness and nondegeneracy of the limiting profile}\label{sec:neumann}
We adapt the integral inequalities on balls and the monotone extremizer argument of Fan, Li and Zhang \cite[Sections~3--4]{FLZ} to the Neumann boundary condition.

For functions on the half-line we use
\[
 H=H^1(0,\infty),\qquad
 \|y\|_H^2=\int_0^\infty (|y'|^2+y^2)\,dr,\qquad
 u_y(x)=\frac{y(|x|)}{|x|}.
\]
In the half-line problem an integral without limits in \(r\) is over \((0,\infty)\), and a double integral in \(r,t\) is over \((0,\infty)^2\). Spatial integrals involving \(u_y\) are taken over \(\R^3\).
Let \(K(r,t)\) be the integral of \(I_\alpha(r\mathbf{e}_1-t\omega)\) over the unit sphere with surface measure. Write
\[
 b_y(t)=t^{2-p}|y(t)|^p,\quad A_y(r)=\int_0^\infty K(r,t)b_y(t)\,dt,
 \quad B_y(r)=r^{2-p}A_y(r).
\]
Here \(A_y=I_\alpha*|u_y|^p\) and \(\int A_y b_y=\D(u_y)/(4\pi)\).
\begin{theorem}[The Neumann profile for \(p\ge2\)]\label{thm:half}
Let \(1<\alpha<3\) and \(2\le p<(3+\alpha)/2\). Then the problem
\begin{equation}\label{eq:half}
 -y''+y=B_y y^{p-1},\quad y>0,\quad y\in H,\quad y'(0)=0
\end{equation}
has exactly one solution \(y\). Its Neumann linearization satisfies \(\ker\mathcal L=\{0\}\) and \(\operatorname{ind}(\mathcal L)=1\).
\end{theorem}
\begin{proof}
\proofstep{Compactness and the positive profile.}
Since \(2<s<3\) and \(H\hookrightarrow L^\infty(0,\infty)\), for \(\|y\|_H\le1\) we have
\[
 \int_0^\rho |y|^sr^{2-s}\,dr\lesssim\rho^{3-s},\qquad
 \int_R^\infty |y|^sr^{2-s}\,dr\lesssim R^{2-s}\|y\|_2^2.
\]
Thus local compactness gives a compact map \(y\mapsto u_y\) from \(H\) to \(L^s(\R^3)\). By the HLS inequality, \(y\mapsto\D(u_y)\) is \(C^2\). By weak compactness and homogeneity, there exists \(z\ge0\) with
\[
 \|z\|_H=1,\qquad \D(u_z)=\max_{\|h\|_H=1}\D(u_h)>0.
\]
Then \(y=(4\pi/\D(u_z))^{1/(2p-2)}z\) solves \eqref{eq:half}. Positivity up to zero follows from the Neumann Green function
\[
 G(r,t)=\cosh(\min(r,t))e^{-\max(r,t)}.
\]

Consider any positive solution. Write \(d=3-\alpha\in(0,2)\) and \(u=u_y\). The angular integral gives
\[
 K(r,t)=c_\alpha\frac{(r+t)^{2-d}-|r-t|^{2-d}}{rt}
 \sim \max(r,t)^{-d}
\]
with a positive constant \(c_\alpha\). Here and below the coefficient includes the Riesz normalization. Since \(p<3\) and \(p\ge2\), we have \(b_y\in L^1\). Thus \(A_y(r)=O(r^{-d})\) at infinity and, by splitting at \(r\) and \(1\),
\[
 A_y(r)\lesssim (1+|\log r|+r^{\alpha-p})\quad (0<r\le1).
\]
In particular \(B_y\in L^1(0,1)\), since \(2+\alpha-2p>-1\). The weak equation gives \(y\in C^1\) up to zero and \(y'(0)=0\). The Green representation gives \(y(0)>0\). At infinity \(V=B_y y^{p-2}=A_y u^{p-2}\) tends to zero, so comparison and the equation give exponential decay of \(y,y',y''\).

\proofstep{Monotonicity in the presence of the pole.}
The function \(u\) is in \(L^s(\R^3)\), belongs to \(H^1\) outside each ball about zero, and solves \(-\Delta u+u=A_y u^{p-1}\) away from zero. It has the pole \(u(r)\simeq y(0)/r\). We claim that \(u\) is strictly decreasing.

In fact, for the reflection in \(x_1=l<0\) write \(\Sigma_l=\{x_1<l\}\) and let \(u_l,A_{y,l}\) be the reflected functions. The original pole lies outside \(\Sigma_l\), and \(u_l\to\infty\) at the reflected pole while \(u\) stays bounded there. The positive part \(w=(u-u_l)_+\) on \(\Sigma_l\) vanishes in a neighborhood of the reflected pole, and its extension by zero belongs to \(H^1(\R^3)\). Hence both equations can be tested there by \(w\), using cut-offs at infinity. Put \(E=\{u>u_l\}\cap\Sigma_l\). The reflected kernel inequality gives
\[
 (A_y-A_{y,l})_+\le p I_\alpha*(\mathbf1_E u^{p-1}w)
 \quad\text{on }\Sigma_l.
\]
Split the difference as \(A_y\,(u^{p-1}-u_l^{p-1})+(A_y-A_{y,l})u_l^{p-1}\). With \(m=6/(3+\alpha)\) and \(s=mp\) as in Section~\ref{sec:three}, the HLS inequality and H\"older's inequality yield
\[
 \|w\|_{H^1}^2\lesssim \big(\|A_y\|_{L^{m'}(E)}\|u\|_{L^s(E)}^{p-2}
                  +\|u\|_{L^s(E)}^{2p-2}\big)\|w\|_{H^1}^2,
\]
where the factor of exponent zero is one. The coefficient tends to zero as \(l\to-\infty\). At a limiting plane \(l<0\) the reflected inequality is strict off the reflected pole by the strong maximum principle and the pole itself. Thus the indicator of the new comparison set tends to zero almost everywhere as the plane approaches this position from the right. By dominated convergence the coefficient in the preceding inequality is then less than one. Hence \(w=0\), so the plane can move farther, a contradiction. Strict comparison therefore holds for every \(l<0\). Reflecting two points on the same ray across their perpendicular bisector gives the strict decrease of \(u\). The claim is proved.

In particular \(A_y\) is strictly decreasing by reflection of the convolution. Hence \(V\) is strictly decreasing. Since \(\alpha>1\), \(\nabla I_\alpha\in L^1_{\rm loc}\). On compact annuli \(u^p\) is locally bounded, and away from the kernel singularity differentiation is justified by \(u^p\in L^1(\R^3)\). Hence \(A_y,V\in C^1_{\rm loc}(0,\infty)\).

A second monotonicity will fix the sign of the scaling test. With \(z=-y'/y\) we have
\[
 z'=z^2+V-1,\qquad (y^2 z')'=y^2 V'.
\]
Since \(|\partial_rG|\le G\), we have \(|y'|\le y\). Thus \(y(r)^2z'(r)\to0\) at infinity. Since \(V\) is strictly decreasing,
\[
 y(r)^2z'(r)=-\int_r^\infty y(t)^2V'(t)\,dt>0.
\]
Hence \(z(0)=0\) and \(z'>0\) give
\begin{equation}\label{eq:logconvex6}
 X(r)=1-r y'(r)/y(r)=1+r z(r),\qquad X'(r)>0.
\end{equation}

\proofstep{A centered integral inequality.}
Put \(\rho=u^p\), \(d\nu=A_y\rho\,dx\), \(M_\nu=\nu(\R^3)\) and
\[
 \chi_t(x)=\mathbf1_{B_t}(x)-\nu(B_t)/M_\nu.
\]
We claim that
\begin{equation}\label{eq:cov6}
 \mathcal B(\rho \chi_s,\rho \chi_t)\ge0\qquad(s,t>0).
\end{equation}
In fact, the argument of \cite[Lemmas~3.3--3.4]{FLZ} extends to this singular density. By the ball identity of \cite[Lemma~3.3]{FLZ},
\[
 \mathcal B(\mathbf1_{B_R},\mathbf1_{B_S})
 =c\int_0^\infty (R^2-v)_+^{\alpha/2}
 (S^2-v)_+^{\alpha/2}v^{d/2-1}\,dv.
\]
Let \(d\lambda(R)=-\rho'(R)\,dR\) and
\[
 F_s(v)=\int_0^\infty(\min\{s,R\}^2-v)_+^{\alpha/2}\,d\lambda(R).
\]
By layer integration and Tonelli,
\[
 \mathcal B(\rho\mathbf1_{B_s},\rho\mathbf1_{B_t})
 =c\int_0^\infty F_s(v)F_t(v)v^{d/2-1}\,dv.
\]
This holds also for \(s,t=\infty\) since \(\rho\in L^m\). For \(0<v<s^2\), put \(a=\alpha/2\). Then
\[
 \frac{F_s(v)}{(s^2-v)^a}
 =\int_0^s\left(\frac{(R^2-v)_+}{s^2-v}\right)^a d\lambda(R)+\lambda([s,\infty)),\qquad
 \frac{F_\infty(v)-F_s(v)}{(s^2-v)^a}
 =\int_s^\infty\left[\left(\frac{R^2-v}{s^2-v}\right)^a-1\right]d\lambda(R).
\]
The first quotient is nonincreasing and the second nondecreasing. Hence \(G_s=F_s/F_\infty\) is nonincreasing and vanishes for \(v\ge s^2\). Taking \(s=t=\infty\) in the integral representation shows that \(dP=cF_\infty^2v^{d/2-1}dv/M_\nu\) is a probability measure. Since \(G_s\) and \(G_t\) are both nonincreasing, Chebyshev's inequality gives
\[
 \frac{\mathcal B(\rho \chi_s,\rho \chi_t)}{M_\nu}
 =\int G_sG_t\,dP-\int G_s\,dP\int G_t\,dP\ge0.
\]
The claim is proved.

\proofstep{A monotone extremizer for the linearized form.}
Define symmetric forms on \(H\), writing \(h=y f\) and \(j=y g\), by
\[
 \mathfrak a(h,j)=(h,j)_H-\int_0^\infty V h j =\int_0^\infty y^2 f'g',\qquad \mathfrak b(h,j)=(p-2)\int_0^\infty V h j +\frac{p}{4\pi}\mathcal B(\rho f,\rho g).
\]
In \(\mathcal B\), \(f,g\) are read as radial functions. The linearization is \(\mathcal L=\mathfrak a-\mathfrak b\) in the form sense. The first identity follows from the equation with the Neumann condition, first on compact supports and then by density since \(|y'/y|\le1\). The map \(H\to L^2(V\,dr)\) is compact by integrability at zero, local compactness and \(V(r)\to0\) at infinity. Also \(|\mathcal B(\rho f,\rho g)|\le\|f\|_{L^2(\nu)}\|g\|_{L^2(\nu)}\) by Cauchy--Schwarz for the positive measure \(I_\alpha(x-x')\rho(x)\rho(x')\,dx\,dx'\). Thus \(\mathfrak b\) is compact and \(\mathfrak a\) is coercive on
\[
 \mathcal T=y^\perp_H=\{h=y f:\int f\,d\nu=0\}.
\]
Indeed, the derivative identity gives \(\ker\mathfrak a=\operatorname{span}\{y\}\). If there were \(h_n\in\mathcal T\) with \(\|h_n\|_H=1\) and \(\mathfrak a(h_n,h_n)\to0\), pass to a weak limit \(h\in\mathcal T\). Compactness in \(L^2(V\,dr)\) gives \(\int V h^2=1\), so \(h\ne0\). On the other hand \(\|h\|_H^2\le1\) gives \(\mathfrak a(h,h)\le0\), whence \(h\) is a multiple of \(y\). This contradicts \(h\in\mathcal T\).

By compactness and strict positivity of the Riesz form,
\[
 \tau=\max_{0\ne h\in\mathcal T}\frac{\mathfrak b(h,h)}{\mathfrak a(h,h)}>0.
\]
We choose a maximizer \(h=yf\) with \(f\) nonincreasing as in \cite[Lemma~4.2]{FLZ}. First suppose \(\operatorname{supp} f'\subset[1/R,R]\) and \(\int f\,d\nu=0\). Then
\[
 f(r)=-\int_0^\infty \chi_t(r) f'(t)\,dt.
\]
Replace \(f'\) by \(-|f'|\) and center the primitive. This preserves \(\mathfrak a\) and increases \(\mathfrak b\) weakly, since the kernel of the double integral in the derivatives is
\[
 \frac{1}{4\pi}\left((p-2)\int \chi_s \chi_t\,d\nu+p\,\mathcal B(\rho \chi_s,\rho \chi_t)\right)\ge0.
\]
The first integral is nonnegative by nesting and the second by \eqref{eq:cov6}. For general \(h\) truncate \(f'\) to \([1/R,R]\) and center both primitives. Their products with \(y\) are Cauchy in \(H\) by coercivity on \(\mathcal T\) and the weighted derivative identity. The original sequence converges to \(h\), since its derivative in the quotient converges to \(f'\) and the mean is fixed. The modified limit has the required monotonicity. This proves the assertion without assuming regularity of \(u\) at its pole.

\proofstep{The scaling test and coercivity.}
At this maximizer, \(\mathfrak b(h,j)=\tau\mathfrak a(h,j)\) for all \(j\in H\) since both sides vanish at \(j=y\). Let \(r_0\) be a sign change of \(f\). Since \(\int Vy^2f=0\) and \(V\) is strictly decreasing,
\[
 \int y^2f=\int Vy^2 f\left(\frac1V-\frac1{V(r_0)}\right)<0.
\]
Set \(a=(2+\alpha)/(2p-2)\), \(y_\lambda(r)=\lambda^{a-1}y(\lambda r)\) and \(h_s=(a-1)y+ry'=y(a-X)\). Since \(r y''(r)\to0\) at zero and \(ry''\in L^2\) by the bound on \(B_y\), we may differentiate in \(H\). Thus
\[
 -y_\lambda''+\lambda^2 y_\lambda=r^{2-p}A_{y_\lambda}y_\lambda^{p-1},
 \qquad \mathcal L h_s=-2y,\qquad h_s'(0)=0,
\]
where \(A_{y_\lambda}=I_\alpha*|u_{y_\lambda}|^p\). By \eqref{eq:logconvex6},
\[
 0<-2\int y^2 f
 = (1-\tau)\mathfrak a(h,h_s)
 = (1-\tau)\int_0^\infty y^2(-f')X'\,dr.
\]
Thus \(\tau<1\). Therefore
\[
 \mathcal L(j,j)\ge(1-\tau)\mathfrak a(j,j)\gtrsim\|j\|_H^2\quad(j\in\mathcal T),
 \qquad \mathcal L(y,j)=-2(p-1)(y,j)_H\quad(j\in H).
\]
Hence \(\operatorname{ind}(\mathcal L)=1\) and \(\ker\mathcal L=\{0\}\).

\proofstep{Uniqueness.}
On \(\|z\|_H=1\) set \(D_+(z)=\D(u_{z_+})/(4\pi)\) and \(D(z)=\D(u_z)/(4\pi)\). On \(D_+>0\) let \(F=D_+^{-1/(p-1)}\). Then \(F\in C^1\) and critical points scale to positive solutions by testing with the negative part and using \(G\). Since \(D_+\le D\),
\[
 \frac{p-1}{2p}F(z)\ge\frac{p-1}{2p}D(z)^{-1/(p-1)}
 =\max_{t>0}\left(\frac{t^2}{2}-\frac{t^{2p}}{2p}D(z)\right).
\]
Equality holds at \(z_0=y/\|y\|_H\). Since \(\mathcal L(y,j)=0\) for \(j\in\mathcal T\), the Hessian of the right side on the sphere at \(z_0\) is \(\|y\|_H^2\mathcal L|_{\mathcal T}\). Hence \(F(z)\ge F(z_0)+c\|z-z_0\|_H^2\) near \(z_0\), also for \(p=2\).

The derivative of \(D_+\) is compact by the embedding above and the HLS inequality. On bounded sublevels of \(F\) the radial multiplier \(2pD_+\) stays bounded away from zero. Thus a sequence with vanishing tangential derivative has a convergent subsequence in \(H\).

The embedding \(h\mapsto h/r\) from \(H\) to \(L^s(\R^3)\) is compact. By the HLS inequality the two interaction terms in the Hessian therefore define compact maps from \(H\) to \(H^*\). Under the Riesz isomorphism, the linearization is the identity minus a compact self-adjoint operator. Its kernel is trivial, so the Fredholm alternative gives invertibility. The absolute-power energy is \(C^2\) also at \(p=2\). The implicit function theorem therefore isolates every positive solution and hence every positive constrained critical point. If two minima existed, the normalized positive segment would join them. Quadratic growth makes the minimax value strictly larger than the endpoint values. The critical set at this level is compact and discrete, hence finite. The deformation in Section~\ref{sec:unique-gap} would lower the maximum of a nearly minimizing path below the minimax level. This proves uniqueness.
\end{proof}

\minorheading{Recovering the Neumann condition from the mass identity}\label{sec:trace-recovery}
We first record how the boundary term arises in both ranges below \(p_0\). For \(\psi\in C_c^\infty([0,\infty))\), integration by parts in the interior equation gives
\begin{equation}\label{eq:trace-ibp}
 \int_\epsilon^\infty(-\phi'')\psi\,dr
 =\phi'(\epsilon)\psi(\epsilon)+\int_\epsilon^\infty\phi'\psi'\,dr .
\end{equation}
In each application we verify that \(\phi''\in L^1(0,1)\) and that the nonlocal term converges as \(\epsilon\downarrow0\). The boundary term therefore contributes \(-\phi'(0)\psi(0)\) on the right of the weak equation. We do not prescribe \(\phi'(0)\).

Let \(b=p-1\), \(A=(2+\alpha)/(2b)\),
\(y\in H^1(0,\infty)\), \(y(0)>0\), and \(Z=(A-1)y+ry'\in H^1(0,\infty)\), with \(Z(0)=(A-1)y(0)\).
Suppose that a symmetric continuous form \(\mathcal Q\) on \(H^1(0,\infty)\) and a function \(\phi\) in this space with a trace \(\phi'(0)\) satisfy
\begin{equation}\label{eq:trace-tests}
 \mathcal Q(\phi,\psi)=-\phi'(0)\psi(0)
 \quad (\psi\in H^1(0,\infty)),\quad
 \mathcal Q(y,\phi)=-2bD_1,\quad
 \mathcal Q(Z,\phi)=-2\int_0^\infty y\phi\,dr .
\end{equation}
In each application the mass identity gives the additional relation
\begin{equation}\label{eq:trace-mass}
 2\int_0^\infty y\phi\,dr=(3+\alpha-p)D_1 .
\end{equation}
We claim that \(D_1=\phi'(0)=0\). In fact, \(Z-(A-1)y\) has zero trace, so
\[
 0=\mathcal Q(\phi,Z-(A-1)y)
 =-2\int_0^\infty y\phi\,dr+2b(A-1)D_1
 =-bD_1 ,
\]
where \(2b(A-1)-(3+\alpha-p)=1-p\). Since \(b>0\), we have \(D_1=0\).
Now take \(\psi=y\) in \eqref{eq:trace-tests}. Then \(y(0)\phi'(0)=2bD_1=0\), so \(\phi'(0)=0\). The claim is proved.

\minorheading{Uniqueness for the original equation}\label{sec:transfer}
\begin{theorem}[Uniqueness of the large solution]\label{thm:transfer}
Let \(1<\alpha<3\) and \(2\le p<p_0\). Then \(\#\mathcal L_\mu=1\) for all sufficiently large \(\mu\).
\end{theorem}
\begin{proof}
Suppose that two distinct centered large solutions exist along a sequence \(\mu\to\infty\).

\proofstep{The common scale.}
Put \(k_i=u_i(0)^{-2}\). Let \(Y\) be the unique solution of \eqref{eq:half} at \(p\). By Lemma~\ref{lem:outer}, each limiting pair \((\tau_*,y)\) satisfies
\[
 \tau_*^{1/(2p-2)}y=Y,\qquad y(0)=\sqrt3.
\]
Hence \(\tau_*=(Y(0)/\sqrt3)^{2p-2}\) and \(y=\sqrt3\,Y/Y(0)\). Thus
\[
k_2\simeq k_1,\qquad k=k_1,\qquad
 f_i=u_i/\sqrt k\to F=y/r\ \text{in }L^2,\qquad
 \tau=\mu k^{p-1}\to\tau_*.
\]
On annuli convergence holds in \(C^1\), and \(V_i=I_\alpha*f_i^p\) converges locally uniformly there to \(P_F=I_\alpha*F^p\). Indeed, the contribution of \(|x-y|<\eta\) is \(O(\eta^\alpha)\) uniformly there. On the complement apply H\"older's inequality with \(m=6/(3+\alpha)\) and \(m'=6/(3-\alpha)\).

\proofstep{Compactness of differences.}
Use \(w=(f_1-f_2)/l\) and the equation of Section~\ref{sec:inner}. Choose
\[
 l=\sup_{0\le r\le1}(k+r)|f_1(r)-f_2(r)|+\|f_1-f_2\|_2.
\]
By \eqref{eq:sharp} and the definition of \(l\),
\begin{align}
 &|w(r)|\lesssim f_i(r)\quad(r\le1),\qquad
 g=(f_1^p-f_2^p)/l,\quad |g|\le C(f_1^{p-1}+f_2^{p-1})|w|,\nonumber\\
 &\lim_{L\to\infty}\limsup_{\mu\to\infty}
 \sum_i\|f_i^{p-1}w\|_{L^m(r>L)}=0,\qquad
 \sup_{\mu}\sum_{i=1}^2\|f_i^{p-1}w\|_m<\infty .\label{eq:tight}
\end{align}
On \(B_1\), \(|f_i(r)^{p-1}w(r)|^m\lesssim r^{-mp}\), which is integrable since \(mp<3\). At infinity for fixed \(p\) apply H\"older with \(6/\alpha\) and \(2\) and the estimate \(f_i(r)\le Cr^{-3/2}\), since \(3(p-1)>\alpha\).

On \(B_{1/2}\) the part of \(I_\alpha*g\) from outside \(B_1\) is bounded by H\"older and \eqref{eq:tight}. The remaining part is bounded by \(C V_1\) using comparability in \(B_1\). Hence \eqref{eq:secbound} holds with a common \(\gamma>0\). As in Section~\ref{sec:inner},
\[
 k w(kt)\longrightarrow c Z(t),\qquad c=\lim_{\mu\to\infty} k w(0),
\]
locally uniformly. On each compact annulus, the local coefficient in the equation for \(w\) is bounded, \(w\) is bounded in \(L^2\), and \(I_\alpha*g\) is bounded in \(L^{m'}\) by the HLS inequality. Interior estimates and the one-dimensional radial equation give local \(C^1\) convergence after extraction to a function \(w_*\), with \(w_*\in L^2(\R^3)\) by exhaustion. In particular
\[
 g\longrightarrow pF^{p-1}w_* \quad\text{in }L^m
\]
by \eqref{eq:tight}, the small-ball bound and convergence on annuli.

Put \(\phi=r w_*\). Away from zero it solves the linearization of the half-line equation at \(y\) with coefficient \(\tau_*\):
\begin{equation}\label{eq:linhalf}
 \mathcal L_*\phi=-\phi''+\phi-\tau_*(p-1)P_F F^{p-2}\phi
 -\tau_*p\, r F^{p-1}(I_\alpha*(F^{p-1}w_*))=0.
\end{equation}
Since \(|w_*(r)|\le CF(r)\) near zero, the last potential is bounded in absolute value by \(C(P_F+1)\) there. Thus \(\phi\) is bounded and \(\phi''\) is integrable near zero by \(p<3\) and \(2+\alpha-2p>-1\). In particular \(\phi'(0)\) exists. The matching estimate \eqref{eq:backward} for \(rw\) gives
\[
 \phi(0)=-c\sqrt3.
\]
Indeed, passing to the limit in the matching estimate gives
\[
 |cLZ(L)-\phi(\rho)|\le \rho|\phi'(\rho)|+C(\rho^2+L^{-2}+\rho^\gamma).
\]
Let \(L\to\infty\) and then \(\rho\downarrow0\), using \(LZ(L)\to-\sqrt3\) and the finiteness of \(\phi'(0)\).

\proofstep{No loss at infinity.}
Take \(\omega=0\) below \(L>2\) and \(\omega=1\) above \(2L\), with \(|\nabla\omega|\le C/L\). Testing by \(\omega^2 w\) as in Section~\ref{sec:inner}, the absolute value of the nonlocal cross term is bounded by
\[
 C\|g\|_m\sum_i\|f_i^{p-1}w\|_{L^m(r>L)}.
\]
Its iterated upper limit vanishes by \eqref{eq:tight}. For fixed \(p\ge2\) the local Hartree coefficient on this exterior is bounded by \(C L^{-d/2}\), so it can be absorbed. The critical term is \(O(k^2)\) as \(\mu\to\infty\) for fixed \(L\). Consequently
\[
 \lim_{L\to\infty}\limsup_{\mu\to\infty}\|\omega w\|_{H^1}^2=0.
\]
Thus \(\phi\in H\) by local convergence and exhaustion. If \(\phi=0\), then \(c=0\) by matching. Hence the inner, intermediate and annular estimates give
\[
 \sup_{0\le r\le1}(k+r)|w(r)|\to0.
\]
Since \(\int_{B_\rho}w^2\lesssim\rho\), the exterior estimate also gives \(\|w\|_2\to0\). This contradicts the normalization. Thus \(\phi\ne0\).

\proofstep{The boundary condition from the mass identity.}
First, \(w\to w_*\) strongly in \(L^2(\R^3)\). Indeed, for \(0<\rho<1\) the normalization gives
\[
 \int_{B_\rho}|w|^2\le4\pi\int_0^\rho \frac{r^2}{(k+r)^2}\,dr\le4\pi\rho .
\]
On \(\rho\le r\le 2L\) we have uniform convergence, and the preceding exterior estimate controls \(r>2L\). Letting \(\mu\to\infty\), then \(\rho\downarrow0\) and \(L\to\infty\), proves the assertion.
In \eqref{eq:subtract} the left side tends to \(2\int_{\R^3}F w_*\). The right side converges by the strong \(L^m\) limits of \(g\) and \(f_i^p\). Dividing by \(8\pi\) gives
\[
 \int_0^\infty y\phi\,dr=\theta p\,D_1,\quad
 D_1=\tau_*\int_0^\infty P_F F^{p-2}y\phi\,dr.
\]
Since \(2\theta p=3+\alpha-p\), this is \eqref{eq:trace-mass}. To verify \eqref{eq:trace-tests}, put \(b=p-1\), \(A=(2+\alpha)/(2b)\), \(Z=(A-1)y+ry'\) and \(V_F=\tau_*P_FF^{p-2}\). The symmetric form of \eqref{eq:linhalf} is
\[
 \mathcal Q(h,j)=(h,j)_H-b\int_0^\infty V_F hj\,dr
   -\frac{p\tau_*}{4\pi}\B(F^{p-1}h/r,F^{p-1}j/r).
\]
As \(2<mp<3\), the embedding used in the proof of Theorem~\ref{thm:half} and the HLS inequality give continuity of the form. In particular,
\[
 \|F^{p-1}j/r\|_m\le\|F\|_{mp}^{p-1}\|j/r\|_{mp},\qquad
 F^{p-1}w_*\in L^m .
\]
Apply \eqref{eq:trace-ibp} to the interior equation. By the preceding \(L^m\) bounds and the HLS inequality, the nonlocal pairing converges as \(\epsilon\downarrow0\). Since \(\phi''\in L^1(0,1)\), the boundary term tends to \(\phi'(0)\psi(0)\). Density of \(C_c^\infty([0,\infty))\) in \(H^1(0,\infty)\) now gives the first identity in \eqref{eq:trace-tests}, with \(\phi'(0)\) still unknown.
As in Section~\ref{sec:neumann}, \(y,Z\in H\), \(y'(0)=Z'(0)=0\), and
\[
 \mathcal L_*y=-2bV_Fy,\qquad \mathcal L_*Z=-2y .
\]
Testing by \(\phi\) gives the remaining identities in \eqref{eq:trace-tests}. The cut-off errors at infinity vanish by the \(H^1\) tails. Section~\ref{sec:trace-recovery} now gives \(D_1=\phi'(0)=0\). The rescaling \(Y=\tau_*^{1/(2p-2)}y\) leaves the linearized operator unchanged. Hence \(\phi\in\ker\mathcal L_Y=\{0\}\) by Theorem~\ref{thm:half}, a contradiction. Existence follows from Theorem~\ref{thm:main} and Section~\ref{sec:classes}.
\end{proof}

\subsubsection{Subquadratic Neumann profiles}\label{sec:singular}
The subquadratic part of the range below \(p_0\) needed for Theorem~\ref{thm:count} is
\begin{equation}\label{sp:strip}
 N=3,\qquad 0<\alpha<2,\qquad
 1+\alpha/2\le p<\min\{2,p_0\}.
\end{equation}
In Section~\ref{sec:singular} set \(b=p-1\) and \(c_\alpha=A_\alpha(3)\), so that \(I_\alpha(x)=c_\alpha|x|^{\alpha-3}\). Thus \(0<b<1\), \(\alpha\le 2b\) and \(0\le 2b-\alpha<1\). The limit in Lemma~\ref{lem:outer}, after a constant rescaling of its amplitude, satisfies
\begin{equation}\label{sp:pole}
 -Y''+Y=VY,\qquad U(r)=Y(r)/r,\qquad V=(I_\alpha*U^p)U^{p-2},
 \qquad Y'(0)=0.
\end{equation}
Here \(Y=\tau_*^{1/(2p-2)}y>0\), \(Y\in H^1(0,\infty)\), is the Neumann profile introduced in Section~\ref{sec:half}. To treat the pole, we adapt the weighted comparison and the spectral argument of \ref{sec:pureproof} to the measure \(Y^2\,dr\).

\begin{theorem}[The subquadratic Neumann profile]\label{sp:new}
Assume \eqref{sp:strip}. Then \eqref{sp:pole} has exactly one positive solution. Its Neumann linearization has trivial kernel and Morse index one. With \(t=r^2/2\), we have
\[
 Y'(r)<0,\qquad \partial_t^2\log Y>0,\qquad
 \frac{\int_0^R VY^2\,dr}{\int_0^R Y^2\,dr}>V(R)
 \quad(r,R>0).
\]
\end{theorem}

We first establish convexity of \(\log U\) in \(r^2/2\) and use it to exclude a first stationary point of \(Y\). Convexity of \(\log Y\) then yields the strict average inequality.

\minorheading{The pole and the logarithmic radius}\label{sp:log}
\proofstep{A comparison at stationary points.}
We first record the estimate from convexity of \(\log U\) in \(r^2\),
\begin{equation}\label{sp:gauss}
 Y'(R)=0\quad\Rightarrow\quad
 \frac{Y(Rt)}{Y(R)}\ge t\exp((1-t^2)/2)\quad(t>0).
\end{equation}
Indeed, the slope of \(\log U\) in \(r^2/2\) at \(R\) is \(-R^{-2}\). Apply the supporting line inequality. We give the details of convexity below because \(V\) can be unbounded at the pole.

Write \(H=H^1(0,\infty)\) and \(A_0=I_\alpha*U^p\). Since \(2<s=6p/(3+\alpha)<3\), the two endpoint estimates in the proof of Theorem~\ref{thm:half} apply without change. Thus \(h\mapsto h/r\) is compact from \(H\) to \(L^s(\R^3)\).
For \(r=|x|\le1/2\), \(U(y)\lesssim |y|^{-1}\) near zero. Hence
\[
 \int_{|y|\le2r}|x-y|^{\alpha-3}U(y)^p\,dy\lesssim r^{\alpha-p},
 \qquad
 \int_{2r<|y|<1}|x-y|^{\alpha-3}U(y)^p\,dy
 \lesssim\int_{2r}^1 s^{\alpha-p-1}\,ds .
\]
The first bound follows by scaling, since the two singularities in the scaled integral are separated and \(p<3\). On \(|y|\ge1\) use \(U^p\in L^{6/(3+\alpha)}\) and \(|y|^{\alpha-3}\in L^{6/(3-\alpha)}(\R^3\setminus B_1)\). Thus
\[
 A_0(r)\lesssim1+|\log r|+r^{\alpha-p}\qquad(0<r\le1).
\]
The Neumann Green formula gives \(Y(0)>0\), \(|Y'|\le Y\). Hence
\[
 V(r)\lesssim r^{\alpha-2b}+r^{1-b}(1+|\log r|),\qquad
 \alpha-2b>-1 \quad\Longrightarrow\quad V\in L^1(0,1).
\]
Since \(Y'(0)=0\) and \(Y''=(1-V)Y\),
\[
 |Y'(r)|\lesssim r+r^{1+\alpha-2b}+r^{2-b}(1+|\log r|)=o(1),
 \qquad rY''(r)=o(1)\quad(r\downarrow0).
\]
In particular the test \(rY'\) has zero derivative trace.

Use the moving planes argument for the pole in the proof of Theorem~\ref{thm:half}, with the same half-space \(\Sigma_l\) and \(E=\{U>U_l\}\cap\Sigma_l\). The reflected pole again lies outside the support of \(w=(U-U_l)_+\) extended by zero. Since \(b=p-1<1\), split the difference at the smaller profile,
\[
 A_l(U^b-U_l^b)+(A_0-A_l)U^b,\qquad A_l(x)=A_0(x^l).
\]
By concavity, the positive solution inequality for \(U_l\) and the reflected kernel estimate,
\[
 \int_E A_l(U^b-U_l^b)w\le b\|w\|_{H^1}^2,\qquad
 \int_E(A_0-A_l)U^b w\le C\|U\|_{L^s(E)}^{2b}\|w\|_{H^1}^2 .
\]
Thus \(C\|U\|_{L^s(E)}^{2b}<1-b\) implies \(w=0\). The same strict comparison and continuation up to \(l=0\) prove that \(U,A_0\) are strictly decreasing.

At infinity, monotonicity gives \(r^3 U(r)^2\lesssim\int_0^r U(s)^2s^2\,ds\), so \(U(r)=O(r^{-3/2})\). Suppose \(U(r)=O(r^{-l})\) as \(r\to\infty\), with \(l\ge3/2\). Then \(pl>\alpha\), and splitting at \(r/2\) and \(2r\) gives, for \(r=|x|>2\),
\begin{align*}
 \int_{|y|<r/2}|x-y|^{\alpha-3}U(y)^p\,dy
 &\lesssim r^{\alpha-3}\left(1+\int_1^{r/2} s^{2-pl}\,ds\right),\\
 \int_{r/2\le|y|\le2r}|x-y|^{\alpha-3}U(y)^p\,dy
 &\lesssim r^{-pl}\int_{|z|\le3r}|z|^{\alpha-3}\,dz\lesssim r^{\alpha-pl},\\
 \int_{|y|>2r}|x-y|^{\alpha-3}U(y)^p\,dy
 &\lesssim\int_{2r}^\infty s^{\alpha-pl-1}\,ds\lesssim r^{\alpha-pl}.
\end{align*}
Consequently, with \(T(l)=bl+\min\{pl,3\}-\alpha\),
\[
 A_0(r)U(r)^b\lesssim r^{-T(l)}(1+\mathbf1_{\{pl=3\}}\log r).
\]
Since \(-Y''+Y=rA_0U^b\), use the Neumann kernel
\(\tfrac12(e^{-|r-s|}+e^{-r-s})\). The part \(s<r/2\) is exponentially small by the pole bound and the polynomial bound above. On \(s\ge r/2\) the kernel has bounded integral and \(T(l)>1\). Thus \(U(r)=O(r^{-l'})\) as \(r\to\infty\) for every \(l'<T(l)\).
Now
\[
 T(l)-l=
 \begin{cases}
  2bl-\alpha\ge3b-\alpha>0,&pl\le3,\\
  (1-b)(k-l),&pl>3,
 \end{cases}
 \qquad k=\frac{3-\alpha}{1-b}>3 .
\]
Choosing \(l'=(l+T(l))/2\) first gives \(pl>3\) in finitely many steps and then gives every exponent below \(k\). In particular \(U^p\in L^1\). For one such \(l\) with \(pl>3\), the last two parts of the split are \(o(r^{\alpha-3})\). In the first part the rescaled kernel is bounded by \(2^{3-\alpha}\) and converges pointwise to one. Hence
\[
 \lim_{r\to\infty}r^{3-\alpha}A_0(r)=c_\alpha\int_{\R^3}U^p.
\]
Comparison in
\[
 (-\Delta+1-b)U^{1-b}\ge(1-b)A_0,\qquad
 (-\Delta+1-b)U\le(1-b)A_0^{1/(1-b)}
\]
gives the sharp constant. Indeed, set \(d=1-b\), \(C_0=c_\alpha\int U^p\). For any \(\lambda>0\),
\[
 (-\Delta+d)r^{-\lambda}=(d+O(r^{-2}))r^{-\lambda}\qquad(r\to\infty).
\]
Thus for fixed \(0<\epsilon<1\) and large \(R\), the first inequality admits the lower comparison \((1-\epsilon)C_0r^{\alpha-3}\) and the second admits the upper comparison \((1+\epsilon)C_0^{1/d}r^{-k}\). Use the exponential boundary corrections from the proof of \eqref{tail} at \(R\). Both comparisons take place outside \(B_R\), away from the pole. Hence
\[
 (1-\epsilon)C_0\le\liminf_{r\to\infty}r^{3-\alpha}U(r)^d
 \le\limsup_{r\to\infty}r^{3-\alpha}U(r)^d\le(1+\epsilon)^d C_0 .
\]
Letting \(\epsilon\downarrow0\) gives \(U(r)^{1-b}/A_0(r)\to1\) as \(r\to\infty\). In particular \(V\) is bounded on each exterior interval. On exterior unit balls \(|\nabla U|+|U''|\le C U\) by the radial equation and the Green bound. On annuli smoothness follows by local elliptic regularity and splitting off the far part of the convolution.

We adapt Lemma~\ref{heat} and Proposition~\ref{conv} to the pole. With \(t=r^2/2\) write \(D=\partial_t\) and \(H_-(F)=(-F D^2\log F)_+\). We claim that
\begin{equation}\label{sp:conv}
 D^2\log U\ge0,\qquad |rU'(r)|\le C U(r/2).
\end{equation}
Here \(C\) is an absolute constant.

In fact, since \(U(r)=Y(r)/r\), \(r^2Y''(r)/Y(r)\to0\) and \(rY'(r)/Y(r)\to0\) as \(r\downarrow0\), we obtain
\[
 D^2\log U=D^2\log Y-D^2\log r=2r^{-4}+o(r^{-4})>0
 \qquad(r\downarrow0).
\] This allows the use of the heat comparison
\[
 H_-(A_0)\le I_\alpha^{(7)}*H_-(U^p)=p I_\alpha^{(7)}*(U^{p-1}H_-(U)),
\]
where the superscript denotes dimension. To apply Lemma~\ref{heat} at the pole, put \(F=U^p\) and \(\ell=\log F\). Choose \(t_0>0\) so that \(\ell''\ge0\) on \((0,t_0]\). Take a smooth \(0\le\chi\le1\) equal to zero near zero and one near one. For \(0\le t<t_0\) set
\[
 \log F_{t_0}(t)=\ell(t_0)+(t-t_0)\ell'(t_0)
       +\int_t^{t_0}(s-t)\chi(s/t_0)\ell''(s)\,ds .
\]
Keep \(F_{t_0}=F\) for \(t\ge t_0\). The two expressions agree near \(t_0\). Since the new second derivative lies between \(0\) and \(\ell''\), the continuation is convex in the logarithm, is decreasing and lies below \(F\). In particular
\[
 0<F_{t_0}\le F,\qquad
 H_-(F_{t_0})=H_-(F).
\]
For fixed \(t_0\) the regularized density has the required smoothness at zero and relative derivative bounds at infinity. Arguing as in the proof of Lemma~\ref{heat}, we can show that
\[
 H_-(I_\alpha*F_{t_0})\le I_\alpha^{(7)}*H_-(F).
\]
Let \(K\) be a compact annulus. For \(t_0\) small, \(K\) is separated from the support of \(F-F_{t_0}\). Thus
\[
 \|I_\alpha*(F-F_{t_0})\|_{C^2(K)}
 \le C_K\int_{|y|<\sqrt{2t_0}}U^p\,dy=o(1)\quad(t_0\downarrow0)
\]
since \(p<3\). This proves the comparison on every such \(K\).

Set \(h=H_-(U)\). With \(G=A_0 U^b\) and \(W=U D^2\log U\), differentiation gives
\[
 (1-\Delta_7)W=G D^2\log G+G(D\log G-D\log U)^2+4(D\log U)W+4tW^2/U.
\]
Consequently \((1-\Delta_7)h\le b Vh+pU^b I_\alpha^{(7)}*(U^b h)\). Under the map \(h\mapsto r^2 h\) this is the radial inequality in angular degree two, by the heat identity for solid harmonics. Testing by cut-offs of \(h\) gives a nonpositive degree-two form at \(r^2h\). Indeed, \(h\) vanishes near zero and \(r^2h(r)=O(U(r))\) at infinity. The Riesz pairing is finite by the Hardy--Littlewood--Sobolev inequality, and the cut-off error tends to zero.

For the reverse inequality put \(v=-U'\). By radial monotonicity,
\(v\ge0\) and \(v\not\equiv0\). Differentiation on annuli gives the
degree-one equation
\[
 -v''-\frac2r v'+\left(1+\frac2{r^2}\right)v
 =bVv+pU^b\int_0^\infty K_1(r,s)U(s)^b v(s)s^2\,ds .
\]
Here \(K_1\) is the degree-one kernel defined below. For \(r\) in a
fixed compact annulus the density at \(s=0\) is \(O(s^{1-p})\),
which is integrable since \(p<2\). The inner boundary term vanishes
because \(s^2U(s)^p=O(s^{2-p})\to0\) as \(s\downarrow0\).
Since \(K_1(r,s)>0\) for \(r\ne s\), the integral is strictly positive.
An interior zero of \(v\) would be a minimum with \(v'=0\) and
\(v''\ge0\), contradicting the equation. Thus \(v>0\) on \((0,\infty)\). Testing with the square of an annular test function divided by \(v\) and symmetrizing the nonlocal term gives a nonnegative degree-one form.
More explicitly, for an annular radial coefficient \(\zeta\) put \(q=\zeta/v\) on its support and \(q=0\) elsewhere, \(d\lambda(r)=r^2dr\). Let \(K_j\) denote the radial kernel acting on the coefficient of a normalized spherical harmonic of degree \(j\), and let \(\mathcal Q_j\) be the corresponding form. The positive solution identity reads
\[
 \mathcal Q_1(\zeta)
 =\int v^2|q'|^2\,d\lambda
 +\frac p2\iint K_1(r,s)(U^bv)(r)(U^bv)(s)
 (q(r)-q(s))^2\,d\lambda(r)d\lambda(s)\ge0 .
\]
Only the quotient on the support of \(\zeta\) is needed in the test. Thus no global finite-energy assumption on the singular function \(v\) enters this identity.

For \(r\ne s\) we have \(0<K_2(r,s)<K_1(r,s)\). Indeed, in the heat representation the coefficients have a common positive factor, and integration by parts gives, for \(c>0\),
\[
 \int_{-1}^1 e^{cx}P_1(x)\,dx=\frac c2\int_{-1}^1e^{cx}(1-x^2)\,dx,\qquad
 \int_{-1}^1 e^{cx}P_2(x)\,dx=\frac c2\int_{-1}^1e^{cx}x(1-x^2)\,dx.
\]
The second integral on the right is positive by pairing \(x\) with \(-x\), and strictly smaller than the first. The increase of the centrifugal term is \((6-2)/r^2=4/r^2\). Thus the degree-two form dominates the degree-one form of the absolute value plus the strictly positive centrifugal difference. In particular \(\mathcal Q_2(\zeta)\ge\mathcal Q_1(|\zeta|)+4\int\zeta^2\,dr\). Apply this to the nonnegative cut-offs of \(r^2h\) used above. Their degree-two forms have nonpositive upper limit, so Fatou's lemma gives \(\int r^4 h^2\,dr=0\). Thus \(h=0\), so \(D^2\log U\ge0\). Since \(U\) is decreasing, the secant inequality for \(\log U\) between \(t=r^2/8\) and \(t=r^2/2\) gives
\[
 0\le-\frac{rU'(r)}{U(r)}
 \le\frac83\log\frac{U(r/2)}{U(r)}
 \le\frac83\frac{U(r/2)}{U(r)}.
\]
Multiplying by \(U(r)\) gives the second estimate. The claim is proved.

\proofstep{Angular integration.}
Suppose \(\alpha\le2b\). In particular \(\alpha<2\). Write
\[
 a=1-\alpha/2,\qquad p_*=2-a,\qquad c=p-p_*,\qquad C_\alpha=4\pi c_\alpha.
\]
Thus \(0<a<1\) and \(0\le c<\min\{a,1/2\}\). Let
\[
 G(t)=\frac12\int_{-1}^1(1+t^2-2tx)^{-(1+2a)/2}\,dx.
\]
Then \(G(1/t)=t^{1+2a}G(t)\) and
\[
 G(t)=\sum_{j\ge0}g_j t^{2j}\quad(0<t<1),\qquad
 g_0=1,\qquad g_j=\prod_{n=2}^{2j+1}\frac{n-\alpha}{n}\quad(j\ge1).
\]
These follow by integration and the binomial formula, taking the limit at \(\alpha=1\). In particular \(0<g_j\le g_1=a(1+2a)/3\) for \(j\ge1\). Put \(d_j=a+2j\) and
\[
 \mathcal K F(x)=\sum_{j\ge0}g_j\int_0^\infty
 [e^{-d_j u}F(x+u)+e^{-(d_j+1)u}F(x-u)]\,du.
\]
Its row integral is
\begin{equation}\label{sp:row}
 D_0=\sum_{j\ge0}g_j\left(\frac1{d_j}+\frac1{d_j+1}\right)
 =\int_0^\infty t^a G(t)\,dt
 =\frac{1}{2(1-a)}\int_0^1[t(1-t)]^{a-1}\,dt.
\end{equation}
Indeed, the middle integral equals \((4\pi)^{-1}\int_{\R^3}|\mathbf{e}_1-y|^{-1-2a}|y|^{a-2}\,dy\). Represent the two powers by gamma integrals in their squared distances, integrate the Gaussian in \(y\) and change the two positive variables to their sum and the first divided by the sum. This gives
\[
 \frac{\sqrt\pi\,\Gamma(1-a)\Gamma((1+a)/2)\Gamma(a/2)}
 {4\Gamma(1/2+a)\Gamma(1-a/2)\Gamma((3-a)/2)}.
\]
The duplication formula gives \eqref{sp:row}. Since \([t(1-t)]^{a-1}\ge t^{a-1}+(1-t)^{a-1}-1\), we have
\begin{equation}\label{sp:Dl}
 D_0\ge\frac1a+\frac1{2(1-a)}.
\end{equation}
For \(R>0\) set \(F(x)=e^{-cx}(Y(Re^x)/Y(R))^p\). Changing the integration radius to \(Re^{x+u}\) yields
\begin{equation}\label{sp:change}
 B_Y(Re^x)=C_\alpha R^{-2c}Y(R)^p e^{-cx}\mathcal K F(x),\qquad
 B_Y(r)=r^{1-b}A_0(r)=V(r)Y(r)^{1-b}.
\end{equation}
In fact \(B_Y(r)=C_\alpha r^{-2c}\int_0^\infty t^{a-c}G(t)Y(rt)^p\,dt\). The factor \(e^{-cx}\) in \(F\) leaves the two rates \(d_j\) and \(d_j+1\) independent of \(p\).

\minorheading{An identity across a splitting radius}
\proofstep{A positive quadratic form.}
Let \(\mathcal K_d\) be the single operator with rates \(d,d+1\) in the definition of \(\mathcal K\), without its coefficient. For bounded locally absolutely continuous \(H\) with \(H'\in L^1(\R)\cap L^2(\R)\) set
\[
 E_d(H)=\int_{\R}H'\left[\mathcal K_d H-
 \left(\frac1d+\frac1{d+1}\right)H\right]dx.
\]
Then
\begin{equation}\label{sp:pos}
 E_d(H)=(2d+1)\int_{\R}
 \left|\int_0^\infty (e^{-du}-e^{-(d+1)u})H'(x+u)\,du\right|^2 dx.
\end{equation}
Indeed, insert the integral of \(H'\) between the two arguments. The correlation \(\int H'(x)H'(x+u)\,dx\) has weight \(e^{-du}/d-e^{-(d+1)u}/(d+1)\) for \(u>0\). We apply Plancherel to \(H'\in L^2(\R)\), since \(H\) itself need not be square integrable. The corresponding multiplier is
\[
 \frac1{d^2+\xi^2}-\frac1{(d+1)^2+\xi^2}
 =\frac{2d+1}{(d^2+\xi^2)((d+1)^2+\xi^2)}.
\]
This is \(2d+1\) times the squared modulus of
\((d-i\xi)^{-1}-(d+1-i\xi)^{-1}\), the multiplier of the one-sided convolution in \eqref{sp:pos}.
This proves \eqref{sp:pos}, with strict positivity unless \(H\) is constant. The sums with weights \(g_j\) converge by \eqref{sp:row} and the bounds on \(H,H'\).

\proofstep{Initial decrease.}
If \(c>0\), dominated convergence in the radial formula for \(B_Y\) gives
\[
 r^{2c}V(r)\to C_\alpha Y(0)^{2b}\int_0^\infty t^{a-c}G(t)\,dt>0\quad(r\downarrow0).
\]
Here \(a>c\), and \(G\) is integrable near one. Thus \(Y''<0\) initially. If \(c=0\), take \(H(x)=(Y(e^x)/Y(0))^p\). The pole estimates, the bound on \(Y'\) and the fixed-parameter decay in Section~\ref{sp:log} give \(H'\in L^1\cap L^2\), \(H(-\infty)=1\), \(H(+\infty)=0\). Multiply \eqref{sp:pole} by \(pY'\) and integrate over the whole half-line. The term in \(|Y'|^2\) vanishes at the two ends. By \eqref{sp:change} and \eqref{sp:pos},
\[
 -\frac{p}{2C_\alpha Y(0)^{2b}}=\int_{\R} H'\mathcal K H\,dx
 =-\frac{D_0}{2}+\sum_{j\ge0}g_j E_{d_j}(H)>-\frac{D_0}{2}.
\]
Therefore \(V(0)=C_\alpha D_0Y(0)^{2b}>p\) and \(Y''(0)<0\). This proves \(Y'(r)<0\) near zero in both cases.

\proofstep{A necessary inequality at a first stationary point.}
If \(Y'\) vanishes, take its first zero \(R>0\). Then \(Y''(R)\ge0\) and \(V(R)\le1\). With \(F\) as in \eqref{sp:change}, \(F(0)=1\) and \(F(x)\ge1\) for \(x\le0\). Set \(H=F\) on \([0,\infty)\) and \(H=1\) on \((-\infty,0)\). For each \(d=d_j\) put
\[
 P_j=\int_0^\infty e^{-(d+1)u}(F(-u)-1)\,du,\qquad
 q_j=d\int_0^\infty e^{-du}(1-F(u))\,du,
\]
\[
 l_j=(d+1)\int_0^\infty e^{-(d+1)u}(1-F(u))\,du.
\]
In particular \(P_j\ge0\). Writing \(Z=C_\alpha R^{-2c}Y(R)^{2b}\), we obtain
\begin{equation}\label{sp:valley}
 Z^{-1}\ge \mathcal K F(0)=D_0+\sum_j g_j(P_j-q_j/d_j).
\end{equation}
Testing \eqref{sp:pole} by \(pY'\) now on \((R,\infty)\) gives
\[
 -\frac{p}{2Z}=\int_0^\infty (F'+cF)\mathcal K F\,dx
 \ge-\frac{D_0}{2}+\sum_j g_j(E_{d_j}(H)-P_j l_j).
\]
Indeed, for \(x\ge0\) the omitted past contributes \(P_j e^{-(d_j+1)x}\), whose pairing with \(F'\) is \(-P_j l_j\). The term containing \(cF\) is nonnegative. Multiplying by \(-2\) reverses the preceding inequality. Hence \eqref{sp:valley} gives
\[
 pD_0+p\sum_jg_j(P_j-q_j/d_j)\le \frac pZ
 \le D_0-2\sum_jg_j(E_{d_j}(H)-P_j l_j).
\]
We have used \(F(x)\ge1\) only for \(x\le0\). Neither \(q_j\) nor \(l_j\) is assumed nonnegative. Rearranging gives
\begin{equation}\label{sp:necessary}
 bD_0+\sum_j g_j\left(2E_{d_j}(H)+(p-2l_j)P_j-\frac p{d_j}q_j\right)\le0.
\end{equation}
For the leading coefficient we retain the part \(x<0\) of \eqref{sp:pos}. There the inner integral equals \(-q_0 e^{ax}+l_0 e^{(a+1)x}\). Hence
\begin{equation}\label{sp:retained}
 2E_a(H)\ge\frac{2a+1}{a}q_0^2-4q_0 l_0+\frac{2a+1}{a+1}l_0^2.
\end{equation}
All terms are finite. On the left, \(F(-u)\le C e^{cu}\) with \(c<a\). On the right, \(F\) and its derivative decay exponentially in \(x\) by Section~\ref{sp:log}.

\minorheading{Exclusion of the first stationary point}
\proofstep{A bound for the interaction across the cut.}
By \eqref{sp:gauss}, with \(0<t<1\),
\[
 F(-\log t)\ge t^c h(t)^p,\qquad h(t)=t^{-1}\exp((1-t^{-2})/2).
\]
The lower bound increases to one. As \(d_j\ge a\), integration against \((d_j+1)t^{d_j}\,dt\) gives
\[
 1-l_j\ge B_p=(1+a)\int_0^1 t^{a+c}h(t)^p\,dt
 =\frac{1+a}2\int_0^\infty e^{-pv/2}(1+v)^{-a-1/2}\,dv.
\]
The last substitution is \(v=t^{-2}-1\). By \(\log(1+v)\le\log2+(v-1)/2\) we have
\[
 B_p\ge\frac{1+a}{p+a+1/2}\left(\frac{e^{1/2}}{2}\right)^{a+1/2}.
\]
The right side minus \((2-p)/2\) is increasing in \(p\ge p_*\) since its derivative is at least \(1/2-2/(5/2)^2>0\). Evaluating at \(p_*\) gives
\begin{equation}\label{sp:margin}
 p/2-l_j\ge B_p-(2-p)/2\ge m_0,\qquad
 m_0=\frac7{24}(1+a)-\frac a2>0.
\end{equation}
Here \((2/5)(e^{1/2}/2)^{3/2}>7/24\), as follows from \(e^{1/2}>13/8\) by the exponential series. Hence every term \((p-2l_j)P_j\) in \eqref{sp:necessary} is nonnegative.

\proofstep{The leading exponential.}
Put \(D_1=1/a+1/(1+a)\) and \(D_2=D_0-D_1\). For \(m=p/2-l_0\ge m_0\), minimize the quadratic polynomial in \(q_0\) given by \eqref{sp:retained}. This yields
\begin{equation}\label{sp:zeroth}
 2E_a(H)-\frac pa q_0
 \ge-\frac{p^2}4 D_1+\frac{p m}{1+a}+\frac{m^2}{(2a+1)(1+a)}
 \ge-\frac{p^2}4 D_1+\frac{p m_0}{1+a}.
\end{equation}

\proofstep{The remaining exponentials.}
For \(j\ge1\), \(1-t^c h^p\le p(1-h)+c(-\log t)\) on \((0,1)\). Consequently
\[
 \sum_{j\ge1}g_j q_j/d_j\le p E+c J,\qquad
 E=\int_0^1 t^{a-1}(G(t)-1)(1-h(t))\,dt,\quad
 J=\sum_{j\ge1}g_j/d_j^2.
\]
We have \(J\le3D_2/10\). In fact \((d+1)/(d(2d+1))\le3/10\) for \(d\ge2\). For \(E\) we use a sharper bound on \(h\). Since
\[
 \frac{h'(t)}{1-t}=(t^{-4}+t^{-3})e^{(1-t^{-2})/2}
 \le16 e^{-3/2}+3\sqrt3 e^{-1}<28/5,
\]
integration gives \(1-h(t)\le(14/5)(1-t)^2\). The maxima of the two summands occur at \(t=1/2\) and \(t=1/\sqrt3\) respectively. The last strict bound follows from \(e>27/10\), \(\sqrt e>13/8\) and \(\sqrt3<7/4\). Using \(G(t)-1\le g_1 t^2/(1-t^2)\) and \(1/(1+t)\le1-t/2-t(1-t)/4\) yields
\[
 E\le\frac{14}5g_1\int_0^1 t^{a+1}(1-t)(1-t/2-t(1-t)/4)\,dt
 =\frac{7a(1+2a)(a^2+10a+28)}{15(a+2)(a+3)(a+4)(a+5)}.
\]
In particular
\begin{equation}\label{sp:angular}
 p_* E<\frac7{24}-\frac1{4(1+a)}.
\end{equation}
For a direct verification, subtract \(p_*=2-a\) times the rational bound from the right side. Multiply by \(120(1+a)(a+2)(a+3)(a+4)(a+5)\). At \(a=x/(1+x)\) the product, multiplied by \((1+x)^6\), equals
\[
 600+5434x+14955x^2+15555x^3+5066x^4+816x^5+1296x^6>0.
\]
We also have \(E<a/6\). Indeed, dropping the last term in the bound for \(1/(1+t)\) gives \(E\le 7a(1+2a)(a+6)/(15(a+2)(a+3)(a+4))\). The strict inequality follows from \(5a^3+17a^2-52a+36>0\) by decrease on \([0,1]\) and evaluation at one.

\proofstep{Strict sign at the first stationary point.}
By \eqref{sp:margin}, \eqref{sp:zeroth} and the preceding bounds, the left side of \eqref{sp:necessary} is at least
\begin{equation}\label{sp:lower}
 L(p)=bD_0-\frac{p^2}4D_1+\frac{p m_0}{1+a}
       -p^2 E-\frac{3pc}{10}D_2.
\end{equation}
At \(p=p_*\), \(b=1-a\), \(c=0\). By \eqref{sp:Dl} and \eqref{sp:angular},
\[
 L(p_*)\ge p_*\left(\frac7{24}-\frac1{4(1+a)}-p_* E\right)>0.
\]
For \(p>p_*\), use \(D_0=D_1+D_2\), \(p+p_*\le4-a\) and \(E<a/6\). Then
\[
 \frac{L(p)-L(p_*)}{c}\ge
 \frac{aD_1}{4}+\frac25 D_2-\frac{(4-a)a}{6}.
\]
If \(0<a\le1/2\), then \(aD_1/4=(1+2a)/(4(1+a))>(4-a)a/6\), since \(3-2a-6a^2+2a^3>0\). If \(1/2\le a\le2/3\), then \(aD_1/4\ge1/3\) and \(D_2\ge1/(2(1-a))-1/(1+a)\ge1/3\) by \eqref{sp:Dl}, while \((4-a)a/6\le10/27\). If \(2/3\le a<1\), then \(D_2\ge9/10\) and the last term is at most \(1/2\) in absolute value. This proves \(L(p)>0\) and contradicts \eqref{sp:necessary}. Thus \(Y'(r)<0\) for every \(r>0\) when \(\alpha\le2b\).

\minorheading{Curvature and the strict average inequality}
Let \(\delta=2b-\alpha\in[0,1)\) and \(d=1-b\). Write a dot for \(r\partial_r\) and put
\[
 X=-\dot Y/Y,\qquad H=\dot X-2X=-r^4\partial_t^2\log Y,\qquad
 Q=-Y''/Y=V-1,\qquad t=r^2/2.
\]
Here \(H\) denotes a function. We write \(\mathcal H=H^1(0,\infty)\) for the space. The preceding estimates give
\[
 X(r)>0,\qquad H(r)\le 2,\qquad
 U(r)=C r^{-k}(1+o(1))\quad(r\to\infty),\qquad k=(3-\alpha)/d>3.
\]
Indeed, \(\partial_t^2\log U\ge0\) and \(\partial_t^2\log r=-2/r^4\) imply the bound on \(H\). For clarity, the power asymptotic gives \(X(r)\to k-1\) by convexity. In fact for \(L(t)=\log U(\sqrt{2t})\), the slopes on \([t/\lambda,t]\) and \([t,\lambda t]\) bound \(L'(t)\) from below and above. Multiply by \(2t\), take \(t\to\infty\) and let \(\lambda\downarrow1\). This gives \(2tL'(t)\to-k\).

\proofstep{Two logarithmic derivatives.}
Use the probability average
\[
 P f(r)=\frac{I_\alpha*(U^p f)}{I_\alpha*U^p}(r)
 =\frac{\int_0^\infty w(s)Y(rs)^p f(rs)\,ds}
 {\int_0^\infty w(s)Y(rs)^p\,ds},\qquad w(s)=s^{2-p}G(s).
\]
The formula for \(V(r)\) is \(C_\alpha r^{-\delta}Y(r)^{-d}\int w(s)Y(rs)^p\,ds\). Thus with \(T=\dot V/V\),
\begin{equation}\label{sp:T-id}
 T=-\delta+dX-pPX,\qquad
 \dot T-2T=2\delta+dH-pPH+p^2\{P(X^2)-(PX)^2\}.
\end{equation}
The first derivative of \(PX\) is \(P\dot X-p\{P(X^2)-(PX)^2\}\). Both differentiations under the integral are valid on compact annuli. Indeed, \(X\) is bounded, \(\dot X(r)=O(1+r^2)\) as \(r\to\infty\), and \(pk>\alpha+2\) by \(k>3\) and \(\alpha<3b\). The angular singularity at one is integrable.

Direct differentiation gives
\begin{alignat}{2}
 \dot X&=X+X^2+r^2Q,
 &\qquad \ddot X&=(3+2X)\dot X-2X-2X^2+r^2\dot Q,\label{sp:xx}\\
 \dot H&=(1+2X)H+2X^2+r^2\dot Q,
 &\qquad \ddot H&=(5+2X)\dot H-4H+2H^2+r^2(\ddot Q-2\dot Q).\label{sp:hh}
\end{alignat}
At a positive local maximum of \(H/X\) write \(m=H/X\). There \(H=mX\), \(\dot H=m\dot X\), \(\ddot H\le m\ddot X\). Subtracting \(m\) times \eqref{sp:xx} from \eqref{sp:hh} yields
\begin{align}
 0&\ge 2m(\dot X-X+X^2)+2H^2
          + r^2(\ddot Q-(2+m)\dot Q),\label{sp:contact}\\
 \ddot Q-(2+m)\dot Q
 &=V\left[(2+m)\delta+pP(mX-H)+T^2
              +p^2\{P(X^2)-(PX)^2\}\right].\label{sp:mix}
\end{align}
Here \(m\) is held fixed inside \(P\). Since \(\dot X=(2+m)X\), the first term of \eqref{sp:contact} is strictly positive. In particular a positive global maximum is impossible.

\proofstep{The two ends.}
If \(\delta>0\), then \(V(r)\simeq c r^{-\delta}\) at zero for some \(c>0\). Integrating \(-Y''=QY\) from zero gives \(X(r)\simeq c r^{2-\delta}/(1-\delta)\) and \(H(r)/X(r)\to-\delta\). If \(\delta=0\), then \(V(0)>p\), so \(X(r)\simeq(V(0)-1)r^2\) and \(H(r)/X(r)\to0\). These conclusions use the first identity for \(\dot X\) and require no differentiated remainder.

Suppose \(M=\sup_{r>0} H(r)/X(r)>0\). It is finite by the two endpoint bounds. If the supremum is approached only at infinity, choose positive local maxima \(r_j\to\infty\) with \(m_j=H(r_j)/X(r_j)\to M\). To see this, every sufficiently late interval of logarithmic length one contains a point with \(H<0\). Otherwise \(\dot X\ge2X\) on such an interval, contradicting \(X(r)\to k-1>0\). Maximize between two such points on opposite sides of each member of a maximizing sequence. Fix a compact radial interval \(I\) on which \(MX-H\ge c>0\). Then
\[
 P\mathbf1_I(r)\longrightarrow
 \frac{\int_{|x|\in I}U(x)^p\,dx}{\int_{\R^3}U^p\,dx}>0\quad(r\to\infty),\qquad
 P(m_jX-H)(r_j)\ge cP\mathbf1_I(r_j)-(M-m_j)\|X\|_\infty.
\]
The first limit follows by the split at \(r/2,2r\) in Section~\ref{sp:log}. Thus the last expression is positive for large \(j\), contradicting \eqref{sp:contact}--\eqref{sp:mix}. Hence \(H\le0\). If \(H\) vanishes at an interior point, use \(m=0\) there. The term \(P(-H)\) is strictly positive since \(H\) cannot vanish identically. This proves \(H<0\).

\proofstep{The one-dimensional identity.}
Write \(\phi(r)=-Y'(r)/(rY(r))=X(r)/r^2\), \(dm=Y^2\,dr\), \(M_R=\int_0^R dm\). Then \(r\phi'(r)=H(r)/r^2<0\). Since
\[
 \int_0^R Q\,dm=\int_0^R |Y'|^2\,dr-Y(R)Y'(R),\quad
 2\int_0^R X\,dm=M_R-RY(R)^2,\quad Q(r)=\phi(r)+r\phi'(r)-r^2\phi(r)^2,
\]
we obtain
\begin{equation}\label{sp:avnew}
 \begin{aligned}
 \frac{\int_0^R Q\,dm}{M_R}-Q(R)
 &=-R\phi'(R)+\frac1{M_R}\int_0^R
 \bigl(X(s)/s-s\phi(R)\bigr)^2\,dm(s)\\
 &\quad+\frac{\phi(R)^2}{M_R}\int_0^R(R^2-s^2)\,dm(s)>0.
 \end{aligned}
\end{equation}
Adding one to \(Q\) leaves this difference unchanged. This proves the strict comparison for every \(R>0\), including the case \(\delta=0\).

\minorheading{The order on initial averages and uniqueness}
To pass from \eqref{sp:avnew} to the spectral assertion, set
\[
 d\nu=V\,dm,\quad F(R)=\nu(0,R),\quad
 \overline f(R)=F(R)^{-1}\int_0^R f\,d\nu,\qquad
 \mathcal C_\nu=\{f:\overline f\text{ is nonincreasing}\}.
\]
Averages below use \(\nu\) unless otherwise indicated. The condition is equivalent to \(f\le\bar f\) almost everywhere. For \(f,g\in L^2(\nu)\) we use \eqref{cov} with \(L=\infty\) and \(\rho=\nu\). For \(f\in L^1(\nu)\) and \(g\in L^\infty(\nu)\), the identity still holds if \((f-\bar f)(g-\bar g)\) has a fixed sign. Indeed, the signed extension in Lemma~\ref{coneone} applies to this finite measure, with \(|F\bar f\bar g|(r)\le\|g\|_\infty\int_0^r |f|\,d\nu\to0\) as \(r\downarrow0\). Jensen's inequality gives \(f^q\in\mathcal C_\nu\) for \(f\ge0\) in the cone, \(q\ge1\) and \(f^q\in L^1(\nu)\).

For \(h=Yf\) the equation, the Neumann condition and approximation give
\begin{equation}\label{sp:ground}
 \|h\|_{\mathcal H}^2=\int |f'|^2\,dm+\int f^2\,d\nu.
\end{equation}
Indeed, for \(h=Yf\) and \(k=Yj\) of compact support up to the endpoint,
\[
 (h,k)_{\mathcal H}-\int Vhk\,dr
 =\int f'j'Y^2\,dr+\big[YY'fj\big]_0^\infty
 =\int f'j'\,dm .
\]
The term at zero vanishes since \(Y'(0)=0\) and \(Y(0)>0\). To pass to general \(h\), choose \(h_n\in C_c^\infty([0,\infty))\) with \(h_n\to h\) in \(\mathcal H\), allowing arbitrary values at zero. With \(f_n=h_n/Y\) we have
\[
 \|f_n-f_l\|_{L^2(\nu)}^2+\|f_n'-f_l'\|_{L^2(m)}^2
 =\|h_n-h_l\|_{\mathcal H}^2\to0\quad(n,l\to\infty).
\]
Since \(Y\) has a positive minimum on every compact interval, the two limits are \(h/Y\) and \((h/Y)'\). This proves \eqref{sp:ground} including the free trace. In particular
\[
 (Y,Yf)_{\mathcal H}=\int f\,d\nu,\qquad
 \int Vh^2\,dr\le\|h\|_{\mathcal H}^2 .
\]
Testing with \(Y\) and \(rY'\) gives
\begin{equation}\label{sp:poisson}
 \frac{\int |Y'|^2}{\int Y^2}=\frac{3b-\alpha}{2+\alpha-b},
 \qquad V_*:=\frac{\int d\nu}{\int dm}=\frac{2p}{3+\alpha-p}.
\end{equation}
For the second test the interaction of \(Y(\lambda r)/r\) scales as \(\lambda^{2p-3-\alpha}\). Cutoffs are justified by the bounds in Section~\ref{sp:log}. If \(\alpha\le2b\), \eqref{sp:avnew} gives \(1/V>\overline{1/V}\). Here \(1/V\) is bounded. If \(f=\bar f\) almost everywhere, then \((\bar f)'=0\), so \(f\) is constant. Hence \eqref{cov} with \(L=\infty\), \(\rho=\nu\) and \(g=1/V\) implies
\begin{equation}\label{sp:masssign}
 V_*\int f\,dm<\int f\,d\nu
 \qquad(f\in L^1(\nu)\cap\mathcal C_\nu,\ f\text{ nonconstant}).
\end{equation}

\proofstep{Preservation by the potential.}
We keep the full-space pairing \(\mathcal B\) of Section~\ref{sec:scales} and use a separate symbol for the radial pairing on the half-line,
\[
 \mathcal B_3(g,j):=\frac{1}{4\pi}\mathcal B(g,j)
   =\frac{1}{4\pi}\int_{\R^3}(I_\alpha*g)j .
\]
Thus the normalized potential satisfies
\[
 Pf=\frac{I_\alpha*(U^p f)}{A_0},\qquad
 \int gPf\,d\nu=\mathcal B_3(U^p f,U^p g).
\]
Here \(d\nu=VY^2\,dr=A_0U^p r^2\,dr\). In particular \(P1=1\), and symmetry gives preservation of the mean and self-adjointness on \(L^2(\nu)\).
As in Lemmas~\ref{Pinv} and~\ref{coneone}, \(P\) preserves the order on initial averages for integrable inputs. We check the effect of the pole. In squared radii \(x,y\) the finite symmetric joint measure with marginal \(\nu\) and conditional law \(P\) has density proportional to
\[
 q(x)q(y)\int_0^{\min(x,y)}
 z^{(3-\alpha)/2-1}(x-z)^{a-1}(y-z)^{a-1}\,dz,\quad
 q(x)=U(\sqrt x)^p,\quad a=\alpha/2.
\]
This is \eqref{joint} with \(N=3\). It is integrable by the compact embedding in Section~\ref{sp:log} and the Hardy--Littlewood--Sobolev inequality. For \(z>0\) the conditional tail \(T(z)\) in Lemma~\ref{Pinv} is finite. The proof of \eqref{mixed} uses monotonicity of \(q\), total mass one after normalization, and the bound \(2/J(l)\) on the variation over \([l,L]\) with \(l>0\). None requires a bound for \(q\) at zero. Thus the rectangle argument and the \(L^1\) extension in Lemma~\ref{coneone} apply without change.

\proofstep{Maximization.}
Put \(u_h=h/r\). Let
\(\mathcal D(h)=\mathcal B_3(|u_h|^p,|u_h|^p)\). Maximize \(\mathcal D\) on the closed unit ball subject to \(h\ge0\) and \(h/Y\in\mathcal C_\nu\). The cone is weakly closed by \eqref{sp:ground}. Compactness from Section~\ref{sp:log} gives a maximizer \(v\) of norm one. Under \eqref{sp:strip}, we claim that a positive multiple of \(v\) solves the unconstrained Euler equation.

In fact, fix the first density \(u_v^p\) and maximize \(\mathcal B_3(u_v^p,|u_Z|^p)\) on the whole unit ball. A nonnegative maximizer \(Z\) satisfies
\[
 -Z''+Z=\kappa VY g (Z/Y)^b,\quad Z'(0)=0,\qquad
 g=P((v/Y)^p)\in\mathcal C_\nu,\quad \kappa>0.
\]
The source is integrable near zero since \(Z,v\) are bounded and the potential estimate of Section~\ref{sp:log} applies. The Green formula gives \(Z>0\) up to zero. Put \(w=Z/Y\) and \(J=Y^2 w'\). Then
\[
 J'=F'w^b(w^{1-b}-\kappa g),\qquad J(0)=J(\infty)=0.
\]
Indeed, \(J'\) is integrable by H\"older and \(\int g w^p\,d\nu<\infty\). The limit at infinity vanishes by \(\int J^2/Y^2<\infty\). At zero both Neumann traces vanish. Since
\[
 (Jw^{-b})'=F'(w^{1-b}-\kappa g)-bY^2w^{-b-1}(w')^2
 \le F'(w^{1-b}-\kappa g),
\]
integration from \(0\) to \(r\) and Jensen's inequality for the concave function \(s^{1-b}\) give
\[
 Jw^{-b}\le F\big((\bar w)^{1-b}-\kappa\bar g\big).
\]
If \(F(w-\bar w)>0\) on a component, its derivative \(Fw'\) is positive somewhere there since the left trace is zero. At that point \(J>0\), so the preceding inequality gives \((\bar w)^{1-b}>\kappa\bar g\). On the rest of the component \(\bar w\) increases and \(\bar g\) is nonincreasing. Since \(g\le\bar g\) almost everywhere,
\[
 w^{1-b}>(\bar w)^{1-b}>\kappa\bar g\ge\kappa g
 \quad\Longrightarrow\quad J'>0\quad\text{a.e.}
\]
Hence \(J\) stays positive and \(F(w-\bar w)\) keeps increasing. A finite right endpoint would force \(F(w-\bar w)=0\) there, whereas an infinite endpoint would contradict \(J(\infty)=0\). Thus \(Z/Y\in\mathcal C_\nu\), and \(Z\) is admissible for the original maximization. By maximality of \(Z\) for the frozen functional, the Cauchy--Schwarz inequality and maximality of \(v\), respectively,
\[
 \mathcal D(v)\le\mathcal B_3(u_v^p,u_Z^p)
 \le\sqrt{\mathcal D(v)\mathcal D(Z)}\le\mathcal D(v).
\]
Both ends coincide, so \(v\) also maximizes the frozen functional on the whole unit ball. Its Euler equation therefore holds without the constraint \(v/Y\in\mathcal C_\nu\). Testing by \(v\) and using \(\|v\|_{\mathcal H}=1\) shows that \(\mathcal D(v)^{-1/(2b)}v\) is a positive solution. The claim is proved.

Recall that \(\alpha\le2b\) by \eqref{sp:strip}. The norm ratio in \eqref{sp:poisson} applies also to \(v\) since it is invariant under multiplication by a positive constant. For \(v/Y\) nonconstant apply \eqref{sp:masssign} to \((v/Y)^2\) and use \eqref{sp:ground}. This gives
\[
 \|v\|_{\mathcal H}^2=V_*\int v^2<\int Vv^2\le\|v\|_{\mathcal H}^2.
\]
Thus \(v=Y/\|Y\|_{\mathcal H}\).

\proofstep{The spectral test.}
For quotient functions put
\[
 \mathfrak a(f,j)=\int f'j'\,dm+(1-b)\int fj\,d\nu,\qquad
 \mathfrak a(Rg,j)=\int gj\,d\nu.
\]
The Neumann linearized form is
\(\mathcal Q_Y(Yf)=\mathfrak a(f,f)-p\int fPf\,d\nu\).
By \eqref{sp:ground},
\[
 (1-b)\|Yf\|_{\mathcal H}^2\le\mathfrak a(f,f)\le\|Yf\|_{\mathcal H}^2 .
\]
Thus \(R\) is well defined on \(L^2(\nu)\). Since \(P1=1\) and \(P\) is symmetric,
\[
 (1-b)\int RPf\,d\nu=\int f\,d\nu,\qquad
 \mathfrak a(RPf,j)=\mathcal B_3(U^b u_{Yf},U^b u_{Yj}).
\]
The second identity gives symmetry and nonnegativity. For compactness suppose \(Yf_n\rightharpoonup0\) in \(\mathcal H\). With \(s=6p/(3+\alpha)\), \(q=s/p\), Section~\ref{sp:log} gives
\[
 u_{Yf_n}\longrightarrow0\ \text{in }L^s,\qquad
 \|U^b u_{Yf_n}\|_q\le\|U\|_s^b\|u_{Yf_n}\|_s\longrightarrow0 .
\]
Hence the HLS inequality implies
\[
 \sup_{\mathfrak a(j,j)\le1}|\mathfrak a(RPf_n,j)|
 \le C\|U^b u_{Yf_n}\|_q\longrightarrow0 .
\]
Thus \(RP\) is compact, self-adjoint and nonnegative on the invariant subspace \(\int f\,d\nu=0\).

Let \(g\) be bounded and \(f=Rg\). Testing with \((f-c)_+\) and \((-f-c)_+\), where \(c=\|g\|_\infty/(1-b)\), gives \(\|f\|_\infty\le c\). These tests belong to the form domain by \eqref{sp:ground} and truncation. Since
\[
 (Y^2f')'=\big((1-b)f-g\big)F'\in L^1(0,\infty),
\]
the flux has a trace at zero. The weak equation holds for compactly supported tests with arbitrary trace, so this flux is zero there. Hence
\[
 Y^2 f'=F\big((1-b)\bar f-\bar g\big).
\]
With \(B=F(f-\bar f)\) this gives
\[
 B'=Ff',\qquad (Y^2B'/F^2)'=(1-b)F'B/F^2-(\bar g)'.
\]
If \(g\in\mathcal C_\nu\), then \((\bar g)'\le0\). On a positive component of \(B\), the flux \(Y^2 B'/F^2\) is therefore increasing. Since \(B\) vanishes at the left endpoint, \(B'(r_0)>0\) at some interior point. Hence, to the right of \(r_0\) on this component,
\[
 B(r)\ge B(r_0)+\frac{Y(r_0)^2B'(r_0)}{F(r_0)^2}
                          \int_{r_0}^{r}\frac{F(s)^2}{Y(s)^2}\,ds .
\]
A finite right endpoint would have \(B=0\). An infinite endpoint contradicts boundedness of \(B\), since \(F(\infty)>0\) and \(Y(r)\to0\) as \(r\to\infty\). Thus \(B\le0\), so \(R\) preserves the cone for bounded inputs.

Put
\[
 \tau=\max\sigma\big(RP|_{\{\int f\,d\nu=0\}}\big).
\]
If tangent coercivity fails, the quadratic form gives \(p\tau\ge1\). By compactness, \(\tau\) is then an eigenvalue. We show that some bounded nonincreasing function of zero mean has nonzero projection onto the eigenspace for \(\tau\). Indeed, approximate \(Yf\) by \(h_l\) as in \eqref{sp:ground} and set \(w_l=h_l/Y\). Then
\[
 w_l=w_{l,1}-w_{l,2},\qquad
 w_{l,1}(r)=\int_r^\infty(w_l')_-\,ds,\qquad
 w_{l,2}(r)=\int_r^\infty(w_l')_+\,ds .
\]
Both terms are bounded, nonincreasing and belong to the form domain. Subtract their respective \(\nu\)-means. Since the centering map is continuous by \eqref{sp:ground}, these differences are dense in the tangent space. Thus the orthogonal projection in \(\mathfrak a\) cannot vanish on all centered inputs of this type. Choose one, denoted by \(g_0\), with nonzero projection.

Arguing as in Section~\ref{sec:end}, we obtain
\[
 g_j=\tau^{-j}(RP)^jg_0\longrightarrow f\ne0
 \quad\text{in the form norm},\qquad
 g_j\in L^\infty\cap\mathcal C_\nu,\qquad \int g_j\,d\nu=0 .
\]
For each fixed \(j\), the functions \(Y(1+tg_j)\) are positive and admissible after normalization for \(0<t<(1+\|g_j\|_\infty)^{-1}\). Moreover \((Y,Yg_j)_{\mathcal H}=\int g_j\,d\nu=0\). Thus the one-sided second variation at the maximizer \(Y/\|Y\|_{\mathcal H}\), computed as in \eqref{conehess}, yields
\[
 0\le\mathcal Q_Y(Yg_j)=\mathfrak a(g_j,g_j)-p\mathfrak a(RPg_j,g_j).
\]
No uniform bound on \(\|g_j\|_\infty\) is needed, since the variation is taken before passing to the limit in \(j\). Hence
\[
 0\le(1-p\tau)\mathfrak a(f,f)\le0.
\]
Consequently \(Yf\) belongs to the full Neumann kernel, since the linearized pairing with \(Y\) also vanishes. For \(A=(2+\alpha)/(2b)\) the scaling \(\rho^{A-1}Y(\rho r)\) yields
\[
 \mathcal L_Y((A-1)Y+rY')=-2Y.
\]
Put \(Z=(A-1)Y+rY'\). At infinity the power law gives \(Y(r)=O(r^{1-k})\), \(k>3\). Thus \(|Y'|\le Y\) and \(Y''=(1-V)Y\) give \(Z,Z'\in L^2(1,\infty)\). At the pole \(Z\) is bounded and
\[
 Z'(r)=AY'(r)+rY''(r)\longrightarrow0\qquad(r\downarrow0).
\]
Hence \(Z\in\mathcal H\), and the scaling identity holds for all tests up to zero. By symmetry,
\[
 -2\int f\,dm=\langle\mathcal L_Y Z,Yf\rangle
             =\langle\mathcal L_Y(Yf),Z\rangle=0.
\]
But \(f\in\mathcal C_\nu\) by closedness, \(f\ne0\) and \(\int f\,d\nu=0\). Thus \eqref{sp:masssign} gives \(V_*\int f\,dm<0\), a contradiction. Consequently \(p\tau<1\), and for \(h=Yf\perp_{\mathcal H}Y\),
\[
 \mathcal Q_Y(h)\ge (1-p\tau)\mathfrak a(f,f)
                 \ge(1-p\tau)(1-b)\|h\|_{\mathcal H}^2 .
\]
Finally \(\mathcal L_Y Y=-2bVY\). Therefore
\[
 \mathcal Q_Y(Y)=-2b\|Y\|_{\mathcal H}^2<0,\qquad
 \langle\mathcal L_Y Y,h\rangle=-2b(Y,h)_{\mathcal H}=0
 \quad(h\perp_{\mathcal H}Y).
\]
The splitting \(\mathcal H=\R Y\oplus Y^\perp\) now gives precisely one negative direction and a trivial kernel.

\proofstep{The variational conclusion.}
For any fixed pair for which all positive profiles have tangent coercivity, use
\[
 D_+(v)=\mathcal B_3((v_+/r)^p,(v_+/r)^p),\qquad
 E(v)=\tfrac12\|v\|_{\mathcal H}^2-D_+(v)/(2p).
\]
By Section~\ref{sp:log}, \(D_+\) is weakly continuous on the closed unit ball. Since it has positive supremum and degree \(2p\), a maximizer has norm one. For \(\|v\|_{\mathcal H}=1\) and \(D_+(v)>0\) put
\[
 \Pi(v)=D_+(v)^{-1/(2b)}v,\qquad
 \Phi(v)=E(\Pi(v))=\frac{p-1}{2p}D_+(v)^{-1/b}.
\]
Then \(\Pi\) maps these directions bijectively onto the constraint
\(G(w):=\|w\|_{\mathcal H}^2-D_+(w)=0\), \(w\ne0\). At a constrained critical point,
\[
 E'(w)=\lambda G'(w),\qquad
 0=E'(w)w=-2b\lambda\|w\|_{\mathcal H}^2
 \quad\Longrightarrow\quad\lambda=0 .
\]
Testing by the negative part gives \(w_-=0\). The Neumann Green kernel is strictly positive, so \(w>0\). In particular scaling the maximizer gives existence.

For compactness let \((v_j)\) be a Palais--Smale sequence for \(\Phi\) at bounded levels. Write \(d_j=D_+(v_j)\). The formula for \(\Phi\) and the HLS inequality give \(0<c\le d_j\le C\). Thus the tangential derivative of \(D_+\) tends to zero. Since \(D_+'(v_j)v_j=2pd_j\),
\[
 \big\|D_+'(v_j)-2pd_j(v_j,\cdot)_{\mathcal H}\big\|_{\mathcal H^*}\to0.
\]
Pass to \(v_j\rightharpoonup v\). By the compact embedding above, \(u_{v_j}\to u_v\) in \(L^s\). Hence the positive parts raised to powers \(p,b\) converge in \(L^{s/p},L^{s/b}\), respectively. The HLS inequality gives
\[
 d_j\to D_+(v)\ge c,\qquad
 D_+'(v_j)\to D_+'(v)\quad\text{in }\mathcal H^* .
\]
It follows that \(v_j\to v\) in \(\mathcal H\).

At a solution \(Y\) use the quadratic form \(\mathcal Q_Y\) defined above. Let \(t\to0\) along a sequence and let \(h=h_t\) satisfy \(\|h\|_{\mathcal H}=1\) and \(h_t\rightharpoonup h_0\). If \(Y+t h_t\) lies on the constraint, then \(h_0\perp_{\mathcal H} Y\) and
\[
 \liminf_{t\to0} \frac{E(Y+t h_t)-E(Y)}{t^2}
 \ge \tfrac12 \mathcal Q_Y(h_0)+\frac{2-p}{4}\liminf_{t\to0}\|h_t-h_0\|_{\mathcal H}^2.
\]
Indeed, the density difference divided by \(t\) converges in \(L^{6/(3+\alpha)}\) by compactness. In the pairing with the fixed density use the ordinary Taylor formula on compact interior intervals. For the tails, \eqref{power} with \(z=d/x\) gives
\[
 0\le(x+d)_+^p-x^p-px^{p-1}d\le(p^2/4)x^{p-2}d^2\qquad(x>0).
\]
Write \(a_t(r)\) for the quotient of the middle expression by \(x^{p-2}d^2\) with \(x=Y(r)\), \(d=t h_t(r)\), and use \(p(p-1)/2\) when \(d=0\). Then
\[
 0\le a_t\le p^2/4,\qquad
 a_t(r)\longrightarrow p(p-1)/2\quad(t\to0)
\]
locally uniformly, since \(Y\) is bounded below on compact intervals. Put \(z_t=h_t-h_0\). By \eqref{sp:ground}, \(z_t\rightharpoonup0\) in \(L^2(V\,dr)\). Dominated convergence gives \(a_t h_0\to p(p-1)h_0/2\) strongly in that space. Thus
\begin{align*}
 \int a_t Vh_t^2\,dr
 &=\int a_t Vh_0^2\,dr+2\int a_t Vh_0z_t\,dr+\int a_t Vz_t^2\,dr\\
 &\le \frac{p(p-1)}2\int Vh_0^2\,dr
       +\frac{p^2}{4}\|z_t\|_{\mathcal H}^2+o(1)\qquad(t\to0).
\end{align*}
For clarity, set \(\delta_t=((Y+t h_t)_+/r)^p-U^p\). The two contributions to the nonlocal energy are separated by
\[
 \frac{E(Y+t h_t)-E(Y)}{t^2}
 =\frac12\|h_t\|_{\mathcal H}^2
   -\frac1p\int a_t Vh_t^2\,dr
   -\frac1{2p}\mathcal B_3(\delta_t/t,\delta_t/t).
\]
Here the linear terms cancel by \(E'(Y)=0\). Since \(\delta_t/t\to pU^b u_{h_0}\) in \(L^{6/(3+\alpha)}\), the last term converges to \(-p\mathcal B_3(U^b u_{h_0},U^b u_{h_0})/2\). The remaining coefficient of \(\|z_t\|_{\mathcal H}^2\) is \(1/2-p/4=(2-p)/4>0\). This proves the lower bound. Also \(G'(Y)h_0=-2b(Y,h_0)_{\mathcal H}=0\) by the constraint, and
\(\|h_0\|_{\mathcal H}^2+\|z_t\|_{\mathcal H}^2=1+o(1)\).
Tangent coercivity therefore gives a uniform positive lower bound for the quotient, which proves strict quadratic growth.

We next prove isolation in \(\mathcal H\) by a normalized difference argument. In fact, if distinct critical points \(Y_j\) converge to \(Y\), put \(t_j=\|Y_j-Y\|_{\mathcal H}\), \(h_j=(Y_j-Y)/t_j\) and take \(h_j\rightharpoonup h\). Then \(u_{h_j}\to u_h\) in \(L^{6p/(3+\alpha)}\), and
\[
 \frac{u_{Y_j}^p-u_Y^p}{t_j}\longrightarrow
 p u_Y^{p-1}u_h\quad\text{in }L^{6/(3+\alpha)}.
\]
Fix \(R>0\). On \([0,R]\), \(Y_j\to Y\) uniformly and \(Y\) is bounded below by a positive constant. With the quotient extended by continuity,
\[
 \frac{Y_j^b-Y^b}{Y_j-Y}\longrightarrow bY^{b-1}
 \quad\text{uniformly on }[0,R],\qquad
 r^{2-p}A_0=VY^{2-p}\in L^1(0,R).
\]
Thus for \(\psi\in C_c^\infty([0,R))\), the local difference converges by domination and the nonlocal difference converges by the HLS inequality. Hence
\[
 (h,\psi)_{\mathcal H}=b\int Vh\psi\,dr+
              p\mathcal B_3(U^b u_h,U^b u_\psi).
\]
These tests can have \(\psi(0)\ne0\), so the identity includes the Neumann condition. By density it holds throughout \(\mathcal H\). The triviality of the kernel gives \(h=0\). Consequently the nonlocal difference term tends to zero in the dual. On \(\{h_j>0\}\) use concavity at \(Y\), and on \(\{h_j<0\}\) use concavity at \(Y_j\). With \(V_j=(I_\alpha*u_{Y_j}^p)u_{Y_j}^{p-2}\), the two bounds for the local contribution are
\[
 b\int V(h_j^+)^2\,dr\le b\|h_j^+\|_{\mathcal H}^2,\qquad
 b\int V_j(h_j^-)^2\,dr\le b\|h_j^-\|_{\mathcal H}^2
\]
by \eqref{sp:ground} for the respective profiles. Testing the difference in the two orders gives
\[
 \|h_j^\pm\|_{\mathcal H}^2\le b\|h_j^\pm\|_{\mathcal H}^2+o(1).
\]
Adding yields \(1\le b+o(1)\), a contradiction.

The deformation argument of Section~\ref{sec:unique-gap} now applies on the unit sphere of \(\mathcal H\). Indeed, the projection has the same formula, its sublevels stay away from \(D_+=0\), and the compactness, quadratic growth and isolation required there have just been proved. The normalized segment joining any two positive directions lies in \(D_+>0\). Thus there is only one positive profile. This proves Theorem~\ref{sp:new}. \hfill\(\square\)

\minorheading{Transfer to the critical problem}\label{sp:matching}
\begin{proposition}[The unique scale below the quadratic power]\label{sp:transfer}
Assume \eqref{sp:strip}. Then \(\#\soll=1\) for every sufficiently large \(\mu\). If \(Y\) is the profile of Theorem~\ref{sp:new} and \(k=u(0)^{-2}\) for \(u\in\soll\), then
\[
 \mu^{1/(p-1)}k\longrightarrow Y(0)^2/3.
\]
\end{proposition}
\begin{proof}
Theorem~\ref{thm:main} and Theorem~\ref{thm:smallfull} give existence of a large solution. For any sequence of centered large solutions with \(\mu\to\infty\), Lemma~\ref{lem:outer} gives, after extraction,
\[
 \mu k^b\to\tau_*>0,\qquad u_\mu/\sqrt k\to y_0/r\quad\text{in }L^2,\qquad y_0(0)=\sqrt3.
\]
Theorem~\ref{sp:new} gives \(\tau_*^{1/(2b)}y_0=Y\). Hence every such sequence has the common scale \(\mu^{1/b}k\to Y(0)^2/3\).

Suppose that two distinct centered large solutions exist along \(\mu\to\infty\). Then \(k_2/k_1\to1\). As in Section~\ref{sec:transfer}, put \(k=k_1\), \(\tau=\mu k^{p-1}\), \(F=y_0/r\), \(m=6/(3+\alpha)\), \(f_i=u_i/\sqrt k\) and
\[
 w=(f_1-f_2)/l,\qquad l=\sup_{0\le r\le1}(k+r)|f_1(r)-f_2(r)|+\|f_1-f_2\|_2.
\]
Write \(g=(f_1^p-f_2^p)/l\), \(V_i=I_\alpha*f_i^p\). Then
\[
 -\Delta w+w=k^2\Big(\sum_{j=0}^4 f_1^{4-j} f_2^j\Big)w+
 \tau(V_1 f_1^b-V_2 f_2^b)/l.
\]
At zero, \(mp<3\) gives
\[
 \int_{B_\epsilon}|f_i^b w|^m\,dx\lesssim\int_0^\epsilon r^{2-mp}\,dr
 \lesssim\epsilon^{3-mp}\qquad(0<\epsilon\le1).
\]
At infinity, \(1/m=1/2+\alpha/6\), \(f_i(r)\lesssim r^{-3/2}\) for \(r\ge1\), and \(\|w\|_2\le1\). Hence, for \(L\ge1\),
\begin{align*}
 \|f_i^b w\|_{L^m(r>L)}
 &\le\|f_i^b\|_{L^{6/\alpha}(r>L)}\|w\|_2
 \lesssim\left(\int_L^\infty r^{2-9b/\alpha}\,dr\right)^{\alpha/6}
 \lesssim L^{-(3b-\alpha)/2}.
\end{align*}
Since \(b\ge\alpha/2\), we have \(3b-\alpha\ge\alpha/2>0\). In particular this estimate gives decay also at the endpoint \(p=1+\alpha/2\).
Thus \(g\) is bounded in \(L^m\). On compact annuli the \(f_i\) are bounded above and away from zero. On each slightly larger annulus the coefficient of \(w\) in the divided equation is bounded, since \(f_i\) stay in a compact subinterval of \((0,\infty)\) and \(V_i\) are locally bounded there. Also \(I_\alpha*g\) is bounded in \(L^{m'}\), \(m'=6/(3-\alpha)>2\). Thus the equation for \(rw\) bounds its second derivative in \(L^2\) there. Interior one-dimensional compactness gives \(w\to w_*\) in \(C^1\) on the smaller annulus after extraction. The two end estimates imply \(g\to p F^b w_*\) in \(L^m\).

On \(\{w>0\}\) split the Hartree difference divided by \(l\) as \(V_2(f_1^b-f_2^b)/l+f_1^b(I_\alpha*g)\). Exchange the indices on the other sign. Take a smooth cut-off \(\chi_L\) equal to zero below \(L\) and to one above \(2L\), with \(|\chi_L'|\le C/L\). In the test by \(\chi_L^2 w\), concavity and the positive solution inequality for the smaller solution bound the local term including \(\tau\) by \(b\|\chi_L w\|_{H^1}^2\). The critical coefficient is \(O(k^2)\) as \(k\downarrow0\) for fixed \(L\) on this exterior. Hence
\[
 (1-b)\|\chi_L w\|_{H^1}^2
 \le C L^{-2}+C k^2+C\|g\|_m\sum_i\|f_i^b w\|_{L^m(r>L)}.
\]
Since \(b<1\), this gives tightness. Also \(\int_{B_\rho} w^2\le C\rho\) by normalization. Thus \(w\to w_*\) in \(L^2(\R^3)\) and \(\phi(r)=rw_*(r)\) solves the linearization at \(y_0\) on \((0,\infty)\).

To verify nonvanishing, let \(a_0=\lim_{\mu\to\infty} kw(0)\) after extraction. On \(B_1\) we have \(|w|\le C f_i\) and \(|g|\le C f_i^p\) by Lemma~\ref{lem:single} and the annular limit in Lemma~\ref{lem:outer}. On \(B_{1/2}\) the contribution to \(I_\alpha*g\) from outside \(B_1\) is bounded by H\"older. Since \(V_i\gtrsim1\) by integration over a fixed annulus, \(|I_\alpha*g|\lesssim V_i\) on \(B_{1/2}\). Also \(f_1\sim f_2\) there and \(|f_1^b-f_2^b|/l\lesssim f_i^{b-1}|w|\). Hence by \eqref{eq:b}, with \(\eta=\gamma\),
\[
 \frac{\tau}{l}|V_1(r) f_1(r)^b-V_2(r) f_2(r)^b|\lesssim\tau V_i(r) f_i(r)^{p-2}(k+r)^{-1}\lesssim r^{-2+\eta}(k+r)^{-1}.
\]

The inner estimates of Sections~\ref{sec:inner} and~\ref{sec:transfer} therefore give, for \(Z(t)=W_0(t)+2tW_0'(t)\) and \(W_0(t)=(1+t^2/3)^{-1/2}\), locally uniform convergence \(kw(kt)\to a_0Z(t)\) and the estimate
\[
 \sup_{Lk\le r\le\rho}|rw(r)-\rho w(\rho)|
 \le \rho|(rw)'(\rho)|+C(\rho^2+L^{-2}+\rho^\eta).
\]
Indeed, for \(h(r)=rw(r)\), the divided equation gives \(|h''(r)|\le C(1+k^2/r^4+r^{-2+\eta})\) on \(Lk\le r\le\rho\). Apply \eqref{eq:backward} with \(\gamma=\eta\).

Suppose \(w_*=0\). For fixed \(L\) and \(\rho\), annular \(C^1\) convergence gives \(h(\rho),h'(\rho)\to0\), whereas \(h(Lk)\to a_0 LZ(L)\). Consequently
\[
 |a_0 LZ(L)|\le C(\rho^2+L^{-2}+\rho^\eta).
\]
Let \(\rho\downarrow0\) and then \(L\to\infty\). Since \(LZ(L)\to-\sqrt3\), we get \(a_0=0\). Thus the inner convergence and the annular convergence give, respectively,
\[
 \sup_{0\le r\le Lk}(k+r)|w(r)|\to0,\qquad
 \sup_{\rho\le r\le1}(k+r)|w(r)|\to0\qquad(\mu\to\infty).
\]
On the remaining interval \(k+r\le(1+1/L)r\). Therefore
\[
 \limsup_{\mu\to\infty}\sup_{Lk\le r\le\rho}(k+r)|w(r)|
 \le C(1+1/L)(\rho^2+L^{-2}+\rho^\eta).
\]
Sending \(\rho\downarrow0\) and then \(L\to\infty\) gives \(\sup_{r\le1}(k+r)|w(r)|\to0\). Since \(\|w\|_2\to0\) as well, this contradicts \(\sup_{r\le1}(k+r)|w(r)|+\|w\|_2=1\). Hence \(w_*\ne0\).

Near zero \(I_\alpha*F^p\) and \(I_\alpha*(F^b w_*)\) are \(O(1+|\log r|+r^{\alpha-p})\) by Section~\ref{sp:log} and \(|w_*(r)|\le C/r\).  Thus \(\phi''(r)=O(1+r^{1-b}|\log r|+r^{\alpha-2b})\) near zero. Since \(\alpha-2b>-1\), \(\phi''\in L^1(0,1)\), so \(\phi'(0)\) exists. On \((1,\infty)\) we have \(\phi'=w_*+rw_*'\in L^2\) by the exterior estimate. Hence \(\phi\in\mathcal H\).

Write \(D_1=\tau_*\int (I_\alpha*F^p)F^{p-2}y_0\phi\) and \(A=(2+\alpha)/(2b)\). Applying \eqref{eq:mass} to \(u_i=\sqrt k\,f_i\) gives
\[
 \int_{\R^3} f_i^2=\frac{3+\alpha-p}{2p}\tau\int_{\R^3}(I_\alpha*f_i^p) f_i^p.
\]
Both identities have the same factor \(\tau\), since both \(f_i\) were defined with \(k=k_1\). By strong \(L^2\) convergence on the left and the HLS inequality on the right,
\[
 \frac{1}{4\pi}\int_{\R^3}(f_1+f_2)w\longrightarrow 2\int y_0\phi,\qquad
 \frac{\tau}{4\pi}\int_{\R^3}(V_1+V_2)g\longrightarrow 2pD_1.
\]
Indeed, \(f_i^p\to F^p\) in \(L^m\) by the bounds at both ends and \(g\to pF^bw_*\) in \(L^m\). Hence \(2\int y_0\phi=(3+\alpha-p)D_1\).

We now recover the boundary condition from this relation. Put
\(V_F=\tau_*(I_\alpha*F^p)F^{p-2}\) and \(Z=(A-1)y_0+ry_0'\). Define
\[
 \mathcal Q(\phi,\psi)=(\phi,\psi)_{\mathcal H}
 -b\int V_F\phi\psi\,dr
 -p\tau_*\mathcal B_3(F^b\phi/r,F^b\psi/r).
\]
Since \(\alpha-2b>-1\), \(V_F\in L^1(0,1)\). It is bounded at infinity by Section~\ref{sp:log}. Hence the local term is continuous on \(\mathcal H\times\mathcal H\), and the same holds for the last term by the HLS inequality. Apply \eqref{eq:trace-ibp} to the interior equation. The two densities in the nonlocal pairing belong to \(L^m\) since \(F,\phi/r,\psi/r\in L^{mp}\). Thus the cut-off error tends to zero by the HLS inequality. Since \(\phi''\in L^1(0,1)\), letting \(\epsilon\downarrow0\) and using the density of \(C_c^\infty([0,\infty))\) in \(\mathcal H\) gives
\[
 \mathcal Q(\phi,\psi)=-\phi'(0)\psi(0)\qquad(\psi\in\mathcal H).
\]
In particular the trace \(\phi'(0)\) is still unknown. On the other hand \(y_0,Z\in\mathcal H\) and \(y_0'(0)=Z'(0)=0\) by the pole estimates. The equation for \(y_0\) and the scaling identity give
\[
 \mathcal Q(y_0,\phi)=-2b\int V_F y_0\phi\,dr=-2bD_1,\qquad
 \mathcal Q(Z,\phi)=-2\int y_0\phi\,dr.
\]
Since \(Z(0)=(A-1)y_0(0)\), we have verified \eqref{eq:trace-tests} with \(y=y_0\). The mass relation above is precisely \eqref{eq:trace-mass}. Section~\ref{sec:trace-recovery} therefore gives \(D_1=0\) and \(\phi'(0)=0\).
Thus \(\phi\) is a nonzero Neumann kernel element. The amplitude change \(Y=\tau_*^{1/(2b)}y_0\) leaves the linearization unchanged. This contradicts Theorem~\ref{sp:new}.
\end{proof}

\begin{proof}[Proof of Theorem~\ref{thm:count} in dimension three]
Suppose first that \(p\ge\ptfive=\min\{2,1+\alpha/2\}\). By Theorem~\ref{thm:smallfull}, \(\#\sols=1\). For \(p\ge2+\alpha\) we have \(p>p_0\), so the consequence of \eqref{eq:masslaw} established after Lemma~\ref{lem:scale} gives \(\soll=\varnothing\).

Let \(\min\{2,1+\alpha/2\}\le p<2+\alpha\). By Theorem~\ref{thm:main}, \(\#\soll\ge1\). The following three cases exhaust this interval.
\[
 \begin{array}{ll}
  p_0\le p<2+\alpha & \text{Section~\ref{sec:inner}},\\
  2\le p<p_0 & \text{Theorem~\ref{thm:transfer}},\\
  1+\alpha/2\le p<\min\{2,p_0\} & \text{Proposition~\ref{sp:transfer}}.
 \end{array}
\]
The second case requires \(\alpha>1\), and the third requires \(0<\alpha<2\). In each case the cited result gives \(\#\soll=1\). Adding the small solution and using the lower bound from Section~\ref{sec:second} for \(p_-<p<\ptfive\) proves the three-dimensional row of \eqref{eq:count}.
\end{proof}

\paragraph{AI use declaration.}
In addition to the proof checks described in the Introduction, the author
used ChatGPT (OpenAI) to help draft and revise parts of the manuscript
and to check references. The author takes full responsibility for the
content of this article, including all mathematical statements and proofs.

\paragraph{Data availability.}
This work is theoretical. No datasets were generated or analysed in this study.

\par\medskip
\renewcommand{\runmark}{References}\markboth{References}{}
\phantomsection
\addtocontents{toc}{\protect\addvspace{7pt}}
\addcontentsline{toc}{section}{\protect
\end{document}